\documentclass[11pt,letterpaper,twoside,openany]{report}
\usepackage[T1]{fontenc}
\usepackage{lmodern,amsmath,amssymb,amsthm,microtype}
\usepackage[letterpaper,textwidth=6.38in,textheight=9.13in,centering,
            headheight=14pt,headsep=15pt,footskip=25pt]{geometry}
\usepackage{enumitem,needspace,tikz,tikz-cd,etoolbox,fancyhdr}
\usetikzlibrary{decorations.markings}
\definecolor{crossref}{RGB}{13,70,94}
\definecolor{paperref}{RGB}{15,84,73}
\usepackage[colorlinks=true,linkcolor=crossref,citecolor=paperref,urlcolor=paperref,hypertexnames=false,pdfencoding=auto,
            bookmarksnumbered,bookmarksdepth=2,bookmarksopen,bookmarksopenlevel=0,linktoc=all]{hyperref}
\hypersetup{pdftitle={Some aspects of two-dimensional groups},pdfauthor={Daniel T. Wise}}
\ifdefined\pdfgentounicode
  \input glyphtounicode
\fi

\renewcommand{\bibname}{References}
\makeatletter
\renewcommand*\l@section{\@dottedtocline{1}{1.5em}{3.1em}}
\renewcommand{\@makechapterhead}[1]{%
  {\parindent\z@\centering\normalfont\interlinepenalty\@M
   \scshape \@chapapp\space\thechapter\par\nobreak\vskip 6pt
   \normalfont\Large\bfseries #1\par\nobreak\vskip 16pt}}
\renewcommand{\@makeschapterhead}[1]{%
  {\parindent\z@\centering\normalfont\Large\bfseries #1\par\nobreak\vskip 9pt}}
\renewcommand{\section}{\@startsection{section}{1}{\z@}%
  {-2.5ex plus -.5ex minus -.2ex}{1.15ex plus .2ex}%
  {\centering\normalfont\large\bfseries}}
\newcommand{\withperiod}[1]{#1\@addpunct{.}}
\renewcommand{\subsection}{\@startsection{subsection}{2}{\z@}%
  {-2ex plus -.4ex minus -.2ex}{-.65em}%
  {\normalfont\normalsize\bfseries\withperiod}}
\renewcommand{\@seccntformat}[1]{\csname the#1\endcsname.\enspace}
\patchcmd{\thebibliography}{\chapter*{\bibname}}%
  {\chapter*{\bibname}\markboth{References}{}\addcontentsline{toc}{chapter}{\bibname}\small}{}{}
\patchcmd{\thebibliography}{\@mkboth{\MakeUppercase\bibname}{\MakeUppercase\bibname}}{}{}{}
\renewenvironment{abstract}
  {\normalsize\begin{list}{}{\setlength{\leftmargin}{1.55em}\setlength{\rightmargin}{1.55em}
   \setlength{\topsep}{.1em}\setlength{\parsep}{3.5pt}\setlength{\listparindent}{1.25em}}\item\relax\textsc{Abstract.}\enspace}
  {\end{list}\medskip}
\newcommand{\introtopic}[1]{%
  \subsection*{#1}%
  \begingroup\def\toclevel@subsection{1}%
  \addcontentsline{toc}{subsection}{#1}\endgroup}
\makeatother

\renewcommand{\sectionmark}[1]{}
\fancypagestyle{plain}{\fancyhf{}\fancyfoot[C]{\small\thepage}}
\setlist{itemsep=2pt,topsep=4pt,parsep=0pt}
\setlist[enumerate]{label=\textup{(\arabic*)},leftmargin=2.4em}

\newtheorem{theorem}{Theorem}[chapter]
\newtheorem{lemma}[theorem]{Lemma}
\newtheorem{proposition}[theorem]{Proposition}
\newtheorem{corollary}[theorem]{Corollary}
\newtheorem{mainlemma}[theorem]{Main Lemma}
\newtheorem{criterion}[theorem]{Criterion}
\newtheorem*{restatement}{\resultname}
\newenvironment{introresult}[2][Theorem]
  {\def\resultname{#1~\ref{#2}}\begin{restatement}}
  {\end{restatement}}
\theoremstyle{definition}
\newtheorem{example}[theorem]{Example}
\newtheorem{definition}[theorem]{Definition}
\theoremstyle{remark}
\newtheorem{remark}[theorem]{Remark}

\def\C{\mathcal C}
\newcommand{\Z}{\mathbb Z}
\newcommand{\Q}{\mathbb Q}
\newcommand{\area}{\mathrm{Area}}

\newcommand{\Yt}{\widetilde Y}
\newcommand{\rank}{\operatorname{rank}}
\newcommand{\im}{\operatorname{im}}
\newcommand{\onto}{\twoheadrightarrow}
\newcommand{\imm}{\looparrowright}
\newcommand{\fg}{f.g.\@}
\newcommand{\step}[1]{\par\needspace{3\baselineskip}\smallskip\noindent\textbf{\withperiod{#1}}\enspace\ignorespaces}
\newcommand{\pf}{\par\smallskip\noindent\emph{Proof.}\enspace\ignorespaces}
\newcommand{\XX}{\widehat X}
\newcommand{\wt}{\operatorname{wt}}
\newcommand{\out}{\operatorname{out}}
\newcommand{\sect}[1]{\S\ref{#1}}
\newcommand{\rk}{\operatorname{rk}}
\newcommand{\End}{\operatorname{End}}
\newcommand{\arxivref}[1]{\href{https://arxiv.org/abs/#1}{\texttt{arXiv:#1}}}
\newcommand{\doiref}[1]{\href{https://doi.org/#1}{\texttt{doi:#1}}}

\newcommand{\supp}{\operatorname{supp}}
\newcommand{\CAT}{\mathrm{CAT}(0)}

\newcommand{\Hm}{\mathsf H}
\newcommand{\Tor}{\operatorname{Tor}}

\newcommand{\Stab}{\operatorname{Stab}}

\title{Some aspects of two-dimensional groups}
\author{Daniel T. Wise}
\date{}

\begin{document}
\pagenumbering{roman}
\thispagestyle{empty}
\pdfbookmark[0]{Some aspects of two-dimensional groups}{title}
\vspace*{.083\textheight}
\begin{center}
  {\huge\bfseries Some aspects of\\[.26em] two-dimensional groups\par}
  \vspace{1.55em}
  {\large\scshape Daniel T. Wise\par}
\end{center}
\vspace{1em}
\begin{center}
\begin{minipage}{.96\textwidth}

\begin{abstract}
Every contractible $2$-complex has nonpositive towers.
We prove that if a connected $2$-complex $X$ has nonpositive towers,
then $G=\pi_1X$ is coherent. For each finitely generated $H\le G$
we construct a finite $K(H,1)$ of dimension at most two in a space
homotopy equivalent to the corresponding cover.

We characterize nonpositive towers both by vanishing of the second
$L^2$-Betti number of the universal cover and by asphericity together
with \mbox{$b_2(H)<b_1(H)$} over $\mathbb Q$ for every nontrivial
finitely generated $H\le G$.

In particular every labelled oriented tree group is coherent.
If the tree is finite with distinct edge labels, its standard complex
has nonpositive immersions and the second derived subgroup is locally
free. Coherence gives minimal Seifert manifolds for smooth ribbon
$n$-knots with $n\ge3$.

A second proof of coherence uses two affine actions to give each
finitely generated subgroup of $G$ a finite hierarchy with finitely
generated edge groups and trivial leaves. For groups with such
hierarchies we construct Linnell embeddings over arbitrary division
rings. An angle estimate gives the zero-divisor conjecture in
characteristic zero for fundamental groups of compact nonpositively
curved piecewise Euclidean $2$-complexes.

For compact $2$-complexes with negative immersions we construct
acylindrical quasiconvex hierarchies and characterize the fundamental
groups up to finite index. In hyperbolic virtually
free-by-cyclic groups, a finitely generated subgroup is quasiconvex
if and only if it has finite height.

We prove the strengthened Hanna Neumann inequality with coefficient
one for first $L^2$-Betti numbers in torsion-free locally quasiconvex
hyperbolic groups that are virtually compact special. In free groups
we give the sharp bound on intersection rank in terms of the ranks
of the two subgroups and their join.
\end{abstract}

\end{minipage}
\end{center}
\clearpage

\pdfbookmark[0]{Contents}{contents}
\begingroup
\small
\setlength{\baselineskip}{11.2pt}

\tableofcontents
\endgroup
\clearpage
\pagenumbering{arabic}

\chapter*{Introduction}
\markboth{Introduction}{}
\addcontentsline{toc}{chapter}{Introduction}

Let $X$ be a connected subcomplex of a contractible $2$-complex.
Then $\pi_1X$ is coherent, i.e.\ every finitely generated subgroup
of $\pi_1X$ is finitely presented. In fact each such subgroup has
a finite classifying space of dimension at most two.

A tree $T$ whose edges are oriented and labelled by
vertices of $T$ is called a \emph{labelled oriented tree} (LOT).
Such trees occur in Yajima's description of ribbon $2$-knot groups
\cite[p.~441]{Yajima} and in Howie's study of ribbon disc complements
\cite{HowLOT,HowRibbon}. For a finite LOT let $X_T$ be the standard
$2$-complex of the presentation
\[
       G_T=\langle V(T)\mid uz=zv \text{ for each }
                       u\xrightarrow{z}v\text{ in }T\rangle .
\]
Attach a disc to $X_T$ along any one of the generators. The resulting
complex is contractible. Indeed, adjacent generators are conjugate,
so the complex is simply connected, and its Euler characteristic
is one.

Thus $G_T$ is coherent. The same conclusion holds for infinite
trees (Corollary~\ref{coherence:cor:lot}).

\introtopic{Nonpositive towers}
A finite composition of subcomplex inclusions and covering maps is
called a \emph{tower}. Chapter~\ref{ch:towers} proves the following
result, which I have been curious about for over twenty years
(see e.g.\ Chemtov and Wise \cite{CWT}).

\begin{introresult}{towers:thm}
Let $A\to Y$ be a tower where $Y$ is a contractible $2$-complex.
If $A$ is finite and connected and $\chi(A)>0$ then $A$ is contractible.
\end{introresult}

A $2$-complex $Y$ has \emph{nonpositive towers} if every
finite connected tower $A\to Y$ with $\chi(A)>0$ has contractible
source. Asphericity alone does not suffice. The product of two
bouquets of two circles is aspherical and has Euler characteristic
one, so its identity tower fails the test.

By Theorem~\ref{towers:equiv}, a connected $2$-complex $Y$ has
nonpositive towers if and only if $Y$ is aspherical and $G=\pi_1Y$
satisfies
\begin{equation*}
  b_2(H)<b_1(H)\qquad\text{for each nontrivial finitely generated }
                                      H\le G. \tag{B}\label{intro:betti}
\end{equation*}
The $b_i$ are rational Betti numbers. Since they are integers,
\eqref{intro:betti} is equivalent to $1-b_1(H)+b_2(H)\le0$.
The left side is the Euler characteristic of any finite
two-dimensional $K(H,1)$, since $b_0(H)=1$. Equality occurs even
for noncyclic $H$. For the torus we have $b_1(\Z^2)=2$ and
$b_2(\Z^2)=1$. For the additional strict
inequality on towers see Corollary~\ref{ni:strict}.

Each $H$ in \eqref{intro:betti} has $b_1(H)\ge1$ and hence maps
onto $\Z$. Thus $G$ is \emph{locally indicable}.
Theorem~\ref{towers:equiv} also shows that it suffices to test
towers built from inclusions and infinite cyclic covers.
A third equivalent condition is $b_2^{(2)}(\widetilde Y)=0$, as
conjectured in \cite[Conjecture~1.1]{AL}. See Theorem~\ref{towers:l2},
Corollary~\ref{nph:criterion} and Remark~\ref{nph:infinite}.

\introtopic{Coherence}
Can we turn \eqref{intro:betti} into a finite presentation for $H$?

\begin{introresult}{coherence:thm:main}
Let $X$ be a connected $2$-complex with nonpositive towers. Then
$\pi_1X$ is coherent. Each finitely generated subgroup has a finite
classifying space of dimension at most two.
\end{introresult}

Put $G=\pi_1X$. Let $1\ne H\le G$ be finitely generated and let $X_H$ be the
corresponding cover of $X$. Choose a finite connected subcomplex
$B\subset X_H$ with $\pi_1B\onto H$.
How large can we make $\chi(B)$? The exact sequence of the pair gives
\[
            \chi(B)+b_2(X_H,B)=1-b_1(H)+b_2(H).
\]
If we attain the upper bound for $\chi(B)$, then $\pi_1B\to H$ is
injective by Lemma~\ref{coherence:lem:ns}. The lemma uses OpenAI's solution
of Howie's problem on nonsingular systems of equations \cite{HowPairs,NS}. We attain the bound
after replacing $X_H$ by a homotopy equivalent $2$-complex.

The carrier lemma is used twice. Suppose a connected $2$-complex
$Y$ satisfies \hyperref[towers:star]{$(*)$} of \sect{towers:passing}.
In every $2$-complex homotopy equivalent to $Y$, each finite connected
subcomplex of positive Euler characteristic is contractible.
Given a nontrivial finitely generated $H\le\pi_1Y$, Lemma~\ref{coherence:lem:carrier}
gives a finite connected
$B\subset W\simeq Y$ with $\im(\pi_1B\to\pi_1W)$ containing $H$ and
\[
              1-b_1(H)+b_2(H)\le\chi(B)\le0 .
\]
This proves \eqref{intro:betti} for $\pi_1Y$. Since the condition
passes to subgroups, we can pass to arbitrary covers in
Theorem~\ref{towers:equiv}. For Theorem~\ref{coherence:thm:main}
we take $Y=X_H$. Now $\pi_1B\onto H$, so the exact sequence
of $(W,B)$ forces equality on the left.

In the proof of the carrier lemma we start with a map $C\to Z$
of finite $2$-complexes. Several faces of $C$ can map to the same
face of $Z$. How can we keep just one copy of each image face
without decreasing Euler characteristic? In \sect{coherence:sec:proof}
we retain the first term in the count of edge ends used by
Bartholdi, Ionin, Kuzminskiy and Mikhailov \cite[\S6]{BIKM} in their
proof of Whitehead's asphericity conjecture \cite{Wh41}. The count then gives $\chi(B)\ge\chi(C)$
by \eqref{coherence:eq:comparison}.

Applying Theorem~\ref{coherence:thm:contract} to $X_T$ gives the
example at the start of the paper.

\begin{introresult}[Corollary]{coherence:cor:lot}
Every labelled oriented tree group is coherent, even when the tree is infinite.
\end{introresult}
For a finite LOT we exhibit an HNN splitting of $G_T$ with finitely
generated and hence finitely presented base (Proposition~\ref{coherence:prop:hnn}).
It follows from the work of Howie and Silver \cite{HowRibbon,Silver}
that every smooth ribbon $n$-knot in $S^{n+2}$ with $n\ge3$ admits
a minimal Seifert manifold (Corollary~\ref{coherence:cor:silver}).

\introtopic{Immersions}
Can we replace towers by immersions? An \emph{immersion} is a
locally injective combinatorial map. A complex $X$ has \emph{nonpositive
immersions} \cite{Wise03,Wise} if each compact connected $A$ immersing in $X$ with
$\chi(A)>0$ is simply connected. There are contractible
$2$-complexes which fail this test
\cite{CWT,FisherW}. Coherence for complexes with nonpositive
immersions was conjectured in \cite[Conjecture~12.11]{Invitation}.
For immersed attaching maps Jaikin-Zapirain and Linton proved
homological coherence \cite[Theorem~3.6]{JZL}.
Theorem~\ref{coherence:thm:npi} gives coherence in that case.
The \hyperref[nph:early]{tower argument} in \sect{nph:towers}
removes the restriction on attaching maps.

A LOT is called \emph{injective} if distinct edges have distinct
labels \cite[p.~286]{HuR}. The next result settles the injective
case of \cite[Conjecture~12.21]{Invitation}.

\begin{introresult}{injective:npi}
Let $T$ be a finite injective LOT. If $A\to X_T$ is
an immersion with $A$ finite and connected, then $\chi(A)\le0$
or $A$ is contractible.
\end{introresult}

Both proofs use the selection graph of Huck and Rosebrock \cite{HuR}.
The first (\sect{injective:first}) follows a plan of Harlander and
Rosebrock \cite[\S7]{HR2}, separating subtrees by splitting vertices. The second proof
(\sect{injective:second}) uses the cover $\widehat X_T$
corresponding to the second derived subgroup $G_T''=[G_T',G_T']$,
where $G_T'=[G_T,G_T]$. By Theorem~\ref{injective:metabelian},
every finite connected complex immersing in $\widehat X_T$ is homotopy
equivalent to a graph. In particular $G_T''$ is locally free
(Corollary~\ref{injective:localfree}). Thus every alternating knot
group has locally free second derived subgroup
(Corollary~\ref{injective:alternating}). For a nonfibred alternating
knot the first derived subgroup is never locally free \cite{FF}.

Can \emph{contractible} be replaced by \emph{collapsible}? We give an
injective LOT $T$ on eleven vertices and an immersion
$A\to X_T$ where $A$ is contractible, has $34$ squares, and has no
free faces. The tree $T$ is reduced, i.e.\ each leaf labels an edge
and no edge is labelled by an endpoint. A sphere with $68$ squares maps to $X_T$ by a combinatorial
map locally injective off the vertices (Theorem~\ref{injective:doublethm}).

\introtopic{Hierarchies}
A finite hierarchy expresses a group as the fundamental group of a finite graph of groups and
repeats this on vertex groups, stopping after finitely many steps.
If we split $G_T$ as an HNN extension and then split the base,
why should this process stop? For a finite injective LOT
we first arrange that the base lies in $G_T'$. At each subsequent
HNN splitting we decrease the rank of the image of the base in
$G_T'/G_T''$. When the rank is zero we have a finitely generated
subgroup of $G_T''$ and hence a free group (\sect{injective:hier}).

\begin{introresult}{injective:hierarchy}
Let $T$ be a finite injective LOT. Every finitely generated subgroup of
$G_T$ has a finite hierarchy over finitely generated subgroups
terminating in trivial groups.
\end{introresult}

For an injective LOT this proof bounds the depth in terms of the
Alexander polynomial (Remark~\ref{injective:depth}). To get a
hierarchy without assuming injectivity, we return to
\eqref{intro:betti}.

\begin{introresult}[Corollary]{nph:betti}
Let $G$ have geometric dimension at most two and satisfy
\eqref{intro:betti}. Every finitely generated subgroup of $G$
has a finite hierarchy over finitely generated groups terminating
in trivial groups.
\end{introresult}

This applies to every LOT, even an infinite one
(Corollary~\ref{nph:lot}). In the combinatorial setting we can
weaken the tower hypothesis itself.

\begin{introresult}{nph:main}
Let $X$ be a connected combinatorial $2$-complex. Suppose that
every finite connected tower $Y\to X$ with $\chi(Y)>0$ has
$\pi_1Y=1$. Every finitely generated subgroup of $\pi_1X$ has a
finite hierarchy over finitely generated subgroups terminating
in trivial groups.
\end{introresult}

Both nonpositive towers and nonpositive immersions imply this
hypothesis, denoted by \eqref{nph:NT}. Put $G=\pi_1X$. We use two affine actions.
The first is on a vector space over the division
closure $D_G$ of $\Q G$. Its point stabilizers account for all of
the second homology with these coefficients
(Theorem~\ref{nph:ordinary}). A finite approximation inside each
stabilizer gives vanishing of this homology. Why use another
action? The first action can fix a point even for $\Z^2$. On a finite
direct sum of copies of $D_G/\Q G$ we record the obstruction to splitting the second
boundary map over $\Q G$. On each leaf of the resulting hierarchy
the obstruction vanishes, so the leaf is free. This second argument
applies to any locally indicable group of rational cohomological
dimension at most two with vanishing second $L^2$-Betti number
(Theorem~\ref{nph:algebra}).

\introtopic{Division rings}
Let $k$ be a division ring. Suppose $G=A*_C B$ and we have
embedded $kA$ and $kB$ in division
rings. Do they induce the same division ring on $kC$? Even if we
can arrange this, we face the same problem at the next stage, where
\emph{any} subgroup of $G$ might be an edge group.

For this purpose we allow more general hierarchies
(Definition~\ref{rings:hierarchy}). Start with the trivial group
and close under directed unions and fundamental groups of arbitrary
graphs of groups whose vertex groups have already been obtained.
An embedding of $kG$ in a division ring $D$
is \emph{Linnell} if $kG$ generates $D$ as a division ring and,
for each $H\le G$, representatives of distinct cosets $Hg$ are left
linearly independent over the division subring generated by $kH$
\cite[\S2.3]{JZL}. See also \cite[Definition~2.2]{FS}.

\begin{introresult}{rings:thm}
For each group $G$ so obtained and each division ring $k$, the
group ring $kG$ has a Linnell embedding in a division ring.
In particular $kG$ has no zero divisors.
\end{introresult}

For instance, every LOT group $G_T$ is the directed union of its
finitely generated subgroups, each of which has a finite hierarchy
by Corollary~\ref{nph:lot}. Thus $kG_T$ embeds in a division ring.

After adjoining variables we compute the rank of a matrix by
putting vector spaces at the vertices and edges of a tree. We
minimize the sum of the dimensions at the vertices less the sum
at the edges, taking one representative of each orbit
(Proposition~\ref{rings:tree}). For a matrix over a subgroup we get the
same answer by restricting the action to the subgroup
(Proposition~\ref{rings:restriction}).

\introtopic{Zero divisors}
The zero-divisor problem goes back to Higman \cite[p.~77]{Hig}
and Kaplansky \cite[Problem~6]{Kap}. Can a free action on a
$2$-complex rule out zero divisors? In characteristic zero we can use the geometry of the
complex without first finding a hierarchy for $G$.

\begin{introresult}{angles:main}
Let $G$ act freely by cellular isometries on a proper locally finite
$\CAT$ piecewise Euclidean $2$-complex. Then $kG$ has no zero
divisors for any field $k$ of characteristic zero.
\end{introresult}

Criterion~\ref{angles:criterion} reduces the problem to two
conditions on a subdivision. Every finite subcomplex must lie
in a finite connected subcomplex with vanishing first homology
over $\mathbb C$, and every absolutely summable $2$-cycle must
vanish. The first condition follows by using metric balls.
For the second, we recover each coefficient of a $2$-chain from
its boundary.

Fix a point $p$ inside a triangle $F$. Orient the circle
of directions at $p$ using $F$. Measure the signed angle subtended
at $p$ by each oriented edge, in turns.
The sum around $F$ is one, and the sum around every other triangle
is zero. Since each edge subtends less than half a turn, we obtain
\[
                      |z_F|\le\tfrac12\|\partial z\|_1
\]
for every absolutely summable $2$-chain $z=\sum_Q z_Q Q$.

In the proof of the criterion a relation $ab=0$ with $a,b$ nonzero
in $\mathbb C G$ gives coefficient spaces on the cells whose
zeroth homology has von Neumann dimension strictly between zero
and one. We enlarge the spaces until each $1$-cycle bounds uniquely.
The dimension stays in this interval and is now an Euler characteristic,
hence an integer.

\introtopic{Negative immersions}
What more can we deduce if $-\chi(Y)$ grows at least linearly
with the number of faces? Fix $\kappa>0$ and require
$-\chi(Y)\ge\kappa\,\mathrm{Area}(Y)$ for each compact connected
immersion $Y\to X$ with $\pi_1Y\ne1$ in which the attaching maps
traverse each edge at least twice, counting occurrences.
Here $\mathrm{Area}(Y)$ counts the $2$-cells. This is the weaker
of the two conventions for \emph{negative immersions}
in \sect{ni:statement}. For the suggestion see \cite{Wise04} and
for this formulation see Abdenbi and Wise \cite[\S2]{niAW}.

Each splitting in the hierarchy below is a finite graph of finitely
generated groups. Quasiconvexity refers to the edge groups in the group
being split. Acylindricity means that sufficiently long segments of
the Bass--Serre tree have trivial pointwise stabilizer.

\begin{introresult}{ni:main}
Let $X$ be a compact connected combinatorial $2$-complex with negative
immersions. Each finitely generated subgroup of $\pi_1X$ has an
acylindrical quasiconvex hierarchy ending in cyclic groups. It is
hyperbolic, locally quasiconvex and virtually compact special.
\end{introresult}

For hyperbolicity and virtual specialness in the one-relator case see Linton~\cite[Theorem 7.2]{Linton}.
The cores of Proposition~\ref{ni:blobcore}, related to those of
Meanwell and Wise \cite{niMW}, give a positive first $L^2$-Betti
number for every finitely generated noncyclic subgroup. By
Theorem~\ref{ni:abs} this positivity suffices for any coherent
locally indicable group.

How do we prove local quasiconvexity at each step of the hierarchy?
In \sect{ni:secgeom} we use the cores again to control intersections
with vertex groups. For partial graph immersions of finite directed height we control
these intersections by cutting graphs (Proposition~\ref{ni:awedge}).
A different proof uses homological fillings. We count the distinct
faces that a filling projects to in a subgroup cover
(Lemma~\ref{fill:test} and Theorem~\ref{fill:main}).

Which groups admit a model with negative immersions? For
infinite finitely generated groups the answer up to finite
index is given by Theorem~\ref{model:virtual}. One characterization
is that the group is virtually free-by-$\Z$ and contains no
$F_r\rtimes\Z$ with $1\le r<\infty$. Here $F_r$ is free of rank
$r$, whereas the free kernel in the first condition can have
infinite rank.

\introtopic{Finite height}
What happens if we allow these mapping tori? For $H\le G$, its
\emph{height} is the supremum of the sizes of finite families of
distinct cosets $gH$ whose stabilizers have infinite common
intersection. Gitik, Mitra, Rips and Sageev \cite{htGMRS} proved
that quasiconvex subgroups of hyperbolic groups have finite height.
Swarup asked about the converse for finitely presented subgroups
\cite[p.~40]{htMitra}.

\begin{introresult}{ht:main}
Let $G$ be hyperbolic and virtually free-by-cyclic. A finitely
generated subgroup is quasiconvex if and only if it has finite
height in $G$.
\end{introresult}

In \sect{ni:secgeom} the combination theorem already gives quasiconvex edge
groups. Chapter~\ref{ch:height} tests a \emph{given} finite hierarchy
over finitely generated groups. Under the hypotheses of
Theorem~\ref{ht:main} it is quasiconvex exactly when each edge
group has finite height in the group being split
(Corollary~\ref{ht:hierarchy}). By Corollary~\ref{ht:towers} this applies under \eqref{nph:NT}
when $\pi_1X$ is hyperbolic and virtually RFRS (\sect{fill:start}).
Theorem~\ref{ht:asc} treats injective
endomorphisms of finite-rank free groups.

\introtopic{Intersections}
How large can the intersections $A\cap gBg^{-1}$ be, taken together?

\begin{introresult}{hn:main}
Let $G$ be torsion-free, hyperbolic, locally quasiconvex and virtually compact special.
For finitely generated $A,B\le G$,
\[
 \sum_{AgB\in A\backslash G/B} b_1^{(2)}(A\cap gBg^{-1})
                \le b_1^{(2)}(A)\,b_1^{(2)}(B).
\]
\end{introresult}

For a free group $H$ of finite rank, $b_1^{(2)}(H)=\max\{0,\rank H-1\}$.
Hanna Neumann \cite{hnHanna} asked whether the coefficient two in
her bound for a single intersection could be replaced by one.
Walter Neumann \cite[Question~2.2]{hnWalter} asked for coefficient one
in the bound for the sum over double cosets. This is the strengthened
Hanna Neumann inequality, proved independently by Friedman and
Mineyev \cite{hnFr,hnMineyev}.

For surface groups see Antol\'in and Jaikin-Zapirain \cite{hnAJ},
and for limit groups and certain graphs of free groups with cyclic
edge groups see Fisher and Morales \cite{hnFM}.

Suppose further that $A\cap B\ne1$ and $G=\langle A,B\rangle$.
If the sum over double cosets \emph{in the join} is positive,
Theorem~\ref{hn:sharp} gives a bound involving $b_1^{(2)}(G)$ as well.
For free groups this gives the sharp upper bound proposed by
Soroko \cite[Conjecture~1.3]{hnSor}. The single term $A\cap B$ can attain it
(\hyperref[hn:sharpness]{examples in \S\ref*{hn:join}}).
Corollary~\ref{hn:minimum} uses the minimum of $b_1^{(2)}$
over finitely generated overgroups of each subgroup.
Theorem~\ref{vfhn:main} treats virtually free groups.

For complexes with negative immersions in the point convention,
a face count in the pullback of two covers bounds the sum of the
ordinary second Betti numbers \eqref{blob:pullback}.
For the HNN extensions in \eqref{bridge:split},
Theorem~\ref{bridge:main} refines the product bound for
quasiconvex subgroups by counting edges in ordered trees.

\clearpage
\introtopic{Guide to the proofs}
The proof of coherence on \hyperref[coherence:thm:main]{p.~\pageref*{coherence:thm:main}}
uses no splitting. For combinatorial complexes, Chapter~\ref{ch:nph}
constructs the hierarchy independently and then applies
Jaikin-Zapirain and Linton \cite[Theorem~4.6]{JZL}
on \hyperref[nph:second]{p.~\pageref*{nph:second}}.
The proof for injective LOTs in \sect{injective:hier}
uses neither affine action.

There are two ways to count the intersections in Theorem~\ref{hn:main}.
Both use the same finite cover (\sect{hn:hall}). One counts dimensions
by maximum excess or by \hyperref[hn:rows]{generic rows} (\sect{hn:count}).
The other matches pairs of marks (\sect{hn:marks}) as in Dicks's
\hyperref[bridge:free]{bridge argument} for free groups \cite{bridgeD}.
The \hyperref[hn:square]{example on p.~\pageref*{hn:square}} shows
what is gained by keeping track of the span of the intersections.

\begin{center}
\small
\renewcommand{\arraystretch}{1.18}
\begin{tabular}{@{}ll@{}}
\hline
\textit{Result} & \textit{Main steps}\\
\hline
Coherence (Theorem~\ref{coherence:thm:main}) & Carrier (Lemma~\ref{coherence:lem:carrier}) and injectivity (Lemma~\ref{coherence:lem:ns})\\
Vanishing of $b_2^{(2)}$ (Proposition~\ref{nph:van}) & Theorem~\ref{nph:ordinary}(H) and approximation in \sect{nph:approx}\\
Trivial leaves (Theorem~\ref{nph:algebra}) & Quotient action (Theorem~\ref{nph:quot}) and splitting free groups\\
Linnell embeddings (Theorem~\ref{rings:thm}) & Coset independence (Lemma~\ref{rings:cosets}) and ranks (Theorem~\ref{rings:intrinsic})\\
Zero divisors (Theorem~\ref{angles:main}) & \hyperref[angles:measure]{Angle estimate} in \sect{angles:geometry} and Criterion~\ref{angles:criterion}\\
Cyclic leaves (Theorem~\ref{ni:abs}) & Theorem~\ref{nph:ordinary}(T), Corollary~\ref{nph:minimum} and \eqref{ni:plus}\\
Virtual models (Theorem~\ref{model:virtual}) & Cuts in \sect{ni:awcuts} and realization in \sect{fill:realize}\\
Affine closure (Proposition~\ref{model:closed}) & Injectivity in Theorem~\ref{nph:ordinary}(H)\\
Finite height (Theorem~\ref{ht:main}) & Estimate \eqref{ht:cost}, flaring (\sect{ht:flaring}) and Lemma~\ref{ht:period}\\
\hyperref[hn:sharpness]{Sharp bound for free groups} & Counting in \S\S\ref{hn:graphs}--\ref{hn:count} and the join in \sect{hn:join}\\
General product bound \eqref{hn:product} & Hall (\sect{hn:geometry}), then Lemma~\ref{hn:translate} or the injection in \sect{hn:marks}\\
Minimum in the join (Corollary~\ref{hn:minimum}) & The image formula of Corollary~\ref{nph:minimum}\\
Several orbits (Lemma~\ref{vfhn:orbits}) & Direct sum in Theorem~\ref{nph:ordinary}(H)\\
Bridge count (Theorem~\ref{bridge:main}) & Lemma~\ref{bridge:count} and cancellation in \sect{bridge:heights}\\
\hline
\end{tabular}
\end{center}

\introtopic{Use of generative AI}
OpenAI's ChatGPT assisted in organizing and revising this manuscript,
developing and checking mathematical arguments, drafting portions
of the exposition and checking references.

\chapter[Nonpositive towers for contractible 2-complexes]{Nonpositive towers for contractible $2$-complexes}\label{ch:towers}
\begingroup
\setlist[enumerate]{label=\textup{(\roman*)},leftmargin=2.4em}

\section{From subcomplexes to covers}\label{towers:passing}
All complexes in this chapter are CW complexes of dimension at most two.
Unless otherwise specified we use rational homology and write
$b_i=\dim_{\Q}H_i$. A tilde denotes the universal cover. A \emph{tower}
is a finite composition of subcomplex inclusions and covering maps.
A complex $X$ has \emph{nonpositive towers} if for each tower
$A\to X$ with $A$ finite and connected,
\[
              \chi(A)\le 0 \qquad\text{or}\qquad A\text{ is contractible}.
\]
We may take all stages connected.

\begin{theorem}\label{towers:thm}
Every contractible $2$-complex has nonpositive towers.
\end{theorem}

For this formulation see Chemtov and Wise \cite[Conjecture~1.4]{CWT}.
The earlier conjecture for immersions \cite{Wise} fails even for
contractible complexes \cite{CWT,FisherW}. Start with an immersion
of a sphere in a contractible $2$-complex. As in
\cite[Lem.~2.1 and \S2]{FisherW}, wedge a circle onto the sphere
and a disc onto the target, mapping
the circle onto the boundary of the disc. The new target is still
contractible and the source has Euler characteristic one and
infinite cyclic fundamental group.

Bartholdi, Ionin, Kuzminskiy and Mikhailov \cite[Rem.~7.1]{BIKM} prove the case of
infinite cyclic covers. For arbitrary covers we use a condition on
the fundamental group which passes to subgroups.

\subsection{Injectivity}
For the following relative version of \cite[Lem.~2.1(c)]{BIKM}
we use OpenAI's solution of Howie's problem on nonsingular systems
\cite{HowPairs,NS}. Finite systems suffice even when $W$ has
infinitely many cells.

\begin{lemma}\label{coherence:lem:ns}
Let $B\subset W$ be connected $2$-complexes.
If $H_2(W,B)=0$ then $\pi_1 B\to\pi_1 W$ is injective.
\end{lemma}

\begin{proof}
Collapse a maximal tree of $W$ extending a maximal tree of $B$.
The $1$-cells outside $B$ are variables and the $2$-cells outside
$B$ give equations over $\pi_1 B$. Their exponent sum vectors
are the columns of the relative boundary map
$C_2(W,B)\to C_1(W,B)$. These are linearly independent since
$H_2(W,B)=0$ and there are no $3$-cells.
By the nonsingular systems theorem \cite[Thm.~1 and Rem.~5.1]{NS}, each finite
subsystem has a solution in an overgroup of $\pi_1 B$.
If a nontrivial element of $\pi_1 B$ were killed in $\pi_1 W$, it
would be a product of conjugates of finitely many of the relators.
Solve just these equations, sending all remaining variables to $1$.
The product then becomes trivial in the overgroup, a contradiction.
\end{proof}

\subsection{The subcomplex condition}
Consider the following condition on $X$.
\begin{quote}
\noindent\phantomsection\label{towers:star}$(*)$\enspace In every $2$-complex $W\simeq X$, each finite
connected subcomplex of positive Euler characteristic is contractible.
\end{quote}
A contractible $X$ satisfies \hyperref[towers:star]{$(*)$}. Indeed, let $D\subset W\simeq X$
be finite and connected with $\chi(D)>0$. As $W$ is contractible and has no $3$-cells,
$H_2(D)=0$. Thus $H_1(D)=0$. The exact sequence
of the pair gives $H_2(W,D)=0$, so Lemma~\ref{coherence:lem:ns}
gives $\pi_1D=1$. Since $H_2(D;\Z)$ is free abelian, $D$ is contractible.

Condition \hyperref[towers:star]{$(*)$} is homotopy invariant and passes to connected
subcomplexes. Indeed, if $X_0\subset X$ and $X_0\to W_0$ is a
cellular homotopy equivalence, the gluing lemma gives
\[
                 W_0\subset X\cup_{X_0}W_0\simeq X .
\]
Moreover, \hyperref[towers:star]{$(*)$} implies asphericity. As observed in
\cite[p.~2]{BIKM}, the proof of Theorem~A there
applies to any class closed under subcomplexes and homotopy
equivalence whose finite connected members of positive Euler
characteristic are contractible. Apply it to the class defined by
\hyperref[towers:star]{$(*)$} componentwise.

\needspace{10\baselineskip}
\subsection{The subgroup criterion}
For groups too, $b_i(H)=\dim_{\Q}H_i(H;\Q)$. An infinite cyclic cover is a
connected regular cover with deck group $\Z$.

\begin{theorem}[Subgroup criterion]\label{towers:equiv}
For a connected $2$-complex $X$ the following are equivalent.
\begin{enumerate}
\item $X$ has nonpositive towers.
\item $X$ has nonpositive towers using only inclusions and infinite cyclic covers.
\item $X$ satisfies \hyperref[towers:star]{$(*)$}.
\item $X$ is aspherical and $b_2(H)<b_1(H)$ for each nontrivial
finitely generated subgroup $H\le\pi_1X$.
\end{enumerate}
\end{theorem}

A connected subcomplex $B\subset W\simeq X$ \emph{carries} $H\le\pi_1X$ if
the image of $\pi_1B$ in $\pi_1X$ contains $H$. We use the indicated
homotopy equivalence to identify fundamental groups and suppress
basepoints.

\begin{lemma}[Carrier lemma]\label{coherence:lem:carrier}
Suppose $X$ satisfies \hyperref[towers:star]{$(*)$} and $1\ne H\le\pi_1X$ is finitely
generated. Then $b_2(H)$ is finite and some $2$-complex $W\simeq X$
contains a finite connected subcomplex $B$ carrying $H$ with
\[
                    1-b_1(H)+b_2(H)\le\chi(B)\le0 .
\]
\end{lemma}

The image of $\pi_1B$ may be larger than $H$. In the proof of
Theorem~\ref{coherence:thm:main} we first pass to the $H$-cover,
so that $\pi_1B$ maps onto $H$.

\begin{proof}[Proof of Theorems~\ref{towers:equiv} and~\ref{towers:thm} assuming the carrier lemma]
We first prove (iii) $\Leftrightarrow$ (iv).
Condition \hyperref[towers:star]{$(*)$} implies asphericity, and Lemma~\ref{coherence:lem:carrier} gives
$b_2(H)<b_1(H)$.

Conversely, assume (iv) and take a finite connected $D\subset W\simeq X$.
Let $J$ be the image of $\pi_1D$ in $\pi_1W$.
The inclusion lifts to the $J$-cover of $W$, a $K(J,1)$.
The lift is onto on $H_1$ and injective on $H_2$, since the
inclusion is injective on $H_2$ in dimension two. If $J\ne1$, then
\[
               \chi(D)\le 1-b_1(J)+b_2(J)\le0 .
\]
If $J=1$, the lift identifies $D$ with a subcomplex of the
contractible universal cover. Thus $\chi(D)>0$ implies that $D$
is contractible, proving \hyperref[towers:star]{$(*)$}.

Now (iv) passes to covers and (iii) passes to subcomplexes.
Hence \hyperref[towers:star]{$(*)$} passes up any tower, giving (iii) $\Rightarrow$ (i).
Since contractible complexes satisfy \hyperref[towers:star]{$(*)$}, this proves
Theorem~\ref{towers:thm}. Clearly (i) implies (ii). We prove
(ii) $\Rightarrow$ (iii) independently in \sect{towers:cyclic}.
\end{proof}

In particular, the nonpositive towers property is homotopy
invariant and implies local indicability of the fundamental group.

\subsection{How to find the subcomplex}
For $H$ as in Lemma~\ref{coherence:lem:carrier} put
$m=\min\{b_1(H),b_2(H)\}$, which is finite even if $b_2(H)$
is infinite. We choose a finitely presented group $P$ mapping onto
$H$ in \sect{coherence:sec:carrying}. In \sect{coherence:sec:proof}
we factor this map as $P\onto\pi_1C\onto H$ for a finite connected
$2$-complex $C$ and construct $B\subset W\simeq X$ carrying $H$ with
\[
             1-b_1(H)+m\le\chi(C)\le\chi(B)\le0 .
\]
The choice of $P$ gives the first inequality and \hyperref[towers:star]{$(*)$} gives the
last since $H\ne1$. Several faces of $C$ may map to the same face. For the middle
inequality we must use each image face just once
without decreasing Euler characteristic.

\needspace{16\baselineskip}
\section{Two finite approximations}\label{coherence:sec:carrying}

We choose finitely many relations of $H$ to preserve $b_1(H)$ and
at least $m$ independent classes in $H_2(H)$. We then realize them
by an immersion. Both lemmas will be used again in the proof of
Theorem~\ref{coherence:thm:npi}.

\begin{lemma}\label{coherence:lem:disks}
Let $H$ be finitely generated and $m$ a nonnegative integer with
$m\le b_2(H)$. There is an epimorphism $P\onto H$ with $P$
finitely presented such that for every factorization
\[
              P\onto\pi_1 C\onto H
\]
through a finite connected $2$-complex $C$, we have
$\chi(C)\ge1-b_1(H)+m$.
\end{lemma}

\begin{proof}
Choose a $K(H,1)$ with finite $1$-skeleton. In its $2$-skeleton
take a finite subcomplex $A$ containing the whole graph, enough
faces for their boundaries to span $\im\partial_2$, and the
supports of cycles representing $m$ independent classes in $H_2(H)$.
Thus $P=\pi_1A$ maps onto $H$ and $b_1(A)=b_1(H)$.

Realize the given factorization by maps $A\to C\to K(H,1)$.
The composite is homotopic to the inclusion since it induces the
same homomorphism on $\pi_1$. Thus $b_2(C)\ge m$. The epimorphisms
give $b_1(A)\ge b_1(C)\ge b_1(H)$, so $b_1(C)=b_1(H)$.
This proves the inequality.
\end{proof}

A $2$-complex is \emph{combinatorial} if its $2$-cells, or
\emph{faces}, are attached along nonempty closed edge paths.
A combinatorial map takes open cells homeomorphically to open cells
and respects the parametrizing disks, mapping their boundaries
edge by edge. We write $C\imm X$ for such a map when it is locally
injective, i.e.\ an \emph{immersion}.

\subsection{An immersion carrying a subgroup}
We first give a finite version of the approximation by immersions
used in \cite[Lem.~4.4]{LW} and the proof of
\cite[Prop.~2.9]{JZL}.

\begin{lemma}\label{coherence:lem:immersion}
Let $X$ be a combinatorial $2$-complex. Each homomorphism
$P\to\pi_1 X$ of a finitely presented group factors as
\[
                 P\onto\pi_1 C\overset{f_*}{\longrightarrow}\pi_1 X
\]
where $f:C\imm X$ is a combinatorial immersion of a compact
connected $2$-complex.
\end{lemma}

\begin{proof}
Choose a finite presentation of $P$ and represent its generators
by based loops in the $1$-skeleton $X^1$. In $\pi_1 X^1$ express
each relator as a product of conjugates of attaching paths and
their inverses.
Let $U\le\pi_1 X^1$ be generated by the chosen loops and the
\emph{individual conjugates} occurring in these products.

In the cover of $X^1$ corresponding to $U$, let $D$ consist of the
basepoint and the based lifts of the above loops and conjugates,
taken as edge paths without cancellation. Then $\pi_1 D=U$,
since $D$ is a subgraph containing loops representing a generating
set. For each conjugate $p r^{\pm1}p^{-1}$ the lift of the attaching
path $r$ at the end of the lift of $p$ is closed, by uniqueness of
the lift of $p^{-1}$ ending at the basepoint. Attach a copy of the
corresponding face along this lift, using just one copy for each
distinct lift of each parametrized attaching map.

The resulting $C\to X$ is an immersion. Indeed $D\to X^1$ is an
immersion. If two copies of a face folded together at a point of
$D$, the two lifts of its attaching map would agree at the same
point of the parametrizing circle and hence everywhere.

The added faces kill the individual conjugates. Hence the original
loops generate $\pi_1 C$ and satisfy the relators of $P$.
\end{proof}

\needspace{14\baselineskip}
\section{Proof of the carrier lemma}\label{coherence:sec:proof}

Fix $P\onto H$ as in Lemma~\ref{coherence:lem:disks} with
$m=\min\{b_1(H),b_2(H)\}$.

\subsection{Choosing the map}
Represent the images of generators of $P$ by loops in $X$ and
fill the finitely many defining relations of $P$. This gives a
factorization of $P\onto H\hookrightarrow\pi_1X$ through $\pi_1X_0$
for some finite connected $X_0\subset X$. It suffices to construct
$B$ in a complex homotopy equivalent to $X_0$, since we can glue
the replacement back into $X$ as in \sect{towers:passing}.

Consider combinatorial maps $f:C\to Y$ of finite connected
$2$-complexes, with $Y$ having one vertex, and a homotopy
equivalence $Y\to X_0$. We require that the chosen homomorphism
$P\to\pi_1X_0$ factor as
\begin{equation}\label{coherence:eq:admissible}
              P\onto\pi_1C\xrightarrow{f_*}\pi_1Y
                       \xrightarrow{\cong}\pi_1X_0 .
\end{equation}
Since $P\onto\pi_1C$, the image of $\pi_1C$ in $\pi_1X$ is exactly
$H$.

Such maps exist. Collapse a maximal tree of $X_0$ and homotope
the attaching maps to edge paths. A constant attaching map would
give a sphere subcomplex, contrary to \hyperref[towers:star]{$(*)$}. Now use
Lemma~\ref{coherence:lem:immersion}.

\subsection{Multiplicity}
Orient the edges of $Y$ and call them letters. An edge of $C$ has
as label its image letter, with the orientation pulled back from $Y$. Let $Y_d$ be the union of the
closed faces of $Y$ having at least $d$ preimage faces, for $d\ge1$.
Write $f_d,e_d,\ell_d$ for its numbers of faces and letters and
its total boundary length, counted without cancellation. As in
\cite[\S3]{BIKM}, minimize $(\ell_d,-e_d)$ lexicographically,
starting with the highest nonempty level and working down to
$d=1$. First minimize the highest level itself, taking it to
be zero for a graph. A minimum exists since $e_d\le\ell_d$.

The moves of \cite[\S\S4--6]{BIKM} preserve
\eqref{coherence:eq:admissible}. In each case below the target
changes by a homotopy equivalence, and on the source we use a
homotopy equivalence or a quotient inducing a surjection on $\pi_1$.

\subsection{Links}
Let $\Gamma_d$ be the link in $Y_d$. Its vertices are the $2e_d$
ends of letters, called \emph{darts}, and its edges are the corners
of faces. The label of a dart of $C$ is the dart of $Y$ to which it
maps. Write $c_d$ for the number of components of $\Gamma_d$. Use the empty
graph at an empty level.

Any $k>0$ faces of $Y_d$ use at least $k+1$ letters
\cite[Lem.~4.1]{BIKM}. Otherwise these faces and their letters
form a subcomplex of positive Euler characteristic, hence
contractible by \hyperref[towers:star]{$(*)$}. Collapsing it shortens level $d$ without
worsening any higher level. Collapse each component of its
preimage separately in $C$. This quotient is onto on $\pi_1$
since successive edges of a loop can be joined in the collapsed
components. No surviving face can have empty boundary word by \hyperref[towers:star]{$(*)$}.

The cut vertex argument of \cite[Lem.~4.2 and Cor.~4.3]{BIKM}
shows that $\Gamma_d$ has no loops or cut vertices and that both
ends of each letter lie in the same component. Indeed, for a letter
$a$ with ends $i,j$, separate the component of $\Gamma_d-i$
containing $j$ from all other darts of $Y$. Split the vertex of
$Y$ accordingly, joining the two vertices by a new edge $t$ and
inserting $t^{\pm1}$ at every crossing corner, even on unused
faces. Split each vertex of $C$ according to the labels of its
darts. Collapsing the new edges recovers $f$ by homotopy
equivalences. Instead collapse $a$, which now joins distinct
vertices, and the components of its preimage.

At levels $h\ge d$ each crossing corner involves $i$, so each
insertion matches a deletion of $a^{\pm1}$. Equal length merely
renames $a$. Minimality thus forces every neighbour of $i$ in
$\Gamma_d$ to lie in the specified component. This proves the
assertions about $\Gamma_d$. All letters of each face now belong
to a single component. Counting letters in each component gives
\begin{equation}\label{coherence:eq:support}
                         e_d-c_d\ge f_d .
\end{equation}

\subsection{Using each face once}
To form $B$ retain all vertices of $C$ and all edges
lying on no face. For each component $K$ of $\Gamma_1$ add one vertex,
one loop there for each letter of $K$, and one copy of each face
of $Y_1$ belonging to $K$, attached by its boundary word.
Add a single edge $s_{vK}$ from $v$ to $K$ whenever a dart at
$v$ on a face of $C$ has label in $K$. Let $r$ be the number of
these pairs $(v,K)$.

Map $B\to Y$ by collapsing the joining edges and using the
labels on the other cells. To map $C\to B$, keep the retained
edges fixed and send each edge $vw$ on a face, labelled $a$
in component $K$, to the path
\[
               v\xrightarrow{s_{vK}} K\xrightarrow{a} K
                    \xrightarrow{s_{wK}^{-1}} w .
\]
At each corner the joining edges cancel since the two labels
belong to the same $K$. Thus the image of each attaching path
is conjugate to the boundary of the corresponding face of $B$.
The map extends, and $C\to B\to Y$ induces $f_*$ on $\pi_1$.
Every new vertex lies on one of these paths, so $B$ is connected
and carries $H$.

Let $E$ count edges of $C$ on faces and $F$ its faces. Counting cells gives
\begin{equation}\label{coherence:eq:comparison}
          \chi(B)-\chi(C)=(E-r)-(e_1-c_1)-(F-f_1).
\end{equation}
If $C$ is a graph then $B=C$. Otherwise $F-f_1$ counts the repeated faces.

\subsection{Counting edge ends}
By \cite[Lem.~5.2]{BIKM} there is a single order on the darts of
$Y_1$ such that in each component of each $\Gamma_d$ every dart
except the first has an earlier neighbour and every dart except
the last has a later neighbour. Write $I_d$ for the darts other
than these two extremes in each component. Thus $|I_d|=2(e_d-c_d)$.

Of the $2E$ darts on faces of $C$, mark a dart if it meets an
earlier label at one corner and a later label at another. For each $i\in I_d$
there are at least $d$ marked darts labelled $i$, by the argument
of \cite[Lem.~6.1]{BIKM}. Indeed, split the letter at $i$ into
two parallel edges bounding a bigon, separating the occurrences
with earlier neighbours from those with later neighbours in $Y_1$.
In $C$ split just the edges having both kinds of occurrence. Edges with only one
kind map to the corresponding side of the bigon.
Folding the bigons recovers the original map by homotopy
equivalences, first on the graphs with the bigons adjoined and
then by gluing on the remaining faces. The new bigon has one
preimage per mark labelled $i$. If there were fewer than $d$,
all levels $h\ge d$ would have unchanged length and at least as
many letters, with a strict increase at level $d$, contradicting minimality.

For each pair $(v,K)$ the least and greatest labels there are
distinct since $\Gamma_1$ has no loops. Their darts are unmarked.
This accounts for at least $2r$ unmarked darts. On the other hand,
for each $d$ and each $i\in I_d$ count the $d$-th marked dart
labelled $i$, in any fixed enumeration. These are all distinct.
Dividing by two and \emph{keeping the first term} gives
\[
   E-r\ \ge\ \sum_{d\ge1}(e_d-c_d)
   \ \ge\ (e_1-c_1)+\sum_{d\ge2}f_d
   \ =\ (e_1-c_1)+(F-f_1).
\]
Here we used \eqref{coherence:eq:support} only for $d\ge2$.
By \eqref{coherence:eq:comparison} we have $\chi(B)\ge\chi(C)$.

\subsection{Making \texorpdfstring{$B$}{B} a subcomplex}
The faces of $B$ map to distinct faces of $Y$. Take the
mapping cylinder of $B^1\to Y^1$, attaching the faces of $B$ at
the $B^1$ end and the unused faces of $Y$ at the $Y^1$ end.
The retraction onto $Y^1$ extends by gluing to a homotopy
equivalence of this $2$-complex $W_0$ with $Y$ restricting to our map
on $B$. Compose with $Y\to X_0$ to obtain $q:W_0\to X_0$.
Choose a cellular homotopy inverse $u:X_0\to W_0$ and put
$W=X\cup_u W_0$. Then $B\subset W_0\subset W$ and the natural map
$X\to W$ is a homotopy equivalence. Its homotopy inverse restricts
on $W_0$ to $W_0\xrightarrow{q}X_0\subset X$ up to homotopy.
Thus $B$ still carries $H$, so \hyperref[towers:star]{$(*)$} gives $\chi(B)\le0$.
Combining Lemma~\ref{coherence:lem:disks} with the edge count above gives
$1-b_1(H)+m\le\chi(C)\le\chi(B)\le0$.
Hence $m<b_1(H)$, so $m=b_2(H)$. This proves
Lemma~\ref{coherence:lem:carrier}.\hfill$\square$

\needspace{18\baselineskip}
\section{Testing with infinite cyclic covers}\label{towers:cyclic}

We prove (ii) $\Rightarrow$ (iii) of Theorem~\ref{towers:equiv}
using finite subcomplex stages. Since \hyperref[towers:star]{$(*)$} is homotopy invariant,
this also answers the question about homotopy invariance for
regular towers in \cite[Rem.~5.10]{AL}.

\subsection{The maximal lift}
As in \cite[Def.~5.3 and Lems.~5.6--5.7]{AL}, each map $A\to X$
from a finite connected complex factors up to homotopy as
\[
                   A\longrightarrow D\longrightarrow X
\]
where $D$ is finite and connected, $D\to X$ is a tower as in (ii),
and $H_1(A)\to H_1(D)$ is onto. Indeed, take the smallest
subcomplex containing the image. If the map on rational $H_1$ is
not onto, there is a primitive integral character vanishing on the
image. Lift to the corresponding infinite cyclic cover and again
take the smallest subcomplex containing the image.

\subsection{Why the process stops}
Before lifting, restrict to a finite target and replace its attaching
maps by homotopic edge paths. Triangulate the new target with
the graph as a subcomplex. To map back, take a small closed disc
inside one open triangle of each face and map it by the original
characteristic map. Map the surrounding annulus into the graph
by the attaching homotopy. This gives a homotopy equivalence
fixing the graph.

Take a finite simplicial model for the source
\cite[Thm.~2C.5]{Hatcher}. Compose the given map with a homotopy
inverse of the equivalence above, simplicially approximate, and
map back. The preimage of each small disc under the simplicial map
is a finite union of disjoint discs inside open triangles. Thus
finitely many closed source discs map by characteristic maps
and their compact exterior maps to the graph.

Each lifted disc accounts for one closed face. To bound the number
of edges, subdivide the original finite graph so that open vertex
stars are trees. Cover the exterior by finitely many connected
sets mapping into these stars, using local path connectedness.
The graph maps in the tower are immersions, so each component
over a star embeds in it. This bounds the number of edges met by
the exterior in every lift, including those required by the
attaching maps. Connectedness bounds the number of vertices.
Yet each new subcomplex projects onto the preceding one by
minimality of the latter. Equal cell counts would give an
isomorphism and thus a section of a nontrivial connected cover.
The cell count therefore increases strictly and the process stops.

\subsection{Applying the test}
Assume (ii). For $A=S^2$ we have $b_1(D)=0$, so $\chi(D)>0$.
Thus $D$ is contractible and $X$ is aspherical. Now take a finite
connected $A\subset W\simeq X$ with $\chi(A)>0$ and apply the
maximal lift to $A\to W\to X$. This map is injective on $H_2$,
so $b_2(D)\ge b_2(A)$. Since $b_1(D)\le b_1(A)$ we have
$\chi(D)\ge\chi(A)>0$. Hence $D$ is contractible and $A$ lifts
to the contractible universal cover of $W$. As observed in
\sect{towers:passing}, a contractible complex satisfies \hyperref[towers:star]{$(*)$}.
Thus $A$ is contractible, proving \hyperref[towers:star]{$(*)$} for $X$.\hfill$\square$

\needspace{32\baselineskip}
\section{Aspherical targets and the second \texorpdfstring{$L^2$}{L2}-Betti number}\label{towers:betti}
For the two-petal rose $R$, the identity tower of $R\times R$ violates nonpositivity. This complex is aspherical with $\chi=1$ and fundamental group $F_2\times F_2$.

For a tower $T\to Y$ of connected complexes with aspherical target, a component of $T\times_Y\Yt$ has fundamental group $\ker(\pi_1T\to\pi_1Y)$. Pulling back the stages and choosing compatible components gives a tower to $\Yt$, since subcomplex inclusions and covers pull back to maps of the same kind. The component therefore has nonpositive towers by Theorem~\ref{towers:thm}. By Theorem~\ref{towers:equiv} every nontrivial finitely generated subgroup of the kernel satisfies $b_2<b_1$. If the map on $\pi_1$ is trivial the component is a copy of $T$, so a finite $T$ of positive Euler characteristic is contractible.

\begin{theorem}\label{towers:l2}
Let $Y$ be a connected $2$-complex, $G=\pi_1Y$ and $\mathcal N(G)$ its
group von Neumann algebra. If $b^{(2)}_2(\Yt;\mathcal N(G))=0$, then $Y$
has nonpositive towers.
\end{theorem}
This gives (i) $\Rightarrow$ (ii) of \cite[Conj.~1.1]{AL}. We use the algebraic definition, which allows infinite $Y$ \cite[eq.~(2.1)]{AL}. For the converse see
Corollary~\ref{nph:criterion} and Remark~\ref{nph:infinite}.

\begin{proof}
Put $N=\mathcal N(G)$. For a free $G$-complex $Z$ set
\[
       H_i^N(Z)=H_i\big(N\otimes_{\mathbb C G} C_*(Z;\mathbb C)\big).
\]
Its von Neumann dimension is $b_i^{(2)}(Z;N)$. We use additivity of dimension \cite[Thm.~6.7(4b)]{Luck} and the fact that every nonzero submodule of a free $N$-module has positive dimension. Indeed, a coordinate projection has image containing $Na$ for some $a\ne0$. Choose $\epsilon>0$ so that $p=\mathbf 1_{[\epsilon,\infty)}(a^*a)\ne0$. By bounded functional calculus $p=g(a^*a)a^*a\in Na$, where $g(t)=1/t$ on $[\epsilon,\infty)$ and zero elsewhere. Thus $Na$ contains $Np$, whose dimension is the positive trace of $p$.

There are no $3$-cells, so $H_2^N(\Yt)$ is a submodule of a free module. It therefore vanishes. Integral top cycles inject into it by the coordinate inclusion $\Z G\subset N$. Thus $\Yt$ is simply connected and acyclic, hence contractible.

To check \hyperref[towers:star]{$(*)$}, take $A\subset W\simeq Y$ with $A$ finite and connected. Put $H=\im(\pi_1 A\to G)$. If $H=1$, then $A$ lifts to the contractible universal cover of $W$, so Theorem~\ref{towers:thm} applies. Suppose $H\ne1$ and let $\overline A$ be the full inverse image in $\widetilde W$. The cellular chain inclusion is degreewise split over $\mathbb C G$, hence stays injective after tensoring. There are no $3$-cells, so
\[
              H_2^N(\overline A)\hookrightarrow H_2^N(\widetilde W)
                       \cong H_2^N(\Yt)=0.
\]
The isomorphism uses an equivariant chain homotopy equivalence. The components of $\overline A$ form the $G$-set $G/H$, so by right exactness $H_0^N(\overline A)\cong N\otimes_{\mathbb C H}\mathbb C$. For $1\ne h\in H$ this module is a quotient of $N/N(h-1)$. Since $N(h-1)$ is a nonzero submodule of $N$, it has positive dimension. Thus
\[
       \chi(A)=\dim_N H_0^N(\overline A)-\dim_N H_1^N(\overline A)<1 ,
\]
using the cell counts of $A$ as the chain ranks. Hence $\chi(A)\le0$ by integrality. This proves \hyperref[towers:star]{$(*)$}, so $Y$ has nonpositive towers by Theorem~\ref{towers:equiv}.
\end{proof}

\clearpage
\endgroup

\chapter{Coherence from nonpositive towers}\label{ch:coherence}
\begingroup

\section{Finite classifying spaces}\label{coherence:bound}

A group is \emph{coherent} if each of its finitely generated
subgroups is finitely presented. We continue to use rational
homology and $2$-complexes of dimension at most two. Recall from
\sect{towers:passing} that $X$ satisfies \hyperref[towers:star]{$(*)$} if in every $2$-complex $W\simeq X$ each finite
connected subcomplex of positive Euler characteristic is contractible.
The \emph{geometric dimension} $\operatorname{gd}G$ is the least
dimension of a $K(G,1)$.

\begin{theorem}\label{coherence:thm:main}
Let $X$ be a connected $2$-complex with nonpositive towers. Then
$G=\pi_1X$ is coherent. In fact every finitely generated subgroup
of $G$ has a finite classifying space of dimension at most two.
\end{theorem}

By Theorem~\ref{towers:equiv} the groups arising in this way are
precisely those with $\operatorname{gd}G\le2$ satisfying \eqref{intro:betti},
\[
 b_2(H)<b_1(H)\quad\text{for every nontrivial finitely generated }H\le G.
\]
Indeed $X$ is aspherical, and conversely every $2$-dimensional
$K(G,1)$ for such a group has nonpositive towers.

\begin{proof}
Let $1\ne H\le G$ be finitely generated. The corresponding cover
$X_H\to X$ has nonpositive towers since towers compose. Thus $X_H$
is a $K(H,1)$ and satisfies \hyperref[towers:star]{$(*)$} by Theorem~\ref{towers:equiv}.
Apply Lemma~\ref{coherence:lem:carrier} to the \emph{whole}
fundamental group of $X_H$. We obtain a
finite connected $B\subset W\simeq X_H$ with
\[
         \pi_1B\onto H\qquad\text{and}\qquad
         \chi(B)\ge1-b_1(H)+b_2(H).
\]
Since $\pi_1B\onto H$, the exact sequence of the pair is
\[
 0\to H_2(B)\to H_2(W)\to H_2(W,B)\to H_1(B)\to H_1(W)\to0 .
\]
All these spaces are finite dimensional by \eqref{intro:betti}
and finiteness of $B$. Consequently
\[
          0\le b_2(W,B)=1-b_1(H)+b_2(H)-\chi(B)\le0 .
\]
Thus $\pi_1B\to H$ is an isomorphism by Lemma~\ref{coherence:lem:ns}.
The universal cover $\widetilde B$ embeds in the contractible $2$-complex
$\widetilde W$. Hence $H_2(\widetilde B;\Z)=0$ and $\widetilde B$
is contractible. For $H=1$ take a point.
\end{proof}

The retraction
$S^1\vee\mathbb{R}P^2\to S^1$ is onto on $\pi_1$ and induces an
isomorphism on rational homology, yet kills an element of order
two. Its mapping cylinder is $3$-dimensional. Taking the mapping
cylinder only on the $1$-skeleton in \sect{coherence:sec:proof}
kept $W$ two-dimensional.

\subsection{Factoring a map}
\begin{corollary}\label{towers:factor}
Let $X$ satisfy \hyperref[towers:star]{$(*)$} and let $A$ be a finite connected $2$-complex.
Suppose $f:A\to X$ is not nullhomotopic. There is a factorization up
to homotopy
\[
               A\xrightarrow{q}B\xrightarrow{g}X
\]
with $q_*$ onto and $g_*$ injective on fundamental groups,
where $B$ is a finite connected aspherical $2$-complex with $\chi(B)\le0$.
Moreover
\begin{equation}\label{towers:rank}
       \rank\big(H_2(A)\xrightarrow{f_*} H_2(X)\big)\le b_1(A)-1 .
\end{equation}
\end{corollary}

\begin{proof}
By Theorem~\ref{towers:equiv}, $X$ is aspherical and $\pi_1X$
satisfies \eqref{intro:betti}. Hence $H=f_*(\pi_1A)$ is nontrivial.
Take a finite $2$-dimensional $K(H,1)$ for $B$ by
Theorem~\ref{coherence:thm:main}. Realize $\pi_1A\onto H\hookrightarrow
\pi_1X$ by maps. Their composite is homotopic to $f$. Now
$b_2(B)<b_1(B)\le b_1(A)$, giving both inequalities.
\end{proof}

This applies equally to maps into any cover of $X$. In particular,
when $b_1(A)=0$ every map is nullhomotopic, recovering
\cite[Thm.~A]{BIKM} for its original targets.

\subsection{Adding one relation at a time}
For any map $A\to X$ with $A$ finite and connected and $X$
satisfying \hyperref[towers:star]{$(*)$}, put $H=\im(\pi_1 A\to\pi_1 X)$. Use the classifying
map of $\pi_1 A\onto H$ to map $H_2(A)$ to $H_2(H)$.
For $H\ne1$, Lemma~\ref{coherence:lem:carrier} gives a finite connected
$B\subset W\simeq X$ carrying $H$ with
\[
 \chi(B)\ge 1-b_1(H)+b_2(H)
          \ge \chi(A)-\dim\ker\big(H_2(A)\to H_2(H)\big).
\]
Indeed $b_1(H)\le b_1(A)$ and the rank on $H_2$ is at most $b_2(H)$.
The same inequalities hold for $H=1$ by taking $B$ to be a point.

\begin{remark}\label{coherence:rem:disk}
Let $H\ne1$ be as in the proof of Theorem~\ref{coherence:thm:main}.
Suppose a finite connected $B\subset W\simeq X_H$ carries
$H$ but $\pi_1 B\to H$ is not injective. By Lemma~\ref{coherence:lem:ns},
$H_2(W,B)\ne 0$. Build a $K(H,1)$ from $B$ by attaching $2$-cells
killing the kernel and then cells of dimension at least three.
The inclusion $B\to W$ extends to a homotopy equivalence, since
$W$ is a $K(H,1)$. It induces an isomorphism on homology relative
to $B$. Since we added no $1$-cells, the new $2$-cells generate
the relative $H_2$. Thus one of them gives a disk in $(W,B)$
representing a nonzero relative class.

Adjoin this disk to $B$ to obtain $A$. Then $H_2(A)\to H_2(W)$
is injective, since this holds both on $B$ and relative to $B$.
The preceding inequality applied to $A$ yields $B'\subset W'\simeq W$ carrying $H$
with $\chi(B')\ge\chi(B)+1$. If $H$ is generated by $n$ elements
we can start with a rose of rank $n$, adjoining each generator together with a defining $2$-cell.
By \hyperref[towers:star]{$(*)$} there are at most $n-1$ steps.
Compare the folding and maximal tower lift in \cite[\S12.d]{Invitation}. Here each step changes the ambient $2$-complex.
\end{remark}

\section{Applications}\label{coherence:sec:applications}

\begin{theorem}\label{coherence:thm:contract}
Let $X$ be a subcomplex of a contractible $2$-complex.
Then $\pi_1 X$ is coherent. More generally, if $Y\to X$ is a tower
then $\pi_1 Y$ is coherent.
\end{theorem}

\begin{proof}
Since towers compose, both $X$ and $Y$ have nonpositive towers
by Theorem~\ref{towers:thm}. Apply Theorem~\ref{coherence:thm:main}
to each connected component.
\end{proof}

A \emph{labelled oriented tree}, or LOT, is a tree $T$ with oriented
edges, each labelled by a vertex of $T$ \cite[\S2]{HowRibbon}. Its group $G_T$ has a
generator for each vertex and a relation $uz=zv$ for each edge
from $u$ to $v$ labelled $z$.

\begin{corollary}\label{coherence:cor:lot}
Every labelled oriented tree group is coherent.
\end{corollary}

\begin{proof}
Let $X_T$ be the presentation complex of $G_T$.
Choose a vertex $t$ of $T$ and attach a disk along $t$.
The resulting complex is simply connected since adjacent generators
are conjugate. The cellular boundary of each square is $u-v$.
These differences form a basis for the kernel of the augmentation
$\Z[V(T)]\to\Z$, by exactness of the augmented cellular chain
complex of the tree. Together with $t$ they therefore form a basis
of $\Z[V(T)]$. Thus the enlarged complex is contractible, even
when $T$ is infinite. Apply Theorem~\ref{coherence:thm:contract}.
\end{proof}

\needspace{16\baselineskip}
\subsection{Nonpositive immersions}
A combinatorial $2$-complex $X$ has \emph{nonpositive immersions} if $\chi(Y)\le 0$
for each immersion $Y\imm X$ with $Y$ compact and connected and
$\pi_1Y\ne 1$.

\begin{theorem}\label{coherence:thm:npi}
Let $X$ be a combinatorial $2$-complex with immersed attaching maps.
If $X$ has nonpositive immersions then $\pi_1 X$ is coherent.
\end{theorem}

This proves the conjecture stated in \cite[Conj.~12.11]{Invitation}
and \cite{Wise}, with the convention on attaching maps in
\cite[\S2.4]{JZL}. Jaikin-Zapirain and Linton proved homological
coherence in this setting \cite[Thm.~3.6]{JZL}. Here each finitely
generated subgroup has a finite classifying space of dimension at most two.

\begin{proof}
We may assume $\pi_1X\ne1$, so $X$ is aspherical by
\cite[Cor.~2.8]{JZL}. Suppose some nontrivial finitely generated
$H\le\pi_1X$ has $b_2(H)\ge b_1(H)$. Choose $P\onto H$ by
Lemma~\ref{coherence:lem:disks} with $m=b_1(H)$.
By Lemma~\ref{coherence:lem:immersion}, the composite
$P\onto H\hookrightarrow\pi_1X$ factors through an immersion
$C\imm X$ of a finite connected complex with $P\onto\pi_1 C$.
Thus $P\onto\pi_1C\onto H$, so $\pi_1C\ne1$ and
$\chi(C)\ge1-b_1(H)+m=1$, a contradiction.
Hence \eqref{intro:betti} holds. Since $X$ is aspherical,
Theorem~\ref{towers:equiv} gives nonpositive towers. Now apply
Theorem~\ref{coherence:thm:main}.
\end{proof}

For arbitrary combinatorial attaching maps, every tower is still
an immersion. Thus nonpositive immersions imply \eqref{nph:NT}.
In \sect{nph:towers} we deduce coherence from this condition using
Lemma~\ref{nph:bound} with trivial rational coefficients.

\section{Splitting a LOT group}\label{coherence:sec:splitting}

Howie proved that the group of a finite LOT of diameter at most
three splits as an HNN extension with finitely presented base
\cite[Thm.~1.1]{HowRibbon}. By coherence it now suffices to find a
finitely generated base. We describe one for any finite LOT.

\subsection{The base and associated subgroups}
Let $T$ be a finite LOT with $n$ vertices. Its \emph{initial} and
\emph{terminal} graphs $L$ and $R$ each have vertex set $V(T)$.
For each relation $uz=zv$ put an edge from $u$ to $z$ in $L$ and
from $z$ to $v$ in $R$. Retain loops, multiple edges and isolated
vertices. Write $L(x)$ and $R(x)$ for the components containing $x$.

Let $\Lambda$ be the bipartite graph with vertex set
$\pi_0 L\sqcup\pi_0 R$ and one edge $x:L(x)\to R(x)$ for each
$x\in V(T)$. The edges $u,z,v$ of $\Lambda$ lie in the same
component for each relation $uz=zv$, so $\Lambda$ is connected.
Compare the graph $\widehat L$ in \cite[\S5]{HowRibbon}.

Form a $2$-complex $K$ with the same vertices as $\Lambda$ and
one additional vertex $o$. Take two edges for each $x\in V(T)$ and
one square for each $u\xrightarrow{z}v$, as follows.
\[
       A_x:L(x)\longrightarrow o,\qquad
       B_x:o\longrightarrow R(x),\qquad
       A_u B_z=A_z B_v .
\]
Define $\alpha,\beta:\Lambda\to K$ by $\alpha(x)=A_x$ and
$\beta(x)=B_x$. Thus $\alpha$ sends all right vertices to $o$,
and $\beta$ sends all left vertices to $o$. Let $M$ be obtained
by attaching $\Lambda\times[0,1]$ to $K$ by $\alpha$ and $\beta$.
The intervals over the vertices of $\Lambda$ form a star with
centre $o$. Collapsing the star gives one bigon between $A_x$
and $B_x$ for each $x$. Folding these bigons, carrying the squares
along, gives a homotopy equivalence $M\to X_T$.

\begin{proposition}\label{coherence:prop:hnn}
$G_T$ splits as an HNN extension with base the image of $\pi_1 K$
in $G_T$ and associated subgroups the two images of $\pi_1\Lambda$.
The base and associated subgroups have compact $2$-dimensional
classifying spaces.
\end{proposition}

\begin{proof}
With suitable choices of basepoints and paths, van Kampen's theorem gives
\[
 G_T=\langle\pi_1 K,s\mid s^{-1}\alpha_*(a)s=\beta_*(a),
                                      \ a\in\pi_1\Lambda\rangle .
\]
Let $V$ be the image of $\pi_1 K$ in $G_T$. We may replace $\pi_1 K$
by $V$ in this presentation, since this merely adds relations that
already hold in $G_T$. Conjugation by $s$ identifies the two images
in $V$, so this is an HNN extension. The quotient killing $V$ is
infinite cyclic, so $V$ is proper. By the proof of
Corollary~\ref{coherence:cor:lot}, $X_T$ is a subcomplex of a
contractible $2$-complex, so it has nonpositive towers by
Theorem~\ref{towers:thm}. The three image subgroups are finitely
generated since $K$ and $\Lambda$ are compact. Thus
Theorem~\ref{coherence:thm:main} supplies their classifying spaces.
\end{proof}

Recall that a Seifert manifold for a knot is \emph{minimal} if
its interior is $\pi_1$-injective in the knot complement. The
following removes the diameter restriction in
\cite[Cor.~1.2]{HowRibbon}.

\begin{corollary}\label{coherence:cor:silver}
Every smooth ribbon $n$-knot in $S^{n+2}$ with $n\ge3$ admits a minimal
Seifert manifold.
\end{corollary}

\begin{proof}
The group of a ribbon $n$-knot has a finite LOT presentation
\cite[\S2]{HowRibbon} and hence is coherent by
Corollary~\ref{coherence:cor:lot}. By Silver \cite[Cor.~1]{Silver}
it splits as an HNN extension with finitely generated, hence finitely
presented, base. For $n\ge3$ Silver \cite[Thm.~1]{Silver} gives the
desired manifold.
Alternatively, Proposition~\ref{coherence:prop:hnn} supplies the
required splitting directly from the LOT.
\end{proof}

\subsection{A sufficient condition for a hierarchy}
A finite hierarchy successively splits groups as finite graphs of
groups, starting with the given group and continuing with the vertex
groups. A hierarchy \emph{over} a class uses edge groups in that class.
Write $g_L=b_1(L)$ and $g_R=b_1(R)$. Since $L$ and $R$ each have
$n-1$ edges, they have $1+g_L$ and $1+g_R$ components respectively.
Since $K\subset M\simeq X_T$, we have $H_2(K)=0$. Moreover,
$0=\chi(M)=\chi(K)-\chi(\Lambda)$. Hence
\[
                  b_1(K)=b_1(\Lambda)=n-1-g_L-g_R .
\]

\begin{proposition}\label{coherence:prop:hierarchy}
Suppose $\min\{g_L,g_R\}\le1$ and both
$\alpha_*,\beta_*:H_1(\Lambda)\to H_1(K)$ are injective.
Then $G_T$ has a finite hierarchy over finitely generated free groups
terminating in free groups.
\end{proposition}

\begin{proof}
Consider the mapping cylinder $M_\alpha$ of $\alpha$. The exact
sequence of the pair gives $H_2(M_\alpha,\Lambda)=0$, where
$\Lambda$ denotes the free end of the cylinder. Thus $\alpha$ is
$\pi_1$-injective by Lemma~\ref{coherence:lem:ns}, and similarly for $\beta$.
The HNN normal form theorem now gives $V=\pi_1 K$, with free
associated subgroups.

Choose a rooted spanning forest of $L$. Collapse the edge $A_x$ for
each root $x$ and one $B$-edge at each right vertex. These edges
form a maximal tree of $K^1$. Working outwards from the roots,
use the relation $A_u B_z=A_z B_v$ for each forest edge $uz$ to
eliminate the $A$-generator of the child in terms of that of its
parent and the $B$-generators. This leaves $g_L$ relators.
Interchanging the roles of $L$ and $R$ gives a presentation with
$g_R$ relators.

Consequently $V$ is free or has a one-relator presentation. In the
latter case apply Linton's one-relator hierarchy
\cite[Thm.~4.13]{Linton}. Each splitting is over a \fg\ free group,
and the terminal group is finite cyclic. It is trivial since
$V\le G_T$ and $G_T$ is torsion-free by asphericity of $X_T$.
\end{proof}

For every LOT, Corollary~\ref{nph:lot} gives a finite hierarchy
over finitely generated groups. Under the hypotheses of
Proposition~\ref{coherence:prop:hierarchy} the edge groups can be
chosen free.

\begin{remark}\label{coherence:rem:ascending}
If $L$ is a tree, the elimination above shows that $\beta$
induces an isomorphism on $\pi_1$. Indeed the graph of $B$-edges
is then $\Lambda$ and no relators remain. Thus $G_T$ has a presentation
$\langle F,s\mid s^{-1}xs=\phi(x),\ x\in F\rangle$ for an
endomorphism $\phi$ of a \fg\ free group $F$, reversing $s$ if
necessary. The ranks of $\phi^k(F)$ are nonincreasing and hence stabilize, so
$\phi$ is injective on $\phi^k(F)$ for sufficiently large $k$ by
Hopficity. Since $\ker\phi^k$ is killed in $G_T$ by conjugating
$k$ times, we can replace $F$ by $F/\ker\phi^k\cong\phi^k(F)$.
Thus $G_T$ is an ascending HNN extension of a \fg\ free group.
The case where $R$ is a tree is symmetric.
\end{remark}

\clearpage
\endgroup

\chapter{Nonpositive immersions and hierarchies for injective LOTs}\label{ch:injective}
\begingroup
\setlength{\parskip}{1.6pt}
\renewcommand{\qed}{\unskip\nobreak\hfill$\square$}

\section{The standard complex of an injective LOT}\label{injective:firstresults}
In this chapter all labelled oriented trees are finite. A LOT $T$ is \emph{injective} if distinct edges have distinct labels. The complex $X=K(T)=X_T$ has one vertex, an oriented loop for each vertex of $T$, and a square with boundary $uzv^{-1}z^{-1}$ for each edge $u\xrightarrow{z}v$. Its fundamental group is
$$
 G=G_T=\pi_1 X=\langle V(T)\mid uz=zv\text{ for each }u\xrightarrow{z}v\rangle.
$$
Immersions are locally injective combinatorial maps. Our first result proves the injective case of \cite[Conj.~12.21]{Invitation}.

\begin{theorem}\label{injective:npi}
Let $T$ be an injective LOT. Then $X$ has nonpositive immersions. More precisely, if $Y\to X$ is an immersion with $Y$ finite and connected, then $\chi(Y)\le 0$ or $Y$ is contractible.
\end{theorem}

For $\chi(Y)>0$ the definition in \sect{coherence:sec:applications}
requires $\pi_1Y=1$. Here $Y$ is contractible. Must it collapse to
a point? Theorem~\ref{injective:doublethm} gives a counterexample.

Both proofs of Theorem~\ref{injective:npi} use the selection graph of Huck and Rosebrock \cite[\S\S2--3]{HuR}, defined in \sect{injective:forests}. In each we split vertices and look for free faces.

A \emph{sub-LOT} is a subtree containing the labels of all its edges.
A LOT is \emph{prime} if no proper sub-LOT contains an edge. Our
first proof (\sect{injective:first}) follows a plan of Harlander
and Rosebrock \cite[\S7]{HR2}. We collapse $k$ disjoint sub-LOTs to
obtain a prime LOT $Q$ on $k$ vertices. For $k\ge3$ we apply
Lemma~\ref{injective:twoforests}. The $k$ circles of $K(Q)$ share
one vertex and thus form a bouquet of Euler characteristic $1-k$
(compare Chemtov and Wise \cite{CWN}). We separate the sub-LOTs by
expanding each vertex of $Y$ to a star.

For the second proof we pass to the universal metabelian cover $\XX\to X$ corresponding to $G''$. We distinguish certain spanning trees of the selection graph in the Alexander module $G'/G''$ by specializing the deck transformation $t$ of the infinite cyclic cover to $-1$. This enables us to split a vertex into an interval crossed by just one corner of a given nonempty finite set of squares.

\begin{theorem}\label{injective:metabelian}
Let $T$ be an injective LOT. Every finite connected complex immersing in $\XX$ is homotopy equivalent to a graph.
\end{theorem}

We deduce Theorem~\ref{injective:npi} by a F\o lner argument in
\sect{injective:second}. Theorem~\ref{injective:metabelian} also
gives local freeness of $G''$, in particular for every alternating
knot group (Corollaries~\ref{injective:localfree}
and~\ref{injective:alternating}).

\begin{theorem}\label{injective:hierarchy}
Let $T$ be an injective LOT. Then $G$ is coherent. Every finitely generated subgroup of $G$ admits a finite hierarchy over finitely generated subgroups terminating in trivial groups.
\end{theorem}

An injective LOT is \emph{reduced} if each leaf labels an edge and no edge is labelled by an endpoint. A \emph{near-immersion} is a combinatorial map locally injective off the vertices. The example in \sect{injective:double} answers a question of Harlander and Rosebrock \cite[\S7]{HR2}.

\begin{theorem}\label{injective:doublethm}
There is a reduced injective LOT $T$ on eleven vertices such that $K(T)$ admits an immersion of a contractible complex with $34$ squares and no free faces, and a near-immersion of a sphere with $68$ squares.
\end{theorem}

\step{Splitting a vertex}
Replace a vertex by a tree and attach each incident edge germ at a chosen vertex of the tree. At each corner insert the unique reduced path in the tree joining the two attachment points. This preserves homotopy type since collapsing the tree recovers the original complex up to constant segments in the attaching paths.

If a new edge occurs just once among the face boundaries, we can collapse it together with its face. Indeed, the characteristic disc deformation retracts onto the complementary closed boundary arc. This descends through all identifications, even if the attaching path backtracks elsewhere.

\needspace{10\baselineskip}
\section{The two forests of Harlander and Rosebrock}\label{injective:forests}
Write $x^+,x^-$ for the outgoing and incoming germs of $x$ in $K(T)$.

\step{The selection graph}
Let $r$ be the unique vertex of the injective LOT $T$ unused as a label. For $z\ne r$ write $u_z\xrightarrow{z}v_z$ for the edge labelled $z$, abbreviating $u_z,v_z$ to $u,v$ when $z$ is understood. The \emph{selection graph} $\Sigma(T)$ on $V(T)$ has two arrows of label $z$,
$$
 A_z:z\longrightarrow u,\qquad B_z:z\longrightarrow v.
$$
We reverse the arrows of \cite[\S5]{HR1}. A \emph{selection tree} is a spanning tree using one arrow of each label. It is directed towards $r$ since each other vertex has one outgoing arrow.

Every nonempty $S$ missing $r$ has an arrow leaving it, as $T$ cannot have $|S|$ edges in $S$. Thus every vertex reaches $r$. Choose arrows decreasing directed distance to $r$ to obtain a selection tree.

We recall the prime case of the bi-forest theorem, following \cite[\S\S5--7]{HR1}. The opposite colours of the two germs of each generator are explicit in \cite[proof of Thm.~4.1]{HR3}.

\begin{lemma}[Two-forest lemma of Harlander and Rosebrock {\cite[Thms.~3.2--3.3]{HR1}}]\label{injective:twoforests}
Let $Q$ be a prime injective LOT with at least three vertices. The vertices of the link of $K(Q)$ can be coloured red and blue so that $x^+$ and $x^-$ have opposite colours for each $x$, each colour induces a tree, and each square has exactly two monochromatic corners.
\end{lemma}

\pf
No edge is labelled by an endpoint, since it would itself be a proper sub-LOT.

Every nonempty $S\subseteq V(Q)$ missing $r$ has at least two arrows leaving it in $\Sigma(Q)$. Indeed, if at most one leaves, then at least $|S|-1$ edges labelled in $S$ have both endpoints in $S$. They form a spanning tree on $S$, contradicting primeness if $|S|\ge2$. For a singleton both arrows leave since no edge is labelled by an endpoint.

\step{Two branchings}
By Edmonds' theorem \cite{Edmonds} the arrows partition into two selection trees. We include the argument of Lov\'asz \cite{Lovasz}.

Grow a tree directed towards $r$ with vertex set $U$, initially $\{r\}$. Let $d(S)$ count unused arrows leaving $S$. Maintain $d(S)\ge1$ for every nonempty $S$ missing $r$. If $S$ is nonempty and disjoint from $U$, then $d(S)\ge2$ since all used arrows have tails in $U$.

Call a nonempty set $S$ missing $r$ \emph{tight} if $d(S)=1$. As long as $U$ is proper we can add an arrow from outside $U$ into $U$ which leaves no tight set. Indeed, if no tight set meets the complement of $U$, take any arrow entering $U$. Otherwise choose an inclusion-minimal tight set $S$ meeting that complement. Since $d(S-U)\ge2$ and $d(S)=1$, there is an unused arrow from $S-U$ to $S\cap U$. If it left a tight set $R$, then $S\cap R$ would be tight by the cut inequality
$$
 d(S\cap R)+d(S\cup R)\le d(S)+d(R).
$$
But $S\cap R$ contains the tail and omits the head, contradicting minimality. Thus we can enlarge the tree and preserve the bound.

When the tree spans, the cut bound ensures that every vertex still reaches $r$ by unused arrows. The $|V(Q)|-1$ unused arrows thus form a second selection tree.

\step{The signed link}
Colour the trees red and blue. Give $z^+,z^-$ the colours of $A_z,B_z$ respectively. These are opposite since each tree uses one arrow of label $z$. Give $r^+,r^-$ opposite colours arbitrarily. The corners join $z^+$ to $u^\pm$ and $z^-$ to $v^\pm$. One of each pair is monochromatic. Forgetting signs identifies the two induced graphs with the two trees.\qed

\needspace{8\baselineskip}
\section{Nonpositive immersions by separating sub-LOTs}\label{injective:first}
\noindent\emph{First proof of Theorem~\ref{injective:npi}.}
Let $Y\to K(T)$ be a finite connected immersion.
Induct on $|V(T)|$. If $T$ has a single vertex, then $Y$ is a graph. Suppose $|V(T)|\ge2$.

\step{The prime quotient}
Partition $V(T)$ into the vertex sets of proper sub-LOTs $S_i$, called \emph{blocks}, with prime quotient $Q$. Start with singleton blocks. To form the quotient, contract each block to a vertex and replace each remaining label by the block containing it. Whenever the quotient has a proper sub-LOT containing an edge, merge its blocks together with their joining edges. Their union contains the labels of the joining edges. This process terminates with at least two blocks.

Call an edge joining distinct blocks \emph{exterior} and all other edges \emph{internal}. The quotient is injective since a block with $s$ vertices already uses $s-1$ distinct labels internally, leaving at most one available for an exterior edge. We use the same terminology for the corresponding squares of $K(T)$ and their preimages in $Y$.

\step{Separating the blocks}
Replace each vertex $v$ of $Y$ by a star with centre $v$ and one tip $(v,i)$ per block. Its edges are called \emph{spokes}. Attach each old edge germ at the tip of its block and insert the corresponding paths in the stars. Denote the resulting complex by $W\simeq Y$. Let $B$ range over the components of the union of all tips, old edges and internal squares. Each $B$ belongs to a single block and has at most one tip over each vertex of $Y$. Hence it immerses in the corresponding $K(S_i)$ by restriction. By induction $\chi(B)\leq0$ or $B$ is contractible.

Give each generator degree one, its inverse degree minus one, and a path the sum of these degrees. Between successive star centres an exterior face traverses a spoke, a path in some $B$, and a spoke. Call this a \emph{visit}. For a visit to block $i$ along a path of degree $\epsilon$, record $i^\epsilon$.

\step{Exterior faces}
If $|V(Q)|\geq3$, no edge of $Q$ is labelled by an endpoint. Consequently, cyclically consecutive letters of an exterior square belong to distinct blocks. Each visit uses a single letter, and we record the corresponding square of $K(Q)$.

If $|V(Q)|=2$, let $u\xrightarrow{z}v$ be the unique exterior edge. Its square gives two visits. According as $z$ belongs to the block of $u$ or $v$, their paths are
$$
 (z^{-1}uz,\ v^{-1})\qquad\text{or}\qquad (u,\ zv^{-1}z^{-1}).
$$
The degrees are $+1$ and $-1$, so we record the bigon $ab^{-1}$, where $a,b$ are the blocks of $u,v$ respectively. The paths in $W$ remain unchanged, even when they backtrack. The two link edges of the bigon are $a^+b^+$ and $a^-b^-$. Colour the positive germs red and the negative germs blue.

\step{Free spokes}
Collapse an exterior face along a spoke whenever that spoke occurs just once among the remaining face boundaries. Repeat until impossible. This leaves every $B$ unchanged. Remove the open spokes unused by the remaining faces. Let $Z$ range over the components of the resulting complex that contain an exterior face. In $Z$ let $n_0,n_1,n_2$ count centres, spokes and exterior faces, respectively. Then
$\chi(Z)=\sum_{B\subseteq Z}\chi(B)+n_0-n_1+n_2$.

\step{Counting corners}
For each retained spoke $s$, read each remaining visit through $s$ from the centre out along $s$, reversing the visit if necessary. Let $t_s\in\{1,2\}$ be the number of distinct signs of the degrees so obtained. The sign can differ from that of the first letter, as in $z^{-1}uz$. Thus a transition from $i^\epsilon$ to $j^\delta$ gives a link edge joining $i^{-\epsilon}$ to $j^\delta$, independently of the direction in which we read the face.

In the link of each centre, split each spoke germ according to its signs. The resulting graph embeds in the link of the complex with one generator per block and one recorded word per exterior edge. Indeed there is at most one spoke per block at a centre. Distinct corners there came from distinct corner occurrences in $K(T)$ by immersion. Distinct exterior edges remain distinct in the quotient tree. The changes of block in each target square correspond bijectively to the recorded corners, including the two changes in the bigon case.

Apply the colouring of Lemma~\ref{injective:twoforests} to $K(Q)$, or the colouring of the bigon if $|V(Q)|=2$. Both colours occur at each centre. Otherwise no spoke germ was split, since opposite signs have opposite colours. The unsplit link would be a nonempty forest, yet each vertex has degree at least two since no retained spoke is free. If the link of a centre has $m$ vertices after splitting, the two forests have at most $m-2$ edges altogether. Counting the two monochromatic corners per face gives
$$
 2n_2\leq\sum_s t_s-2n_0,\qquad
 2\chi(Z)\leq\sum_{B\subseteq Z}\left(2\chi(B)-\sum_{s\text{ ending in }B}(2-t_s)\right).
$$
\step{Extremal tips}
A summand with $\chi(B)\leq0$ is nonpositive. Otherwise $B$ is contractible by induction. Degree is a cocycle since every square has degree zero, so on $B$ it gives an integer height by integration from a base vertex. Each $B\subseteq Z$ meets a retained spoke, since the spokes are its only connections to the rest of $Z$. Take extrema \emph{among the tips of retained spokes in $B$}. Each retained spoke occurs in a visit, and the other spoke of that visit is also retained. The two tips differ in height by one, so the extrema are distinct. Every visit read from a lowest tip has degree $+1$, and every visit read from a highest tip has degree $-1$. These give two distinct spokes with $t_s=1$, offsetting $2\chi(B)=2$. Hence $\chi(Z)\leq0$.

Restore the unused spokes. They form the edges of a connected graph $\Gamma$ whose vertex spaces $U$ are the components $Z$, the remaining components $B$ and isolated centres. Hence
$$
\chi(Y)=1-b_1(\Gamma)-\sum_U(1-\chi(U)).
$$
All terms subtracted are nonnegative integers. If $\chi(Y)>0$, then $\Gamma$ is a tree and each $U$ has Euler characteristic one. Hence no $Z$ occurs and each $U$ is contractible. Collapsing the vertex spaces individually gives a tree, so $Y$ is contractible.\qed

\section{The universal metabelian cover}\label{injective:cover}
The two arrows $A_z,B_z$ of label $z$ in \sect{injective:forests}
give the two terms of a column of the Alexander matrix.
Write $V=V(T)$. We assume $|V|\ge2$, as
Theorem~\ref{injective:metabelian} is immediate for a circle.

\step{The Alexander module}
Write $e_x$ for the unit vector at $x$ in $\Z^V$. Let $L$ consist of the vectors with coordinate sum zero. Write $b_x=e_x-e_r$, so $b_r=0$. Use the same notation for an arrow and its incidence vector. The matrices $A,B$ have columns
$$
 A_z=e_z-e_u,\qquad B_z=e_z-e_v \qquad (z\ne r).
$$
Let $R=\Z[t,t^{-1}]$. The degree map taking each generator to $1$ is the abelianization since $T$ is connected. In the infinite cyclic cover collapse the line of $r$-edges. Let $t$ raise height by one. The remaining edges at height $p$ give homology generators $t^pb_x$. The square at height $p$ with boundary $uzv^{-1}z^{-1}$ gives the relation
$$
 t^p(b_u+tb_z-tb_v-b_z)=-t^p(A_z-tB_z)=0.
$$
Consequently
$$
 M=G'/G''=(L\otimes R)/(A-tB)R^{V-\{r\}}.
$$
Write $[b_x]$ for the image in $M$. Using the same order for the basis vectors $b_z$ and the columns indexed by $z\ne r$, put $\Delta(t)=\det(A-tB)$. Since $A-B$ is an incidence matrix of the tree $T$, its columns form a basis of $L$. Thus $\Delta(1)=\pm1$.

Expanding in the columns gives $\Delta(t)=\sum_F(-t)^{b(F)}$, where $F$ ranges over the selection trees and $b(F)$ counts its $B$ arrows. Indeed, a directed cycle gives dependent columns. Every other choice is a selection tree with unitriangular incidence matrix when the vertices are ordered by distance from $r$. Thus $\Delta(-1)$ counts all selection trees.

The abelian group $M$ is torsion-free. Indeed, if $p y=(A-tB)h$ for a prime $p$, reduction modulo $p$ gives $h=0\pmod p$ since the determinant is nonzero over $\mathbb F_p[t,t^{-1}]$. Divide by $p$. Fix a translation-invariant total order on $M$, for instance by ordering $M\otimes\Q$ lexicographically in a basis.

\step{The cover}
Splitting the degree map by $r$ identifies $G/G''$ with $M\rtimes\Z$, where $1$ acts by $t$ and $x$ maps to $([b_x],1)$. The edge $x$ of $\XX$ starting at $(g,p)$ ends at
$$
 (g+t^p[b_x],p+1).
$$
The height of $(g,p)$ is $p$.

\begin{lemma}[Corner lemma]\label{injective:cornerlemma}
Given a nonempty finite set of squares in $\XX$, some vertex admits a partition of its edge germs crossed by exactly one corner of these squares.
\end{lemma}

A corner crosses the partition if its two germs lie in different parts. We count individual corner occurrences, including loops and parallel edges in links. We prove the lemma in \sect{injective:corner}.

\step{Proof of Theorem~\ref{injective:metabelian}}
Let $Z\to\XX$ be a finite connected immersion. We induct on the number of squares of $Z$. If there are none, $Z$ is a graph. Otherwise apply Lemma~\ref{injective:cornerlemma} to the set of distinct image squares. Choose a preimage of the unique crossing corner and pull back the partition to the germs at its vertex in $Z$. Exactly one corner crosses there since the link map is injective.

Replace the vertex by an interval, attaching the two parts at opposite ends and inserting the interval at the crossing corner. The interval occurs just once among the face boundaries. Collapse it together with that face.

The remaining complex still immerses in $\XX$, since both new links are subgraphs of the old link and elsewhere we only removed incidences. Induction completes the proof.\qed

\section{Finding a corner}\label{injective:corner}
Each square of label $z$ in $\XX$ is determined by the initial vertex $(g,p)$ of its two paths $uz$ and $zv$. We first choose a height at which to look for a crossing corner, then use the order on $M$ to single out one vertex at that height. We prove Lemmas~\ref{injective:costs} and~\ref{injective:cut} in \sect{injective:exchange}.

A \emph{minimum selection tree} is one with the fewest $B$ arrows.

\begin{lemma}\label{injective:costs}
There are integers $\ell_z$ such that, for the costs
$$
 c(A_z)=\ell_z,\qquad c(B_z)=\ell_z+1,
$$
a selection tree is a minimum spanning tree of the underlying graph if and only if it is a minimum selection tree. As $F$ ranges over the minimum selection trees, the sums
$$
 \sigma(F)=\sum_{B_z\in F} t^{\ell_z}[b_z]\in M
$$
are pairwise distinct even in $M/(t+1)M$.
\end{lemma}

\noindent For each integer $k$ contract the components of the graph of arrows of cost $<k$ and keep only the arrows of cost $k$. Call the resulting graph $D_k$, retaining loops and multiplicities. Take $D$ to be the disjoint union of the $D_k$ having edges. A spanning forest consists of a tree on each component. The minimum spanning trees correspond exactly to the spanning forests of $D$. Indeed, the greedy algorithm takes a maximal forest at each cost after contracting the cheaper edges.

A cut is a partition of the vertices into two nonempty parts. An edge crosses it if its endpoints lie in different parts. In any edge-labelled graph call a spanning forest using each label once a \emph{selection forest}. By Lemma~\ref{injective:costs} the selection forests of $D$ correspond exactly to the minimum selection trees of $\Sigma(T)$.

\begin{lemma}\label{injective:cut}
Let a finite edge-labelled graph admit a selection forest. Give its edges weights in a totally ordered abelian group so that distinct selection forests have distinct total weights. Declare a nonempty set of labels active, and call the edges with these labels active. There is a cut such that the maximum weight among active edges crossing it is attained exactly once.
\end{lemma}

\step{Proof of Lemma~\ref{injective:cornerlemma}}
For the given squares, with labels $z$ and initial vertices $(g,p)$, put
$$
 m=\min(p-\ell_z).
$$
Call $z$ active if this minimum is attained at $z$, and let $g_z$ be the largest $g$ attaining it there. Give the two arrows of an active label the weights
$$
 \wt(A_z)=g_z,\qquad \wt(B_z)=g_z+t^{m+\ell_z}[b_z].
$$
Use the same formula with $g_z=0$ on inactive labels. The total weight of a selection forest is $\sum_z g_z+t^m\sigma(F)$. These totals are distinct since $t^m$ is invertible. Apply Lemma~\ref{injective:cut}. Restrict its cut to the component containing the unique heaviest active crossing edge, say in $D_k$. Pull it back to a partition of $V$, taking all other components on one side. No cheaper arrow crosses, since its endpoints were contracted together. Every crossing of cost $k$ was already a crossing of the chosen cut.

Let $h$ be the weight of the chosen edge. Assign both germs of each generator to its part. We claim that exactly one corner crosses at $(h,m+k)$. Indeed the two $u,z$ corners have heights $p,p+1$, and the two $z,v$ corners have heights $p+1,p+2$. Let $a=A_z$ for a crossing of the first pair and $a=B_z$ for the second. Its height is
$$
 (p-\ell_z)+c(a)+\epsilon\ge m+k,
$$
where $\epsilon=0$ at the earlier corner of the pair and $1$ at the later one. Equality requires $p=m+\ell_z$, $c(a)=k$ and $\epsilon=0$. These earlier corners have first coordinates $g$ and $g+t^p[b_z]$, respectively. At height $m+k$, the largest first coordinate for each active crossing arrow of cost $k$ is therefore its weight, since translations preserve the order on $M$. This maximum occurs only once for that arrow, since the label and initial vertex determine the square. Only the chosen arrow attains $h$.\qed

\needspace{9\baselineskip}
\begin{example}[A prime LOT]\label{injective:prime}
Consider the LOT with triples $(u,z,v)$
$$
 (1,2,3),\ (3,6,4),\ (3,0,5),\ (0,4,1),\ (2,5,0),\ (6,3,0).
$$
Here $r=1$. No proper subtree with an edge contains all its edge labels, since starting with any edge and successively adjoining paths to the labels gives $T$. Thus $T$ is prime.

The $A$ arrows contain the cycle $3\to6\to3$. A path from this cycle to $1$ must use $B_3$ or $B_6$ to leave $\{3,6\}$ and $B_0$ or $B_4$ to leave $\{0,3,4,6\}$. The three minimum selection trees have $B$ labels $\{4,6\}$, $\{0,6\}$ and $\{0,3\}$. The fourth pair $\{3,4\}$ gives the cycle $3\to0\to3$.

Take $\ell_3=\ell_6=-1$ and all other $\ell_z=0$. Each of these trees spans $\{3,6\}$ at cost $-1$, spans $\{0,3,4,6\}$ and $\{1,2,5\}$ by cost zero, and joins them at cost one. Thus all three are minimum spanning trees. Their sums in Lemma~\ref{injective:costs} are
$$
 [b_4]+t^{-1}[b_6],\qquad [b_0]+t^{-1}[b_6],\qquad [b_0]+t^{-1}[b_3].
$$
Take $t=-1$ and send $([b_0],\ldots,[b_6])$ to $(5,0,3,6,8,4,7)$ in $\Z/11$. The relations $2[b_z]=[b_u]+[b_v]$ hold and the sums map to $1,-2,-1$, respectively. Here $\Delta(t)=t^2(3-5t+3t^2)$. Since $\Delta(-1)=11$, the induced map $M/(t+1)M\to\Z/11$ is an isomorphism. Minimality is essential for separation at $t=-1$. The nonminimum selection tree with $B$ labels $\{0,2,4,6\}$ gives the same sum modulo $(t+1)M$ as the one with $B$ labels $\{0,6\}$, since $[b_2]+[b_4]$ maps to $3+8=0$.
\end{example}

\section{Exchanging edges in a spanning forest}\label{injective:exchange}
Let $F$ be a spanning forest. An edge crosses the fundamental cut of $f\in F$ if the path in $F$ between its endpoints uses $f$. To exchange several edges of $F$ for equally many new ones, form the matrix with rows the removed edges and columns the new edges, with entry $1$ for a crossing and $0$ otherwise.

A unique nonzero permutation term ensures a spanning forest by Krogdahl's criterion \cite{Krogdahl}. Indeed the matrix is then nonsingular over $\mathbb F_2$. A cycle would contain a new edge and cross each cut evenly. No retained edge crosses these cuts, so the columns of the new edges on the cycle would sum to zero.

\step{Proof of Lemma~\ref{injective:cut}}
Contract the inactive edges of a selection forest and discard the other inactive edges. Selection forests extend by the contracted edges, and cuts lift with the same active crossings. Thus assume all labels are active.

Let $F=\{f_i\}$ be the maximum weight selection forest, indexed by label. Draw $i\to j$ if an edge $a_i\notin F$ of label $i$ crosses the cut of $f_j$ with $\wt(a_i)\ge\wt(f_j)$. If no cut works, each $j$ has an incoming arc. Take a shortest directed cycle, possibly a loop $i\to i$, and choose such an $a_i$ for each arc. Exchanging the $f_i$ for the $a_i$ on this cycle preserves labels and cannot decrease the weight.

In the exchange matrix each cycle entry has nonnegative gain (column weight minus row weight). Every other nonzero entry has negative gain, for otherwise it gives a shortcut. A different nonzero permutation term would have smaller total gain, impossible since it uses the same rows and columns. Thus the exchange is valid, contradicting uniqueness of the maximum.\qed

\step{Proof of Lemma~\ref{injective:costs}}
Put $c_0(A_z)=0$ and $c_0(B_z)=1$. Fix a minimum selection tree $F$ with chosen arrows $f_i$ and unchosen arrows $a_i$ of label $i$. Draw $i\to j$ of length $c_0(a_i)-c_0(f_j)$ if $a_i$ crosses the cut of $f_j$.

Suppose there is a negative cycle. Among cycles of minimum mean length $\mu<0$ take one with fewest arcs. Subtract $\mu$ from all lengths, eliminating negative cycles. Shortest distances $d_i$ from an extra source with zero-length arcs to all vertices give adjusted lengths $c_0(a_i)-c_0(f_j)-\mu+d_i-d_j\ge0$. On the cycle these sum to zero, so each vanishes. All other arcs between its vertices have positive adjusted length, since a zero shortcut gives a cycle of the same mean with fewer arcs. Again the sum in any nonzero permutation term is fixed by the rows and columns. Hence the cycle gives a valid exchange reducing cost by $-\mu$ times its number of arcs, a contradiction.

Now let $\ell_i$ be shortest distances from the same source for the original lengths. These integers give $c_0(f_j)+\ell_j\le c_0(a_i)+\ell_i$ on each arc, the fundamental cut criterion for $F$ to be a minimum spanning tree. The shifts add the same constant to the cost of every selection tree.

\needspace{8\baselineskip}
\step{Separating the tree sums}
If minimum selection trees $F_1,F_2$ have equal sums at $t=-1$, then
$$
 \sum_{z\ne r}d_z b_z=(A+B)h,\qquad
 d_z=(-1)^{\ell_z}\big(\mathbf1_{B_z\in F_1}-\mathbf1_{B_z\in F_2}\big)
$$
for some integral $h$, since $M/(t+1)M=L/(A+B)\Z^{V-\{r\}}$. Suppose $h\ne0$. Interchanging the trees and replacing $h$ by $-h$ if necessary, we may assume that $P=\{z:h_z>0\}$ is nonempty.

Combine the \emph{even-cost} arrows of $F_2$ with the \emph{odd-cost} arrows of $F_1$. This gives a spanning tree $C$ by \sect{injective:corner}, taking a whole spanning forest at each level $D_k$. Its outdegree at $z\ne r$ is $1+d_z$. For even $\ell_z$ we take $A_z$ from $F_2$ and $B_z$ from $F_1$ whenever present, and for odd $\ell_z$ the roles reverse.

Write $C[P]$ for the subgraph induced by $P$. Let $\out(P)$ and $\out_C(P)$ count arrows leaving $P$ in $\Sigma(T)$ and $C$. In the sum of $(A+B)h$ over $P$, internal arrows cancel, outgoing arrows contribute at least one each and incoming arrows contribute nonnegatively. Since $C[P]$ is a forest,
$$
 \out(P)\le\sum_{z\in P}d_z
 =\sum_{z\in P}\deg_C^+(z)-|P|
 =|E(C[P])|+\out_C(P)-|P|\le\out(P)-1.
$$
Thus $h=0$, so every $d_z=0$ and $F_1=F_2$.\qed

\needspace{9\baselineskip}
\section{A second proof of nonpositive immersions}\label{injective:second}
We give the covering argument for infinite amenable deck groups. Compare \cite{WP} for the free abelian case.

\begin{lemma}[Covering lemma]\label{injective:covering}
Let $P\to Y$ be a connected regular cover of a finite connected complex with infinite amenable deck group $H$. If $\chi(Y)>0$, then $P$ contains finite connected subcomplexes of arbitrarily large Euler characteristic.
\end{lemma}

\pf
Fix a vertex $v$ of $P$ and a finite symmetric generating set $S$ of $H$. Choose a finite connected subcomplex $D\subset P$ containing a lift of each cell of $Y$ and paths from $v$ to $sv$ for $s\in S$.

Take a sequence of finite connected right F\o lner sets $F$ in the Cayley graph with edges $h\to hs$, so $|Fa\smallsetminus F|/|F|\to0$ for every $a\in H$. Indeed, in each F\o lner set take a component of no larger edge-boundary ratio. Its size tends to infinity since every nonempty finite set has nonempty boundary.

The subcomplex $Z_F=\bigcup_{h\in F}hD$ is connected since $hD$ and $hsD$ meet at $hsv$. For a cell of $Y$ fix a lift $e$ in $D$ and let $A_e=\{a\in H:ae\subset D\}$. Its lifts in $Z_F$ are indexed by $FA_e$. Since $A_e$ is finite and contains $1$,
$$
 |F|\le |FA_e|\le |F|+\sum_{a\in A_e}|Fa\smallsetminus F|=|F|+o(|F|).
$$
Summing with alternating signs gives $\chi(Z_F)=|F|\chi(Y)+o(|F|)$.\qed

\step{Second proof of Theorem~\ref{injective:npi}}
Let $Y\to X$ be a finite connected immersion with $\chi(Y)>0$. Put $H=\operatorname{im}(\pi_1Y\to G/G'')$. The cover of $Y$ determined by the kernel immerses in $\XX$. Thus each of its finite connected subcomplexes has Euler characteristic at most one by Theorem~\ref{injective:metabelian}. Since $G/G''=M\rtimes\Z$ is torsion-free and amenable by \sect{injective:cover}, Lemma~\ref{injective:covering} forces $H=1$. Hence $Y$ itself immerses in $\XX$ and is homotopy equivalent to a connected graph of positive Euler characteristic. Thus $Y$ is contractible.\qed

\needspace{12\baselineskip}
\section{The hierarchy}\label{injective:hier}
Our first HNN splitting of $G$ puts the base group in $G'$. We then decrease the rank of its image in $M=G'/G''$. To finish we need the following consequence of Theorem~\ref{injective:metabelian}.

\begin{corollary}\label{injective:localfree}
The second derived subgroup $G''$ of an injective LOT group is locally free.
\end{corollary}

\pf
Exhaust $\XX$ by finite connected subcomplexes. Fix finitely many based loops. At each sufficiently large stage they generate a free group by Theorem~\ref{injective:metabelian} and Nielsen--Schreier. The maps between these groups are surjective. Their ranks stabilize, so the maps are eventually isomorphisms by Hopficity. Any relation in the union holds at some finite stage. Thus the loops generate a free subgroup of $\pi_1\XX=G''$.\qed

\needspace{10\baselineskip}
\begin{corollary}[Alternating knots]\label{injective:alternating}
If $G$ is an alternating knot group, then $G''$ is locally free.
\end{corollary}

\pf
The unknot is immediate. For a nontrivial alternating knot, deleting one redundant Wirtinger relator from a reduced alternating diagram gives an injective LOT \cite[p.~291]{HuR}. Apply Corollary~\ref{injective:localfree}.\qed

By Freedman and Freedman \cite{FF}, $G'$ fails to be locally free whenever the knot is nonfibred.

Virtual fibring gives a finite-index subgroup $K$ with $K'$ free, since $K'$ lies in the fibre group. Consider, however, the group $G$ of the Kinoshita--Terasaka knot. This knot is hyperbolic of genus two with Alexander polynomial $1$ \cite[\S5]{DFJ}. Its exterior is virtually fibred \cite[Cor.~4.2.3(4)]{AFW}. The Seifert matrix presentation of its Alexander module has unit determinant, so the module vanishes. A fibred knot of genus two would have Alexander module of abelian rank four. Hence the knot is nonfibred and $G''=G'$ fails to be locally free.

\needspace{15\baselineskip}
Corollary~\ref{nph:lot} gives a hierarchy for every LOT. The direct
argument below gives the depth bound in Remark~\ref{injective:depth}
and a second proof of Corollary~\ref{coherence:cor:lot} for injective LOTs.

\step{Proof of Theorem~\ref{injective:hierarchy}}
To meet the convention in \cite[\S2.4]{JZL}, contract any edge labelled by one of its endpoints. Its relation identifies the endpoints. The group is unchanged and injectivity persists since the contracted edge used one of the two labels. Repeat until all attaching paths are immersed. Theorem~\ref{injective:npi} gives nonpositive immersions for the resulting LOT. If only one vertex remains, $G=\Z$ and each nontrivial subgroup splits as a loop of trivial groups.

By Jaikin-Zapirain and Linton \cite[Thm.~3.6]{JZL}, every finitely generated subgroup $H\le G$ is of type $\mathrm{FP}_2(\Z)$. By \cite[\S2.1]{BS} this is precisely almost finite presentation over $\Z$. Thus for any epimorphism $H\to\Z$, the theorem of Bieri and Strebel \cite[Thm.~A]{BS} expresses $H$ as an HNN extension with finitely generated base and associated subgroups in the kernel. Choose the stable letter to map to $1$.

If $H\not\le G'$, use the epimorphism from $H$ onto its image in $G/G'\cong\Z$. The base lies in $G'$, so it remains to consider $H\le G'$. The image of $H$ in $M$ is free abelian of finite rank $d$, since $M$ is torsion-free. If $d>0$, map this image onto $\Z$ and split $H$ using the composite. The image of the new base in $M$ has rank at most $d-1$. After at most $d$ such splittings we reach a finitely generated subgroup of $G''$. This subgroup is free by Corollary~\ref{injective:localfree} and hence is the fundamental group of a finite bouquet with trivial vertex and edge groups.

Reading the hierarchy backwards gives a finite presentation for $H$. At each HNN step we add a stable letter and one conjugacy relation for each generator of an associated subgroup. Thus $G$ is coherent.\qed

\needspace{6\baselineskip}
\begin{remark}[Depth of the hierarchy]\label{injective:depth}
By Smith normal form over $\Q[t,t^{-1}]$, the dimension of $M\otimes\Q$ equals the breadth of $\Delta$, i.e.\ the difference of its extreme exponents. For a one-vertex LOT the empty determinant is $1$. Thus the ranks of the images in $M$ are bounded by this breadth. Counting a finite graph of groups as one step, including the final bouquet with trivial groups, the depth is at most $2+\operatorname{breadth}(\Delta)$.
\end{remark}

\needspace{5\baselineskip}
\section{Failure of collapsing nonpositive immersions}\label{injective:double}
Harlander and Rosebrock \cite[Def.~1.1 and \S7]{HR2} ask whether every reduced injective LOT has \emph{collapsing nonpositive immersions}. In the terminology of Theorem~\ref{injective:npi} this asks whether $Y$ must collapse to a point when $\chi(Y)>0$. We construct a collapsible complex whose only free edges form a two-edge path. Doubling along that path removes every free face.

\step{The tree}
Let $S$ be the LOT with relations
$$
 xa=ay,\qquad yx=xa,\qquad by=yx,\qquad cb=ba,\qquad ac=ct.
$$
Thus $S$ is the path $b,x,y,a,c$ with the additional edge $at$. Its labels are $a,x,y,b,c$. Form $T$ from two copies of $S$ by identifying their vertices $t$, leaving all other vertices distinct. The only unused letter $t$ now has valence two. Every leaf is a label and no edge is labelled by an endpoint. Hence $T$ is a reduced injective LOT on eleven vertices.
\begin{center}
\begin{tikzpicture}[x=1.04cm,y=1cm,>=stealth,thick]
\foreach \i/\v in {-5/b,-4/x,-3/y,-2/a,-1/c,1/{c'},2/{a'},3/{y'},4/{x'},5/{b'}}{
 \node (\i) at (\i,0) {$\v$};}
\node (t) at (0,-.74) {$t$};
\foreach \i/\j/\v in {-5/-4/y,-4/-3/a,-3/-2/x,-1/-2/b,5/4/{y'},4/3/{a'},3/2/{x'},1/2/{b'}}
 \draw[->] (\i) -- node[above,font=\small] {$\v$} (\j);
\draw[->] (-2) -- node[below,font=\small] {$c$} (t);
\draw[->] (2) -- node[below,font=\small] {$c'$} (t);
\end{tikzpicture}
\end{center}

\step{A three-square bigon}
The first three relations give $ay=xa=yx=by$. Attach a square between each successive pair of these paths and identify the final $y$-edges of the first and last paths. This gives a disc with boundary $ab^{-1}$. We use four copies of this disc, sharing certain $y$-edges as specified below.

\step{The complex $P$}
We now build a complex $P$ mapping to $K(S)$ by the edge labels. Take vertices $L_{-1},\ldots,L_3$. Write $s_i$ for an edge labelled $s$ from $L_i$ to $L_{i+1}$. Take the edges listed in each column and attach the five squares on the right.
$$
\begin{array}{c|cccc}
 i&-1&0&1&2\\\hline
 &a&a&a&a\\
 &b&b&b&b\\
 &c&c&c&\\
 &&t&t&
\end{array}
\qquad\qquad
\begin{array}{rl}
 c_i b_{i+1}=b_i a_{i+1}&(-1\le i\le1),\\[4pt]
 a_i c_{i+1}=c_i t_{i+1}&(-1\le i\le0).
\end{array}
$$
Fill the bigon between $a_i$ and $b_i$ for $-1\le i\le2$. Explicitly, add vertices $H_{-1},\ldots,H_3$ and $M_{-1},\ldots,M_2$, and a single edge $L_j\xrightarrow{y} H_j$ for each $j$. Attach a square between each successive pair of paths
\begin{center}
\begin{minipage}{.43\linewidth}
$$
\begin{array}{ccccc}
 L_i&\xrightarrow{a_i}&L_{i+1}&\xrightarrow{y}&H_{i+1}\\
 L_i&\xrightarrow{x}&M_i&\xrightarrow{a}&H_{i+1}\\
 L_i&\xrightarrow{y}&H_i&\xrightarrow{x}&H_{i+1}\\
 L_i&\xrightarrow{b_i}&L_{i+1}&\xrightarrow{y}&H_{i+1}.
\end{array}
$$
\end{minipage}
\begin{minipage}{.54\linewidth}
\centering
\begin{tikzpicture}[x=.94cm,y=.88cm,>=stealth,thick,every node/.style={font=\small}]
\coordinate (u) at (0,0);
\coordinate (v) at (6,0);
\coordinate (w) at (4.2,0);
\coordinate (m) at (2.1,.85);
\coordinate (h) at (2.1,-.85);
\draw[->] (u) .. controls (1.2,2.55) and (4.8,2.55) .. node[above] {$a_i$} (v);
\draw[->] (u) .. controls (1.2,-2.55) and (4.8,-2.55) .. node[below] {$b_i$} (v);
\draw[->] (u) -- node[pos=.66,below] {$x$} (m);
\draw[->] (m) -- node[pos=.32,below] {$a$} (w);
\draw[->] (u) -- node[pos=.66,above] {$y$} (h);
\draw[->] (h) -- node[pos=.32,above] {$x$} (w);
\draw[->] (v) -- node[above] {$y$} (w);
\foreach \p/\pos/\l in {u/left/{L_i},v/right/{L_{i+1}},w/below/{H_{i+1}},m/above/{M_i},h/below/{H_i}}
 \fill (\p) circle (1.25pt) node[\pos] {$\l$};
\end{tikzpicture}
\end{minipage}
\end{center}
\noindent The map $P\to K(S)$ is an immersion. Indeed, each vertex has at most one incoming and one outgoing edge of each letter. For a fixed square type and a fixed corner position, the vertex at that corner varies injectively with $i$. Thus each link embeds, even though the two intermediate vertices of each of the first five squares coincide.

Each $a_i$ and $b_i$ occurs both in a bigon and in at least one of the first five squares. Each $c_i$ occurs in both families of those squares. Apart from $a_i,b_i$, each edge of a bigon lies on two of its squares. Thus the only free edges are $t_0,t_1$. The complex $P$ collapses to a tree by successively removing squares along the $t_i$, the $c_i$, the $b_i$, the edges $H_iH_{i+1}$ and the edges $L_iM_i$, in that order.

\step{The double}
Glue two copies of $P$ along the interval $t_0t_1$ to obtain $Y$. The two target blocks share only the letter $t$, and the only $t$-edges in each copy of $P$ are precisely those identified. No two square types from opposite blocks coincide. Hence $Y\to K(T)$ is an immersion. The complex $Y$ is contractible since it is the union of two contractible subcomplexes along an interval. Its numbers of vertices, edges and faces are
$$
 2(14,30,17)-(3,2,0)=(25,58,34).
$$
Every edge now lies on at least two squares. Thus $\chi(Y)=1$ and no collapse can start.

\step{A near-immersed sphere}
The following near-immersion of a sphere shows that $K(T)$ fails to be diagrammatically reducible.

Start with a sphere divided into two discs by an equator reading $tt\bar t\bar t$, where a bar denotes inverse. Use a different copy of $S$ on each side. In each disc cut off a square along each equatorial edge using $ac=ct$. Read the remaining boundary from the same starting point and in the same direction on both sides.
$$
 (\bar c a c)(\bar c a c)(\bar c\bar a c)(\bar c\bar a c).
$$
Keep the adjacent $c\bar c$ between the third and fourth parentheses. Cut off six more squares using $cb=ba$ at all other occurrences of $c^{\pm1}$. With $U=ba\bar b$ and $V=b\bar a\bar b$ the new boundary reads
$$
 (V a U)(V a U)(V\bar a c)(\bar c\bar a U).
$$
Pair the sides as indicated below. Identify the four dashed pairs directly. For each solid pair, insert a fresh three-square bigon along the $a$-side, replacing $a^{\pm1}$ by $b^{\pm1}$ with the same sign, and then identify the paired sides.
\begin{center}
\begin{tikzpicture}[x=.265in,y=.16in]
\foreach \k/\s in {1/b,2/\bar a,3/\bar b,4/a,5/b,6/a,7/\bar b,8/b,9/\bar a,10/\bar b,11/a,12/b,13/a,14/\bar b,15/b,16/\bar a,17/\bar b,18/\bar a,19/c,20/\bar c,21/\bar a,22/b,23/a,24/\bar b}{
\node at (\k,0) {$\s$};
\node[font=\scriptsize] at (\k,-.95) {\k};}
\foreach \i/\j/\h in {1/2/1,3/4/1,6/7/1,9/12/2,10/11/1,13/14/1,15/16/1,21/22/1}
\draw[thick] (\i,.55) .. controls (\i,.55+\h) and (\j,.55+\h) .. (\j,.55);
\foreach \i/\j/\h in {5/24/6,8/17/3.6,18/23/2.6,19/20/1}
\draw[densely dashed,thick] (\i,.55) .. controls (\i,.55+\h) and (\j,.55+\h) .. (\j,.55);
\end{tikzpicture}
\end{center}
The pairing is noncrossing. To see that it gives a sphere, perform the identifications from the innermost pairs outwards. At each step the two sides to be identified are consecutive and oppositely oriented. Gluing them amounts to closing a slit in a disc, reducing its perimeter by two. At the last step the two sides of a bigon are identified, giving a sphere. The four equatorial vertices remain distinct. Indeed, numbering vertices by the number of letters preceding them modulo $24$, their classes on either side are
$$
 \{0,2,4\},\quad \{5,7,17,23\},\quad \{8,12,14,16\},\quad \{19\}.
$$

There is no folding edge. The pairs $(5,24)$ and $(8,17)$ join different $b$-positions of $cb=ba$. The pair $(18,23)$ joins squares of types $ac=ct$ and $cb=ba$, and $(19,20)$ joins different $c$-positions of $ac=ct$. All other edges separate distinct square types, including the equatorial edges since the two copies of $S$ are different. Each hemisphere has $4+6+8\cdot3=34$ squares. This proves Theorem~\ref{injective:doublethm}.\qed

\clearpage
\endgroup

\chapter{Hierarchies for nonpositive towers}\label{ch:nph}
\begingroup
\def\NPHFP{\mathrm{FP}_2(\Q)}
\def\NPHcd{\operatorname{cd}_{\Q}}
\def\NPHH#1{H_1(#1;D)}

\section{What happens at Euler characteristic zero?}\label{nph:start}

In Theorem~\ref{injective:hierarchy} the second derived subgroup
of an injective LOT group supplied the free groups at the end of
the argument. How can we reach free groups for an arbitrary LOT?
We shall use two affine actions. The first detects vanishing of the
second $L^2$-Betti number. The second produces splittings.

A \emph{hierarchy} in this chapter expresses a group as the fundamental
group of a finite graph of groups with finitely generated vertex
and edge groups and injective edge maps. We repeat the operation on
the vertex groups, stopping after finitely many steps. The depth is
the greatest number of splittings along a branch, possibly zero.
A terminal group is a \emph{leaf}. An infinite cyclic leaf splits
once more using a loop of trivial groups. Compare the more general
closure operations of Definition~\ref{rings:hierarchy}.

Let $X$ be a connected combinatorial $2$-complex of dimension at most two.
A tower is a finite composite of covers and subcomplex inclusions.
The covers may be infinite or nonregular. We require the following
for every tower $Y\to X$ with $Y$ finite and connected.
\begin{equation}\tag{NT}\label{nph:NT}
                    \pi_1Y\ne1\quad\Longrightarrow\quad\chi(Y)\le0 .
\end{equation}
Nonpositive towers in the sense of \sect{towers:passing}
require $Y$ to be contractible when $\chi(Y)>0$. This implies
\eqref{nph:NT}. Nonpositive immersions also imply \eqref{nph:NT},
since every tower is an immersion.

\begin{theorem}\label{nph:main}
Let $X$ satisfy \eqref{nph:NT}. Every finitely generated
subgroup of $G=\pi_1X$ has a finite hierarchy over finitely generated
subgroups terminating in trivial groups. In particular $G$ is coherent.
If $G\ne1$, then $X$ is aspherical and $b_2^{(2)}(G)=0$.
\end{theorem}

The second action gives the following group-theoretic result.
Here $\NPHcd G$ denotes the cohomological dimension of $G$ over $\Q$.
\begin{theorem}\label{nph:algebra}
Let $G$ be locally indicable, with $\NPHcd G\le2$ and $b_2^{(2)}(G)=0$.
Every finitely generated subgroup of $G$ has a finite hierarchy over
finitely generated subgroups terminating in trivial groups.
\end{theorem}

For a locally indicable $G$ write $D_G$ for the division closure
of $\Q G$ in the ring of operators affiliated to $\mathcal N(G)$.
The first action is on a vector space over $D_G$. The
second is on a finite sum of copies of the additive quotient $D_G/\Q G$.
It records the obstruction to splitting the second boundary map over
the group ring. On a subgroup fixing a point this obstruction vanishes.

\step{The torus}
Take $G=\langle a,b\mid aba^{-1}b^{-1}\rangle$. The boundary of a lifted face is
$(1-b)e_a+(a-1)e_b$. The cochain sending $e_a$ to $(1-b)^{-1}$ and $e_b$ to zero takes
this boundary to $1$. Modulo $\Q G$ it is a cocycle. Its action fixes zero on $\langle
b\rangle$, the base of the HNN splitting with stable letter $a$. It cannot fix a point
globally, since that would split the boundary over $\Q G$, whereas both entries have
augmentation zero.

The torus has nonpositive towers by Theorem~\ref{towers:equiv}.
Indeed it is aspherical and its nontrivial subgroups are free abelian
of rank one or two, with $(b_1,b_2)=(1,0)$ or $(2,1)$. Yet
$b_1^{(2)}(G)=0$, since the displayed boundary becomes injective
over $D_G$ and the Euler characteristic is zero. Moreover, any action
of $\Z^2$ on a simplicial tree without a fixed point preserves a line
and has infinite translation kernel on that line. Arbitrarily long
segments then have nontrivial stabilizer.

We deduce Theorems~\ref{nph:main} and~\ref{nph:algebra} from the
two affine actions in \sect{nph:actions}. The proofs of the affine
results share the coefficient comparison of Lemma~\ref{nph:compare}.

\section{Finiteness from towers}\label{nph:towers}
We use two consequences of \eqref{nph:NT}. Each finitely generated subgroup of $G$ is
of type $\NPHFP$, and its second $L^2$-Betti number is at most its first. We give the
finite tower argument with twisted coefficients. Compare \cite[Proposition 2.9]{JZL}.

\begin{lemma}\label{nph:kill}
Suppose $Y$ is a connected combinatorial $2$-complex and $C\subset Y$
is a finite connected subcomplex carrying $\pi_1Y$. Given finitely many elements of $\ker(\pi_1 C\to\pi_1 Y)$, there is a
factorization $C\hookrightarrow T\to Y$ through a finite connected tower such that
$\pi_1 C\to\pi_1 T$ is onto and kills the given elements.
\end{lemma}
\begin{proof}
Represent each given element by a based edge loop in $C$. In $Y^{(1)}$
each loop is based homotopic to a product of conjugates of face boundaries
and their inverses. Attach a separate
disc on a stem to $C$ at its basepoint for each factor, mapping its stem to the
conjugating path and its disc to the face. Subdivide stems as necessary. This gives a
finite $C^+$ with $\pi_1 C^+=\pi_1 C$.

Take the image in $Y$. While the map from $C^+$ to the current image fails to surject
on $\pi_1$, lift to the connected cover for its image subgroup and take the lifted
image. Cell counts strictly increase, since equality would give a section of a proper
connected covering. They are bounded by the cell count of $C^+$. The final image $T$
contains the copy of $C$. The products and original loops agree in $\pi_1 T^{(1)}$,
since its graph immerses in $Y^{(1)}$. The attached discs now kill the loops.
\end{proof}

\begin{lemma}\label{nph:bound}
Let $X$ satisfy \eqref{nph:NT} and put $G=\pi_1X$.
For $1\ne A\le G$ finitely generated, write $Y=X_A$ for the corresponding cover. If $K$
is any division ring with a homomorphism $A\to K^\times$, then
\[
             \dim_K H_2(Y;K)\ \le\ \dim_K H_1(Y;K)-\dim_K H_0(Y;K).
\]
Here $K$ is a right module via the given homomorphism.
\end{lemma}
\begin{proof}
Choose any $s$ independent twisted $2$-cycles in $Y$ and a finite connected $C\subset
Y$ carrying $A$ and supporting them, with the restricted local system. Attach discs
abstractly to $C$ along all based loops in the kernel on fundamental groups. The map to
$Y$ extends and induces a $\pi_1$-isomorphism, hence an isomorphism on $H_1$ with these
coefficients. Thus $H_1(C;K)\twoheadrightarrow H_1(Y;K)$ and its kernel is spanned by
the twisted boundaries of those discs. The kernel is finite dimensional, so finitely
many loops suffice.

Apply Lemma~\ref{nph:kill} to those loops. Surjectivity on $\pi_1$ gives surjectivity
on twisted $H_1$ for the pulled-back system, by the same disc argument. In
\[
 H_1(C;K)\twoheadrightarrow H_1(T;K)\twoheadrightarrow H_1(Y;K)
\]
the first map kills the chosen spanning set for the kernel of the composite.
Thus $H_1(T;K)\cong H_1(Y;K)$ and likewise for $H_0$. The chosen cycles remain independent
in $T$ by mapping to $Y$. As $\pi_1T$ surjects onto $A$, the composite tower to $X$
gives
\[
      s\ \le\ \dim_K H_2(T;K)
        =\chi(T)+\dim_K H_1(Y;K)-\dim_K H_0(Y;K).
\]
Use \eqref{nph:NT} and vary $s$.
\end{proof}

\step{Local indicability and asphericity}
Taking $K=\Q$ with trivial action in Lemma~\ref{nph:bound}
gives $b_1(A)\ge1$, so $G$ is
locally indicable. If $G=1$ the hierarchy is immediate. Suppose
$G\ne1$ and choose $g\in G$ of infinite order. If $\widetilde X$
has a nonzero integral cellular $2$-cycle, its finite support
embeds in the cover for $\langle g^m\rangle$ for sufficiently
large $m$. Indeed only finitely many deck transformations carry
a cell of the support to another such cell. The projected cycle
remains nonzero over $\Q$, and there are no $3$-cells. This
contradicts Lemma~\ref{nph:bound} with trivial coefficients, since
$b_1(\langle g^m\rangle)=1$. Hence $\widetilde X$ is simply
connected and integrally acyclic, so it is contractible.

\needspace{6\baselineskip}
\phantomsection\label{nph:early}
\step{Coherence before any splitting}
Suppose $G\ne1$. Each $X_A$ is now a $K(A,1)$, so
Lemma~\ref{nph:bound} over $\Q$ gives
$b_2(A)<b_1(A)$ for each nontrivial finitely generated $A\le G$.
Thus in this case \eqref{nph:NT} implies nonpositive
towers by Theorem~\ref{towers:equiv}, and
Theorem~\ref{coherence:thm:main} gives coherence. For $G=1$
coherence is immediate. In particular Theorem~\ref{coherence:thm:npi}
holds for arbitrary combinatorial attaching maps, since towers
are immersions.

For the hierarchy we start again with local indicability,
asphericity when $G\ne1$, and Lemma~\ref{nph:bound}. We shall
obtain the finiteness we need without assuming coherence.

\step{Coefficients}
For $G$ locally indicable, $D=D_G$ is a Hughes-free division ring
by \cite[Corollaries 6.2--6.3]{JZLA}. For $A\le G$ we identify $D_A$
with the division subring of $D$ generated by $\Q A$. Indeed this
subring is again Hughes-free, so the identification follows from
uniqueness \cite[Theorem~2.3]{JZL}. Representatives of distinct
right cosets $Ag$ are left linearly independent over $D_A$ \cite[Theorem 2.5]{JZL}. The
involution gives the opposite version as well. In particular $D_A\cap\Q G=\Q A$. We
use $D$ as a right group module by multiplication, so $H_i(A;D)$
is a left $D$-space. We write
\[
  \Hm(A)=H_1(A;D),\qquad
  \beta_i(A)=\dim_D H_i(A;D)=b_i^{(2)}(A),\qquad
  \beta(A)=\beta_1(A).
\]
Extension from $D_A$ to $D$ preserves dimensions and detects exactness. See
\cite[\S2.3]{JZL}. For $A\ne1$, $H_0(A;D)=0$, since $a-1$ is invertible for $1\ne
a\in A$. In the setting of Theorem~\ref{nph:main},
Lemma~\ref{nph:bound} gives
\begin{equation}\label{nph:ineq}
                \beta_2(A)\ \le\ \beta(A)<\infty
                \qquad(A\le G\text{ finitely generated}).
\end{equation}
The trivial subgroup also satisfies this inequality.

\step{A finiteness condition}
A group is of type $\NPHFP$ if the trivial module has a projective
resolution over its rational group ring with finitely generated
terms in degrees zero, one and two.
When $\NPHcd G\le 2$, finiteness of $\beta_2(A)$ for each finitely generated $A$ implies
\begin{equation}\tag{FP}\label{nph:F}
                 \text{Every finitely generated subgroup of }G\text{ is of type }\NPHFP.
\end{equation}
Indeed, in a partial resolution over $\Q A$ with finite free terms in degrees zero and
one, the second syzygy $P$ is projective. The map from $D\otimes_{\Q A}P$
to the term in degree one after tensoring has kernel $H_2(A;D)$.
Thus $D\otimes_{\Q A}P$ is finite dimensional.
Embed $P$ as a summand of a free module. After
tensoring, its image is supported on finitely many coordinates, hence so is $P$ since
$\Q A\hookrightarrow D$. Projecting those basis elements back generates $P$. Compare
\cite[Corollary 3.5]{JZL}.

For Theorem~\ref{nph:algebra}, $\beta_2(A)=0$ for every $A\le G$.
We give Fisher's argument \cite[Proposition~3.7]{JZL} over $\Q$.
Coset independence
gives an injection $D_A\otimes_{\Q A}\Q G\hookrightarrow D$ of right $\Q G$-modules by
multiplication. Since $\NPHcd G\le2$, $H_2(G;-)$ preserves injections. Thus Shapiro's
lemma gives
\[
 H_2(A;D_A)\ \cong\ H_2(G;D_A\otimes_{\Q A}\Q G)\ \hookrightarrow\ H_2(G;D)=0 .
\]
Extend scalars from $D_A$ to $D$. This proves \eqref{nph:F} in that case as well.

\begin{lemma}[Finite replacement]\label{nph:replace}
Assume \eqref{nph:F} and let $A\le G$ be finitely generated. If $A$
acts on a tree without inversions, it splits as a finite graph of
finitely generated vertex and edge groups whose vertex groups fix
vertices of the given tree.

Consequently, a finitely generated subgroup of a group $A\le G$
with a finite hierarchy has a finite hierarchy of no greater depth.
Each new leaf is contained in a conjugate of an old leaf.
\end{lemma}
\begin{proof}
The translates of paths from one vertex to its translates by a finite
generating set form an invariant subtree with finite quotient. In the
trivial case take one vertex. By \eqref{nph:F}, $A$ is of type
$\NPHFP$. Apply \cite[Theorem~4.4]{JZL} to the constant sequence
of this tree. The resulting cocompact tree has finitely generated
stabilizers and dominates the given subtree. In particular, every
vertex stabilizer in the new tree fixes a point of the old one.

For the consequence, restrict the first Bass--Serre action to the
subgroup and apply the first assertion. Each new vertex group is
a finitely generated subgroup of a conjugate of an old vertex
group. Induct on depth, using \eqref{nph:F} at each stage.
\end{proof}
\noindent In particular, for an action by translations on the simplicial
line the new vertex groups lie in the kernel of the translation homomorphism.

\section{Two affine actions}\label{nph:actions}
For $S\le G$ an affine action on a left $\Q S$-module here means
\[
      s\cdot x=sx+d(s),\qquad d(su)=d(s)+s d(u).
\]
A subgroup fixes $p$ exactly when $d(s)=(1-s)p$ on that subgroup.
For a left $D$-space and $s\ne1$ there is a unique fixed point
$p_s=(1-s)^{-1}d(s)$. For a related use of cocycles with coefficients
in affiliated operators see Peterson and Thom~\cite[\S4]{niPT}.

\begin{theorem}[Affine lemma]\label{nph:ordinary}
Suppose $G$ is locally indicable. Let $S\le G$ act affinely
on a left $D$-space $V$ with the indicated scalar action. Write $A_x$ for the
stabilizer of $x$ in $A\le S$. Choose one representative per orbit.
\begin{itemize}
\item[(H)] For every $A\le S$, inclusions induce an injection for $i=1$ and an isomorphism for $i\ge2$
\[
            \bigoplus_{x\in A\backslash V} H_i(A_x;D)\longrightarrow H_i(A;D).
\]
\end{itemize}
If $G$ also satisfies \eqref{nph:F}, then the following hold.
\begin{itemize}
\item[(T)] Each finitely generated $A\le S$ has a hierarchy whose leaves fix points of $V$.
\item[(J)] For $A$ finitely generated, every finite subset of $A_x$ lies in a finitely
generated $B\le A_x$ such that $\NPHH B\to\NPHH{A_x}$ is an isomorphism.
\end{itemize}
\end{theorem}

\noindent We prove (H) and (T) together in \sect{nph:ordinaryproof}
and deduce (J) from them in \sect{nph:approx}.
A coherent group satisfies \eqref{nph:F}, using the cellular
chains of the universal cover of a finite presentation complex
in degrees at most two.

\step{The first action}
Let $I_A=\ker(\Q A\to\Q)$ and $V_A=D\otimes_{\Q A} I_A$. Put $\partial_A
a=1\otimes(a-1)$. For $A\ne1$ the augmentation sequence gives
\begin{equation}\label{nph:aug}
  0\longrightarrow \NPHH A\longrightarrow V_A
   \xrightarrow{\ \mu\ } D\longrightarrow 0,\qquad \mu(\partial_A a)=a-1 .
\end{equation}
The identity $\partial_A(ab)=\partial_A a+a\partial_A b$ gives
the affine action $a\cdot x=ax+\partial_A a$. Its translates of $0$
span $V_A$.

\begin{corollary}[The image of a subgroup]\label{nph:minimum}
Let $G$ be locally indicable and satisfy \eqref{nph:F}. Suppose
$1\ne H\le A\le G$ with $H$ and $A$ finitely generated. Then
\[
 \dim_D\im\big(\Hm(H)\to\Hm(A)\big)
    =\min\{\beta(C):H\le C\le A,\ C\text{ finitely generated}\}.
\]
Put $S=\operatorname{span}_D\partial_A H$ and let $P$ be the
stabilizer of zero in the induced affine action on $V_A/S$.
Every finite subset of $P$ lies in some finitely generated
subgroup $B$ with $H\le B\le P$ attaining this minimum.
If $H=\langle h\rangle$, then $P=A_{p_h}$ in the action on $V_A$
and the minimum is zero.
\end{corollary}
\begin{proof}
The map on homology factors through $\Hm(C)$ for every such $C$.
Since $H\le P$, apply \hyperref[nph:ordinary]{(J)} at zero in $V_A/S$, prescribing the given
finite subset and a generating set of $H$. This gives $B$ with
$\Hm(B)\cong\Hm(P)$ by inclusion. By \hyperref[nph:ordinary]{(H)} this space injects into
$\Hm(A)$. The images of $V_H$ and $V_B$ in $V_A$ are both $S$,
since $\partial_A b\in S$ for all $b\in P$. By \eqref{nph:aug}
the images of $\Hm(H)$ and $\Hm(B)$ are therefore both
$S\cap\ker\mu$. This proves the formula.

For $H=\langle h\rangle$ we have $S=Dp_h$ and $\mu(p_h)=-1$.
Thus $S\cap\ker\mu=0$, and $\partial_A a\in S$ exactly when
$\partial_A a=(1-a)p_h$, by applying $\mu$. This is the condition
that $a$ fix $p_h$.
\end{proof}

For vanishing in degree two we need only the cyclic case of
Corollary~\ref{nph:minimum}. The full minimum gives the correction
term in Corollary~\ref{hn:minimum}.

\begin{proposition}\label{nph:van}
Under \eqref{nph:F} and local indicability, if every finitely generated $B\le G$ with
$\beta(B)=0$ has $\beta_2(B)=0$, then $\beta_2(A)=0$ for every finitely generated $A\le
G$.
\end{proposition}
\begin{proof}
Use the action on $V_A$ from \eqref{nph:aug} for $A\ne1$. Let $P=A_p\ne1$ and take
$1\ne h\in P$. Then $p=p_h$. A bar cycle in $H_2(P;D)$ uses
only finitely many elements of $P$. By Corollary~\ref{nph:minimum}
with $H=\langle h\rangle$, these elements lie in a finitely
generated $B\le P$ with $\beta(B)=0$. The cycle bounds in $B$ by
hypothesis. Thus $H_2(P;D)=0$ for every point stabilizer. Apply
\hyperref[nph:ordinary]{(H)} in degree two.
\end{proof}
\noindent In Theorem~\ref{nph:main}, \eqref{nph:ineq} supplies the hypothesis of
Proposition~\ref{nph:van}. Hence $H_2(A;D)=0$ for each finitely
generated $A\le G$. A bar cycle for $G$ with coefficients in $D$
uses only finitely many group elements, so is already a cycle
for some such $A$ and bounds there. Thus $\beta_2(G)=0$ even
when $X$ is infinite.

\step{The second action}
Write $W_G=D_G/\Q G$. This additive quotient is a $\Q G$-bimodule.
We use the left action, so right multiplication by any group element
commutes with the linear part of the action.
In \sect{nph:quotient} we use \hyperref[nph:ordinary]{(T)} to prove
the following.
\begin{theorem}[Quotient action]\label{nph:quot}
Suppose $G$ is locally indicable and satisfies \eqref{nph:F}. For each affine action of
$S\le G$ on $W_G^r$, $r<\infty$, every finitely generated $A\le S$ admits a hierarchy
whose leaves fix points of $W_G^r$.
\end{theorem}

\begin{proof}[Proof of Theorems~\ref{nph:main} and~\ref{nph:algebra} assuming
Theorems~\ref{nph:ordinary} and~\ref{nph:quot}]
Take a finitely generated subgroup $A\le G$. In both cases we have
$\NPHcd A\le2$ and \eqref{nph:F} by \sect{nph:towers}.
We also have $\beta_2(A)=0$, by Proposition~\ref{nph:van} in the
first case and Shapiro's lemma as in \sect{nph:towers} in the second.
Choose a projective resolution over $R=\Q A$
\[
        0\to P_2\xrightarrow{\partial_2} P_1
         \xrightarrow{\partial_1}P_0\to\Q\to0
\]
with all terms finitely generated. Take a split inclusion $\iota:P_2\hookrightarrow
R^r$. For $A=G$ in Theorem~\ref{nph:main} with $X$ finite and $G\ne1$, one can take the cellular
resolution and $\iota$ the identity on the module of faces.

Since $H_2(A;D_A)=0$, $1\otimes\partial_2$ over $D_A$ is injective. Extend
$1\otimes\iota$ from its domain across this injection by linear algebra. Restriction
gives an $R$-map $w:P_1\to D_A^r$ with
\[
                w\partial_2=\iota .
\]
Reducing $w$ modulo $R^r$ gives a cocycle $\bar w$ in degree one. The connecting map
for $0\to R^r\to D_A^r\to W_A^r\to0$ sends its class to
\[
                 [\iota]\in H^2(A;R^r).
\]
Represent $[\bar w]$ by a group derivation and use Theorem~\ref{nph:quot} with ambient
group $A$. On each leaf $H$ a fixed point makes the derivation principal. Naturality
gives $\operatorname{res}^A_H[\iota]=0$.

The displayed resolution is still projective over $\Q H$, since $\Q A$ is free there.
Vanishing means exactly that there is a $\Q H$-map $v:P_1\to R^r$ with
$v\partial_2=\iota$. Compose with a retraction of $\iota$. This splits $\partial_2$
over $\Q H$, hence $\NPHcd H\le1$. By
Dunwoody's theorem \cite[Theorem~1.1]{nphDun}, $H$ acts on a tree with
finite stabilizers. Local indicability makes $H$ torsion-free, so it is free.

Express each finitely generated free leaf as the fundamental group of a finite bouquet
with trivial vertex and edge groups. This completes the construction
of the hierarchies.
\end{proof}

\needspace{7\baselineskip}
\phantomsection\label{nph:second}
\step{A second proof of coherence}
We may now apply the theorem of Jaikin-Zapirain and Linton
\cite[Theorem~4.6]{JZL}. In both Theorems~\ref{nph:main}
and~\ref{nph:algebra}, every finitely generated subgroup of $G$
is of type $\NPHFP$ by \sect{nph:towers}. Each such subgroup
belongs to the class generated from coherent groups by amalgamated
free products, HNN extensions, subgroups, finite extensions and
directed unions. Indeed, start at the trivial leaves and build
each graph of groups along a maximal tree, then adjoin the stable
letters. Taking the directed union gives $G$ itself. Their theorem
with $k=\Q$ therefore gives coherence of $G$.

Here one can also see finite presentability directly. The vertex
groups at the leaves are finitely presented, and at each stage
only finitely many edge relations are needed, one for each
generator of each edge group. Induct up the finite hierarchy.
Under \eqref{nph:NT} both arguments are independent of the
carrier lemma (Lemma~\ref{coherence:lem:carrier}).

\section{Laurent coefficients and blocks of edges}\label{nph:coeff}
The two descents use the same comparison of Laurent coefficients. Fix a finitely
generated $L\le G$, an epimorphism $q:L\to\Z$, $M=\ker q$, and $t$ of height $q(t)=1$.
Put $\alpha(a)=tat^{-1}$. Coset independence embeds the skew Laurent ring
\[
      R_M=D_M[t^{\pm1};\alpha]\ \subseteq\ D_L .
\]
Its Ore division ring of fractions is $D_L$ since it contains $\Q L$ and is contained
in $D_L$. Thus there are unique expansions $x=\sum_j x[j]t^j$ in the skew Laurent
series field, with $x[j]\in D_M$ and exponents bounded below. Coefficient maps are left
$D_M$-linear.

\step{Expressions}
Represent elements of $D_L$ by finite sums of terms
\[
                     \lambda R_1^{-1}\cdots R_k^{-1}g
                     \qquad(\lambda\in\Q^\times,\ g\in L)
\]
where $k$ may be zero. Each $R_i$ is a nonzero expression of the same form, with at
least one final group label equal to $1$ among its outer terms. Products distribute by
moving group labels to the right, conjugating operands as they pass. To invert $R$
choose a final label $h$ and write $R^{-1}=(h^{-1}R)^{-1}h^{-1}$. This gives the
normalization recursively and accounts for every element of the division closure.

Order finite multisets of elements of a well-ordered set by comparing multiplicities at
the largest differing entry. This order is well founded, for instance by representing
multisets by Cantor normal forms. Give a term the weight consisting of the multiset of
costs of its direct operands $R_i$. The cost $c(P)$ of an expression is the pair
\[
    \big(\text{maximum inverse nesting depth},\ 
                 \text{multiset of the weights of its terms}\big)
\]
with lexicographic order. This is well founded by induction on bounded depth. The empty
sum has depth zero and represents zero. Keep multiplicities even when terms cancel.
Translation on either side by a group element and conjugation preserve this cost.
All references to cost and homogeneity concern the chosen expression.

\begin{lemma}\label{nph:compare}
Each $P[j]$ has an expression over $M$ of cost at most $c(P)$, strictly smaller unless
$P$ is homogeneous of degree $j$, meaning all its outer labels have height $j$ and all
nested labels have height zero.
\end{lemma}
\begin{proof}
Induct on depth, adapting \cite[\S6.2, Lemma~6.2]{niV}. At depth zero retain the terms of height $j$ and replace $g$ by
$gt^{-j}$. A homogeneous operand is necessarily of degree zero by normalization. If an
operand $R$ is not homogeneous, all its coefficients $a_i=R[i]$ have lower cost by
induction. With $a_b$ its first nonzero coefficient put
\[
              F=t^{-b}a_b^{-1}R-1,\qquad
              R^{-1}=\sum_{n\ge0}(-F)^n t^{-b}a_b^{-1}.
\]
Only strictly positive powers occur in $F$. In fact
$F[k]=\alpha^{-b}(a_b^{-1}a_{b+k})$ for $k>0$.
At any given degree only finitely many products occur. Their factors come from conjugates of $a_b^{-1}$ and $a_i$ for $i>b$.
In normalized form the inverse of $a_b$ uses an operand of cost $c(a_b)<c(R)$, and the
direct operands within each $a_i$ have smaller depth than $R$. Hence each output term
arising from such a factor replaces $c(R)$ in the weight by finitely many smaller
entries. Other homogeneous operands retain their cost. The depth never increases. A
term with only homogeneous operands either contributes once at the height of its final
label, or disappears. Thus at unchanged depth each original term
either survives with its weight or is replaced by finitely many terms
of strictly smaller weight, possibly none. Equality of costs requires
every term to survive with its weight, as claimed.
\end{proof}

\step{The coefficient of a translate}
If $q(s)=b$ and $v\in D_L$, then
\begin{equation}\label{nph:increment}
        (sv)[j]=s\,v[j-b]t^{-b}
           =\big(s\,v[j-b]s^{-1}\big)\big(st^{-b}\big)\in D_M .
\end{equation}
The last expression is a conjugate followed by right multiplication
by an element of $M$. Thus the comparison of costs applies even
after a change of representatives.

\step{Blocks of edges}\phantomsection\label{nph:blocks}
Let $S$ act on a connected graph $\Gamma$ freely on edges, without inversions,
with finitely many edge orbits. Fix a finite list of closed trails,
where a trail is nonempty and traverses each unoriented edge at most
once. On unoriented edges take the equivalence relation generated
by lying on a common translate of a listed trail. Each class with
its endpoints is a connected subgraph called a \emph{block}.

The incidence graph has one edge for each pair $(x,B)$ with
$x$ a vertex of the block $B$.
Within a block $B$ choose one edge per orbit meeting $B$ and one
translate in $B$ of each listed trail having a translate there.
These are representatives under $H=\Stab_S B$, since a translate
of $B$ meeting it in an edge equals $B$. Each traversal along a
retained trail has the form $h e_i$, up to orientation, for a
representative edge $e_i$ and a label $h\in H$.

\emph{These finitely many labels generate $H$.} Let $K$ be the
subgroup they generate. The $K$-translates of the representative
edges are closed under passing along any translated trail sharing
an edge. Indeed a shared edge $k e_i=g h e_i$ with $k\in K$ and
label $h$ gives $g=kh^{-1}\in K$ by freeness. Thus the translates
exhaust $B$. For any $g\in H$ we have $g e_i=k e_i$ for some
$k\in K$, so $g=k$. For a one-edge block $H=1$.

\section{The vector-space argument}\label{nph:ordinaryproof}
We prove \hyperref[nph:ordinary]{(H)} and \hyperref[nph:ordinary]{(T)} of Theorem~\ref{nph:ordinary} together.
Throughout the induction require \hyperref[nph:ordinary]{(T)} only under \eqref{nph:F}.
The two uses of Lemma~\ref{nph:replace} concern \hyperref[nph:ordinary]{(T)} alone.

For an affine action of $S$ on $V$ and an invariant subset $\Omega\subset V$, consider,
for every $A\le S$, the maps
\[
    \lambda_i(A,Y):\bigoplus_{x\in A\backslash Y} H_i(A_x;D)\longrightarrow H_i(A;D)
        \qquad(Y=\Omega\text{ or }V).
\]
\phantomsection\label{nph:IS}We seek injectivity for $Y=\Omega$ in positive degrees, surjectivity for $Y=V$ in
degrees at least two, and \hyperref[nph:ordinary]{(T)} for finitely generated $A$, allowing fixed points
anywhere in $V$. These assertions are denoted by (I), (S) and \hyperref[nph:ordinary]{(T)}. It suffices to test
finitely generated groups. Indeed a relation for injectivity involves finite bar cycles
and a finite bounding chain. Take the subgroup generated by their entries. Distinct
orbits stay distinct in the subgroup. For surjectivity take the entries of one bar
cycle. Changing representatives uses conjugation by $g$ with coefficients multiplied on
the right by $g^{-1}$, which induces the usual identification in ambient homology.

\step{Products}
The assertions pass to finite products with the diagonal action.
Take the product of the selected sets, or any invariant subset of it.
For two coordinates take first the $A$-orbits of $x$, then
the $A_x$-orbits of $y$. The map on homology factors through the sums for the first
coordinates. Apply \hyperref[nph:IS]{(I)} or \hyperref[nph:IS]{(S)} successively. For \hyperref[nph:ordinary]{(T)} append a hierarchy for the second
action to each leaf of the first.

\step{Cyclic extensions}
If the assertions hold for the restriction to $N\lhd S$ with $S/N\cong\Z$, they hold
for $S$. Take $A\le S$ finitely generated and put $K=A\cap N$. We may suppose
$A/K\cong\Z$. By Shapiro, $\lambda_i$ is the map on $\Tor_i^{\Q A}(D,-)$ induced by
$\Q[Y]\to\Q$. First use the skew Laurent ring $R_K$ for this quotient as in
\S\ref{nph:coeff}, in place of $D$. As a right $\Q A$-module $R_K=D_K\otimes_{\Q K}\Q
A$. Thus the corresponding map on Tor identifies with that for $K$ using coefficients
$D_K$. The latter has the required property by faithful extension to $D$ and the
assertions for $N$. Flat Ore localization from $R_K$ to $D_A$, then scalar extension to
$D$, give the result. For \hyperref[nph:ordinary]{(T)} apply Lemma~\ref{nph:replace} to the
action of $A$ on the line of $A/K$ and append the hierarchies of
the new vertex groups inside $K$.

\step{Incidence trees}
Suppose $S$ acts on a bipartite tree with one vertex class $\Omega$ and the other
called blocks. Suppose the assertions hold at each block for its stabilizer with the
incident points selected. For $A\le S$ set $E_i$, $B_i$, $P_i$ equal to the sums of
$i$th homology with coefficients $D$ of the edge, block and point stabilizers,
respectively, over $A$-orbits. In the tree exact sequence
\[
         E_i\longrightarrow B_i\oplus P_i\longrightarrow H_i(A;D)
                 \longrightarrow E_{i-1}\longrightarrow B_{i-1}\oplus P_{i-1},
\]
the map $E_i\to B_i$ is injective for $i\ge1$ by block \hyperref[nph:IS]{(I)}. Indeed the edge stabilizers
at a block are exactly the stabilizers of incident points in the block group. Hence
$P_i$ injects for $i\ge1$ and the vertex sum surjects for $i\ge2$. Block \hyperref[nph:IS]{(S)} supplies
the block terms from stabilizers of points of $V$, proving \hyperref[nph:IS]{(S)}. For \hyperref[nph:ordinary]{(T)} use
Lemma~\ref{nph:replace}. Point vertices already fix points.
For a new vertex group fixing a block, apply \hyperref[nph:ordinary]{(T)} inside its stabilizer.

\step{A graph for the scalar case}
Now $V=D$. Suppose $\Omega$ is the actual vertex set of a connected graph with a
compatible $S$-action free on edges, without inversions, with finitely many edge orbits
and no loops. Parallel edges are allowed. Write $e_1,\ldots,e_m$ for equivariantly
oriented representatives with nonzero increments $v_i$ given by endpoint differences.
Record a finite rational chain as a row over $\Q S$ by writing $s$ in column $i$ for $s
e_i$. A cycle row annihilates the column of increments. In $D_S^m$ choose a basis of
the left span of the cycle rows made up of closed trails.
This is possible since every rational cycle is a finite linear
combination of such trails. Denote its size by $r$ and
the sum of its lengths by $\ell$. Choose expressions for the increments and induct on
\begin{equation}\label{nph:original}
                   \big(\{\!\{c(v_i)\}\!\},\ m-r,\ \ell\big).
\end{equation}
The edgeless graph has one vertex fixed by $S$, giving all the assertions.

\step{Block projection}
Use the basis trails to form the \hyperref[nph:blocks]{blocks}.
In a block $B$ take representatives of the edge and trail orbits
under $H=\Stab_S B$. Each representative change $e_i\mapsto b_i e_i$ multiplies column $i$ on the right by
$b_i^{-1}$, and translating a trail multiplies its row on the left.

In these representatives, restriction of any rational cycle to the edges of $B$ lies in
the left $D_H$-span of the retained rows. To see this, express the cycle over $D_S$ in
the changed basis and retain the columns of $B$. Rows belonging to other block orbits
vanish on these columns. Choose a right $D_H$-linear projection $D_S\to D_H$ which is
the identity on $D_H$ and annihilates $sD_H$ for $s\notin H$, using coset independence.
Applied entrywise it extracts the restriction of a rational chain to $B$. It acts on
the coefficients in the row expression, since retained row entries lie in $\Q H$. Thus
the retained rows give a basis for the cycle span of $B$ and every such restriction
annihilates the increments.

The incidence graph of vertices and blocks is a tree. Otherwise paths joining
successive points within blocks on a simple incidence circuit would form a closed walk.
Its restriction to one block would be a path with zero increment and distinct endpoints
in $D$, an impossibility. The incidence tree argument reduces the assertions to the
block stabilizers. For a block missing an edge orbit use induction. A block meeting
every orbit retains every basis trail up to translation. Work directly in it with its
stabilizer in place of $S$. This gives a single block, with $S$ finitely generated. For
$S=1$ the assertions are immediate.

\step{Projecting a coefficient}
Translate the origin to a vertex and right multiply values by a group element so one
outer label is $1$. Let $L$ be generated by $S$ and all expression labels, including
nested ones. All vertex values and $d(S)$ are in $D_L$, by summing increments
along paths from the origin. Choose $q:L\twoheadrightarrow\Z$
by local indicability. Put $M=\ker q$, $N=S\cap M$, and choose
$t\in L$ with $q(t)=1$. At degree $j$
project vertices to $x[j]$ with derivation $d_j(n)=d(n)[j]$ on $N$. Here we
\emph{identify all equal projected values}, delete zero edges, and keep other edges
distinct. Call the connected graph $\Gamma_j$ and select its vertices for the action on
$D$.

Test the assertions on $U\le N$ finitely generated. Choose paths from a base vertex to
its generator translates and to finitely many selected vertices needed to test
injectivity. Take the $N$-translates of these paths and the base vertex, and use the
base component. Its stabilizer contains $U$ and has at most one edge orbit per
$N$-orbit used. Indeed a translate taking one edge of this
component to another preserves the component. The $N$-orbits
in $Se_i$ are indexed by $b=q(s)\in q(S)$. By \eqref{nph:increment}
the new increment is $s v_i[j-b]t^{-b}$. A homogeneous $v_i$
of degree $a_i$ can contribute only at $b=j-a_i$.
Unless every old increment is homogeneous and every orbit contributes once in the
component, the first entry of \eqref{nph:original} decreases by
Lemma~\ref{nph:compare}. The graph induction needs no finite generation of the
component stabilizer. It gives the assertions for $U$ with all points needed for this
test.

In the equality case the invariant union contains every surviving edge, hence the
component is $\Gamma_j$ and its stabilizer is $N$. Take representatives $s_i e_i$ with
$q(s_i)=b_i=j-a_i$, where $a_i$ is the degree of $v_i$. Group the sides $s e_i$ of an
old basis trail $z$ by grade $q(s)-b_i$. For each occurring grade $a$ translate the
trail by $u_a$ of height $-a$ in $S$ and project. Its surviving part is a closed trail
$p(z,a)$, since deleted sides have equal projected endpoints. In the new
representatives its traversal labels are $u_a s s_i^{-1}\in N$. Consequently
\[
        z\,\operatorname{diag}(s_1^{-1},\ldots,s_m^{-1})
                       =\sum_a u_a^{-1}p(z,a)
                 \qquad\text{over }D_S .
\]
Replace the rows on the left successively. At each step some $p(z,a)$
lies outside the left $D_S$-span of the other current rows, for
otherwise the displayed identity puts the old row in that span.
Use this $p(z,a)$ as the replacement. The resulting rows lie in
$(\Q N)^m$ and are independent over $D_S$, hence over $D_N$. Extend them to a
basis of trail rows in $\Gamma_j$. If rank increased then $m-r$ decreased. At equal
rank lengths did not increase and a trail of more than one grade gives a strict
decrease.

If all trails had just one grade, use the representatives $s_i e_i$ and the translates
$u_a z$ back in the old block. Every traversal label is in $N$.
Since these labels \hyperref[nph:blocks]{generate the block stabilizer},
we have $S=N$. Thus $b_i=0$
and all outer labels have the same height $j$, necessarily zero by normalization. The
nested labels also have height zero. This contradicts $q(L)=\Z$. Hence induction proves
\hyperref[nph:IS]{(I)}, \hyperref[nph:IS]{(S)}, \hyperref[nph:ordinary]{(T)} for the projected action at each $j$.

\step{Return to the original action}
Fix finitely generated $U\le N$. In $D_L$ take the left $D_M$-span of $d$ on its
generators and the finitely many vertices required for a test of \hyperref[nph:IS]{(I)}. This finite-dimensional space is invariant under the affine action of $U$. It contains
\[
                  p_u=(1-u)^{-1}d(u)\qquad(1\ne u\in U),
\]
the unique fixed point of $u$ on $D$. Finitely many coefficient maps separate this
space since their common kernel is zero. Take at least one. By the product assertion we
have the three properties for the tuple of these projected actions. For \hyperref[nph:IS]{(I)}, the
specified points retain their stabilizers and distinct orbits by separation on the
invariant space. For \hyperref[nph:IS]{(S)} and \hyperref[nph:ordinary]{(T)}, if $1\ne C\le U$ fixes a tuple, all $p_u$ for $1\ne
u\in C$ have that tuple of coefficients, since $(1-u)^{-1}\in D_M$. Thus they coincide.
Every contributing stabilizer in \hyperref[nph:IS]{(S)} lies in an original point stabilizer, and each
leaf in \hyperref[nph:ordinary]{(T)} fixes an original point. This proves the assertions for $N$ and hence for
$S$ by the cyclic extension argument if $S\ne N$.

\step{Removing the graph}
For any finitely generated test group take its Cayley graph with values $d(s)$. Attach
free orbits of pendant edges for the finitely many points needed for \hyperref[nph:IS]{(I)}, specifying
those values on the new endpoints at the identity and extending equivariantly. Identify
equal values and remove zero edges, keeping other edges distinct. The graph result
gives \hyperref[nph:IS]{(I)}, \hyperref[nph:IS]{(S)}, \hyperref[nph:ordinary]{(T)} for the scalar action. Products give the finite-dimensional case.
In general the finite-dimensional span of the generator values and points needed for
\hyperref[nph:IS]{(I)} is invariant and suffices for the test. This proves \hyperref[nph:ordinary]{(H)} and \hyperref[nph:ordinary]{(T)}.

\section{Finite approximation inside a stabilizer}\label{nph:approx}
We finish Theorem~\ref{nph:ordinary} by proving \hyperref[nph:ordinary]{(J)}. Recall $V_P$ from \eqref{nph:aug},
with $V_1=0$. Its $D$-dual is the space of derivations $P\to D$, since the augmentation
ideal represents derivations. When $\beta(P)=0$, every such derivation is principal by
\eqref{nph:aug}. Also, for $C\le P$, injectivity of $V_C\to V_P$ is equivalent to that
of $\NPHH C\to\NPHH P$.

\begin{lemma}\label{nph:treelimit}
Suppose $P\le G$ acts on a tree without inversions, with $\beta(P)$ and
$\sum_e\beta(P_e)$ finite, summing over edge orbits. Suppose every finite subset of a
vertex stabilizer $P_v$ lies in a finitely generated $C_v\le P_v$ with $V_{C_v}\to
V_{P_v}$ injective. Then every finite subset of $P$ lies in a finitely generated $B\le
P$ with $V_B\to V_P$ an isomorphism.
\end{lemma}
\begin{proof}
Prescribe also elements whose derivatives span $V_P$, possible by finite dimension.
This ensures surjectivity. Fix a rooted maximal tree in the quotient and use the
associated Bass--Serre presentation. Retain a finite connected subgraph containing the
root, the paths and vertex coefficients needed for the prescribed words, every edge
with $\beta(P_e)>0$, and the tree paths from all these vertices to the root. There are
finitely many positive terms since dimensions are integers.

For each retained edge choose finitely many elements whose derivatives span $V_{P_e}$,
using the embedding $j_+$ below. At both ends prescribe their images, together with the
vertex coefficients already required. Choose $C_v$ as in the statement. Take $B$
generated by those $C_v$ and the stable letters for retained edges outside the maximal
tree.

Every derivation on $B$ extends to $P$. Indeed extend the derivations on $C_v$ to $P_v$
by extending functionals from $V_{C_v}$ to $V_{P_v}$. Keep the values on retained
stable letters. Write the edge relation as $t_e j_-(h)t_e^{-1}=j_+(h)$ with $t_e=1$ on
tree edges. The required compatibility is
\[
       d(j_+(h))=t_e d(j_-(h))+(1-j_+(h))d(t_e).
\]
The two sides are derivations in $h$ with the action via $j_+$. They agree on the
chosen edge elements, so they agree everywhere on each retained edge. On an omitted
tree edge the restriction from the nearer vertex is principal since $\beta(P_e)=0$. Put
a principal derivation of the same parameter on the farther vertex and continue
outwards. For any omitted non-tree edge, write the restrictions as $(1-j_\pm(h))c_\pm$
and put $d(t_e)=c_+-t_e c_-$. This satisfies the same formula. The presentation gives
an extension, proving injectivity of $V_B\to V_P$ by duality.
\end{proof}

\begin{proof}[Proof of \textup{(J)} in Theorem~\ref{nph:ordinary}]
Take a hierarchy from \hyperref[nph:ordinary]{(T)} for $A$ and induct on its depth. If $A$ fixes a point,
$P=A_x$ is either $A$ or trivial by uniqueness of a fixed point for any nonidentity
element. Otherwise restrict the top tree to $P$. Its vertex stabilizers are conjugates
of point stabilizers inside the corresponding vertex groups. Induction gives the vertex
hypothesis of Lemma~\ref{nph:treelimit}. For a top edge group $E$ the $P$-orbits of
edges of this type correspond to the $E$-orbits in $A\cdot x$ by
\[
                   PaE\longmapsto E\cdot(a^{-1}\cdot x).
\]
The stabilizers correspond by conjugation. By \hyperref[nph:ordinary]{(H)} for $E$, the total of their first
homology dimensions is at most $\beta(E)$, finite since $E$ is finitely generated.
There are finitely many top edge types. Similarly $\beta(P)\le\beta(A)<\infty$.
Lemma~\ref{nph:treelimit} now gives $B$, and \eqref{nph:aug} gives the required
isomorphism on first homology.
\end{proof}

\section{Descent for the quotient action}\label{nph:quotient}
In proving Theorem~\ref{nph:quot} we allow the locally indicable
ambient group to vary subject to \eqref{nph:F}.
Both hypotheses pass to every subgroup.
It suffices to treat a single copy of $W_G$. For a finite product
apply the next action on each leaf, since subgroups preserve the
fixed points already obtained.

When we pass from $L$ to a height kernel $M$, the acting subgroup
$S$ may already lie in $M$. We use \eqref{nph:complexity} to
obtain fixed points for each Laurent coefficient separately.
The exact sequence \eqref{nph:tail} and \hyperref[nph:ordinary]{(T)}
then reduce the simultaneous problem to finitely many coefficients
on each leaf.

\step{Graphs}
Let $S\le G$, possibly infinitely generated, act on a nonempty connected graph $\Gamma$
freely on edges, without inversions, with finitely many edge orbits. Give its vertices
an equivariant map to $W_G$ for the affine action. We allow distinct vertices with
equal values. Require distinct values across each edge. Also specify a finite list
$\mathcal C$ of closed \hyperref[nph:blocks]{trails} whose $S$-translates
span $H_1(\Gamma;\Q)$ over $\Q$. We regard graph cycles as finite chains.

For these data we prove that every finitely generated subgroup of $S$ has a hierarchy
ending in groups fixing points of $W_G$. This suffices. Indeed for a finitely generated
test group take its Cayley graph with vertex values $d(s)$. By \eqref{nph:F} the cycle
module is finitely generated over the rational group ring, being the second syzygy in
the Cayley graph sequence. Each chosen rational cycle decomposes into a finite linear
combination of closed trails.

Whenever edges have zero increment, contract each connected component of the subgraph
of those edges to one vertex. Keep all other edges distinct. The values descend,
and the action on the remaining edges is still free and without inversions.
Every closed walk lifts to a closed walk by joining successive endpoints
inside contracted components. Thus the images of all translates of the listed trails still
span the cycles, after dropping empty images. This applies in particular to the initial
Cayley graph. Identifying all vertices of equal value as in
\S\ref{nph:ordinaryproof} could create new cycles.

\step{Complexity}
Orient edges equivariantly and take representatives $e_1,\ldots,e_m$. For each endpoint
difference in $W_G$ choose a lift $v_i\in D_G$ and an expression for it. On $s e_i$ use
$s v_i$. Induct over all ambient groups as above on the lexicographically ordered pair
\begin{equation}\label{nph:complexity}
        \left(\ \{\!\{c(v_i)\}\!\}_{i=1}^m,\quad
                    \{\!\{|z|:z\in\mathcal C\}\!\}\ \right).
\end{equation}
Both entries are multisets in the order of \S\ref{nph:coeff}. The edgeless case has a fixed vertex.

\step{Blocks}
Form the \hyperref[nph:blocks]{blocks} with the list $\mathcal C$.
The incidence graph between vertices and blocks is a tree. Indeed
restriction of any rational cycle to a block is a cycle, since
this holds for every translated generator. A simple circuit of
incidences would give a closed walk by joining successive vertices
inside each of its blocks. Its restriction to one block has
distinct endpoints, a contradiction. By the same restriction,
the retained trails in $B$ generate the cycle module there under
$\Stab_S B$.

Apply Lemma~\ref{nph:replace} on the incidence tree to a finitely
generated test group. Each new vertex group fixes either a vertex
of $\Gamma$, hence its value, or a block $B$. In the latter case we
need a hierarchy for this subgroup of $\Stab_S B$. There is just
one $\Stab_S B$-orbit in $B$ for each $S$-edge orbit meeting $B$,
and changing representatives only left translates the lifts.
Thus if $B$ misses an orbit we can append the hierarchy given by
induction. If $B$ meets every orbit it retains a translate of
each listed trail, and their $\Stab_S B$-translates still connect
all edges of $B$ into a single block. We treat this case directly,
replacing $S,\Gamma$ by the block stabilizer and block.
In particular the \hyperref[nph:blocks]{traversal labels} generate $S$,
so $S$ is finitely generated.
The case $S=1$ is immediate.

\step{Cutting by height}
Choose a vertex value $p$ and a final outer label $h$ of a term of
one $v_i$. The change of coordinates $x\mapsto (x-p)h^{-1}$ replaces
$d(s)$ by $(d(s)-(1-s)p)h^{-1}$ and $v_i$ by $v_i h^{-1}$.
The costs are unchanged and one outer label is now $1$. Continue
to write $d$ and $v_i$ for the new derivation and lifts. Let $L$ be
generated by $S$ and all labels of the resulting expressions at every depth.
Thus $L$ is finitely generated. Since $D_L\cap\Q G=\Q L$, we have
$W_L\subset W_G$. Summing increments along paths from the vertex
now valued at zero puts all vertex values in $W_L$, including
$d(s)=s\cdot 0$ for $s\in S$.

Choose an epimorphism $q:L\to\Z$ by local indicability, and use $M,t,R_M$ of
\S\ref{nph:coeff}. Set $N=S\cap M$. For any integer $j$ the coefficient map induces
\[
               W_L\longrightarrow W_M,\qquad
               x+\Q L\longmapsto x[j]+\Q M .
\]
Indeed the coefficient map on $D_L$ is left $D_M$-linear and
takes $\Q L$ into $\Q M$, so the induced map is left
$\Q M$-linear. Thus $d_j(n)=d(n)[j]$ is a derivation on
$N$ and the map intertwines the two affine actions of $N$.
Project the vertex values and contract the zero-increment components as above,
obtaining $\Gamma_j$.

\phantomsection\label{nph:coefficientclaim}We first prove that for each $j$ and each finitely generated $U\le N$ there is a
hierarchy for $U$ whose leaves fix points of $W_M$ for $d_j$. Before contraction, the
$N$-orbits inside $Se_i$ correspond to $b=q(s)\in q(S)$. By \eqref{nph:increment}
a lift of the projected increment on $s e_i$ is $s\,v_i[j-b]t^{-b}\in D_M$.
By Lemma~\ref{nph:compare}, a nonhomogeneous $v_i$ contributes only smaller costs. A
homogeneous $v_i$ of degree $a_i$ can contribute at most once, at $b_i=j-a_i$. If
$b_i\in q(S)$ it does contribute. Indeed, for $q(s)=b_i$ we have
$s v_i=(s v_i[a_i]t^{-b_i})t^j$. If the coefficient were in
$\Q M$, then $v_i$ would belong to $\Q L$, contrary to the nonzero
increment.

\step{When the first multiset decreases}
Suppose some $v_i$ is nonhomogeneous or some orbit has no surviving edge. The graph
$\Gamma_j$ may have infinitely many $N$-edge orbits. We construct a graph carrying $U$
which uses at most one orbit for each of finitely many retained $N$-edge orbits, and
which again has a finite generating list of cycles.

Choose paths in $\Gamma_j$ from a vertex $o$ to its translates by a
finite generating set of $U$. If all paths are constant, $U$ fixes
the value at $o$. Otherwise take the union of the $N$-translates
of these paths. For every vertex orbit choose
a representative $x$, using $o$ for its orbit. Write the endpoints of every
representative edge in the form $a x$ with $a\in N$. Replace $N/\Stab_N(x)$ by
$N/K_x$ for a finitely generated $K_x\le\Stab_N(x)$, using endpoint $aK_x$ on that
edge and extending equivariantly. This keeps the same free edge orbits. To lift the
chosen paths, at every contact $c x=c' x$ put $c^{-1}c'$ into the generators of $K_x$.
Use the same rule at the start and end, matching the first endpoint
with $K_o$ and the last with $uK_o$ for the path of $u$. For a
constant path put $u$ in $K_o$. Only finitely many contacts occur.
The projection $aK_x\mapsto ax$ gives the new vertices their old
values, so each edge keeps its projected increment.

Let $\Delta$ be the component of $K_o$ and $P$ its stabilizer in $N$.
The lifted paths show that $U\le P$.
Two edges in $\Delta$ in the same $N$-orbit are in the same $P$-orbit, since such a
translation preserves the component. The same holds for vertices,
so $P\backslash\Delta$ is finite. For $v=aK_x$ in $\Delta$ the
whole stabilizer $aK_xa^{-1}$ preserves $\Delta$. Thus $P_v$ is
finitely generated.

To see that $P$ is finitely generated, take vertex representatives
including $K_o$. For each oriented edge orbit choose an edge starting
at a representative $v$ and ending at $g_e w$ for a representative
$w$ and $g_e\in P$. Let $P'$ be generated by these $g_e$ and the
stabilizers of the vertex representatives. Every edge starting at
$v$ in this orbit is a $P_v$-translate of the chosen edge. Thus
the $P'$-translates of the representatives contain all their
neighbours, hence all vertices of $\Delta$. Since $P'$ also
contains the stabilizer of $K_o$, we have $P'=P$.

Over $\Q P$ the left module $C_1(\Delta;\Q)$ is finite free and $C_0(\Delta;\Q)$ is finitely
presented, since each vertex stabilizer is finitely generated.
Indeed, each vertex orbit contributes $\Q[P/P_v]$, with one generator
and relations $(h-1)$ on that generator for $h$ in a finite generating
set of $P_v$. We have the exact
sequence
\[
  0\to H_1(\Delta;\Q)\to C_1(\Delta;\Q)\to C_0(\Delta;\Q)\to\Q\to0 .
\]
Choose a finite free module $F$ mapping onto $C_0$. By Schanuel's
lemma and \eqref{nph:F} for $P$, the kernel of $F\to\Q$ is finitely
presented. Its quotient by the finitely generated kernel of
$F\to C_0$ is therefore finitely presented. This quotient is the
image of $C_1\to C_0$. Since $C_1$ is finite free, its kernel
$H_1(\Delta;\Q)$ is finitely generated over $\Q P$.
Decompose these generators into closed trails. Use the lifts
in \eqref{nph:increment} on representative edges of $\Delta$.
For each nonhomogeneous $v_i$ we replace $c(v_i)$ by finitely
many smaller costs. Each homogeneous $v_i$ contributes at most
one cost, no larger than $c(v_i)$, and none if its orbit disappears.
Thus the first entry of \eqref{nph:complexity} strictly decreases.
Induction for $P$ with ambient $M$ gives the assertion for $U$.

\step{When every orbit survives once}
Now all $v_i$ are homogeneous and $b_i\in q(S)$ for every $i$. Use all of $\Gamma_j$
and choose $s_i\in S$ with $q(s_i)=b_i$. Give each traversal of $s e_i$ on a listed
trail $z$ the grade $q(s)-b_i$. For each grade $a$ present, translate the trail by $u_a\in
S$ with $q(u_a)=-a$ and project. Precisely the traversals of grade $a$ survive, as a
closed trail. Indeed all gaps have been contracted, and surviving edges stay distinct.
For $g\in S$ the surviving traversals of $gz$ come from the grade
$a=-q(g)$ of $z$. If that grade occurs, $g u_a^{-1}\in N$ carries
the projection of $u_a z$ to that of $gz$. Thus the resulting finite
list generates over $\Q N$, since all cycles lift under contraction.

For each $z$ the lengths of its projected trails sum to $|z|$.
If any trail has more than one grade the second multiset of \eqref{nph:complexity}
strictly decreases, while the first has not increased. Induct with
group $N$ and ambient group $M$, even if $N$ is infinitely generated. If
each trail has just one grade, use representatives $s_i e_i$ and the translates $u_a z$
of the old trails in the original block. Every traversal label $u_a s s_i^{-1}$ lies in
$N$. These labels \hyperref[nph:blocks]{generate the block stabilizer},
so $S=N$. Thus $b_i=0$ for all $i$ and every
outer label has height $j$. One is $1$, so $j=0$. All nested labels have height zero by
homogeneity. This contradicts $q(L)=\Z$. The claim for each coefficient follows.

\step{Reassembling the fixed points}
Fix a finitely generated $U\le N$.
We cannot detect a class in $W_L$ by its coefficients in $W_M$. For $L=\langle
t\rangle$ and $M=1$ all these coefficients vanish, yet $(1-t)^{-1}$ has nonzero class
in $W_L$. To obtain a single point, use the exact sequence of $\Q N$-modules
\begin{equation}\label{nph:tail}
 0\longrightarrow \bigoplus_{j\in\Z} W_M t^j
     \longrightarrow W_L
     \longrightarrow D_L/R_M\longrightarrow0 .
\end{equation}
Indeed $\Q L=\bigoplus_j\Q M t^j$. Thus
$R_M/\Q L=\bigoplus_j W_M t^j$, where the coefficient maps detect
every nonzero element. Since $R_M$ is closed under left multiplication
by $D_M$, the last term of \eqref{nph:tail} is a left $D_M$-space.
Apply \hyperref[nph:ordinary]{(T)} of
Theorem~\ref{nph:ordinary} with ambient group $M$ to the induced affine action of $U$
on that space. For each finitely generated leaf $B$ choose a lift $p\in W_L$ of its
fixed point. The residual derivation on $B$ is
\[
                     r(b)=d(b)-(1-b)p\ \in\ \bigoplus_j W_M t^j .
\]
Its values are supported on a common finite set $J$ of degrees. Take the union of
supports on generators and use that $B\le M$ preserves each degree.

The set $J$ depends on $B$ and the lift $p$. The \hyperref[nph:coefficientclaim]{coefficient assertion}
holds for every finitely generated subgroup of $N$. Thus for each
$j\in J$ we may refine the hierarchy by applying it to the current
leaves. Each final leaf $C\le B$ has points $y_j\in W_M$ fixed for $d_j$, $j\in J$.
Then
\[
                     p+\sum_{j\in J}(y_j-p[j])t^j
\]
is fixed by $C$ in $W_L$. Indeed for $c\in C$ and $j\in J$ we have
$r(c)[j]=(1-c)(y_j-p[j])$, and $r(c)$ is zero in every other degree.
The equality holds in the direct sum in \eqref{nph:tail}, so the
correction kills $r$. This proves the desired assertion for every finitely generated subgroup of
$N$.

For a finitely generated subgroup of $S$ with nonzero height image, apply
Lemma~\ref{nph:replace} on the line. Its vertex groups lie in $N$,
so append their hierarchies. In both cases the fixed points in
$W_L$ give fixed points in $W_G$ upon undoing the change of
coordinates. This proves
Theorem~\ref{nph:quot}.\hfill$\square$

\needspace{13\baselineskip}
\section{The subgroup criterion and LOT groups}\label{nph:applications}
Here we use nonpositive towers in the sense of \sect{towers:passing}.

\begin{corollary}\label{nph:criterion}
Let $X$ be a connected combinatorial $2$-complex and let
$G=\pi_1X$. Then $X$ has nonpositive towers if and only if
\[
                     b_2^{(2)}(\widetilde X;\mathcal N(G))=0.
\]
\end{corollary}
\begin{proof}
Vanishing implies nonpositive towers by
Theorem~\ref{towers:l2}.
Conversely, if $G\ne1$, Theorem~\ref{nph:main} gives asphericity
and $b_2^{(2)}(G)=0$, so the displayed number vanishes.
If $G=1$ then $X$ is contractible by Theorem~\ref{towers:equiv}.
\end{proof}

The same Betti number condition \eqref{intro:betti} that gave
coherence in Theorem~\ref{coherence:thm:main} also gives a hierarchy.

\begin{corollary}\label{nph:betti}
Let $G$ have geometric dimension at most two. Suppose
$b_2(H)<b_1(H)$ for every nontrivial finitely generated subgroup
$H\le G$, with rational coefficients. Then every finitely generated
subgroup of $G$ has a finite hierarchy over finitely generated
subgroups terminating in trivial groups.
\end{corollary}
\begin{proof}
Choose a $K(G,1)$ of dimension at most two. Replace its attaching
maps by homotopic combinatorial edge paths. Each attaching loop
lies in a finite subgraph and is homotopic there to an edge path.
Homotopy invariance of attachment applies to their disjoint union. No attaching loop
can be nullhomotopic in the graph, since it would give a sphere
with nonzero cellular $2$-chain in the universal cover.
The resulting complex has nonpositive towers by
Theorem~\ref{towers:equiv}. Apply Theorem~\ref{nph:main}.
In particular we did not use finite classifying spaces from
Theorem~\ref{coherence:thm:main} to obtain the hierarchy.
\end{proof}

\begin{remark}[Arbitrary CW complexes]\label{nph:infinite}
The equivalence in Corollary~\ref{nph:criterion} holds for every
connected CW complex $X$ of dimension at most two. Vanishing
implies nonpositive towers by Theorem~\ref{towers:l2}.
Conversely, if $X$ has nonpositive towers, then it is aspherical
and $G=\pi_1X$ satisfies \eqref{intro:betti} by Theorem~\ref{towers:equiv}.
The combinatorial model in the proof of Corollary~\ref{nph:betti} gives
$b_2^{(2)}(G)=0$ by Theorem~\ref{nph:main}, with the trivial
group immediate. This gives the assertion by asphericity and
completes the equivalence of \cite[Conjecture~1.1]{AL}. The regular
covers allowed there include infinite cyclic covers, so
Theorem~\ref{towers:equiv} identifies the two tower conditions.
\end{remark}

\begin{corollary}\label{nph:lot}
Let $T$ be any labelled oriented tree. Every finitely generated
subgroup of $G_T$ has a finite hierarchy over finitely generated
subgroups terminating in trivial groups.
\end{corollary}
\begin{proof}
By the proof of Corollary~\ref{coherence:cor:lot}, attaching a disc
along one generator of $X_T$ gives a contractible $2$-complex, even
when $T$ is infinite. Thus $X_T$ has nonpositive towers by
Theorem~\ref{towers:thm}. Apply Theorem~\ref{nph:main}.
\end{proof}

This removes injectivity from the hierarchy conclusion of
Theorem~\ref{injective:hierarchy}. For a finite
injective LOT the direct proof also bounds the depth by two plus
the breadth of the Alexander polynomial
(Remark~\ref{injective:depth}).

Finally $G_T$ is the directed union of its finitely generated
subgroups. Hence it has a hierarchy in the sense of
Definition~\ref{rings:hierarchy}. For any
division ring $k$, the group ring $kG_T$ therefore has a Linnell
embedding in a division ring by
Theorem~\ref{rings:thm}.

\clearpage
\endgroup

\chapter{Division rings for groups with a hierarchy}\label{ch:rings}
\begingroup

\section{From a hierarchy to a division ring}\label{rings:start}

\subsection{The zero-divisor problem}
Let $G$ be a torsion-free group and let $k$ be a field.
Can $kG$ have zero divisors? This question goes back to Higman
\cite[p.~77]{Hig} and Kaplansky \cite[Problem~6]{Kap}.
In the counterexample to Kaplansky's zero-divisor conjecture
given by OpenAI \cite{OAI},
$G$ has a finite $2$-dimensional classifying space and $k=\mathbb F_2$.
Mghirbi and Douglas \cite{MD} have subsequently given torsion-free
hyperbolic examples in each positive characteristic.
For a result in characteristic zero under a curvature hypothesis
see Theorem~\ref{angles:main}.

\begin{definition}[Hierarchy]\label{rings:hierarchy}
Let $\C$ be the smallest class of groups containing the trivial group
and closed under the following two operations.
\begin{enumerate}
\item If $G$ is the fundamental group of a possibly infinite graph of
groups whose vertex groups are in $\C$, then $G\in\C$.
\item If $G$ is a directed union of groups in $\C$, then $G\in\C$.
\end{enumerate}
A group $G$ has a \emph{hierarchy} if $G\in\C$.
\end{definition}

This includes the finite hierarchies in Proposition~\ref{coherence:prop:hierarchy}
and Theorems~\ref{injective:hierarchy} and~\ref{nph:main}, since
free groups are fundamental groups of graphs of trivial groups.
By Bass--Serre theory \cite[Ch.~I, Sect.~5]{Serre}, (1) says that
$G\in\C$ whenever $G$ acts on a tree with vertex stabilizers in $\C$.
All actions on trees are simplicial and without inversions.

For any division ring $k$ we form $kG$ with the elements of $G$
commuting with those of $k$.
An embedding $kG\hookrightarrow D$ is \emph{Linnell} provided $kG$
generates $D$ as a division ring, and for each $H\le G$, representatives
of distinct right cosets $Hg$ are left linearly independent over the
division subring generated by $kH$. See \cite{Linnell,LinnellLoc},
\cite[Sect.~2.3]{JZL} and \cite[Definition~2.2]{FS}. The existence
and uniqueness of such a division ring for an arbitrary torsion-free
group were conjectured by Jaikin-Zapirain and Linton
\cite[Conj.~1]{JZL} for fields, and by Fisher and S\'anchez-Peralta
\cite[Conj.~1.2]{FS} for crossed products.

\begin{theorem}\label{rings:thm}
Let $G$ have a hierarchy and let $k$ be a division ring.
Then $kG$ has a Linnell embedding in a division ring.
In particular, $kG$ has no zero divisors.
\end{theorem}

For instance, let $G=\pi_1X$ where $X$ is a connected $2$-complex
with nonpositive towers. By Theorem~\ref{towers:equiv} and
Corollary~\ref{nph:betti}, each finitely generated subgroup belongs
to $\C$. Taking their directed union gives $G\in\C$. This applies
in particular to all LOT groups (Corollary~\ref{nph:lot}).
In \sect{nph:actions} we used a division ring over $\Q$ to find
splittings. Here the splittings give an embedding for every
division ring $k$.

No group in the counterexamples of \cite{OAI,MD} can therefore
embed in a group with a hierarchy. We deduce Theorem~\ref{rings:thm}
from the rank theorem for a larger ring (Theorem~\ref{rings:intrinsic})
and coset independence (Lemma~\ref{rings:cosets}).

\subsection{Groups with a hierarchy}
A subgroup inherits a hierarchy. Indeed, restrict the
action on the tree to the subgroup, and in the case of a directed
union, intersect the subgroup with each term of the union.
Moreover, each group in $\C$ is torsion-free since a finite group
acting on a tree fixes a vertex.

S\'anchez-Peralta \cite[Def.~1.5]{SP} considered the class $\mathcal T$
obtained by starting with all finite groups. The class $\C$ consists
precisely of the torsion-free groups in $\mathcal T$. Indeed, the class
of groups whose torsion-free subgroups lie in $\C$ contains all finite
groups and is closed under (1) and (2).

The class $\C$ is closed under extensions. To see this, let $N,Q\in\C$
and consider an extension of $Q$ by $N$. Argue by induction on the
hierarchy of $Q$. In case (1) let the extension act on the same tree.
Each vertex stabilizer is an extension of a vertex stabilizer of $Q$
by $N$, and hence lies in $\C$ by induction. In case (2) take the
preimages of the terms of the directed union.

In particular, poly-free groups have hierarchies. A right-angled Artin
group has a hierarchy since we can remove one generator at a time,
expressing the group as an HNN extension over the subgroup generated
by the link of that generator. For an infinite graph take the directed
union over its finite induced subgraphs. Higman's group has a hierarchy
since it is an amalgam of two groups each of which is an amalgam of
two copies of $BS(1,2)$ \cite[proof of Prop.~3.14]{FS}.

\begin{example}[Products of trees]\label{rings:producttrees}
Suppose $G$ acts freely on a finite product of trees by simplicial
automorphisms preserving the factors. Then $G$ has a hierarchy.
Indeed, subdivide the first tree to remove inversions. Each vertex
stabilizer acts freely on the product of the remaining trees, so
we can induct on the number of factors.
\end{example}

\subsection{Combining division rings}
Lewin \cite[Thm.~6]{Lewin} embedded the group algebra of an amalgam
of two free groups along an arbitrary subgroup in a division ring.
Using work of Cohn and Dicks \cite{CohnFree,Dicks,Cohn}, Fisher and
S\'anchez-Peralta \cite[Def.~3.6 and Thm.~3.10]{FS} gave a combination
theorem for graphs of groups. In the case of $A*_C B$, for instance,
they require coset independence at each end of the edge, and that
the division rings for $A$ and $B$ induce isomorphic division rings
on $kC$. They show that $k[A*_C B]$ embeds in the corresponding
amalgam of division rings and that this amalgam is a semifir, i.e.\
every finitely generated one-sided ideal is free of unique rank.

The difficulty in applying their theorem a second time is that
\emph{any} subgroup of $A*_C B$ might be the next edge group.
We enlarge the coefficient ring and compute the rank of a matrix by
minimizing a sum of dimensions over vertex orbits minus a sum over
edge orbits (Definition~\ref{rings:families}). For a matrix over a
subgroup we get the same answer by restricting the action to that
subgroup (Proposition~\ref{rings:restriction}). Thus the ranks agree
on the next edge group.
For questions concerning the embedding of Fisher and S\'anchez-Peralta
see \cite[Question~3.13]{FS} and \cite[Question~B.9]{FisherS}.

Suppose $G$ is locally indicable.
An embedding $kG\hookrightarrow D$ generating $D$ is \emph{Hughes-free} if the powers
$t^i$, $i\in\Z$, are left linearly independent over the division
subring generated by $kN$ whenever $N\triangleleft H\le G$,
$H$ is finitely generated, and $H/N=\langle tN\rangle\cong\mathbb Z$.
Thus a Linnell embedding is Hughes-free. For the converse see
Gr\"ater \cite[Cor.~8.3]{Graeter}. By Hughes' theorem
\cite{Hughes,DHS} any two Hughes-free division rings are isomorphic
over $kG$. Thus in the amalgam $A*_C B$ the two division rings
induced on $kC$ agree when the embeddings are Linnell and $C$ is locally
indicable. In particular \cite[Cor.~3.11]{FS} already gives an
embedding in a division ring for a graph of free groups.
For locally indicable groups over fields of characteristic
zero existence follows from \cite[Cor.~1.4]{JZLA}.
See \cite{JZ} for the question of universality.

Fisher, Gardam and S\'anchez-Peralta
\cite[Thms.~1.2 and 1.5]{FGS} give combination theorems for
Hughes-free embeddings. One of their results is that a graph of
locally indicable, Hughes-free embeddable groups is Hughes-free
embeddable provided the image of each edge inclusion is a retract
of the vertex group. They also embed the group algebra of Higman's
group over any field in a division ring \cite[Thm.~1.6]{FGS}.

A torsion-free one-relator group is locally indicable
\cite{Brodskii,HowBrodskii} and has a hierarchy. Indeed, after removing
unused generators, which give a free factor, the Magnus--Moldavanskii
hierarchy terminates in a finite cyclic subgroup
\cite[Thm.~4.13]{Linton}, which is necessarily trivial.
Hence by Theorem~\ref{rings:thm} and \cite[Thm.~7.8]{FS} the embedding
of Lewin and Lewin \cite{LL} is Hughes-free. This answers
\cite[Question~7.13]{FS}.

\section{Adjoining variables}\label{rings:variables}

\subsection{The coefficient ring}
All ring homomorphisms are unital. Fix a group $G$ and a division
ring $k$. For all subgroups of $G$ use the same coefficient
division ring $F$, where
\[
 \Omega=\coprod_{H\le G}G/H,\qquad
 F=k(t_{\omega,i}:\omega\in\Omega,\ i\in\mathbb N).
\]
The variables commute with one another and with the elements of $k$.
The action of $G$ on $F$ fixes $k$ and permutes the variables by the
left action on $\Omega$. For $B\le G$ let $R_B$ be the skew group ring
\[
 R_B=F\rtimes B,\qquad b\,t_{\omega,i}\,b^{-1}=t_{b\omega,i}.
\]
We write $t_{H,i}$ for the variable associated to the coset $1H$.

When $k$ is noncommutative, $F$ denotes the Ore division ring of
fractions of the polynomial ring. To see the Ore condition let $p,q$
be nonzero polynomials of degree at most $d$, and let $V_n$ be the
right $k$-space of polynomials of degree at most $n$ in the finitely
many variables occurring in $p,q$. By considering leading terms we
see that $pV_n$ and $qV_n$ each have dimension $\dim_k V_n$. Hence
they intersect nontrivially since $2\dim_k V_n>\dim_k V_{n+d}$ for
large $n$. This gives a common nonzero right multiple. Apply the
same argument in the opposite ring for left multiples. Permutations
of the variables extend to automorphisms of $F$ by localization.

\begin{lemma}[Coset independence]\label{rings:cosets}
Let $H\le B\le G$ and let $R_B\to D$ be a homomorphism to a division
ring. Then the images of representatives of distinct right cosets $Hb$
are left linearly independent over the division subring generated by the
image of $R_H$. In particular, $R_B\to D$ is injective.
\end{lemma}
\begin{proof}
Write $\phi:R_B\to D$, $u_g=\phi(g)$ and let $E$ be the division
subring generated by $\phi(R_H)$. Choose a shortest relation
$\sum_{j=1}^n d_j u_{g_j}=0$ with $0\ne d_j\in E$ and distinct
$Hg_j$. Right multiplication by $u_{g_1}^{-1}$ replaces $g_j$
by $g_jg_1^{-1}$, preserving distinctness. Thus we may assume
$g_1=1$. Put $t=t_{H,1}$. Since $\phi(t)$ centralizes $E$,
taking the commutator with $\phi(t)$ gives
\[
              \sum_{j=2}^n d_j\phi(t-t_{g_jH,1})u_{g_j}=0.
\]
For $j>1$ we have $g_j\notin H$, so $g_jH\ne H$.
The restriction of $\phi$ to $F$ is injective and $F\subseteq R_H$,
so each new coefficient is nonzero in $E$. This contradicts
minimality since a one-term relation is impossible.
Taking $H=1$ gives injectivity by the left $F$-basis of $R_B$.
\end{proof}

\subsection{The main lemma}
Use right vector spaces and write vectors as columns.
A \emph{division-ring rank} on a ring $R$ assigns to each finite
rectangular matrix over $R$ its rank under a homomorphism $R\to D$
to a division ring. We always take $D$ to be generated by the image
of $R$ as a division ring. The rank determines $D$ up to a unique
isomorphism over $R$, by the \hyperref[rings:expressions]{calculation
with rational expressions} in the proof of Lemma~\ref{rings:lift}.
We order ranks pointwise.
Thus a rank $r$ is \emph{maximal} if $r'\ge r$ implies $r'=r$.

For a homomorphism $R\to D$ and a $D$-bimodule $U$, a
\emph{derivation} is an additive map $\delta:R\to U$ such that
$\delta(xy)=x\delta(y)+\delta(x)y$, using the given map for the actions.

\phantomsection\label{rings:conditions}
Consider the following assertions for $B\le G$.
\begin{enumerate}
\item[(i)] There is a unique division-ring rank $r_B$ on $R_B$ whose
restriction to $R_H$ is maximal among division-ring ranks on $R_H$
for each $H\le B$, including $B$ itself.
\item[(ii)] Let $R_B\hookrightarrow D_B$ induce $r_B$. Each derivation
of $R_B$ into a $D_B$-bimodule extends to a derivation of $D_B$.
\end{enumerate}

\begin{mainlemma}\label{rings:mainlemma}
Let $B$ act on a tree. Suppose \textup{(i)} and \textup{(ii)} hold
for each subgroup of each vertex stabilizer. Then \textup{(i)} and
\textup{(ii)} hold for each subgroup of $B$.
\end{mainlemma}

\begin{theorem}\label{rings:intrinsic}
Let $B\le G$ have a hierarchy. Then \textup{(i)} and \textup{(ii)} hold for $B$.
\end{theorem}

If $H\le B$ and \textup{(i)} holds for both $B$ and $H$, then
$r_B|_{R_H}=r_H$ by uniqueness for $H$. Indeed, the restriction
is maximal on $R_J$ for every $J\le H$. Likewise conjugation by $g\in G$ carries $r_B$
to $r_{gBg^{-1}}$ whenever both are defined. Uniqueness in (i) concerns
the enlarged rings $R_B$ for the fixed ambient group $G$.

When $B$ is locally indicable any two homomorphisms from $R_B$ to
division rings induce the same rank. Indeed, Lemma~\ref{rings:cosets} gives
Hughes-freeness over $F\rtimes B$ upon passing to the division subring
generated by the image, so Hughes' theorem applies \cite[Thm.~7.1]{DHS}.

\subsection{Ranks and derivations}\label{rings:ranks}
We recall the Cohn--Malcolmson criterion \cite[Ch.~7]{Cohn},
\cite[Thm.~2]{Malcolmson}. See also \cite[Thm.~3.1.16]{Lopez}.
A function $r$ on finite matrices over $R$ with values in the
nonnegative integers is a division-ring rank provided it vanishes
on zero matrices, takes the value $1$ on $(1)$, is additive on
block sums, and satisfies
\[
 r(AB)\le\min\{r(A),r(B)\},\qquad
 r\begin{pmatrix}A&*\\0&B\end{pmatrix}\ge r(A)+r(B).
\]

Suppose the image of $R\to D$ generates $D$ as a division ring
and let $U$ be a $D$-bimodule.
An additive map $\delta:R\to U$ is a derivation exactly when
$f(x)=(x,\delta(x))$ lifts $R\to D$ to a homomorphism to the ring
$W=D\ltimes U$ with multiplication $(x,a)(y,b)=(xy,xb+ay)$.
Here we also denote the image of $x$ in $D$ by $x$.

\begin{lemma}\label{rings:lift}
Suppose that for each matrix $A$ over $R$ there is a factorization
$f(A)=XY$ over $W$ where the number of columns of $X$ equals
$\rk_D A$, the rank of the image of $A$ over $D$. Then $\delta$
extends to $D$.
\end{lemma}
\begin{proof}
A matrix invertible modulo a square-zero ideal is invertible.
Indeed, lift its inverse and use $(1+x)^{-1}=1-x$ for $x$ in the
ideal. Hence each rational expression over $R$ defined in $D$ can be
evaluated in $W$. We show that an expression vanishing in $D$
vanishes in $W$.

\phantomsection\label{rings:expressions}
Write the expression as $uS^{-1}v$ where $u,S,v$ are over $R$ and
$S$ is an $n\times n$ matrix invertible over $D$. To see this, use
block sums for addition. For multiplication by $u'T^{-1}v'$ use
the upper right block of
$\left(\begin{smallmatrix} S&-vu'\\0&T\end{smallmatrix}\right)^{-1}$
between $u$ and $v'$. For inversion use the matrix
\[
 A=\begin{pmatrix}S&v\\u&0\end{pmatrix},\qquad
 \rk_D A=n+\rk_D(uS^{-1}v).
\]
Indeed, when $uS^{-1}v\ne0$, its inverse is the negative of the lower
right entry of $A^{-1}$. The same formulas evaluate the expression in $W$.

Suppose $uS^{-1}v=0$ in $D$. By hypothesis
\[
 f(A)=\binom{P}{p}\begin{pmatrix}Q&q\end{pmatrix}
 \quad\text{where $P,Q$ are $n\times n$ matrices.}
\]
Since $PQ=f(S)$, the reductions of $P,Q$ have invertible product
over $D$. Hence each is invertible over $D$, and so $P,Q$ are
invertible over $W$. Consequently
\[
 f(u)f(S)^{-1}f(v)=pQ(PQ)^{-1}Pq=pq=0 .
\]
Applying this to differences gives a well-defined section
$D\to W$ extending $f$.
\end{proof}

The rank of $A$ tells us whether $uS^{-1}v$ can be inverted.
Applying the same test to a difference tells us whether two expressions
are equal. Thus, by induction on rational expressions, equality of
ranks on a subring identifies the division subrings it generates.

\begin{lemma}[Stabilizers]\label{rings:recognize}
Let $R_B\hookrightarrow D$ generate $D$ as a division ring and suppose
derivations extend as in \hyperref[rings:conditions]{\textup{(ii)}}.
Let $\omega,\eta\in\Omega$
and let $B_\omega$ be the stabilizer of $\omega$ in $B$.
Suppose $0\ne d\in D$ and $t_{\eta,i}d=d\,t_{\omega,i}$ for each $i$.
Then $\eta\in B\omega$. For each $b\in B$ with $\eta=b\omega$,
the element $b^{-1}d$ lies in the division subring $K$ generated by
$R_{B_\omega}$.
\end{lemma}
\begin{proof}
Choose a rational expression for $d$ and choose $i$ so that no
variable of index $i$ occurs in the expression or its coefficients.
Let $\pi:D\to K$ be a projection of \emph{left} $K$-vector spaces.
Regard $D$ as a subring of $U=\End_{\mathbb Z}(D)$ by left
multiplication. Thus $U$ is a $D$-bimodule. Write
$D\ltimes U=D+\varepsilon U$ where $\varepsilon$ is central and
$\varepsilon^2=0$.

We lift the inclusion of $R_B$ by changing only the variables
\[
      t_{b\omega,i}\longmapsto t_{b\omega,i}+\varepsilon b\pi b^{-1}
                       \qquad (b\in B).
\]
This is well defined since $\pi$ commutes with $B_\omega$.
Moreover, $b\pi b^{-1}$ commutes with $F$ since $b^{-1}Fb=F\subset K$.
Hence the new variables commute with $k$ and with one another.
Nonzero polynomials lift to units, so the map extends to $F$ by Ore
localization. Since our choice of lifts is $B$-equivariant, we obtain
a homomorphism on $R_B$.

Extend this lift to a section $D\to D+\varepsilon U$ by hypothesis.
By our choice of $i$, the lift fixes $d$. Comparing
coefficients of $\varepsilon$ in $t_{\eta,i}d=d\,t_{\omega,i}$ gives
$d\pi=0$ if $\eta\notin B\omega$, which is impossible since $d\pi(1)=d$.
Thus $\eta\in B\omega$. For any $b$ with $\eta=b\omega$ the
same comparison gives $b\pi b^{-1}d=d\pi$. Applying both sides to
$1$ gives $\pi(b^{-1}d)=b^{-1}d$ as desired.
\end{proof}

\section{The rank of a matrix on a tree}\label{rings:trees}

Let $B\le G$ act on a tree $T$. For each cell $s$ of $T$, let $B_s$
denote its stabilizer. Suppose $R_{B_s}$ embeds in and generates
a division ring $D_s$. Suppose also that for each endpoint $v$ of an
edge $e$ the inclusion $R_{B_e}\subseteq R_{B_v}$ extends to an embedding
$D_e\to D_v$, and that conjugation by $b\in B$ extends to an isomorphism
$D_s\to D_{bs}$. These extensions are unique since the division rings
are generated by the indicated subrings. In particular conjugation respects the endpoint
maps. We denote the isomorphism $D_s\to D_{bs}$ by $d\mapsto bdb^{-1}$.

Let $A$ be a matrix over $R_B$ having $m$ rows. Let
\[
             M=R_B^m,\qquad M_s=M\otimes_{R_{B_s}}D_s .
\]
There is a map $M_e\to M_v$ sending $y\otimes d$ to $y\otimes d$
whenever $v$ is an endpoint of $e$. There are also maps
\[
 \tau_b:M_s\to M_{bs},\qquad
 y\otimes d\longmapsto yb^{-1}\otimes bdb^{-1}.
\]
For $b\in B_s$, $\tau_b$ is right multiplication by $b^{-1}$.

Let $x_1,\ldots,x_m$ be the standard basis of $M$. A basis for $M_s$
over $D_s$ consists of the $x_jg\otimes1$ where $g$ ranges over
representatives of $B/B_s$. We label this basis element by $(j,gs)$.
Thus $M_s$ is a direct sum of copies of $D_s^m$, one for each cell
in the orbit of $s$. The map $\tau_b$ preserves labels since
$(gb^{-1})(bs)=gs$. The map $M_e\to M_v$ takes the coordinate
labelled $(j,ge)$ to the coordinate labelled $(j,gv)$, up to a change
of basis representative. This change multiplies the coefficient on the
left by an element of $B_v$. Several coordinates can have the same
image label.

\begin{definition}[Families]\label{rings:families}
A \emph{family} $L$ consists of finite dimensional right $D_s$-subspaces
$L_s\subseteq M_s$, zero except on finitely many $B$-orbits of cells,
such that $\tau_b L_s=L_{bs}$ and $M_e\to M_v$ carries $L_e$ into $L_v$
whenever $v$ is an endpoint of $e$.

Choose a vertex of $T$ for each column of $A$. Then $L$ is
\emph{admissible} for $A$ if $a\otimes1\in L_v$ whenever the column
$a$ is placed at $v$. Define the \emph{cost} of $L$ and the rank of
$A$ on $T$ by
\[
 c(L)=\sum_{[v]}\dim_{D_v} L_v-\sum_{[e]}\dim_{D_e}L_e,
 \qquad r_T(A)=\min\{c(L): L\text{ is admissible for } A\}.
\]
The sums are over representatives of the $B$-orbits of vertices and edges.
\end{definition}

At the orbit representatives, think of the basis elements of the
$L_v$ as generators. Each basis element of an $L_e$ gives a relation
by expressing it in terms of the generators at the two ends of $e$. Each
relation eliminates a different generator.

\begin{proposition}\label{rings:tree}
The minimum exists and is independent of the placement of the columns.
It gives a division-ring rank on $R_B$ extending the vertex ranks and
dominating every division-ring rank extending them. Moreover, if
derivations extend as in \hyperref[rings:conditions]{\textup{(ii)}} at each vertex, then they extend
for the resulting embedding of $R_B$.
\end{proposition}

\begin{proof}
\emph{We first show that $c(L)\ge0$ for any family $L$.}
Choose one representative of each orbit of cells. Observe that the
basis labels for the $M_s$ at these representatives enumerate all
pairs consisting of a row and a cell of $T$, each occurring exactly once.

Choose a root $o$ of $T$. Order the vertex labels by increasing distance
from $o$, breaking ties arbitrarily. Associate to $(j,e)$ the label
$(j,v)$ where $v$ is the endpoint of $e$ furthest from $o$.
This gives a bijection between the edge labels and the vertex labels
other than the $(j,o)$, and induces an ordering of the edge labels.

Choose echelon bases for the $L_s$ at the representatives, taking the
largest label in the support of a vector as its pivot. This involves
only finitely many labels. Transport the bases to the other cells using the $\tau_b$.
The choice of $b$ does not affect the pivot labels.

Consider a basis element of $L_e$ with pivot $(j,ge)$.
Let $v,w$ be the endpoints of $e$, where $gv$ is further from $o$
than $gw$. Its image in $L_v$ has pivot $(j,gv)$. Indeed, \emph{both}
endpoint labels of any smaller edge label precede $(j,gv)$, so there
is no cancellation at $(j,gv)$. For the same reason its image in $L_w$
is zero or has smaller pivot.

The pivot of a nonzero linear combination of echelon basis elements
is the largest pivot occurring with nonzero coefficient. Hence $(j,gv)$
is a pivot of the basis of $L_v$ and, since transport preserves labels,
also of the basis at the representative of its orbit. Thus distinct
edge pivots have been paired with distinct vertex pivots. This proves
the claim. An admissible family is obtained by taking the vertex spans
of the placed columns and their translates and taking $L_e=0$ for
each edge. Hence the minimum exists.

\smallskip
\noindent\emph{Eliminating generators.}
Let $f:R_B\to W$ be a homomorphism to a ring and suppose there are
extensions $f_s:D_s\to W$ of its restrictions to $R_{B_s}$ agreeing on
the edge rings and respecting conjugation by $f(b)$. We claim that for
any admissible $L$, the matrix $f(A)$ factors through $W^{c(L)}$.

Indeed, the maps $\epsilon_s:M_s\to W^m$ given by
$\epsilon_s(y\otimes d)=f(y)f_s(d)$ agree under the maps $M_e\to M_v$.
Moreover
\[
 \epsilon_{bs}((\tau_b z)a)=\epsilon_s(z)f(b)^{-1}f_{bs}(a)
                 \qquad (z\in M_s,\ a\in D_{bs}).
\]
For each vertex pivot $\lambda$ let $z_\lambda$ be the image under
$\epsilon_s$ of its basis element at the representative $s$.
The columns of $f(A)$ are in the right $W$-span of the $z_\lambda$.

For a paired pivot $\lambda$, consider its edge basis element. Expand its
images at the two endpoints in the transported bases and equate their
images in $W^m$. By the pivot calculation above we obtain
\[
             z_\lambda a=\sum_{\mu<\lambda} z_\mu a_\mu,
             \qquad a\in W^\times .
\]
Indeed, the coefficient of $z_\lambda$ is a product of $f(b)^{-1}$
and the image of a nonzero element of a vertex division ring. The
other endpoint contributes only smaller pivots, even when the endpoints
lie in the same orbit. Induction on the pivot order expresses each
$z_\lambda$ in terms of the $c(L)$ unpaired generators, proving the claim.

\smallskip
\noindent\emph{Moving columns.}
Suppose $a$ is placed at $v$ and $e$ joins $v$ to $w$. Adjoin $a\otimes1$
to $L_e$ and $L_w$, together with all translates at the corresponding
cells. This increases each of the two dimensions by at most one since
the stabilizers act by right multiplication. If $L_e$ is unchanged,
then $L_w$ is unchanged as well. Hence the cost does not increase.
Moving back gives the opposite inequality, so $r_T(A)$ is independent
of the placement.

\smallskip
\noindent\emph{Verifying the rank axioms.}
If $a$ is placed at $v$ and $b\in B$, then $ab\otimes1\in L_{b^{-1}v}$ by applying
$\tau_{b^{-1}}$. Write the entries of a matrix $C$ as sums of $b\lambda$
with $b\in B$ and $\lambda\in F$. Starting with a minimizing family for
$A$, move the finitely many translates $ab$ needed for $AC$ to a single
vertex $u$. As $F\subseteq D_u$, the resulting space at $u$ contains
the columns of $AC$. Hence $r_T(AC)\le r_T(A)$.

Left multiplication by a matrix $C$ induces maps at all cells commuting
with the maps of the family. The kernels on the $L_s$ form a family, as
do the images, and their costs add to $c(L)$ by rank-nullity. Since
the kernel family has nonnegative cost, $r_T(CA)\le r_T(A)$.

For an upper triangular block matrix project to the lower rows.
The kernel and image families are admissible for the first and second
diagonal blocks respectively. This gives the required lower bound.
For a block sum, direct sums of minimizing families give the opposite
inequality.

Finally, suppose $A$ is over $R_{B_v}$. Place all columns at $v$ and
choose $v$ as root and orbit representative. Their span is supported
on the labels $(j,v)$, and so forces at least $\rk_{D_v} A$ pivots
at the root. None of these is paired with an edge. Thus
$c(L)\ge\rk_{D_v} A$, and equality is attained by taking this span
and its translates, with zero edge spaces. This proves extension of
the vertex ranks, and in particular normalization. The zero family
takes care of zero matrices.

\smallskip
\noindent\emph{Domination and extension of derivations.}
By the \hyperref[rings:ranks]{Cohn--Malcolmson criterion},
$r_T$ is a division-ring rank.
Let $R_B\to D'$ induce any division-ring rank $r'$ extending
the vertex ranks. Each $D_s$ embeds in $D'$ by equality of ranks
on $R_{B_s}$. These embeddings are compatible by uniqueness.
Elimination applied to a minimizing family gives $r'(A)\le r_T(A)$.

Now let $D$ induce $r_T$, let $U$ be any $D$-bimodule and let
$f:R_B\to D\ltimes U$ lift the embedding in $D$.
For each vertex $v$ the restriction to $R_{B_v}$ takes values in
$D_v\ltimes U$, where we regard $U$ as a $D_v$-bimodule.
By hypothesis this restriction extends to $D_v$. The extensions
agree on $D_e$ since they agree on $R_{B_e}$ and the latter generates
$D_e$ as a division ring. Likewise they respect conjugation by the
$f(b)$. Applying elimination with $W=D\ltimes U$ gives the factorization
required by Lemma~\ref{rings:lift}.
\end{proof}

\Needspace{7\baselineskip}
\section{Restricting the action to a subgroup}

\subsection{Comparing the two ranks}
Let $B$ act on $T$ as in \sect{rings:trees} and let $H\le B$.
Put $H_s=H\cap B_s$ and let $K_s$ be the division subring of $D_s$
generated by $R_{H_s}$. The maps at the ends of edges and the maps
induced by elements of $H$ restrict to the $K_s$. We thus have two
ways of computing the rank of a matrix over $R_H$.

\begin{proposition}\label{rings:restriction}
Suppose derivations extend as in \hyperref[rings:conditions]{\textup{(ii)}} for each
$R_{B_s}\hookrightarrow D_s$. Then the rank $r_T^H$ obtained from
the action of $H$ on $T$ using the $K_s$ is the restriction of
$r_T$ to $R_H$.
\end{proposition}

\begin{proof}
The restriction of $r_T$ has the prescribed ranks on the vertex
rings $R_{H_v}$. Hence $r_T|_{R_H}\le r_T^H$ by
Proposition~\ref{rings:tree}.

Let $A$ be a matrix over $R_H$ with $m$ rows and fix a placement of its columns.
For the reverse inequality we convert a minimizing $B$-family
into an $H$-family of the same cost.

\smallskip
\noindent\emph{There is a least minimizing $B$-family $L$.}
Indeed, among all minimizing families choose $L$ minimizing
$\sum_{[s]}\dim_{D_s}L_s$ over cell orbit representatives. For any other minimizing family $L'$
both $L+L'$ and $L\cap L'$ are admissible. Since
\[
       c(L+L')+c(L\cap L')=c(L)+c(L')=2r_T(A),
\]
both are minimizing. Our second choice implies $L\cap L'=L$.

Left multiplication by $t_{H,i}$ commutes with the maps of the
family. On each placed column it agrees with right multiplication
by $t_{H,i}$ since $t_{H,i}$ commutes with $R_H$ and belongs to
each $R_{B_s}$. Thus it and its
inverse preserve admissibility and cost. Consequently
$t_{H,i}L_s=L_s$ for each $s$ and $i$.

\smallskip
\noindent\emph{Separating the $H$-orbits.}
Fix a cell $s$. Partition the coordinates of $M_s$ according to
the $H$-orbits in $Bs$. Choose one $g$ for each double coset $HgB_s$.
The block corresponding to $Hgs$ has basis $x_jhg\otimes1$ where $h$
ranges over representatives of $H/H_{gs}$. Observe that
\[
                t_{H,i}\,hg=hg\,t_{g^{-1}H,i}.
\]
Hence on this block left multiplication by $t_{H,i}$ multiplies
each coefficient on the left by $t_{g^{-1}H,i}$.

Choose a basis matrix for $L_s$ with an identity submatrix in
the pivot rows. Let $z$ be a basis column pivoting in the $g$-block.
Since $t_{H,i}z\in L_s$, reading off its pivot coordinates gives
$t_{H,i}z=z\,t_{g^{-1}H,i}$. Thus each entry $d$ of $z$ in the
$g'$-block satisfies
\[
                   t_{g'^{-1}H,i}d=d\,t_{g^{-1}H,i}
                   \qquad\text{for all }i .
\]
Apply Lemma~\ref{rings:recognize} in $D_s$ to the two points of $G/H$.

If $d\ne0$ then $g'^{-1}H$ and $g^{-1}H$ lie in the same $B_s$-orbit,
so $Hg'B_s=HgB_s$ and $g'=g$. Since the stabilizer of $g^{-1}H$ in $B_s$ is $g^{-1}H_{gs}g$,
the lemma with $b=1$ gives $d\in g^{-1}K_{gs}g$. This is the image
of $K_{gs}$ under the isomorphism $D_{gs}\to D_s$ induced by $g^{-1}$.

\smallskip
\noindent\emph{The family for $H$.}
For each cell $s$ put
\[
 M_s^H=R_H^m\otimes_{R_{H_s}}K_s,\qquad
 J_s=L_s\cap M_s^H.
\]
Here $M_s^H\subseteq M_s$ since distinct cosets $hH_s$ in $H$
give distinct cosets $hB_s$ in $B$. These intersections respect
the endpoint maps and $H$-translates, and contain the placed columns.

To compute their dimensions, observe that $\tau_{g^{-1}}$ sends
$x_jh\otimes1$ at $gs$ to $x_jhg\otimes1$ at $s$. Hence it identifies
$M_{gs}^H$ with the $g$-block over $g^{-1}K_{gs}g$, and $J_{gs}$
with the intersection of this space with $L_s$. A basis for the
intersection over $g^{-1}K_{gs}g$ consists of the basis columns
pivoting in this block. Indeed, in expressing a vector of the
intersection in our basis, its coefficients are precisely its pivot
coordinates. Thus
\[
         \dim_{D_s} L_s=\sum_{HgB_s\in H\backslash B/B_s}
                                      \dim_{K_{gs}} J_{gs}.
\]
As $s$ runs through the $B$-orbit representatives, $gs$ runs through
the $H$-orbit representatives. In particular $J$ is supported on
finitely many $H$-orbits. Summing separately over vertices and edges
gives $r_T^H(A)\le c(J)=c(L)=r_T(A)$.
\end{proof}

\begin{proof}[Proof of Main Lemma~\ref{rings:mainlemma}]
For each cell $s$ use the rank $r_{B_s}$ of \hyperref[rings:conditions]{(i)}. Since an edge
stabilizer is a subgroup of each adjacent vertex stabilizer,
uniqueness in (i) gives agreement on the edge rings. Likewise
the ranks agree under conjugation. Hence the division rings satisfy
the hypotheses of Proposition~\ref{rings:tree}.

We claim that $r_T$ is maximal. Indeed, any rank dominating it agrees
with it on each vertex ring by maximality there. Hence it is dominated
by $r_T$ by Proposition~\ref{rings:tree}.

For $H\le B$ the ranks induced on the $R_{H_s}$ are precisely
$r_{H_s}$ by (i) for $H_s$. By Proposition~\ref{rings:restriction} the
restriction of $r_T$ is the rank for the action of $H$ on $T$. Thus
it too is maximal, and derivations extend by Proposition~\ref{rings:tree}
applied to $H$.

Finally, suppose $r$ is a rank on $R_H$ maximal on every subgroup of
$H$. Then $r$ agrees with $r_{H_v}$ on each vertex ring by uniqueness
in (i) for $H_v$. Hence $r\le r_T^H$, and equality holds by maximality
of $r$ on $R_H$.
\end{proof}

\subsection{Application to groups with a hierarchy}
\begin{proof}[Proof of Theorem~\ref{rings:intrinsic}]
Keep $G$ and $F$ fixed. Consider the class of groups $P$ such that
\hyperref[rings:conditions]{(i) and (ii)} hold for each $B\le G$ isomorphic to a subgroup of $P$.
The trivial group belongs to this class since $R_1=F$. If $P$ is
the fundamental group of a graph of groups with vertex groups in
the class, restrict the action on the Bass--Serre tree to $B$
and apply Main Lemma~\ref{rings:mainlemma}.

Suppose $P$ is a directed union of groups $P_i$ in the class.
For an embedding $B\to P$ let $B_i$ be the preimage of $P_i$.
The ranks agree on intersections by (i), so the division rings
$D_{B_i}$ embed compatibly. Indeed, in a common larger stage the
maps agree on the earlier rings and hence on their division closures
by rational generation. Take their directed union $D$.
A derivation of $R_B$ into a $D$-bimodule extends on each $D_{B_i}$
by (ii). The extensions agree on common earlier terms since a
derivation is determined on inverses by
$\delta(x^{-1})=-x^{-1}\delta(x)x^{-1}$.

For $H\le B$ a strict increase of the rank on $R_H$ would already
occur on a matrix over some $R_{H\cap B_i}$, contradicting maximality
there. Uniqueness in (i) follows by restriction to each $R_{B_i}$.
\end{proof}

\begin{proof}[Proof of Theorem~\ref{rings:thm}]
Apply Theorem~\ref{rings:intrinsic} with $B=G$ and take the division subring
of $D_G$ generated by $kG$. For each $H\le G$, Lemma~\ref{rings:cosets}
gives coset independence over the division subring generated by $R_H$,
and hence over the division subring generated by $kH$.
\end{proof}

\clearpage
\endgroup

\chapter{Angles and zero divisors in dimension two}\label{ch:angles}
\begingroup
\renewcommand{\C}{\mathbb C}
\renewcommand{\step}[1]{\par\needspace{3\baselineskip}\medskip\noindent\textbf{\withperiod{#1}}\enspace}

\section{The geometry}\label{angles:geometry}

In Theorem~\ref{rings:thm} we used actions on trees to embed $kG$
in a division ring. Here we use angles in a $2$-complex to rule
out zero divisors in characteristic zero.

Throughout this chapter a free action has trivial point stabilizers.
In particular, any element stabilizing an embedded closed cell
setwise is trivial, by the fixed point theorem for a closed ball.

\begin{theorem}\label{angles:main}
Let $G$ act freely by cellular isometries on a proper locally finite
$\CAT$ piecewise Euclidean $2$-complex $Y$. Then $kG$ has no zero
divisors for any field $k$ of characteristic zero. In particular this
applies to the fundamental group of every compact nonpositively curved
piecewise Euclidean $2$-complex.
\end{theorem}

We take the faces to be convex Euclidean polygons with the usual
polyhedral cell structure. Metric balls give finite contractible
subcomplexes after one subdivision. Directions at a point inside a
face recover its coefficient in a summable chain from the boundary
of the chain. A dual tree as in \sect{angles:dual} would also recover
this coefficient, but even a finite $\CAT$ triangle complex need not have one
(Proposition~\ref{angles:counterexample}).

\step{Finite subcomplexes}
Let $S=\operatorname{sd}Y$ be the barycentric subdivision of $Y$. For a closed metric ball $B$ in $Y$ let
$K_B$ be the full subcomplex of $S$ on the barycenters of the closed
cells meeting $B$. It is finite by properness and local finiteness.
Every finite subcomplex of $S$ lies in some $K_B$.

To contract $K_B$, let $U$ be the union
of the relative interiors of the cells of $Y$ meeting $B$. Thus
$B\subseteq U$. In the barycentric coordinates of a point of $U$, the
largest face in its supporting chain is the cell whose relative interior
contains the point. Its barycenter belongs to $K_B$. Thus dropping the
coordinates outside $K_B$ and renormalizing gives a retraction
$r:U\to K_B$.

For each cell $\sigma$ meeting $B$ move its barycenter to a point of
$\sigma\cap B$. Extend affinely over each simplex of $K_B$. Its image
lies in $B$ by convexity, since all the points lie in the largest cell
of the chain. The straight homotopy stays in $U$. Indeed, until the last
instant a point stays in the relative interior of its original cell.
Contract the resulting map inside $B$ and compose the whole homotopy
with $r$.

\step{Measuring a face by angles}\phantomsection\label{angles:measure}
Fix an oriented triangle $F$ of $S$ and a point $p$ in its interior.
The map
\[
        \rho_p:Y-\{p\}\longrightarrow \operatorname{Lk}(p)=S^1
\]
sends $x$ to the initial direction of $[p,x]$. It is continuous by
continuous dependence of geodesics. Orient the circle using $F$.
For an oriented edge $e$ let $u(e)$ be the change of argument along
$\rho_p(e)$ divided by $2\pi$.

The image of $e$ contains no antipodal pair. Otherwise the geodesics to
two points of $e$ would concatenate at $p$ to form a geodesic, forcing
$p\in e$ by uniqueness. Hence the image lies in an arc of length less
than $\pi$, and $|u(e)|<\tfrac12$. Compare the use of directions in
\cite[Sec.~10.1]{Xie}.

The winding number of $\rho_p$ on $\partial F$ is one. On the boundary
of each other triangle it is zero, since $\rho_p$ extends over that triangle.
Let $F^*$ extract the coefficient $z_F$ of $F$ in an absolutely summable
$2$-chain $z$ and write $\delta$ for cellular coboundary. Thus
\[
          \delta u=F^*,\qquad
          z_F=\langle u,\partial z\rangle,\qquad
          \|z\|_\infty\le\tfrac12\|\partial z\|_1 .
\]
The inequality follows by varying $F$. The sum converges absolutely
since each triangle has three sides. In particular every absolutely
summable $2$-cycle vanishes.

There is even a version for a single direction. Cut the circle at any
direction missing the images of all vertices. Write the arguments of
the vertices in turns in the resulting interval of length one, giving
a $0$-cochain $a$. Then $u-\delta a$ is integral, takes values in
$\{-1,0,1\}$, and still has coboundary $F^*$. On every other triangle
the nonzero contributions occur in cancelling pairs.

\section{The coefficient argument}

\begin{criterion}[Invariant $2$-complex criterion]\label{angles:criterion}
Let $G$ act freely by cellular automorphisms on a connected locally
finite polygonal $2$-complex $S$ with embedded closed cells. Assume
\begin{itemize}
\item[\rm(F)] each finite subcomplex lies in a finite connected
$K\subseteq S$ with $H_1(K;\C)=0$, and
\item[\rm(Z)] every absolutely summable complex $2$-cycle in $S$ is zero.
\end{itemize}
Then $kG$ has no zero divisors for any field $k$ of characteristic zero.
\end{criterion}

To deduce Theorem~\ref{angles:main} take $S=\operatorname{sd}Y$.
The contractible subcomplexes $K_B$ of \sect{angles:geometry} give
\textup{(F)} and the \hyperref[angles:measure]{angle estimate} gives
\textup{(Z)} on the same subdivision.

\step{Proof of Criterion~\ref{angles:criterion}}
Suppose $ab=0$ with $a,b\ne0$ in $kG$. We shall use paths to
realize $a$ as a relation among the translates of $b$ in zeroth
homology. This gives a von Neumann dimension strictly between zero
and one. By enlarging the coefficient spaces we shall make this
dimension an Euler characteristic.

\step{Placing the relation}
We may work over $\C$, since the field generated over $\mathbb Q$ by
the coefficients of $a,b$ embeds in $\C$. Write
\[
          a=\sum_g a_g g,\qquad \sum_g a_g\,gb=0.
\]
Regard $\C G$ as the finitely supported vectors in $\ell^2(G)$,
with $\delta_h$ the unit vector at $h$. Fix a vertex $o$ of $S$. Place $gb$ at $go$ for every $g\in G$. For each
$g\in\supp a$ also place $gb$ at every vertex and edge of a path
from $go$ to $o$.
Include all translates, translating both the path and the vector by
the same element on the left. Let $L_v$ be the span of the vectors
placed at $v$.

By finite support, the identity coordinate occurs on only finitely many
cells among all these translates. Choose $K$ as in \hyperref[angles:criterion]{(F)} containing these
cells. For each cell $s$ put
\[
              P_s=\operatorname{span}\{\delta_h:s\subseteq hK\}
                       \ \subseteq\ell^2(G).
\]
Indeed, if coordinate $h$ occurs at $s$, then the identity coordinate
occurs at $h^{-1}s$, so $s\subseteq hK$. Thus $L_v\subseteq P_v$ and
each vector placed on an edge $e$ belongs to $P_e$.

\step{The zeroth homology}
Orient the cells equivariantly. Write $s^{(0)}$ for the vertices of
a closed cell $s$. Use signed inclusions for cellular boundaries.
For each equivariant choice $L_v\subseteq M_v\subseteq P_v$ set
\[
 M_s=P_s\cap\bigcap_{v\in s^{(0)}} M_v,\qquad
 C_j(M)=\bigoplus_{\dim s=j}^{\ell^2} M_s,\qquad
 H(M)=C_0(M)/\overline{\partial_1 C_1(M)} .
\]
Thus a vector in $M_e$ has the same class at both ends of $e$.
Since $K$ is finite and the action free, the $P_s$ are finite dimensional
and vanish off finitely many cell orbits. Hence the boundaries are bounded.

\step{One generator and a relation}
Consider the equivariant map
\[
          T_M:\ell^2(G)\longrightarrow H(M),\qquad
                     \delta_g\longmapsto[gb\text{ at }go].
\]
It is bounded since the vectors $gb$ have equal norm and are placed at
distinct vertices before passing to the quotient. Moving the terms of $ab$ along their paths
to $o$ gives $T_M a=0$. Yet $T_M\delta_1\ne0$. Indeed, addition of
vertex vectors kills edge boundaries and takes this class to $b$.
Addition is bounded since each coordinate occurs at only $|K^{(0)}|$
vertices.

Write $\dim_G$ for von Neumann dimension \cite[Theorem 1.12]{Luck}.
Each $C_j(M)$ is a finite sum of copies of $\ell^2(G)$, one for each vector of
an orthonormal basis of $M_s$ at each orbit representative $s$, by freeness. Identify
$H(M)$ with the orthogonal complement of the closed boundary space.
For a closed invariant $U\subseteq\ell^2(G)^n$ the dimension is
$\sum_i\|P_U\delta_{1,i}\|^2$, where $P_U$ is orthogonal projection
onto $U$ and $\delta_{1,i}$ is $\delta_1$ in copy $i$.
It is positive for $U\ne0$. For a bounded equivariant map, the dimensions
of the kernel and the closure of the image add to that of the domain.

For $M=L$ the image is dense, since every vector placed on a path
represents its initial class. Choose $M$ \emph{maximal subject to
$T_M$ having dense image}, by maximizing $\sum_{[v]}\dim_{\C} M_v$ over
vertex orbit representatives. Then
\begin{equation}\label{angles:gap}
                   0<\dim_G H(M)=1-\dim_G\ker T_M<1 .
\end{equation}
\step{Why the fillings stay in the chosen spaces}
Coordinate $h$ is allowed precisely on the cells of $hK$. Hence
\[
               C_*(P)=\bigoplus_{h\in G}^{\ell^2} C_*(hK;\C).
\]
Every edge cycle in $C_1(P)$ therefore has a unique filling in $C_2(P)$.
Existence on $K$ follows from \hyperref[angles:criterion]{(F)} and uniqueness from \hyperref[angles:criterion]{(Z)}. The filling
operator is bounded since we repeat one finite-dimensional operator.

\emph{We claim that if $y\in C_2(P)$ and $\partial_2 y\in C_1(M)$,
then $y\in C_2(M)$.} Write $y_q$ for the vector of $y$ at polygon $q$.
Adjoin $y_q$ at all the corners of $q$, for every $q$ and every such
$y$ simultaneously. Call the resulting spaces
$M'_v$. They are equivariant, lie in $P_v$, and give $y_q\in M'_e$ on all
sides of $q$.

If any vertex space grew, $T_{M'}$ would fail to have dense image by
maximality. Take a nonzero continuous linear functional on $H(M')$
annihilating its image. The natural map $H(M)\to H(M')$ carries $T_M$
to $T_{M'}$, so the functional vanishes on the image of $H(M)$ by
density. Pulling it
back to $C_0(M')$ gives a square-summable family of linear functionals
$u_v$ vanishing on $M_v$. They agree on $M'_e$ at the two ends of
each edge since they kill edge boundaries.

Now pair this functional with any of the fillings $y$. Set $c_q=u_v(y_q)$
at any corner $v$ of $q$. These values agree. Put
$D=\sup_v\#\{q\ni v:P_q\ne0\}$. This is finite by local finiteness
since only finitely many vertex orbits meet these polygons.
Choosing one corner $v(q)$ for each $q$, Cauchy--Schwarz gives
\[
 \sum_q |c_q| \le \sum_{P_q\ne0}\|u_{v(q)}\|\,\|y_q\|
 \le \sqrt D\,\|(u_v)_v\|_2\,\|y\|_2 <\infty .
\]
Writing $[q:e]$ for signed incidence, at an edge $e$ with endpoint $v$ we have
\[
          (\partial_2 c)_e=\sum_{q\supset e}[q:e]\,u_v(y_q)
                   =u_v\big((\partial_2 y)_e\big)=0 .
\]
By \hyperref[angles:criterion]{(Z)}, $c=0$. Thus each $u_v$ kills every vector adjoined at $v$.
It already kills $M_v$, so it is zero on $M'_v$, a contradiction.
This proves the claim.

Every edge cycle in $C_1(M)$ now bounds uniquely in $C_2(M)$, so
\[
             \dim_G H(M)=
             \sum_{j=0}^2(-1)^j\sum_{[s],\,\dim s=j}\dim_{\C} M_s .
\]
This integer contradicts \eqref{angles:gap}. \hfill$\square$

\section{Dual trees}\label{angles:dual}

Use the bipartite incidence graph of faces and edges of a locally finite
polygonal complex with embedded closed cells. A dual tree rooted at $F$
is a subtree containing $F$ with the following properties.
\begin{itemize}
\item At each edge-vertex all incident faces and all corresponding
incidences are present.
\item Every face-vertex has an outgoing edge. A branch may end at
a free edge.
\end{itemize}
Here outgoing means away from the root. We may retain just one outgoing edge at each face. Then the root has
degree one and every other face has degree two. Distinct vertices of
the tree represent distinct cells. This property is called \emph{cell-injectivity}.
The first condition is \emph{fullness} at the edge-vertices.

\step{What the tree measures}
Assign $\pm1$ to the first edge so its contribution at $F$ is one.
At each subsequent face assign the sign on the outgoing edge to cancel
the contribution of the incoming edge. Put zero on all unused edges.
Fullness ensures that a face outside the tree sees no selected edge.
We have again constructed a cochain with $\delta u=F^*$. Thus
\[
                   |z_F|\le \|\partial z\|_1
\]
for every finite $2$-chain $z$. For an absolutely summable cycle the
pairing still gives $z_F=0$, since each face has at most two selected
edges and the sum can be rearranged.

One can also sum over generations. For a cycle $z$, the absolute
value at a face is bounded by the sum of the absolute values at its
children across the outgoing edge. Each generation therefore has
mass at least $|z_F|$. The generations are disjoint, so absolute
summability forces $z_F=0$.

\section{Geodesic continuations}

\begin{proposition}\label{angles:subdivision}
A proper locally finite $\CAT$ piecewise Euclidean $2$-complex admits a
single locally finite subdivision in which every face has a dual tree.
\end{proposition}

\step{The geometric trees}
Triangulate first. Fix a basepoint $o$ and an interior point $p_F\ne o$
in each triangle $F$. Choose an initial direction at $p_F$ making angle
greater than $\pi/2$ with the direction to $o$, avoiding the directions
to all vertices. There are only countably many to exclude.

Continue straight across each edge in \emph{every} other incident
triangle, stopping at a free edge. These paths are local geodesics and
hence geodesics. They avoid vertices by the choice of direction.
Once two branches separate they cannot meet again, by uniqueness of
geodesics from $p_F$. Thus we obtain a geometric tree $T_F$.

A bounded part of $T_F$ meets only finitely many cells. Each individual
geodesic meets a given triangle in a connected set by convexity, so
there are only finitely many possible sequences of triangles in a ball
about $p_F$. Each sequence determines at most one continuation.
In particular the tree cuts each triangle in finitely many segments.

\emph{The family of all the trees is locally finite.} Indeed, distance
to $o$ increases along every branch by angle comparison. A tree meeting
$\overline B(o,r)$ starts in this ball, and only finitely many do so.

\step{One subdivision for all the trees}
In any given triangle only finitely many trees occur. The distinct
segments of any one tree there are disjoint, including their endpoints.
Indeed distinct branches meeting in the same point would coincide up to
that point, and a branch through an edge has just one continuation in
each other incident triangle. The initial triangle is visited only once.

Subdivide so that each small triangle meets at most one segment of
each tree. In each old triangle take the mesh smaller than the minimum
distance between the finitely many pairs of disjoint segments of the
same tree there. To realize the required meshes, first refine each triangle
by a fine triangular grid, perturbing its vertices slightly off the
segments and keeping boundary vertices on their respective sides. On a shared edge take the union
of the resulting subdivisions, then triangulate the small triangles
with additional boundary vertices by coning to an interior point off
the segments.

For a small triangle $A$ inside $F$, replace the initial portion of
$T_F$ inside $F$ by a simple path in the dual graph of the triangulated
polygon $F$, from $A$ to the small triangle at the original exit.
Then follow the tree outside $F$. Interior subdivision edges have
degree two. At an old edge we took every continuation, and the mesh
condition prevents repetitions. This gives the desired dual tree.
\hfill$\square$

The subdivision in Proposition~\ref{angles:subdivision} need not be
equivariant. It can also destroy absolute summability, since the
numbers of new triangles per old triangle can be unbounded.

\step{Returning to the original cells}
Return to the barycentric subdivision of \sect{angles:geometry}.
Given a finite connected subcomplex $A$ of $Y$, take $K_B$
containing $\operatorname{sd}A$. In any partly covered old
polygon, collapse a small triangle across an internal side adjacent
to a missing triangle. Such a side exists by connectivity of the dual
graph. Repeat until only whole old cells and a graph remain. The
component of the whole cells containing $A$ is contractible. Indeed
it is a retract of the result, by sending other components to points
and extending over the remaining edges by paths.

\step{What survives on the original triangulation}
On any geodesic triangulation keep the edges where the
\hyperref[angles:measure]{integral cochain} $u-\delta a$ is nonzero,
together with every incident triangle and incidence.
In the component of $F$ the root sees one edge since $\partial F$
maps homeomorphically to the circle of directions. Every other triangle
in this component sees two, with cancelling signs. The component
is full at edge-vertices and may have cycles. Signed cancellation suffices
for the pairing with a summable chain.

\section{A finite counterexample on the original triangles}

\begin{proposition}\label{angles:counterexample}
There is a finite $\CAT$ simplicial $2$-complex with a triangle $F$
at which no cell-injective dual tree exists.
\end{proposition}

Start with an equilateral triangle $F$. At each side $e=ab$ attach
three isosceles triangles with base $e$, base angles $75^\circ$, and
distinct new apices. For each of the three pairs of apices $x,y$
(in either fixed order) and each $u\in\{a,b\}$ make the following
two attachments, using fresh vertices $v,w$ each time.
\begin{itemize}
\item Cone the path $xuy$ to $v$, adding $xuv$ and $yuv$.
\item Cone the path $vxuy$ to $w$, adding $vxw$, $xuw$ and $uyw$.
\end{itemize}

\begin{center}
\setlength{\unitlength}{1pt}
\begin{picture}(330,87)
\thinlines
\put(20,14){\line(1,1){52}}
\put(124,14){\line(-1,1){52}}
\put(72,14){\line(0,1){52}}
\put(184,14){\line(5,4){65}}
\put(314,14){\line(-5,4){65}}
\put(223,14){\line(1,2){26}}
\put(275,14){\line(-1,2){26}}
\linethickness{1.7pt}
\put(20,14){\line(1,0){104}}
\put(184,14){\line(1,0){130}}
\newcommand{\fanpoint}[2]{\put(#1,14){\circle*{3.8}}\put(#1,5){\makebox(0,0){$#2$}}}
\fanpoint{20}{x}\fanpoint{72}{u}\fanpoint{124}{y}
\fanpoint{184}{v}\fanpoint{223}{x}\fanpoint{275}{u}\fanpoint{314}{y}
\put(72,66){\circle*{3.8}}\put(72,76){\makebox(0,0){$v$}}
\put(249,66){\circle*{3.8}}\put(249,76){\makebox(0,0){$w$}}
\end{picture}

{\small The two fans, drawn schematically. The thick paths are the attaching paths.}
\end{center}

\step{Why no tree exists}
Suppose the tree exits $F$ across $e$. All three triangles at $e$
must continue. Two choose sides at the same endpoint $u$, say $xu$
and $uy$. These two edge-vertices are already connected in the tree
through the two triangles and $e$.

By fullness $xuv$ and $yuv$ are present. Neither can use $uv$, since
this would connect $xu$ and $uy$ a second time. Thus $xuv$ must exit
across $xv$. Now the three edges of $vxuy$ are in the tree and are
connected without using the second fan. Its three triangles are forced
by fullness. Neither internal edge $xw$ nor $uw$ is possible, since
either would give a second path between already connected edges.
This leaves the middle triangle $xuw$ without an exit.

\step{Why the metric is $\CAT$}
In the first fan give $xuv$ the angles $60^\circ,105^\circ,15^\circ$
at $x,u,v$ respectively, and use the congruent triangle at $y$.
This is possible since $xu=uy$. In the second fan lay out $vx, xu, uy$
successively in the plane with their prescribed lengths and directions
$75^\circ,-45^\circ,-75^\circ$ from the positive horizontal axis.
Take $w$ sufficiently far vertically above the path. Each segment has
positive horizontal component, so $w$ lies to the left of each oriented
line. The angles through $w$ at $x,u$ are therefore $300^\circ,210^\circ$,
respectively, from the two right turns of $120^\circ,30^\circ$.

The vertex links start as forests. The first fan adds at $u$ a link arc
of length $210^\circ$ between directions at distance $150^\circ$.
The second adds at $x$ an arc of length $300^\circ$ between directions
at distance $60^\circ$, and at $u$ one of length $210^\circ$ across
the same $150^\circ$ as before. Each arc has fresh interior and length
greater than $180^\circ$, so it preserves all old distances below
$180^\circ$ and creates no circuit shorter than $360^\circ$.
At the endpoints of a path we add leaves, and each new apex has
interval link when added. Thus all the attachments satisfy the link
condition. Each fan collapses to its attaching path. The complex is
contractible, hence $\CAT$ by the link condition and Cartan--Hadamard
\cite[Chs.~II.4--5]{BH}. \hfill$\square$

\section{Diagrammatic reducibility}\label{angles:drsection}

The example in Proposition~\ref{angles:counterexample} has $1+3(3+6\cdot5)=100$ triangles. It collapses
to a point, hence every finite subcomplex collapses to a graph. It even
occurs in the universal cover of a compact nonpositively curved complex
without free edges. Attach a separate triangulated flat torus along each
free edge, matching its length to one embedded torus edge. In each
affected vertex link this adds a circle of length $2\pi$ at one point.
The original contractible complex lifts isomorphically. All the forced
incidences from the example persist upstairs.

\step{When can branches share a face?}
Let $Y$ be the locally finite universal cover of a combinatorial
$2$-complex $X$, with embedded closed cells upstairs. Allow a rooted tree
to map to the incidence graph, bijectively on the stars of edge-vertices.
Keep the outgoing edge condition, always using a different edge from the
incoming one. Require that face labels never repeat \emph{on a single
branch}, allowing repetitions between branches.

\begin{proposition}\label{angles:dr}
Such a tree exists at every face if and only if $X$ is diagrammatically
reducible.
\end{proposition}

By Corson--Trace \cite[Theorem 2.4]{CT}, diagrammatic reducibility means
that every finite subcomplex of $Y$ collapses to a graph. Equivalently,
every nonempty finite collection of faces has a free edge. If there
were a finite collection with no free edge, one could follow a branch
forever within it by fullness, contradicting the condition on labels.

Conversely, exhaust $Y$ by finite subcomplexes and collapse each to
a graph. For every face record the edge across which it is removed.
Pass to a diagonal subsequence to get one choice $e(F)$ per face.
Direct an arrow from $F$ to every other face at $e(F)$. There is no
directed cycle, since a finite cycle would occur in a single collapse
and every arrow leads to a face removed earlier. Unfold these arrows from the root, inserting the chosen edges. \hfill$\square$

In particular, if $Y$ is a $\CAT$ triangle complex, straight
continuation as in the proof of Proposition~\ref{angles:subdivision}
gives the branch condition on the original triangles, since a geodesic
cannot reenter a convex triangle. Thus $X$ is diagrammatically reducible.

\step{How multiplicity can defeat summability}
Take oriented triangular circles $C_0,\ldots,C_N$ and cap $C_0$ by a
triangle $D$. For $1\le n\le N$ attach the mapping cylinder of a
degree-two covering $C_n\to C_{n-1}$. Write $A_n$ for its oriented
chain, so that
\[
               \partial D=C_0,\qquad
               \partial A_n=C_n-2C_{n-1}.
\]
Each edge of $C_n$ maps along two successive edges of
$C_{n-1}$. Its strip is a pentagon with one top edge, two side edges
and two bottom edges. Triangulate each pentagon by coning its boundary
to an interior vertex. Starting at $n=N$, collapse each pentagon across
its top edge onto the other four sides, then collapse the vertical
edges. Repeating this for decreasing $n$ collapses the telescope to $D$.

Nevertheless the chain
\[
             z_N=D+\sum_{n=1}^N 2^{-n} A_n
             \quad\text{satisfies}\quad
             \partial z_N=2^{-N}C_N.
\]
Already for $N=2$ its coefficient at $D$ is one whereas its boundary
has norm $3/4$. This contradicts the estimate of \sect{angles:dual} for any
cell-injective dual tree at $D$. Thus the two tree conditions are
strictly different even for compact $X$.

In the infinite telescope the $A_n$ have uniformly bounded norm,
so the sum converges in $\ell^1$ to a nonzero $2$-cycle.
This locally finite example is exhausted by finite collapsible complexes.
It is diagrammatically reducible and satisfies
\hyperref[angles:criterion]{(F)} but fails \hyperref[angles:criterion]{(Z)}.

\section{Tests for summable cycles}

\begin{remark}[A bound on repetitions]\label{angles:repetitions}
Suppose that in a tree rooted at $F$ as in Proposition~\ref{angles:dr} the total number of
occurrences of each face through generation $n$ is at most $M(n)$,
with $M(n)=o(n)$. This already kills the coefficient of the root in
every summable cycle $z$. Indeed, the generation estimate of \sect{angles:dual}
gives
\[
             (n+1)|z_F|\le M(n)\|z\|_1.
\]
Even $M(n)=O(n)$ suffices if each fixed face occurs $o(n)$ times
through generation $n$. Divide the sum of the generation masses by
$n+1$ and use dominated convergence.
\end{remark}

\begin{proposition}[An exact test for \textup{(Z)}]\label{angles:exact}
For a locally finite polygonal complex, write $C^1_c$ for the finitely
supported complex $1$-cochains. Condition \hyperref[angles:criterion]{(Z)} is equivalent to
\[
             F^*\in\overline{\delta C^1_c}^{\,\|\cdot\|_\infty}
                         \quad\text{for every face }F .
\]
\end{proposition}
\begin{proof}
The space $c_0$ of functions on the faces vanishing at infinity
contains $\delta C^1_c$. The annihilator of $\delta C^1_c$ in the
dual $\ell^1$ is exactly the space of absolutely summable $2$-cycles,
by testing one edge at a time. Apply Hahn--Banach and the density of
finite cochains in $c_0$.
\end{proof}

For instance, if the combinatorial perimeters of the faces are uniformly bounded, a bounded
primitive $u$ of $F^*$ as in \sect{angles:geometry} gives the required
approximations. For graph distance $d$ in the incidence graph and $R>0$ take a cutoff
$\max(0,1-d(F,s)/R)$ at each cell $s$. Multiply $u$ by its restriction
to the edges. At a face $q$ the coboundary differs from the cutoff at
$q$ times $F^*(q)$ by at most $|\partial q|\,\|u\|_\infty/R$.
This tends uniformly to zero.

\needspace{18\baselineskip}
\begin{proposition}[Quadratic fillings]\label{angles:quadratic}
Let $Y$ be a simply connected locally finite polygonal $2$-complex with $H_2(Y;\C)=0$ and combinatorial face perimeters
at most a positive integer $P$. If each edge loop of length $n$ bounds a finite real chain
of $\ell^1$ norm at most $Cn^2$, then \hyperref[angles:criterion]{(Z)} holds.
\end{proposition}

\begin{proof}
A finite real edge cycle $b$ in the graph ball of radius $r\ge1$
has a filling of norm at most $18Cr\|b\|_1$. Decompose $b$ into positively
weighted directed loops without cancellation. For lengths $n\le r$
use the hypothesis. For $n>r$ chop into at most $2n/r$ arcs of length
at most $r$, and close them to the centre along paths of length at most
$r$, using the same path at each cut on both sides. The new loops have
length at most $3r$, proving the estimate. Take integer radii throughout.

For a real summable cycle $z$ let $z_r$ retain the faces with all vertices
in the ball. Only faces of $z_{r+P}-z_r$ can cancel boundary terms of
$z_r$ from outside. By uniqueness of finite fillings,
\[
        \|z_r\|_1\le18Cr\|\partial z_r\|_1
                \le18CPr\|z_{r+P}-z_r\|_1 .
\]
If $z\ne0$, summation along multiples of $P$ contradicts summability
by the harmonic series. Apply this to real and imaginary parts.
\end{proof}

Thus in Criterion~\ref{angles:criterion} we may replace \textup{(Z)}
by the hypotheses of Proposition~\ref{angles:quadratic}.

\noindent\textbf{Question.} For $Y=\widetilde X$ as in \sect{angles:drsection}, does
\hyperref[angles:criterion]{(F)} imply \hyperref[angles:criterion]{(Z)}
when $X$ is compact and diagrammatically reducible?

\clearpage
\endgroup

\chapter{Negative immersions and acylindrical hierarchies}\label{ch:ni}

\section{The hierarchy theorem}\label{ni:statement}

Let $X$ be a compact connected combinatorial complex of dimension at most two. An \emph{immersion} is a locally injective combinatorial map. A complex is \emph{collapsed} if it has no free faces, including spurs. An edge is \emph{isolated} if no side of a two-cell traverses it. Write $\mathrm{Area}(Y)$ for the number of two-cells of $Y$.

In the \emph{point convention} \cite[Definition 1.7]{niMW}, $X$ has \emph{negative immersions} if some $\kappa>0$ satisfies
\[
             -\chi(Y)\ \ge\ \kappa\,\mathrm{Area}(Y)
\]
for each compact connected collapsed immersion $Y\to X$ other than a point. In the \emph{weaker convention} \cite[\S2]{niAW} we test only such $Y$ with no isolated edges and with $\pi_1Y\ne1$. A complex with negative immersions and fundamental group $G$ is an \emph{NI model} for $G$. A group admitting such a model is called an \emph{NI group}.

For coherence in the weaker convention see \cite[Theorem 2.1]{niAW}. Consider a triangulated $2$-sphere. In a collapsed immersion without isolated edges, each used edge sees both sides. Each nonempty vertex link is consequently the entire link circle. Thus a connected source with faces covers the sphere. The weaker test is vacuous, whereas the identity violates the point convention. The two conventions give the same class of fundamental groups by Corollary~\ref{fill:point}. Boundary negative immersions, defined in \sect{fill:bounds}, impose a further condition on sources with free faces.

\begin{remark}
Louder and Wilton \cite[Definitions~3.20, 3.24--3.25]{LWUniform}
test irreducible sources. Their ordinary condition requires strict
negativity and their uniform condition adds an area bound.
Reducibility permits unfolding. For the distinction from a free face
on the given complex see \cite[Example~3.26]{LWUniform}.
\end{remark}

We use the finite hierarchies of \sect{nph:start} and count the
trivial group as cyclic. Acylindricity means that in each splitting all sufficiently long segments of the Bass--Serre tree have trivial pointwise stabilizer. The hierarchy is \emph{quasiconvex} if at each step the edge groups are quasiconvex in the group being split. A hyperbolic group is \emph{locally quasiconvex} if every finitely generated subgroup is quasiconvex.

\begin{theorem}\label{ni:main}
Let $X$ be a compact connected combinatorial $2$-complex with negative immersions in either convention. Every finitely generated subgroup of $\pi_1X$ admits an acylindrical quasiconvex hierarchy ending in cyclic groups. It is hyperbolic, locally quasiconvex and virtually compact special.
\end{theorem}

Here is the group-theoretic version. We write $b_i^{(2)}$ for the $i$th $L^2$-Betti number.

\begin{theorem}\label{ni:abs}
Let $G$ be a coherent locally indicable group satisfying
\[
       b_1^{(2)}(A)>0 \qquad
       \text{for every finitely generated noncyclic } A\le G. \tag{+}\label{ni:plus}
\]
Each finitely generated subgroup of $G$ admits an acylindrical quasiconvex hierarchy ending in cyclic groups. It is hyperbolic, locally quasiconvex and virtually compact special.
\end{theorem}

\subsection*{Why is one action enough?}
The torus in \sect{nph:start} has vanishing first $L^2$-Betti
number and still needs to be split. Here \eqref{ni:plus} forces
every finitely generated subgroup with vanishing first $L^2$-Betti
number to be cyclic. Thus the vector-space action of
Theorem~\ref{nph:ordinary} will suffice. We first verify the
hypotheses of Theorem~\ref{ni:abs} for $\pi_1X$ in Theorem~\ref{ni:main}.

\section{Cores and positivity}\label{ni:secNI}
A \emph{blob} is a compact connected collapsed complex other than a point, with no isolated edges. In a cover, a \emph{blob core} is a blob subcomplex whose inclusion induces an isomorphism on fundamental groups.

\begin{proof}[Proof of Theorem~\ref{ni:main} assuming Theorem~\ref{ni:abs}]
Let $1\ne A\le\pi_1X$ be finitely generated. Write $A=F_f*A_1*\cdots*A_m$ by Grushko, where $F_f$ is free of rank $f$ and each $A_i$ is nontrivial, freely indecomposable and distinct from $\Z$. In the cover for $A_i$ take a blob core $C_i$ by Proposition~\ref{ni:blobcore} below. Under the point convention one can also use \cite[Theorem 1.9]{niMW}.

Each core $C_i$ immerses in $X$ with positive area, and
\[
              -\chi(C_i)\ge\kappa\,\mathrm{Area}(C_i)>0.
\]
Wedge the cores together with the $f$ circles for the free part. This gives a finite connected complex $Y$ of dimension at most two with $\pi_1Y=A$ and $\chi(Y)=1-f+\sum_i(\chi(C_i)-1)<0$ unless $A\cong\Z$.

Consequently $A$ is finitely presented and $b_1(Y;\Q)\ge 1$. This proves coherence and local indicability. The first $L^2$-Betti number of $Y$ is that of $A$, since one can attach cells of dimension at least three to obtain a classifying space. As $A$ is infinite, the $L^2$ Euler formula \cite[Theorem 2.18(i)]{niLu} gives
\phantomsection\label{ni:estimates}
\[
 \kappa\,\mathrm{Area}(Y)\le -\chi(Y)
       =b_1^{(2)}(A)-b_2^{(2)}(Y)\le b_1^{(2)}(A).
\]
For the first inequality use the wedge formula above, including the case of a nontrivial free group. This proves \eqref{ni:plus}, so Theorem~\ref{ni:abs} applies. If $d(A)$ denotes the least number of generators, a maximal tree in $Y^{(1)}$ gives
\[
       d(A)-1\le-\chi(Y)+\mathrm{Area}(Y)
               \le(1+\kappa^{-1})b_1^{(2)}(A).
\]
\end{proof}

\begin{proposition}\label{ni:blobcore}
Let $X$ be a compact connected combinatorial $2$-complex. Suppose each compact connected collapsed immersion $Y\to X$ without isolated edges and with $\pi_1Y\ne1$ satisfies $\chi(Y)\le-\kappa\,\mathrm{Area}(Y)$ for some fixed $\kappa>0$. Let $Z\to X$ be the connected cover of a finitely generated freely indecomposable subgroup $A$ other than $1$ and $\Z$. Then $Z$ contains a compact connected collapsed subcomplex without isolated edges whose inclusion induces an isomorphism on fundamental groups.
\end{proposition}
\begin{proof}
Use Delzant's approximation $P\twoheadrightarrow A$ with $P$ finitely presented \cite[Theorem 2.1]{niSW}. Every intermediate quotient through which this \emph{fixed epimorphism} factors is freely indecomposable and distinct from $\Z$. Fix a finite presentation of $P$.

Take a finite connected subcomplex $D\subset Z$ carrying generators of $A$. Based at $z\in D$, choose loops $p_i$ in $D$ representing the prescribed images in $A$ of the presentation generators of $P$. The constraints are the defining relators of $P$, equations expressing generators of $\pi_1D$ in the chosen loops, and optionally one more loop of $D$ trivial in $Z$. For each generator $s$ of $\pi_1(D,z)$ take the equation $s=w_s(p)$ for a word mapping to the image of $s$ in $A$.

All the constraints are trivial in $Z$. Apply Lemma~\ref{nph:kill}
to them, obtaining a finite connected tower $W\to Z$ containing
$D$ with $\pi_1D\twoheadrightarrow\pi_1W$. This is an immersion
(compare \cite[Lemma~3.4]{niMW}). The defining relations now give
$P\to\pi_1W$, and the remaining equations make this map onto. Thus
$P\twoheadrightarrow\pi_1W\twoheadrightarrow A$ factors the prescribed
epimorphism.

Remove free sides with their faces and leaves with their edges until $W$ is collapsed. These operations preserve the fundamental group. The components of the union of closed faces contribute free factors with free complement. Exactly one component $C$ has nontrivial group, and it carries all of $\pi_1W$. In particular
\[
 \kappa\,\mathrm{Area}(C)\le-\chi(C)\le b_1(P;\Q)-1.
\]
Its image in $Z$ is a $\pi_1$-surjective blob, since distinct incident sides remain distinct under an immersion.

Now allow $D$ to be any $\pi_1$-surjective blob in $Z$. Its faces cannot be removed by collapse, as each incident edge has at least two sides already in $D$. It lies inside $C$, since it carries $A$. Thus all these $D$ have bounded area. Choose one of maximal area. Since all its edges are in faces, strict enlargement among such blobs strictly increases area. Repeating the construction for an arbitrary loop of $D$ trivial in $Z$, the image of $C$ contains $D$, hence equals $D$. The immersion $C\to D$ has a section, so it is an isomorphism by uniqueness of path lifts from the section. As $C$ injects on $\pi_1$ in $W$, the loop was already trivial in $D$.
\end{proof}

\begin{corollary}[Euler obstruction]\label{ni:eulerobs}
Let $A$ be a noncyclic subgroup of an NI group. If $A$ has a finite two-dimensional classifying space then $\chi(A)<0$.
\end{corollary}
\begin{proof}
For such a subgroup $A$ the \hyperref[ni:estimates]{wedge of cores and circles} $Y$ has $\chi(Y)<0$. The map $H_2(Y;\Q)\to H_2(A;\Q)$ is onto, by adjoining cells of dimension at least three to make a classifying space. Thus $\chi(A)\le\chi(Y)<0$.
\end{proof}

For a finite two-dimensional $K(A,1)$, strict negativity means
$1-b_1(A)+b_2(A)<0$, or equivalently $b_2(A)\le b_1(A)-2$.
The torus has nonpositive towers by \sect{nph:start}, but its
identity tower has noncyclic fundamental group and Euler characteristic
zero. It thus fails the additional hypothesis in the next corollary.

\begin{corollary}[Strict negativity for towers]\label{ni:strict}
Suppose $X$ is a connected combinatorial $2$-complex satisfying
\eqref{nph:NT}. Suppose also that $\chi(T)<0$ for every finite
connected $\pi_1$-injective tower $T\to X$ with $\pi_1T$ noncyclic.
Then every finitely generated subgroup of $\pi_1X$ admits an
acylindrical quasiconvex hierarchy ending in cyclic groups. It is
hyperbolic, locally quasiconvex and virtually compact special.
\end{corollary}
\begin{proof}
Lemma~\ref{nph:bound} with trivial rational coefficients gives
local indicability of $G=\pi_1X$. As in \sect{nph:towers},
Theorem~\ref{coherence:thm:main} gives coherence when $G\ne1$.
Fix a finitely generated noncyclic $A\le G$. Take a finite connected graph
$C\subset X_A$ carrying $A$. Since $A$ is finitely presented,
the kernel of $\pi_1C\to A$ is finitely normally generated.
Apply Lemma~\ref{nph:kill} to these normal generators to obtain
a finite tower $T\to X_A$. Since
$\pi_1C\onto\pi_1T$ kills the kernel and the composite to $A$
is the original map, $\pi_1T\to A$ is an isomorphism.
Thus the composite tower $T\to X_A\to X$ is $\pi_1$-injective
and $\chi(T)\le-1$. The $L^2$ Euler formula gives
\[
            b_1^{(2)}(A)=b_1^{(2)}(T)
                  =b_2^{(2)}(T)-\chi(T)\ge1 .
\]
This proves \eqref{ni:plus}, so Theorem~\ref{ni:abs} applies.
\end{proof}

The restriction to $\pi_1$-injective towers applies only to
strict negativity. We used \eqref{nph:NT} for all towers.
The \hyperref[ni:estimates]{area and generator estimates} use a
uniform bound in terms of area. It suffices to assume this bound
for blob towers with nontrivial fundamental group. Indeed the face
component $C$ in Proposition~\ref{ni:blobcore} is a subcomplex of
$W$, and $W\to Z\to X$ is a tower. The cores $C_i$ are themselves
subcomplexes of covers.

\section{Universal fixed points}\label{ni:secaction}
Let $G$ be as in Theorem~\ref{ni:abs} and $J\le G$ be finitely generated.
Recall the notation of \S\S\ref{nph:towers}--\ref{nph:actions}.
We use $D=D_G$, $\Hm(A)=H_1(A;D)$ and $\beta(A)=\dim_D\Hm(A)$.
Since $G$ is coherent it satisfies \eqref{nph:F}, so \hyperref[nph:ordinary]{(H)}, \hyperref[nph:ordinary]{(T)} and
\hyperref[nph:ordinary]{(J)} of Theorem~\ref{nph:ordinary} all apply. Use the action
\[
           g\cdot x=gx+\partial_Jg\quad\text{on}\quad
           V_J=D\otimes_{\Q J}I_J
\]
from \eqref{nph:aug}, where $I_J$ is the augmentation ideal.

\step{Subgroups on two generators}
For any nontrivial finitely generated $A\le G$ we have
$\beta(A)\le d(A)-1$, with equality only if $A$ is free.
Indeed, in a presentation on $d(A)$ generators the first
boundary over $D$ has rank one. A shortest nonempty freely
reduced relation, if one exists, traces a simple circuit in
the Cayley graph. Its cellular chain is nonzero over $\Q A$,
hence over $D$. Including this relation in the presentation
therefore decreases the dimension of first homology by at least
one from $d(A)-1$. In particular every two-generator subgroup
is free, since \eqref{ni:plus} rules out this decrease for a
noncyclic subgroup and $G$ is torsion-free.

\step{A point gives a line}
Suppose $1\ne H\le J$ is finitely generated and fixes $p$.
Choose $1\ne h\in H$. Then $p=p_h$, and the image of $V_H$ in
$V_J$ is $Dp$, since $\partial_Ju=(1-u)p$ for $u\in H$.
Apply Corollary~\ref{nph:minimum} to $\langle h\rangle\le J$,
prescribing the generators of $H$ in $J_p$. They lie in a
finitely generated $B\le J_p$ with $\beta(B)=0$.
Hence $B$ and $H$ are cyclic by \eqref{ni:plus}.

As every leaf of \hyperref[nph:ordinary]{(T)} is finitely generated, we obtain a hierarchy ending in cyclic groups. We have also proved
\phantomsection\label{ni:powers}
\[
     gh^a g^{-1}=h^b,\quad h\ne1,\quad ab\ne0
        \quad\Longrightarrow\quad \langle g,h\rangle\text{ is cyclic},
\]
since $p_h$ is the unique fixed point of both powers in the action of $\langle g,h\rangle$, so $g$ must fix it too.

\step{Counting cosets} For $C\le J$ set
$\rho_J(C)=\dim_D\im(\Hm(C)\to\Hm(J))$.
For $C\ne 1$ this image in $V_J$ is spanned by the differences $p_h-p_k$ with $h,k\in C-\{1\}$. Indeed $\mu(p_h)=-1$ and the image of $V_C$ is spanned by these points. In particular $\rho_J(C)>0$ for finitely generated noncyclic $C$ by the preceding argument.

Let $A,H\le J$ be finitely generated with $H$ noncyclic. Then
\[
  \rho_J(H)\,\#\{Ag:g\in J,\ gHg^{-1}\le A\}\ \le\ \beta(A).        \tag{C}\label{ni:cosets}
\]
Choose a basis $w_j$ from the differences for $H$ and distinct such cosets $Ag_i$. For $w_j=p_h-p_k$,
\[
               g_iw_j=p_{g_i h g_i^{-1}}-p_{g_i k g_i^{-1}}
\]
by uniqueness of fixed points, since the translation term cancels in the difference. All $g_iw_j$ lie in the image of $H_1(A;D_A)$ in $V_J$, by forming the same differences over $D_A$ first. They are left independent over $D_A$. A relation groups as $\sum_j(\sum_i a_{ij}g_i)w_j=0$ with $a_{ij}\in D_A$. First use independence of the $w_j$ over $D$, then coset independence over $D_A$. This proves \eqref{ni:cosets}. For cosets in $G$ take $J$ to contain the data of any finite list and use $\rho_J(H)\ge1$.

\step{An obstruction}\phantomsection\label{ni:ascending}
There can be no finitely generated nontrivial $P$ with $uPu^{-1}\le P$ and all $Pu^i$, $i\ge0$, distinct. For noncyclic $P$ use \eqref{ni:cosets} with $A=H=P$. For cyclic $P$ the \hyperref[ni:powers]{relation between powers} makes $\langle P,u\rangle$ cyclic, so $P$ has finite index in it. Thus $G$ contains no ascending HNN extension with nontrivial finitely generated base.

\step{Vanishing and Euler characteristic} Apply \hyperref[nph:ordinary]{(H)} to the action of $J$ on $V_J$. We have seen that each finitely generated subgroup of a point stabilizer is cyclic. Thus the stabilizer has zero homology in degrees at least two by directed unions. It follows that $H_i(J;D)=0$ for $i\ge2$, and likewise for arbitrary subgroups by another directed union.

In particular $\chi(J)=-\beta(J)$ for nontrivial finitely generated $J$. Indeed $J$ has a finite classifying space. Induct on the depth of the cyclic-leaf hierarchy. The edge groups are finitely generated subgroups of lower-depth vertex groups, so Lemma~\ref{nph:replace} supplies hierarchies of smaller depth for them too. Glue finite classifying spaces by edge cylinders, and apply the Euler formula over $D$.

\section{Acylindricity and local quasiconvexity}\label{ni:secgeom}
\noindent Continue under the hypotheses of Theorem~\ref{ni:abs}. Suppose $J\le G$ is the fundamental group of a finite graph of finitely generated groups whose vertex groups are hyperbolic, locally quasiconvex and virtually compact special. We use local quasiconvexity only in these vertex groups.

\step{Counting fixed edges} Put
\[
                        k=1+\sum_e\beta(J_e),
\]
one term per geometric edge in the quotient. A finitely generated noncyclic subgroup $H$ fixes fewer than $k$ edges. Indeed the fixed edges of type $e$ correspond to cosets $gJ_e$ with $g^{-1}Hg\le J_e$. Apply \eqref{ni:cosets} after inversion, with $\rho_J(H)\ge1$.

\step{Segments}\phantomsection\label{ni:segments}
For every positive length there are finitely many $J$-orbits of oriented segments with nontrivial pointwise stabilizer, and their stabilizers are finitely generated. Induct on length starting with edges. At the last vertex of a representative prefix let $P$ be the pointwise stabilizer of the prefix and $C$ an incident edge group in the vertex group $V$. Both are finitely generated, hence quasiconvex in $V$. Incident edges of this type up to $P$ correspond to $PgC$ in $V$, with new stabilizer $P\cap gCg^{-1}$. To obtain continuations, omit the reverse of the last edge if it has this type.

These intersections are quasiconvex. Only finitely many such double cosets have nontrivial intersection. Indeed a nonidentity element of the intersection has infinite order by local indicability. A geodesic joining its limit points lies uniformly close to both $P$ and $gC$ by quasiconvexity. Hence $PgC$ has a uniformly short representative. This completes the induction. In particular the pointwise stabilizer of any segment of length $k$ is cyclic.

\step{Repetition} Let $r$ be the number of orbits of oriented length-$k$ segments with nontrivial pointwise stabilizer. Suppose $1\ne h$ fixes a segment of length $k+r$. Its $r+1$ successive length-$k$ subsegments all have nontrivial stabilizer, so two are translates. Let $g$ send the earlier one to the later one respecting orientation, and let $x$ be the initial vertex of the earlier one. The first edge of $g[x,gx]$ continues $[x,gx]$ forward, even when the subsegments overlap. Thus the translates of this path concatenate to an axis for $g$. Both $ghg^{-1}$ and $h$ belong to the later cyclic stabilizer. Consequently $gh^ag^{-1}=h^b$ for some $ab\ne0$. By the \hyperref[ni:powers]{relation between powers}, $\langle g,h\rangle$ is cyclic. This is impossible since $h$ is nontrivial elliptic and $g$ translates an axis. This proves acylindricity.

\step{Combination}\phantomsection\label{ni:combination}
Edge maps are quasi-isometric embeddings by the vertex hypothesis. The combination theorems of Bestvina--Feighn \cite{niBF} and Kapovich \cite{niKap}, in the form of \cite[Theorem~3.4]{Linton}, give hyperbolicity of $J$ and quasiconvexity of the vertex groups. Indeed one may realize the splitting by a compact graph of spaces using finite presentation complexes for the vertex and edge groups. The latter are quasiconvex in the vertex groups, hence hyperbolic and finitely presented. The lifted attaching maps are quasi-isometric embeddings since the spaces upstairs are quasi-isometric to the groups acting on them.

This applies also to each connected subgraph of groups by restriction to its subtree. Build along a maximal tree and then add the remaining edges. Each attaching group is quasiconvex in the resulting group by transitivity through an incident vertex group. When the vertices have quasiconvex hierarchies, append them, splitting an infinite cyclic leaf over the trivial group. The quasiconvex hierarchy theorem \cite[Theorem 13.3]{niWise} gives virtual compact specialness. For a nonminimal splitting one may first remove a terminal edge whose edge group is the whole terminal vertex group. Such a removed vertex group is quasiconvex in its neighbour by local quasiconvexity.

The edge groups therefore also have finite height in $J$ \cite{htGMRS}.
For a converse when the splitting is given and $J$ is hyperbolic
and virtually free-by-cyclic, see Corollary~\ref{ht:hierarchy}.

\step{An alternative using fillings} For negative immersions, once $J$ is virtually compact special it is virtually RFRS by \sect{fill:start}. Thus Theorem~\ref{fill:main} gives local quasiconvexity of $J$.

\subsection*{A direct proof for negative immersions}
Using the original edge and vertex groups we prove local quasiconvexity and the \emph{Takahasi property} simultaneously. The latter says that ascending chains of subgroups of bounded finite rank stabilize. For free groups this is a theorem of Takahasi \cite{Takahasi}.

Suppose $G=\pi_1X$ as in Theorem~\ref{ni:main}. By the \hyperref[ni:estimates]{core estimates}, for every nontrivial finitely generated $B\le G$ we have
\[
                 d(B)-1\le(1+\kappa^{-1})\beta(B),
\]
where $d$ denotes generator rank. Induct on the depth of the hierarchy of a finitely generated $J\le G$ obtained in \sect{ni:secaction}, starting with cyclic groups. Assume the conclusions of Theorem~\ref{ni:main} and the Takahasi property for the vertex groups. The \hyperref[ni:combination]{combination argument} gives hyperbolicity, quasiconvexity of the vertex and edge groups, and virtual compact specialness of $J$. In particular $J$ is residually finite.

\step{A finite list} In each finitely generated $J_0\le G$ there are only finitely many $J_0$-conjugacy classes of finitely generated noncyclic freely indecomposable subgroups $P$ of bounded $\beta(P)$. Indeed their blob cores in covers of $X$ have area at most $\beta(P)/\kappa$ by the same estimates. Each edge occurs on a face, so bounded area gives finitely many labelled immersions and hence finitely many $G$-conjugacy classes. For one representative $P$, \eqref{ni:cosets} gives at most $\beta(J_0)$ cosets $J_0g$ with $gPg^{-1}\le J_0$. Apply \eqref{ni:cosets} inside the group generated by $P,J_0$ and any finite list of translators. One coset gives one $J_0$-conjugacy class.

\step{A strict minimum} Let $E$ be a nontrivial edge or vertex group. By Haglund--Wise, as recorded in \cite[after Question~11.2]{niMin}, some finite-index $H\le E$ is a retract of a finite-index $J_0\le J$. Fix $r:J_0\to H$. We claim that in a suitable finite-index $U\le J_0$ containing $H$,
\[
                H<B\le U,\quad B\text{ finitely generated}
                  \quad\Longrightarrow\quad \beta(B)>\beta(H).
\]
From each representative $P$ on the list for $\beta(P)\le\beta(H)$ on which $r$ fails to be injective, choose a nonidentity element of $P\cap\ker r$. Take a finite-index normal $N\lhd J_0$ missing the chosen elements. The equalizer
\[
                      U=\{x\in J_0:xN=r(x)N\}
\]
contains $H$ and misses every conjugate of every chosen element.

Suppose $H\le B\le U$ is finitely generated with $\beta(B)\le\beta(H)$. In a Grushko decomposition $B=F_f*P_1*\cdots*P_s$ with free rank $f$ and noncyclic factors $P_i$, the free product formula gives
\[
                       1+\beta(B)=f+\sum_i(1+\beta(P_i)).
\]
Consequently $r$ embeds every conjugate in $B$ of each $P_i$. By Kurosh each noncyclic Grushko factor $H_j$ of $H$ lies in such a conjugate $P'$. Now $r(P')$ is freely indecomposable and contains $H_j$, so it equals $H_j$ by Kurosh and malnormality of the factors. Thus $P'=H_j$. Distinct $H_j$ remain nonconjugate in $B$ by applying $r$.

Killing the noncyclic factors gives an epimorphism between the free quotients, as $r$ sends each $P_i$ into a conjugate of a factor of $H$. Thus the free rank of $B$ is at least that of $H$. The formula forces equality and no extra factors. Hence $B\cong H$. Finitely generated residually finite groups are Hopfian, so $r|_B$ is injective and $B=H$.

\step{The stabilizer} In $V_U$ let $W$ be the left $D$-span of
$\partial_U H$. Act on $V_U/W$ by $u\cdot x=ux+\partial_Uu$ modulo
$W$. The stabilizer $P$ of zero contains $H$. For $p\in P$,
Corollary~\ref{nph:minimum} supplies a finitely generated
$H\le B\le P$ containing $p$ with $\beta(B)\le\beta(H)$.
The strict minimum gives $B=H$. Thus $P=H$.

\step{Intersections}\phantomsection\label{ni:vertexint}
Let $A\le J$ be finitely generated. Restrict the action to $A_0=A\cap U$. Its zero stabilizer is $A\cap H$. Exhaust it by an ascending sequence of finitely generated subgroups from \hyperref[nph:ordinary]{(J)}, prescribing the preceding generators and the next element each time. By \hyperref[nph:ordinary]{(H)} each term has $\beta\le\beta(A_0)$, hence bounded rank. Takahasi in the vertex group containing $E$ gives stabilization. Since
\[
                       [A\cap E:A\cap H]\le[E:H],
\]
$A\cap E$ is finitely generated. Replacing $A$ by $g^{-1}Ag$ gives every $A\cap gEg^{-1}$.

\step{Counting intersections} Fix a vertex group $E$ and bound $d(A)$. We bound the ranks of the intersections and the number of double cosets giving noncyclic intersections. Partition $A\backslash J/H$ into blocks over $AxU\in A\backslash J/U$. In one block the intersections are conjugate to the stabilizers for $x^{-1}Ax\cap U$ on $U\cdot0=U/H$, one per orbit. By \hyperref[nph:ordinary]{(H)} the sum of their $\beta$'s is bounded by $\beta(x^{-1}Ax\cap U)$. This is uniformly bounded by Schreier's inequality, since $\beta\le d$ and the index in $x^{-1}Ax$ is at most $[J:U]$. There are at most $[J:U]$ blocks. Each noncyclic intersection contributes at least one. The rank estimate above gives the required bound for $H$. Passing from $H$ to $E$ costs at most $[E:H]-1$ extra generators. A noncyclic intersection for $E$ stays noncyclic on restriction to $H$ since torsion-free virtually cyclic groups are cyclic. Distinct $E$-double cosets lift to distinct $H$-double cosets.

\step{Ascending chains}\phantomsection\label{ni:chains}
Suppose $A=\bigcup_i A_i$ with $A_i$ ascending and $d(A_i)\le r$. Write $T$ for the splitting tree. At each vertex $v$ the groups $(A_i)_v$ stabilize by the rank bound and lower-depth Takahasi. Thus $A_v$ is finitely generated. Only finitely many vertices of $A\backslash T$ have noncyclic group. Indeed any finite list of distinct such orbits remains distinct for $A_i$, and one sufficiently late term witnesses noncyclicity at every listed vertex.

Delete all edges of trivial group from $A\backslash T$. The resulting graph is locally finite by the \hyperref[ni:segments]{double-coset argument for incident edges}, applied to $A_v$ inside the original vertex group. A simple path of positive length with cyclic interior groups lifts to a segment with nontrivial stabilizer. Consecutive edge groups are commensurable inside each intervening infinite cyclic group, so the finite list has nontrivial common intersection. Acylindricity bounds the length. Consequently each component is finite. Indeed an all-cyclic component has bounded diameter, and every other component lies in bounded-radius balls about its finitely many noncyclic vertices.

The Bass--Serre presentation expresses $A$ as the free product of these finitely generated component groups and a free group. Each nontrivial component group maps onto $\Z$ by local indicability. If there were infinitely many nontrivial factors or the free rank were infinite, $A$ would map onto the free group of rank $r+1$. Preimages of a basis would already lie in one term, a contradiction. Thus $A$ is finitely generated and the chain stabilizes.

\step{Quasiconvexity}\phantomsection\label{ni:chords}
Consider a finite graph of groups with hyperbolic fundamental
group $J$ and finitely generated edge groups. Assume the vertex groups
are quasiconvex in the ambient group and are locally quasiconvex. A finitely generated subgroup whose
intersections with conjugates of the vertex groups are finitely
generated is quasiconvex.

It suffices to check finite generation of the edge intersections.
Indeed, in the induced splitting on a subtree with finite quotient,
retain all edge groups, the stable letters and the vertex coefficients
in words for the subgroup generators. The resulting graph of groups
still maps onto the subgroup. Since we kept the full edge groups,
reduced normal forms stay reduced, so the finitely generated vertex
groups we retained are the full vertex stabilizers. We can take the
subtree through any given vertex.

Work in the one-skeleton of the universal cover of a finite graph of spaces, with vertical edges of length one, and write $\pi$ for projection to $T$. Fix a vertex $x$. For a finitely generated $A\le J$ take an $A$-cocompact subtree through $\pi x$ by joining it to its generator translates and taking all translates. Choose one vertical edge over each tree edge orbit and take all $A$-translates. In each vertex space the chosen endpoints and points of $Ax$ form finitely many $A_v$-orbits. As $A_v$ is finitely generated, it is quasiconvex by the vertex hypothesis and transitivity. Hence ambient geodesic chords joining these points in one vertex space stay uniformly near $Ax$, using the finitely many vertex orbits.

For a vertex $z$ on a geodesic between $a,b\in Ax$, project $\pi z$ to $[\pi a,\pi b]$. Walk from that projection towards each end for an integer $\ell>R+2\delta+2$ edges, where $\delta$ is a thin-triangle constant and $R$ a uniform quasiconvexity constant for vertex spaces. Keep an endpoint if reached. Otherwise replace it by the outer endpoint of a chosen vertical edge over the last edge crossed. The tree projection is $1$-Lipschitz, so the outer half-tree preimage
is at distance at least $\ell$ from $z$. A geodesic to a replacement stays within $R$ of the outer half-tree preimage, since each excursion rejoins its boundary vertex space. Thus it misses the $2\delta$-ball about $z$. Thin quadrilaterals put $z$ near the chord between replacements. This chord stays uniformly near $Ax$ by thin polygons, using at most $2\ell$ chosen edges and $2\ell+1$ vertex chords. Thus $A$ is quasiconvex. For negative immersions we proved \hyperref[ni:vertexint]{finite generation of the vertex intersections} directly. This closes the induction in that case.

\subsection*{The abstract case}
\begin{proof}[Proof of Theorem~\ref{ni:abs}]
We now use only coherence, local indicability and \eqref{ni:plus}.
Section~\ref{ni:secaction} gives the hierarchy. Induct on depth for all finitely generated subgroups of $G$ equipped with cyclic-leaf hierarchies, starting with cyclic groups. Suppose $J$ is at the root and the assertion holds at smaller depth. The \hyperref[ni:segments]{segment argument} gives acylindricity of the top splitting. By \hyperref[ni:combination]{combination}, $J$ is hyperbolic and virtually compact special and its hierarchy is quasiconvex.

For every finitely generated $U\le J$, apply Lemma~\ref{nph:replace} to the restricted action. Each new vertex group at the first step has a hierarchy of smaller depth and so satisfies the vertex hypothesis of the combination argument above. Apply the coset and segment arguments anew to this splitting and combine. Thus $J$ is \emph{locally hyperbolic}, meaning that every finitely generated $U\le J$ is hyperbolic.

Alternatively, for this last step apply Linton \cite[Lemma A.6]{niFS} directly to the original splitting. It is acylindrical. Vertex groups are locally hyperbolic, and edge groups are quasiconvex in $J$ and locally quasiconvex by the vertex hypothesis. Coherence makes every finitely generated subgroup of type $FP_2(\Q)$.

By Linton \cite[Theorem A.2]{niFS}, a virtually compact special locally hyperbolic group is locally quasiconvex if it contains no free-by-cyclic or closed-surface-by-cyclic subgroup with nontrivial finitely generated kernel of the indicated type. The \hyperref[ni:ascending]{obstruction to ascending HNN extensions} excludes all such subgroups. This completes the induction.
\end{proof}

\subsection*{Consequences} Let $J$ be a nontrivial finitely generated group as in Theorem~\ref{ni:abs}, or a nontrivial finitely generated subgroup of one.
\begin{enumerate}
\item $J$ is virtually free-by-$\Z$ by the last assertion of \cite[Theorem A.2]{niFS}. Unless $J$ is cyclic, the free kernel has infinite rank by \S\ref{ni:secaction}. Indeed a torsion-free virtually cyclic group is cyclic.
\item Finitely generated subgroups have finitely generated intersections by quasiconvexity. Only finitely many double cosets give nontrivial intersections by the \hyperref[ni:segments]{limit-point argument}.
\item For negative immersions we proved the \hyperref[ni:chains]{Takahasi property} directly. In the abstract case ascending chains of subgroups with a uniform finite bound on the number of generators stabilize by \cite[Theorem B]{niB}, with empty peripheral structure. Each member is locally quasiconvex by transitivity through its quasiconvex embedding and the ambient hypothesis.
\end{enumerate}

\section{Edge intersections for partial graph immersions}\label{ni:awcuts}
How many times must we pull back a finite set of cuts? The directed height of the immersion gives a bound.

Let $Y$ be a subgraph of a finite connected graph $F$, and let $\psi:Y\to F$ be a cellular immersion. Attach $Y\times[0,1]$ to $F$ by inclusion at the bottom and by $\psi$ at the top. Denote the result by $X_\psi$. Suppose $\psi$ has \emph{finite directed height}. Thus for some $j\ge0$ the set
\[
        \{y\in Y:\psi(y),\ldots,\psi^j(y)\in Y\}
\]
is a forest. All indicated iterates must be defined. For $j=0$ the set is $Y$. Lemma~\ref{fill:bni} gives negative immersions in both conventions and boundary negative immersions for $X_\psi$.

\begin{proposition}\label{ni:awedge}
In the cover of $X_\psi$ corresponding to a finitely generated subgroup $A\le\pi_1X_\psi$, each component over $F$ and each component over $Y$ has finite rank.
\end{proposition}

This proves Property~(11) of Abdenbi--Wise \cite[\S6]{niAW} for
the given splitting. Compare \cite[discussion before Theorem~4.15]{niAW}.
For an HNN extension with a free factor at one end,
see Corollary~\ref{geom:oneside}.
Linton \cite[Corollary~1.2]{niLT} proved the local quasiconvexity
assertion of Abdenbi--Wise \cite[Conjecture~6.1]{niAW} by
characterizing hyperbolic locally quasiconvex mapping tori of free groups.

\begin{proof}
Choose any vertex $v$ of the Bass--Serre tree. For a finite generating set $S$ of $A$, take all $A$-translates of $v$ and the paths $[v,sv]$, $s\in S$. They form a subtree with finite quotient. Restrict the universal cover to it and divide by $A$, obtaining $Z$. The restriction is simply connected by van Kampen over finite subtrees, so $\pi_1Z=A$. We have finitely many full vertex graphs covering $F$, possibly of infinite rank, and finitely many cylinders. Their bottoms are distinct components over $Y$ in those graphs. The tops are attached by lifts of $\psi$.

\step{Cutting cycles} Take spanning trees of the selected bottoms and extend their union to a spanning tree in each vertex graph. Call a non-tree edge outside the bottoms an outside edge. We claim there are at most $d(A)$ such edges in all, where $d$ denotes generator rank.

Form the rational vector space on the horizontal edges, with reversal giving the negative. For each oriented bottom edge $a$ let $f_\#a$ denote the signed sum of edges of its top path. Take the quotient $W$ by the vectors $a-2f_\#a$, one per unoriented bottom edge. The fundamental cycles of the outside edges are independent in $W$. Indeed a dependence would give an integral relation among these cycles and the displayed vectors, with some coefficient odd. Reduce modulo $2$. Reading the outside edges kills the cycle coefficients, then the distinct bottoms kill the remaining coefficients.

To see the bound, read paths in order, multiplying labels by
\[
           (u,s)(w,t)=(u+sw,st),\qquad u,w\in W,\quad s,t\in\Q^\times .
\]
Give a horizontal edge $a$ label $([a],1)$ and an upward edge label $(0,2)$. Use inverse labels on reversals. Bottom then up agrees with up then top, so based loops give a homomorphism from $A$. All translation parts lie in the span of those of the generators. Basing a horizontal circuit only multiplies its vector by a nonzero scalar. This proves the claim.

\step{Separating bottoms} Cut the outside edges. Contracting the selected bottoms now gives a tree in each vertex graph. Cut finitely many further tree edges separating its marked vertices, the contracted bottoms. Every nonempty cyclically reduced circuit missing the cuts lies in one selected bottom. Indeed the remaining edges outside the bottoms lie in trees attached at most once to a bottom.

\step{Pulling back} Enlarge the cuts $j$ times, each time adding all bottom edges whose top paths traverse an earlier cut. The sets stay finite. For each occurrence of a base edge in the image of an edge of $Y$, a specified lift of that occurrence determines a lift of the top path and then, by lifting a vertical interval backwards, its bottom edge.

A nonempty cyclically reduced circuit missing the final cuts passes up $j$ cylinders and still lies in a bottom. There is no cancellation, since every top map is an immersion. Projecting the original circuit to $F$ now gives a reduced circuit in the displayed forest. This is impossible. Hence the final cuts leave a forest. Restoring finitely many edges gives finite rank. The original vertex $v$ was arbitrary. Each component over $Y$ is a connected subgraph of a vertex graph, so its group is a free factor. These groups are the actual edge intersections, up to choice of basepoint.
\end{proof}

\step{The height cover} We can also bound the number of outside edges by passing to a cover of $Z$. Collapse the horizontal graphs to the basepoint of a circle and run once around it on every upward vertical. Pull back $\mathbb R\to S^1$, keeping every component. Each outside fundamental cycle has a copy at each integer level.

All these copies are independent in ordinary rational homology. Suppose a finite linear combination bounds a finite sum of rectangles. Read the lowest level containing a cycle or the bottom of a rectangle with nonzero coefficient. No top occurs there. Each outside edge reads off its own cycle coefficient. Once these vanish, the distinct bottoms read off the rectangle coefficients. This contradicts the choice of level. Taking no cycles proves injectivity of the second boundary as well.

Write $z$ for translation by one level. Localizing the cellular chains from $\Q[z^{\pm1}]$ to $\Q(z)$ gives transport $1$ horizontally and $z$ upwards. The horizontal part of the rectangle boundary is $a-zf_\#a$. Clearing denominators recovers the finite calculation, so the outside cycles are independent over $\Q(z)$. Compare the Alexander module calculation in \cite[proof of Proposition~3.2]{fillFV}.

First homology with these coefficients is computed by any presentation of $A$, since adding cells of dimension at least three to obtain a classifying space preserves first homology. For a presentation on $d(A)$ generators, $\dim C_1=d(A)$ and $\partial_1$ has rank one when the height is nonzero. Thus there are at most $d(A)$ outside edges, and at most $d(A)-1$ when the height is nonzero. Theorem~\ref{fill:surface} gives an NI group for which no height makes the twisted second boundary injective.

With upward transport $2$ over $\Q$, clearing denominators and reducing the horizontal equation modulo two recovers the independence argument in Proposition~\ref{ni:awedge}.

\step{Why a twist is needed} With weight one this argument can fail. In a rose with loops $a,b$ let $Y$ be the $a$-circle and set $\psi(a)=ab$. The immersion has directed height one. In the ordinary homology of the mapping torus the outside loop $b$ vanishes, since the rectangle gives $[a]=[a]+[b]$. With the factor two the relation becomes $-a-2b$, leaving $b$ independent in $W$.

The affine proof also saves one generator when height is nonzero. Some generator acts with scalar $s\ne1$. Taking its fixed point as origin kills its translation part and preserves every pure translation.

\addtocontents{toc}{\protect\newpage\protect\thispagestyle{plain}\protect\centerline{\protect\large\protect\bfseries Contents (continued)}\protect\medskip}

\chapter{Negative immersions and homological fillings}\label{ch:fill}

\section{Where the hierarchy enters}\label{fill:start}

Let $X$ be a compact connected combinatorial $2$-complex with negative immersions. In either convention of \sect{ni:statement} we have
\begin{equation}\label{fill:ni}
 -\chi(B)\ge\kappa\,\area(B)
 \quad\text{for every immersed blob } B\to X \text{ with } \pi_1 B\ne1 .
\end{equation}
Here $\kappa>0$ is fixed, and blobs are as in \sect{ni:secNI}. How can we use this estimate when some edges of a filling have just one incident side? We change the complex, count faces there, and transfer the filling back.

A group is \emph{residually finite rationally solvable} (RFRS) if it has a descending chain of finite-index normal subgroups beginning with the group, with trivial intersection, in which the next subgroup contains the kernel of the current subgroup's map to its rational abelianization.

\begin{theorem}\label{fill:main}
Let $J\le\pi_1X$ be finitely generated and virtually RFRS. Then $J$ is hyperbolic and locally quasiconvex. In fact the linear filling estimate in Lemma~\ref{fill:test} holds in every finite presentation complex of $J$.
\end{theorem}

\step{Application to the hierarchy} Start at the cyclic leaves of the hierarchy in \sect{ni:secaction}. At a node $J$ use the conclusions for the vertex groups to obtain acylindricity and apply \hyperref[ni:combination]{combination} as in \sect{ni:secgeom}. At this point $J$ has a quasiconvex hierarchy and is virtually compact special. By the special embedding theorem \cite{fillHW} and Agol \cite[Corollary~2.3]{fillAg}, $J$ is virtually RFRS. Theorem~\ref{fill:main} now gives local quasiconvexity at this node.

\section{Blobs in the universal cover}\label{fill:up}

\noindent Suppose $D$ is a finite connected subcomplex in a connected cover $Y$
and $\pi_1D\to\pi_1Y=L$ is onto, with $L$ finitely presented. The
kernel is normally generated by finitely many elements, using a
presentation of $L$ on the images of generators of $\pi_1D$.
Apply Lemma~\ref{nph:kill} to those elements. The resulting finite
tower $W\to Y$ contains $D$ and induces an isomorphism on fundamental
groups. Indeed $\pi_1D\to\pi_1W$ is onto and factors through $L$,
and $L\to\pi_1W\to L$ is the identity.

\begin{lemma}\label{fill:dim}
Every blob in $\widetilde X$ embeds under projection to $X$. Maximal blobs are finite, mutually disjoint and simply connected. In particular $\operatorname{cd}_{\Z}(\pi_1X)\le2$.
\end{lemma}
\begin{proof}
Suppose a blob contained vertices $v,gv$ with $g\ne1$. Then its image $D$ in the cover for $\langle g\rangle$ would be a blob carrying that cyclic group, by projecting a path from $v$ to $gv$. Projection preserves the two distinct incident sides at each edge. Apply the tower construction above with $L=\langle g\rangle$, then collapse free faces. Every edge of $D$ already has two incident sides in $D$, so $D$ survives. The component of the closed face union containing $D$ carries all of $L$ and injects on $\pi_1$, since adding the remaining graph gives a free product with the component groups as factors. This component has $\chi\ge0$ since its rational first Betti number is at most one. This contradicts \eqref{fill:ni}. Vertex injectivity gives embedding by uniqueness of lifts of cells.

Thus blob sizes upstairs are bounded by the size of $X$. Intersecting blobs have blob union, so maximal blobs exist and are disjoint. Apply the construction to a maximal blob $D$ upstairs with $L=1$. After collapse the component containing $D$ is simply connected. Its image upstairs is a blob containing $D$, hence equals $D$. This gives a retraction to $D$, proving simple connectivity.

Contract the maximal blobs upstairs to separate vertices. The result is simply connected. Each blob has trivial stabilizer by the embedding assertion, so the deck action remains free. Every finite cellular $2$-cycle upstairs is supported on blobs, since an edge with just one side in the support would have nonzero boundary coefficient. The homology sequence of $\widetilde X$ relative to the union of the maximal blobs, whose $H_1$ vanishes, now gives $H_2=0$ after contraction. The resulting complex is contractible by Hurewicz and Whitehead. This proves the dimension assertion and torsion-freeness.
\end{proof}

\step{Euler obstruction} By Corollary~\ref{ni:eulerobs}, $\pi_1X$ contains no subgroup $F_r\rtimes\Z$ for $F_r$ free of rank $1\le r<\infty$. Indeed a graph mapping torus for an automorphism of $F_r$ is a finite two-dimensional classifying space of Euler characteristic zero.

\section{A filling criterion using cyclic subgroups}\label{fill:criterion}

Let $M$ be a finite connected polygonal complex with torsion-free group $J$. For a finitely generated $A\le J$ put $Y=A\backslash\widetilde M$. Fix a finite connected graph $P\subseteq Y^{(1)}$ carrying $\pi_1Y$. For any closed edge path $c$ in $Y$ take the based cover $Y_c\to Y$ for the subgroup generated by $[c]$ at its initial vertex. Write $\widehat c$ for its based lift and $P_c$ for the full preimage of $P$. The graph $P_c$ is connected and carries $\pi_1Y_c$, by surjectivity for $P$.

Take a finite cellular $2$-chain $B$ in $Y_c$ with
\begin{equation}\label{fill:chain}
    \partial B=\widehat c\pmod{C_1(P_c;\Q)}.
\end{equation}
Such chains exist by the preceding observation. Let $m_P(c)$ be the least number of distinct faces of $Y$ under the support of $B$. Count a face once even if many lifts occur or their coefficients cancel on projection. This section works over any field. We use $\Q$ to divide by an index in \sect{fill:change}.

\begin{lemma}\label{fill:test}
Suppose for each finitely generated $A$, including $1$, some such $P$ satisfies
\begin{equation}\label{fill:subquad}
    \sup_{|c|\le n}m_P(c)=o(n^2).
\end{equation}
Then $J$ is hyperbolic and locally quasiconvex. Conversely these conclusions give the linear bound $m_P(c)\le C_P(|c|+1)$ for every such $P$.
\end{lemma}

\noindent For the linear homological criterion of Gersten see Groves--Manning \cite[\S2.7]{fillGM}. Compare Bowditch \cite{fillBow} on subquadratic filling. Here we count support and also need to locate the short essential loops.

\begin{proof}[Sufficiency]
\emph{Fill.} Project \eqref{fill:chain} to $Y$ and cap a circuit basis of $P$ by discs. Each loop of length $\le n$ now bounds a chain with $o(n^2)$ faces. Perimeters are uniformly bounded, say by $L$, and the graph is unchanged.

Divide a loop into four arcs and let $a,b$ be the distances between opposite arcs. The distances to the first two arcs, truncated at $a,b$, map the graph into $[0,a]\times[0,b]$. If $ab>0$, the arcs go to successive sides with the prescribed endpoints. Extend each filling face inside its boundary box, of area at most $L^2$. These boxes cover the rectangle by winding number about any interior point. Thus $ab=o(n^2)$. This proves hyperbolicity of $Y^{(1)}$ by the quadrilateral argument of Dru\c{t}u \cite{fillDru}. Indeed a simple loop in an asymptotic cone, allowing varying basepoints, has positive distances between opposite quarters. Sampling finely and joining consecutive samples by geodesics at scale $s$ gives polygons of length $O(s)$ with both distances bounded below by a positive multiple of $s$, a contradiction. All cones are real trees.

\emph{Locate.} When $c$ is essential, $\widehat c$ generates $\pi_1Y_c\cong\Z$. In the union of $\widehat c$ and the closed faces of a minimizing $B$, its component must meet $P_c$. Otherwise the restriction of $B$ to that component fills a generator absolutely. After projection there is a connected graph containing $c$ and meeting $P$ with at most $|c|+Lm_P(c)$ edges. Thus essential loops of bounded length lie in a bounded region.

\emph{Lift.} Take $A=1$ first, so that hyperbolicity of $Y^{(1)}$ gives hyperbolicity of $J$. For general $A$, take $k-2>8\delta$ for a hyperbolicity constant of $Y^{(1)}$, with $k$ integral. A fixed ball about the image of a vertex $x\in\widetilde M$ contains all essential loops of length at most $2k$. Project a geodesic $[x,hx]$, $h\in A$. On an excursion beyond a ball one unit larger any shortcut on a vertex subpath of length $\le k$ would give a nullhomotopic loop and lift to a shortcut upstairs. Thus excursions are $(k-2)$-local geodesics. Their endpoints have bounded distance, so local-to-global bounds their length \cite[III.H.1.13]{BH}. Distance downstairs to the basepoint equals distance upstairs to $Ax$. Hence $Ax$ is quasiconvex.
\end{proof}

\begin{proof}[Necessity in Lemma~\ref{fill:test}]
Fix $x$ over a vertex of $P$. The orbit $Ax$ is $D$-quasiconvex in the $\delta$-hyperbolic graph $\widetilde M^{(1)}$. Lift $c$ to a path $\widetilde c$ from $y$ to $hy$, $h\in A$, of length $n$. For $h=1$ use a linear filling upstairs. Otherwise let $\alpha=[p,y]$ with $p$ nearest to $y$ in $Ax$. Choose $N$ larger than every vertex-ball size of radius $4\delta+2$.

If $|\alpha|>Nn+D+4\delta+2$, choose a vertex on $\alpha$ farther than $D+2\delta$ from $p$ and $Nn+2\delta$ from $y$. In each quadrilateral $p,y,h^iy,h^ip$, $1\le i\le N$, this vertex lies within $2\delta$ of $h^i\alpha$. Distance to $Ax$ on each segment equals distance from its orbit end, so all its $h^i$-translates are within $4\delta+2$ of it. Their distinctness contradicts the choice of $N$.

Thus $d(p,hp)\le2|\alpha|+n=O(n+1)$. Join $p,hp$ in the connected full preimage of $P$ by a path of length $O(n+1)$, sampling a geodesic at unit steps and choosing nearby orbit points. Consecutive pairs have only finitely many types up to $A$. Close $\alpha\,\widetilde c\,(h\alpha)^{-1}$ by this path and fill linearly upstairs. In $\langle h\rangle\backslash\widetilde M$ the two stems cancel, giving \eqref{fill:chain}.
\end{proof}

\step{One subgroup}\phantomsection\label{fill:single}
For a hyperbolic $J$, the proof works for a single finitely
generated $A\le J$. The bound \eqref{fill:subquad} for $A$ gives
quasiconvexity of $A$, and quasiconvexity gives the linear bound
for $A$. We apply this to \eqref{ht:cost} in \sect{ht:loops}.

\step{A smaller test} For sufficiency one can test just geodesic triangles, allowing degenerate triangles, and single loop edges. Triangulate the sampled polygon by geodesic diagonals. This gives a fixed number of triangles of perimeter $O(s)$, so the projected fillings still cost $o(s^2)$ in total. For a short essential loop, join its basepoint to its successive vertices by geodesics. Some resulting triangle or loop edge is essential, since the boundary word is a product of the corresponding based loops. It lies within bounded distance of the original basepoint.

\section{Transferring a filling}\label{fill:change}

\begin{lemma}\label{fill:transfer}
Suppose the linear bound in Lemma~\ref{fill:test} holds for some carrying graph for each finitely generated subgroup. This property passes to finitely presented retracts and to finitely presented finite-index overgroups.
\end{lemma}
\begin{proof}
For a retract take finite complexes $M,N$ for the retract and ambient group. Realize inclusion and retraction by cellular maps $i:M\to N$, $r:N\to M$, using edge paths and finite diagrams. Choose equivariant lifts to universal covers. The composite $ri$ is equivariantly homotopic to the identity on the lifted graph, allowing the homotopy to run through faces. Choose paths for vertex representatives and fill the resulting loops for edge representatives upstairs. This costs a bounded number of faces per edge.

For $A\le\pi_1M$ apply the estimate for $iA$ to $i(c)$, with carrying graph $Q$. The maps descend both to the subgroup covers and to the covers in \eqref{fill:chain}, by equivariance for $h$ and $i(h)$, where $h$ is the endpoint translation of the lifted $c$. Push the filling back by $r$ and add the homotopy strip. Its ends cancel in the cover for $\langle h\rangle$. Use a fixed finite carrying graph containing $r(Q)$. All lifts over a single projected face map over a bounded number of projected faces, so the cost remains linear. This includes change of presentation.

For $J_0\le J$ of finite index take $M$ for $J$ and use its finite cover for $J_0$. The preceding argument allows this choice of model. Given $A\le J$, put $A_0=A\cap J_0$. Lift $c$ upstairs from $y$ to $hy$, $h\in A$. Among the cosets $h^iA_0$, $0\le i\le[A:A_0]$, two coincide. Thus $h^d\in A_0$ for some $1\le d\le[J:J_0]$, and $c^d$ lifts closed to the $A_0$-cover. Project its filling from the cover for $\langle h^d\rangle$ to the cover for $\langle h\rangle$. Its boundary there is $d\widehat c$ modulo the preimage of the projected carrying graph. Enlarge that graph to carry $A$ and divide the chain by $d$. Projection cannot increase the projected support.
\end{proof}

\section{Boundary negative immersions}\label{fill:bounds}

For each finite connected immersion $W\to M$ with faces, let $u(W)$ count edges occurring once in face boundaries. The complex $M$ has \emph{boundary negative immersions} if for some fixed $\epsilon,C>0$ all such immersions satisfy
\begin{equation}\label{fill:boundary}
    \chi(W)+\epsilon\,\area(W)\le C u(W).
\end{equation}
We use the inequality of Meanwell--Wise \cite[Definitions 1.3 and 7.1]{niMW}, with trees exempted. A connected graph with a circuit satisfies the inequality, whereas an interval violates it. On collapsed sources the right side vanishes. Thus the boundary inequality implies negative immersions in the point convention. The converse on the given complex is the question in \cite[Remark~7.2]{niMW}.
\begin{lemma}\label{fill:marked}
If $M$ satisfies \eqref{fill:boundary}, the linear estimate in Lemma~\ref{fill:test} holds for $M$.
\end{lemma}
\begin{proof}
Join the basepoint of $P$ to the start of $c$ by a path $v$ in $Y$ and choose a loop $w$ in $P$ representing $vcv^{-1}$. Wedge a disc diagram for $vcv^{-1}w^{-1}$ to $P$ at the basepoint alone. As in the proof of Lemma~\ref{nph:kill}, take the image in $Y$, lifting to the cover for the image subgroup and taking the new image until the map onto the image is surjective on $\pi_1$. Cell counts strictly increase at each lift and are bounded by those of the wedge. The resulting tower contains $P$, which carries its fundamental group. The two copies of $w$ agree by uniqueness of lifts and then the copies of $v$ agree, so $c$ lifts closed. Mark the edges of $P$ and this lift. Collapse along unmarked free edges until none remain.

The resulting immersion $W\to Y$ still has $\pi_1P\twoheadrightarrow\pi_1W$, so $\chi(W)\ge1-\operatorname{rank}\pi_1P$. Also $u(W)\le|E(P)|+|c|$. If faces remain, \eqref{fill:boundary} gives the desired linear bound on their number. Compose the map of the disc with the collapse to $W$ and the immersion into $Y$. Lift to $Y_c$ so that $c$ lifts to $\widehat c$. The stems cancel since $\widehat c$ closes. Its cellular chain gives \eqref{fill:chain}, using at most $\area(W)$ projected faces.
\end{proof}

Return to a \emph{partial immersion} as in \sect{ni:awcuts}, now written $f:D\to R$ with $D$ a subgraph of the finite graph $R$. Each edge maps to a nonempty edge path. Attach $D\times[0,1]$ by inclusion at the bottom and by $f$ at the top, with one polygon per domain edge. Finite directed height means that for some $m\ge1$ the subgraph of $D$ surviving the first $m$ iterates is a forest, subdividing as needed.

\begin{lemma}\label{fill:bni}
For this polygonal mapping torus, finite directed height, ordinary negative immersions in either convention, and \eqref{fill:boundary} are equivalent.
\end{lemma}
\begin{proof}
Suppose first that directed height is infinite. Take the union of all cyclically reduced circuits whose first $j$ iterates stay in $D$. These nonempty subgraphs decrease and stabilize at $C$. Since $f$ preserves reduced circuits, $f(C)\subseteq C$. The successive images of $C$ stabilize in turn at a nonempty graph $L$ without leaves, with $f(L)=L$. Its mapping torus is a subcomplex without free faces. Every horizontal edge occurs at the bottom and at the top, and every vertical edge sees at least two sides. Each component has Euler characteristic zero by counting cells, and contains a loop of positive height since iterating $f$ on a vertex eventually gives a periodic vertex in that component. This violates even the weaker convention.

Conversely, take $m$ as in the definition of finite directed height. Replace $W$ by its possibly disconnected union of closed faces. This can only increase $\chi$ and leaves the other counts unchanged. In its horizontal graph let $S$ consist of the bottoms, $Q$ the edges outside $S$, and $U$ the vertices outside $S$. Let $b$ count ends of $Q$ at $S$, and put $u=u(W)$. By local injectivity each horizontal edge supports at most one bottom, and there is exactly one outgoing vertical per vertex of $S$. Hence verticals correspond to vertices of $S$ and faces to its edges. At a vertex of $U$ the horizontal degree is positive since tops are nonempty, and at least two unless an incoming vertical is free. Indeed an interior turn of a top is reduced, and two sides at an incoming vertical give distinct germs by immersivity of $f$. Thus
\[
 \chi(W)=|U|-|Q|,\qquad 2|Q|\ge b+2|U|-u,\qquad b\le u-2\chi(W).
\]

Join incident cells of $W$ in a graph, measuring distance to a counted end at its vertex. Every bottom is within bounded incidence distance of a free edge or a counted end. Otherwise start with a distant bottom $e_0$. Choose $m$ successive predecessors $e_i$ whose tops contain $e_{i-1}$. Each exists since a bottom occurrence is unique and the edge is not free. Extend $e_m$ in $S$ to a reduced path of length $|E(D)|+1$. A degree-one vertex of $S$ would give a free outgoing vertical.

The top paths concatenate by uniqueness of outgoing verticals. Their concatenation is reduced and contains $e_{m-1}$, hence stays in $S$ since the first exit would give a counted end. Repeat $m$ times. The initial path projects to a reduced path in the specified forest, impossible by its length. Only a bounded neighbourhood was used, since a bottom and each edge of its top share a face. In the incidence graph, radius $4m+2|E(D)|+6$ suffices. Its degrees are uniformly bounded by immersion into the fixed finite complex. Thus for some $C_0>0$ we have $\area(W)\le C_0(b+u)\le 2C_0(u-\chi(W))$.
\end{proof}

\section{A retract of an HNN extension}\label{fill:hnn}

Let $J$ be as in Theorem~\ref{fill:main}. It is coherent by \sect{ni:secNI} (see also \cite[Theorem~2.1]{niAW}). Restricting the resolution from Lemma~\ref{fill:dim} gives $\operatorname{cd}_{\Q} J\le 2$. We may take $J\ne1$, so it is infinite. Since $J$ is finitely generated and virtually RFRS, Fisher--S\'anchez-Peralta \cite[Corollary~1.6, (1) $\Rightarrow$ (7)]{niFS} gives a finite-index subgroup
\[
                 K=F\rtimes\langle t\rangle,\qquad t^{-1}xt=\phi(x)
                   \quad(x\in F),
\]
where $\langle t\rangle\cong\Z$ and $F$ is free, possibly of infinite rank. To make both edge maps free-factor inclusions, we first embed $K$ in a larger group.

\begin{lemma}\label{fill:section}
Let $K=F\rtimes\langle t\rangle$ be finitely generated, where $F$
is free of arbitrary rank and $\langle t\rangle\cong\Z$. Suppose $K$
contains no $F_r\rtimes\Z$ with $1\le r<\infty$.
Then $K$ is a retract of an HNN extension of a finite-rank free group in which both associated subgroups are free factors and sufficiently long directed segments in the Bass--Serre tree have trivial pointwise stabilizer.
\end{lemma}
\begin{proof}
By Feighn--Handel \cite[Theorems~1.1--1.2]{hnFH}, $K$ is finitely
presented. Choose a finite presentation of $K$ on $t$ and a finite subset $S\subset F$, by removing the heights of the other generators. Here height is exponent sum in $t$. Let $l\ge1$ bound the relator lengths. Choose a finite-rank free factor $V$ of $F$ containing all $\phi^j(S)$ for $|j|\le l$, using the basis letters involved. Put
\[
 E=V\cap\phi^{-1}(V),\qquad
 U=\langle V,t\mid t^{-1}at=\phi(a),\ a\in E\rangle.
\]
Both $E$ and $\phi(E)$ are free factors of $V$ by Kurosh. The natural map $\rho:U\to K$ has a section given by the chosen generators. Indeed moving $t$'s to the right in a defining relator replaces a letter $s$ at prefix height $j$ by $\phi^{-j}(s)$. Consecutive values lie in $V$, so each step uses a defining relation of $U$. The remaining word is trivial already in $V$.

The group $U$ is torsion-free since every finite subgroup fixes a tree vertex. Direct the edge $gE$ from $gV$ to $gtV$. The stabilizer of a segment is a free factor at both ends. To see this, induct from the far end, intersecting at the next vertex with the incoming edge group. Kurosh gives a free factor of that edge group. Transport back over the edge and use transitivity. The same argument works backwards. In particular inclusion of stabilizers for nested segments sharing an endpoint is free-factor inclusion.

\phantomsection\label{fill:blocks}
For each length there are finitely many orbits of directed segments with nontrivial stabilizer. Indeed at the end of a prefix with stabilizer $P\le V$ the possibilities are indexed by $PvE$ with $P\cap vEv^{-1}\ne1$. The fibre product of the Schreier covers for $P,E$ over a rose for $V$ has one component per double coset. Each component with nontrivial fundamental group has a reduced circuit in the product of the two finite cores.

Suppose arbitrarily long directed segments have nontrivial stabilizer. The maximum rank of a stabilizer at length $n$ decreases weakly, hence stabilizes at $r>0$, say from length $k$. Choose a long segment with rank $r$. Every length-$k$ block has rank $r$ and the very same stabilizer, by trimming one end at a time. For a sufficiently long segment two disjoint blocks are translates by finiteness of the orbits. Their translator of positive height normalizes this rank-$r$ subgroup. Since $\rho$ is injective on conjugates of $V$ and preserves height, the images generate a subgroup $F_r\rtimes\Z$ in $K$, contrary to the hypothesis.
\end{proof}

\section{Realizing a partial immersion}\label{fill:realize}

\noindent We realize the splitting of Lemma~\ref{fill:section} by a partial graph immersion.
The argument works for any HNN extension of a finite-rank free
group $V$ with $E$ a free factor and a bound on the lengths of
directed segments with nontrivial stabilizer. Write $V=E*D_0$ and $B=\phi(E)$. Choose $m\ge1$ so that every directed segment of length $m$ has trivial stabilizer. If $E=1$ use the rose for $V$ and its vertex as domain. Suppose $E\ne1$.

\step{Refine a tree} Let $T_0$ be the $V$-tree with one vertex group $E$ and a loop of trivial edge group per basis element of $D_0$. The group $B$ cannot fix a vertex. Indeed $B\le vEv^{-1}$ implies $(vt)^{-1}B(vt)\le B$, yielding arbitrarily long fixed directed segments in the HNN tree by repeating the step $vt$.

In $T_i$ let $S_i$ be the minimal $B$-subtree, also viewed as an $E$-tree via $\phi$. It has finite quotient since $B$ is finitely generated. Form $T_{i+1}$ from $T_0$ by replacing the vertex $vE$ by a translate of $S_i$ and attaching the old edges equivariantly. Their stabilizers are trivial, so choose endpoints freely on representatives. Contracting the inserted trees recovers $T_0$ and shows that $T_{i+1}$ is a tree. Its quotient is finite.

There are compatible collapses $T_{i+1}\to T_i$. The first contracts the inserted trees. Each collapse $T_i\to T_{i-1}$ restricts to a collapse $S_i\to S_{i-1}$. Its image is minimal because the preimage of an invariant subtree is an invariant subtree. At the next step lift the previous attaching points through this restriction. All $B$-actions remain nonelliptic by projection to $T_0$.

\step{Stop the refinement} If $1\ne b\in B$ fixes a vertex of $T_i$, projection gives $b=vav^{-1}$ for $a\in E$. This fixes the HNN edge from $V$ to $vtV$. When $i>0$, $\phi(a)=(vt)^{-1}b(vt)$ fixes a vertex of $S_{i-1}$ by the inserted action. Repetition gives $i+1$ directed edges fixed by $b$. Thus $B$ acts freely on $S_i$ for $i\ge m-1$, and $V$ acts freely on $T_{i+1}$.

Once the actions on successive $S_i$ are free, vertex fibres of $S_{i+1}\to S_i$ are finite trees. Each meets a vertex orbit at most once since the action below is free. At a vertex $y$ downstairs, counting directions out of its fibre gives
\[
                        \sum_{x\mapsto y}(\deg x-2)=\deg y-2 .
\]
There are no leaves. Thus the number of orbits of branch vertices cannot decrease, and is bounded by $2\operatorname{rank}B-2$. Choose a step of equality. Over a branch vertex select the unique branch vertex, and in each other fibre, a path, select any vertex equivariantly. Mapping each edge to the path between the selected ends gives a $B$-equivariant homeomorphism $S_i\to S_{i+1}$ up to subdivision. Inside each fibre the paths to the outgoing directions have disjoint interiors and exhaust the fibre.

\step{The marking} In $R=T_{i+1}/V$ the inserted graph $D=S_i/E$ embeds, since its tree projects to the vertex $E$ of $T_0$ with stabilizer $E$. The homeomorphism followed by $S_{i+1}\subset T_{i+1}$ induces an immersion $D\to R$ realizing $\phi$ up to base paths. Choose a point $x$
in the inserted tree and write $y$ for its image under the
equivariant homeomorphism to $S_{i+1}$. A domain loop lifting
from $x$ to $ax$ has top lifting from $y$ to $\phi(a)y$.
Use the projection of the path from $y$ to $x$ as the return
path for the stable letter. This identifies the two inclusions
with the prescribed ones and preserves height.

A reduced circuit whose first $m-1$ iterates stay in $D$ would
give a nonidentity element fixing $m$ successive directed edges.
Indeed lift the circuit and its successive cylinders. At every
bottom the endpoints differ by the same deck transformation and
lie in one lift of the domain. The final bottom already determines
the last edge, without any requirement on its top. Consequently
the subgraph surviving $m-1$ iterations is a forest.

\begin{proof}[Conclusion of the proof of Theorem~\ref{fill:main}]
For $K\le J$ as in \sect{fill:hnn}, Corollary~\ref{ni:eulerobs}
excludes $F_r\rtimes\Z$ with $1\le r<\infty$. Apply
Lemma~\ref{fill:section} and realize the resulting $U$ by the
partial immersion just constructed. Lemmas~\ref{fill:bni}
and~\ref{fill:marked} give the linear estimate for $U$.
Lemma~\ref{fill:transfer} passes it to $K$ and then to $J$.
Lemma~\ref{fill:test} gives hyperbolicity and local quasiconvexity.
\end{proof}

\section{Changing the model}\label{fill:models}

\noindent Can we change the convention without changing the group?

\begin{corollary}\label{fill:point}
For $X$ satisfying \eqref{fill:ni}, contract the projections of the maximal blobs of $\widetilde X$ to separate vertices. The result $X'$ has the same fundamental group and satisfies negative immersions in the point convention with the same constant.
\end{corollary}

\begin{proof}
By Lemma~\ref{fill:dim} the distinct projections are disjoint simply connected subcomplexes. Indeed, if projections meet we may translate the blobs to meet upstairs, forcing equality. Their contraction preserves $\pi_1$. Each remaining face has at least one surviving side. Otherwise its entire boundary would lie in a contracted subcomplex, and a lift of the face could be added to the corresponding maximal blob.

Let $W'\to X'$ be an immersed blob. Replace each vertex over a contracted point by its own copy of the corresponding subcomplex. Attach each surviving edge at its original endpoints in those copies, and restore the deleted runs of sides in each face word using the original polygon. Denote the result by $W\to X$.

This map is immersive. Distinct outside edge germs have distinct images by immersion before expansion. The inserted copies are embedded over $X$ and use only internal edges. Each corner of an outside face along a restored run is determined by the corner between the consecutive surviving sides and its position in the run. Two equal corner occurrences at one vertex would therefore give two equal corner occurrences at the same vertex of $W'$ or the very same occurrence. Here we distinguish positions in the base polygon even when two labels coincide. The same argument applies to sides on inserted edges. Internal faces and outside faces have different images.

Thus $W$ is a blob. Its group is unchanged and
\[
        \chi(W)\ge\chi(W'),\qquad \area(W)\ge\area(W'),
\]
since every inserted complex is simply connected. If $W'$ were simply connected then $W$ would lift upstairs, giving a blob image containing a surviving face, contrary to maximality. Apply \eqref{fill:ni} to $W$. This proves the assertion for face unions and hence for all collapsed sources in the point convention.
\end{proof}

\begin{corollary}\label{fill:virtual}
For $J$ in Theorem~\ref{fill:main}, a subgroup of finite index admits a finite complex satisfying the boundary inequality \eqref{fill:boundary}.
\end{corollary}
\begin{proof}
For nontrivial $J$ take $K$ as in \sect{fill:hnn} and identify it with its image under the section of Lemma~\ref{fill:section}. By \sect{fill:realize} and Lemmas~\ref{fill:bni}, \ref{fill:marked} and~\ref{fill:test}, $U$ is hyperbolic and locally quasiconvex. In particular $V$ and $K$ are quasiconvex in $U$. Their intersection is finitely generated. In the HNN tree take the union of the $K$-translates of the edge from $V$ to $tV$. This is connected since $K$ is generated by $t$ and elements fixing $V$. The quotient is a single loop with free vertex group $K\cap V$. The incident images $K\cap E$ and $K\cap\phi(E)$ are free factors of it by Kurosh. The directed segment bound is inherited. Apply the realization in \sect{fill:realize} to this splitting and then Lemma~\ref{fill:bni}. The trivial group has a point model.
\end{proof}

\step{The virtual formulation} A group virtually has an NI model if and only if it virtually has a model with boundary negative immersions. Indeed, in the forward direction apply Theorem~\ref{ni:main} to the subgroup with the given model. It is virtually compact special and hence virtually RFRS by \sect{fill:start}, so Corollary~\ref{fill:virtual} applies. The converse follows by setting $u=0$ on collapsed sources with faces and observing that a collapsed graph other than a point has nonpositive Euler characteristic.

What about $X$ itself? The triangulated sphere in \sect{ni:statement} satisfies \eqref{fill:ni} but its identity immersion violates \eqref{fill:boundary}. Does the \emph{point convention} for negative immersions imply \eqref{fill:boundary} on the given complex? Lemma~\ref{fill:bni} gives an affirmative answer for mapping tori of partial graph immersions.

\step{Compact cores} Meanwell and Wise \cite[Theorems 1.5 and 1.6]{niMW} use boundary negative immersions for the strong compact core property and the Takahasi property. The first asks that every compact subset of a connected cover with finitely generated fundamental group lie in a compact core. This is a property of the complex. The \hyperref[ni:chains]{ascending chain argument} in \sect{ni:secgeom} proves the Takahasi property for the group under either ordinary convention.

\needspace{34\baselineskip}
\section{Positive words and a surface obstruction}\label{fill:examples}

The first example answers a question of Meanwell and Wise
\cite[Example~6.1 and Proposition~6.2]{niMW}. The second shows
why we passed to finite index in Corollary~\ref{fill:virtual}.

\step{Positive words} Let $X$ be the presentation complex of one nonempty positive word, read cyclically. Make a simple graph on the letters. Join $p$ to $q$ if some letter $x$ has exactly two distinct successors $p,q$ and one of these follows $x$ just once. Thus after locating the exceptional occurrence of $x$, every other occurrence is followed by the same letter.

\begin{theorem}\label{fill:forest}
If the graph contains a forest of $r$ edges, every finite connected immersion $Y\to X$ with $M>0$ faces satisfies
\[
                   \chi(Y)\le -(r-1)M+u(Y).
\]
In particular two distinct edges of the graph suffice for boundary negative immersions.
\end{theorem}
\begin{proof}
Replace $Y$ by the union of its closed faces, which can only increase $\chi$. Orient each face by the positive word and each edge by its label. Write $O_p$ for the set of vertices emitting a $p$-edge and $u_x$ for the number of free edges labelled $x$. Every vertex emits an edge by positivity. Since no vertex emits two edges with the same label, the vertex and edge counts are
\[
                       V=\left|\bigcup_p O_p\right|,
               \qquad E=\sum_p|O_p|.
\]

Fix a forest edge $\{p,q\}$ witnessed by $x$, with $xp$ exceptional. The $M$ copies of that occurrence of $x$ give distinct edges by local injectivity along sides. They have distinct terminal vertices by uniqueness of incoming $x$-edges. Each terminal vertex emits $p$. Unless the edge is free, a second occurrence on it is followed by $q$. Hence
\[
                       |O_p\cap O_q|\ge M-u_x.
\]
If $x$ occurs exactly twice in the word, this intersection has size at least $M-u_x/2$. Indeed the two sets of terminal vertices have size $M$ and their symmetric difference has size $u_x$.

At a vertex emitting $d$ labels, at most $d-1$ forest edges have both ends among these labels. A witnessing letter determines its unordered pair of successors, so distinct forest edges have distinct witnesses. Summing gives
\[
               E-V\ \ge\ \sum_{\{p,q\}\text{ in the forest}} |O_p\cap O_q|
                 \ \ge\ rM-u(Y).
\]
Now add the $M$ faces.
\end{proof}

\step{The Meanwell--Wise example} For $(abc)^2b$ the letter $c$ witnesses $\{a,b\}$ and $b$ witnesses $\{a,c\}$. Thus $\chi(Y)\le -M+u_b+u_c/2$. More generally $(x_1\cdots x_k)^n x_i$ has the same conclusion $\chi(Y)\le -M+u(Y)$ whenever the letters are distinct, $n\ge2$ and $1<i<k$. Use $x_k$ and $x_i$ as witnesses.

\needspace{33\baselineskip}
\step{A surface in the commutator subgroup} Can we split the group itself if we weaken the free factor requirement to injectivity on rational first homology?

\begin{theorem}\label{fill:surface}
There is a finite complex $X$ satisfying \eqref{fill:boundary} whose group $G=\pi_1X$ has
\[
                 H_2(G;K_\lambda)\ne0
\]
for every field $K$ and every character $\lambda:G\to K^\times$, acting on the line $K_\lambda$ by multiplication. In particular $G$ has no HNN splitting with free base and one edge map injective on rational first homology.
\end{theorem}

\begin{proof}
Take one vertex and the twelve edges $u_i,a_i,b_i$ for $1\le i\le4$. Attach five faces along
\[
            R=[u_1,u_2][u_3,u_4],\qquad T_i=u_i^{-1}[a_i,b_i].
\]
Geometrically we attach four punctured tori along the four standard loops on a closed genus-two surface.

\emph{The count.} Let $W\to X$ be a finite connected immersion with faces. Replace $W$ by the union of its closed faces. This can only increase $\chi(W)$ and leaves $u(W)$ and $\area(W)$ unchanged.

Write $f,t$ for the numbers of faces over $R$ and over all $T_i$. Write $u=u(W)$ and let $q$ count free edges whose only side is the $u_i$-side of some $T_i$. Each edge over $u_i$ sees at most two central sides and one peripheral side. Consequently $t\le8f+q$. Every $a_i$- or $b_i$-edge sees at most two sides. Counting the $8f$ central and $4t$ peripheral commutator sides, the $u-q$ free edges among them each waste one place. The $q$ remaining edges use none of these places. Thus
\[
               E\ge 4f+2t+(u-q)/2+q .
\]
The ambient link is an eight-edge circle with four paths of length five added between pairs of its vertices. Their interiors are disjoint. A source link containing a cycle therefore contains the whole circle or a whole added path. Charge that vertex to a fixed corner type of the corresponding face. This counts at most $f+t$ vertices. Each remaining link is a nonempty forest with at least two leaves, and all links together have $2u$ leaves. Hence $V\le f+t+u$. It follows that
\[
 \chi(W)\le -2f+(u-q)/2\le -\tfrac29(f+t)+u/2 .
\]

\emph{The obstruction.} Each circle injects on both sides, by abelianization on the closed surface and the nontrivial boundary word on the punctured torus. The central surface group $S$ embeds by the amalgam normal form, and $S\le[G,G]$ since $u_i=[a_i,b_i]$. Thus $\lambda$ is trivial on $S$. The edge groups are cyclic, so Mayer--Vietoris injects $H_2(S;K)=K$ into $H_2(G;K_\lambda)$. Already on cellular chains the twisted boundary of $R$ is zero.

For a hypothetical HNN splitting take the height character over $\Q(z)$, trivial on the base and sending the stable letter to $z$. Since the base is free, Mayer--Vietoris embeds the twisted $H_2$ into the kernel of $i_*-zj_*$ on edge homology, with $i$ the specified edge map. This kernel is zero by the lowest-power argument, since $i_*$ is injective.
\end{proof}
\noindent In particular $G$ itself admits no HNN presentation with free base and a free factor on one side.

\chapter{Virtual models and subgroup closure}\label{ch:model}

\section{Which groups have a virtual model?}\label{model:main}

Can we recover an NI model from the group properties in
Theorem~\ref{ni:main}? Theorem~\ref{fill:surface} shows why
we pass to finite index to obtain a splitting with free base
and free-factor edge images.

Write $F_r$ for a free group of rank $r$. A free-by-$\Z$ group
has a homomorphism onto $\Z$ with free kernel, possibly trivial
or of infinite rank. We take partial graph immersions $\psi:Y\to F$
as in \sect{ni:awcuts}, with $Y$ connected, possibly a point.
We use either convention of \sect{ni:statement} for an NI model.
For a given splitting with a free factor at one end,
see Corollary~\ref{geom:oneside}.

\begingroup
\setlist[enumerate]{label=\textup{(\roman*)},leftmargin=2.4em}
\begin{theorem}\label{model:virtual}
For an infinite finitely generated group $G$ the following are equivalent.
\begin{enumerate}
\item $G$ virtually has an NI model.
\item $G$ is hyperbolic, locally quasiconvex and virtually compact special.
\item $G$ is virtually free-by-$\Z$ and contains no $F_r\rtimes\Z$ with $1\le r<\infty$.
\item A finite-index subgroup is an HNN extension of a finite-rank free group with both associated subgroups free factors, and contains no such $F_r\rtimes\Z$.
\item A finite-index subgroup is the group of a partial graph immersion $\psi:Y\to F$ with $\psi_*\pi_1Y$ a free factor and $\psi^{-1}(Y)$ a forest.
\end{enumerate}
In (i) one can require boundary negative immersions.
\end{theorem}
\endgroup

Any finite-index subgroup of $F_r\rtimes\Z$, $1\le r<\infty$, has this same form, possibly with different rank. Restrict the height map, identify its image with $\Z$, and apply Nielsen--Schreier to the kernel. Thus the exclusion in (iii) is invariant under passage to finite index. Infinite virtually cyclic groups satisfy all five conditions, taking $Y=F$ a point for their cyclic subgroup.

When $X$ has negative immersions and $\pi_1X$ is infinite, (i)$\Rightarrow$(v) gives the virtual model sought in \cite[Conjecture~6.2]{niAW}, with directed height at most one \cite[Definition~4.2]{niAW}. For finite $\pi_1X$ the trivial subgroup is realized by $\varnothing\to *$ if empty domains are admitted. The empty graph counts as a forest in \cite[\S2]{niAW}. For a nonempty connected domain the height map is onto $\Z$.

\begin{proposition}\label{model:one}
Suppose $K$ is finitely generated and maps onto $\Z$ with free
kernel. If $K$ contains no $F_r\rtimes\Z$ with $1\le r<\infty$,
then $K$ itself has an acylindrical HNN splitting as in
Theorem~\ref{model:virtual}(iv), realizing the given homomorphism.
\end{proposition}
\begin{proof}
Apply Lemma~\ref{fill:section}. Write $V$ for the base of the
resulting extension $U$, and $E,\phi(E)$ for the two associated
subgroups. We have a bound for directed segments with nontrivial
pointwise stabilizer. A change of direction gives two distinct
edges at a vertex whose stabilizers are conjugates of the same
free factor by representatives of distinct cosets. Their intersection
is trivial by malnormality. Thus the action of $U$ is acylindrical.

Identify $K$ with the image of the section. In the Bass--Serre
tree of $U$ the translates by $K$ of the edge from $V$ to $tV$
form a connected subtree. Indeed $K$ is generated by $t$ and
elements of $V$. There is one vertex orbit and one edge orbit.
The vertex stabilizer $K\cap V$ is finitely generated. To see
this, realize $U$ by the partial immersion of \sect{fill:realize}
and apply Proposition~\ref{ni:awedge} to the cover corresponding
to $K$. The two incident images $K\cap E$ and $K\cap\phi(E)$
are free factors of $K\cap V$ by Kurosh. The action inherits
acylindricity and the stable letter $t$ has height one.
\end{proof}

\begin{proof}[Proof of Theorem~\ref{model:virtual}]
(ii)$\Rightarrow$(iii). By Linton \cite[Theorem~A.2]{niFS} the group is virtually free-by-$\Z$. It cannot contain an $F_r\rtimes\Z$ as above. The finitely generated infinite normal subgroup $F_r$ would be quasiconvex of infinite index in the hyperbolic subgroup $F_r\rtimes\Z$. Indeed, the distinct left cosets of $F_r$ represented by powers of the stable letter have the same limit set by normality. A geodesic joining two of its points lies uniformly near every coset by quasiconvexity, contradicting finiteness of a fixed ball.

(iii)$\Rightarrow$(iv). Apply Proposition~\ref{model:one} to a finite-index free-by-$\Z$ subgroup.

(iv)$\Rightarrow$(v). Write $V$ for the base and $t$ for the
stable letter. There is an $m\ge1$ such that every directed segment
of length $m$ has trivial stabilizer. Otherwise the \hyperref[fill:blocks]{repeated blocks}
in the proof of Lemma~\ref{fill:section} give
an $F_r\rtimes\Z$ in the extension itself, before applying the
retraction. As in Proposition~\ref{model:one}, the bound holds
for all segments.

Take the cyclic cover of the splitting of degree $n>m$. Keep the edge from vertex $n-1$ back to vertex $0$ and amalgamate the path of the other $n-1$ edges into a single vertex group $W$. An amalgam along free factors is the free product of the common factor with the two complements. Each vertex group thus remains a free factor of the finite-rank free group $W$, as do both images $H',K'$ of the remaining edge group.

Use the path from $V$ to $t^{n-1}V$ in the original Bass--Serre tree $T$, identifying $W$ with the group generated by the stabilizers along this lift. The two images fix vertices at heights $n-1$ and $0$, respectively, using the two endpoint inclusions into $W$. Every element of $W$ has height zero, so these heights stay separated under any conjugation by $W$. In particular $d_T(t^{n-1}V,wV)\ge n-1\ge m$ for $w\in W$. A common stabilizer fixes that whole path. Thus
\[
                      H'\cap wK'w^{-1}=1 \qquad(w\in W).
\]
In the new splitting every segment of length two has trivial stabilizer, by this formula and malnormality. Apply the construction in \sect{fill:realize}.
A reduced circuit in $\psi^{-1}(Y)$ would survive one application
of $\psi$ in $Y$ and give a nontrivial stabilizer of two successive
edges.

(v)$\Rightarrow$(i) follows from Lemma~\ref{fill:bni}, which also gives the boundary assertion. Finally (i)$\Rightarrow$(ii) follows from Theorem~\ref{ni:main}, applied to the subgroup with the NI model. Hyperbolicity passes up through finite index, and virtual compact specialness is transitive. Each finitely generated subgroup meets the subgroup of finite index in a finitely generated quasiconvex subgroup. Quasiconvexity passes to the ambient group by the finite-index quasi-isometry, and the original subgroup is at finite Hausdorff distance from that intersection.
\end{proof}

\section{The torsion-free case}\label{model:torsion}

\begin{corollary}\label{model:positive}
Let $G$ be a finitely generated torsion-free group. Then $G$ is
hyperbolic, locally quasiconvex and virtually compact special if
and only if it is coherent, locally indicable and satisfies \eqref{ni:plus}
of Theorem~\ref{ni:abs}.
\end{corollary}
\begin{proof}
Theorem~\ref{ni:abs} gives the geometric conclusions from
the algebraic hypotheses. Conversely, suppose $G$ is hyperbolic,
locally quasiconvex and virtually compact special. We may suppose $G\ne1$. Every finitely
generated subgroup is quasiconvex, hence hyperbolic and finitely
presented. This gives coherence.

By Linton \cite[Theorem~A.2]{niFS}, $G$ has a finite-index free-by-$\Z$ subgroup $G_0$. By Feighn--Handel \cite[Theorem~1.2]{hnFH} each nontrivial finitely generated subgroup of $G_0$ has a presentation
\begin{equation}\label{hn:pres}
\langle X,Y,t\mid t^{-1}xt=\phi(x),\ x\in X\rangle,\qquad
 \phi:F(X)\hookrightarrow F(X\sqcup Y)
\end{equation}
where $X,Y$ are finite and $F(X)$ denotes the free group on $X$. Attach a cylinder on the $X$-rose to the rose on $X\sqcup Y$ by inclusion at the bottom and a graph map inducing $\phi$ at the top. The universal cover is a tree of contractible vertex and edge spaces, so this is a classifying space. Its Euler characteristic is $-|Y|$.

Each nontrivial finitely generated $J\le G$ is torsion-free and hyperbolic, so has a finite classifying space by the Rips complex theorem \cite[Theorem~5]{hnMS}. Applying \eqref{hn:pres} to $J\cap G_0$ gives $\chi(J)\le0$ by scaling. Rational homology above degree two vanishes by transfer. Thus $b_1(J;\Q)=1+b_2(J;\Q)-\chi(J)\ge1$, so $J$ maps onto $\Z$. This proves local indicability.

If $\chi(J)=0$ then $Y$ in \eqref{hn:pres} for $J\cap G_0$
is empty. If $V=F(X)\ne1$, then $t^{-j}Vt^j\le V$ for all
$j\ge1$. Hence $Vt^{-j}V$ gives infinitely many double cosets
with nontrivial intersection, distinguished by height in $J\cap G_0$.
This contradicts quasiconvexity of $V$ in the torsion-free
hyperbolic group $G$, by the \hyperref[ni:segments]{limit-point argument} in
\sect{ni:secgeom}. Thus $V=1$ and $J$ is torsion-free virtually
cyclic, hence cyclic. Finally $\beta(J)=b_1^{(2)}(J)\ge-\chi(J)$
by applying the $L^2$ Euler formula to the two-dimensional model
for $J\cap G_0$ and scaling by the index
\cite[Theorems~2.7(vii) and 2.18(i)]{niLu}. This proves \eqref{ni:plus}.
\end{proof}

\step{A uniform bound for generators}
Let $G\ne1$ satisfy the equivalent conditions of
Corollary~\ref{model:positive}. By Theorem~\ref{model:virtual},
some subgroup $U$ of finite index $n$ has an NI model with
constant $\kappa$. For every nontrivial
finitely generated $P\le G$, set $m=[P:P\cap U]\le n$. By
the \hyperref[ni:estimates]{core estimates} and finite-index scaling,
\begin{equation}\label{model:rank}
 d(P)\le d(P\cap U)+m-1
      \le m+(1+\kappa^{-1})m\beta(P).
\end{equation}
Thus a bound on $\beta(P)$ gives a uniform bound on $d(P)$.

\section{Overgroups of bounded rank}\label{model:chains}
For $H\le P$, the group $P$ is called an \emph{algebraic overgroup} of $H$ if $H$ lies in no proper free factor of $P$. For free groups see Kapovich--Myasnikov \cite{KMfree} and Miasnikov--Ventura--Weil \cite[\S3]{MVW}. Rank means the least number of generators.

\begin{proposition}\label{model:finite}
Let $G$ be torsion-free, locally quasiconvex and hyperbolic. A fixed nontrivial finitely generated $H\le G$ has only finitely many algebraic overgroups $P\le G$ of rank at most $r$.
\end{proposition}
\begin{proof}
Choose a finite generating set of $H$ without the identity. Form a list of these generators and their pairwise products, omitting trivial elements. In any tree with trivial edge stabilizers, if the listed elements are elliptic then $H$ fixes a vertex. Indeed the fixed subtrees of the generators meet pairwise by the product criterion, and we apply Helly's property.

For each listed $h$ attach a fresh closed genus-two surface group $S_h$ to $G$, identifying a maximal infinite cyclic subgroup of $S_h$ with $\langle h\rangle$. Denote the resulting star of groups by $\widehat G$. Each length-three segment in its tree has an interior surface vertex. The two edges there have trivial common stabilizer by malnormality on the surface side. The vertex groups are hyperbolic and locally quasiconvex, and the edge groups are cyclic. Combination \cite{niBF,niKap}, in the form \cite[Theorem~3.4]{Linton}, gives hyperbolicity and quasiconvex vertex and edge groups. A finite-order element fixes a vertex and is trivial. For each finitely generated subgroup of $\widehat G$ the edge stabilizers are cyclic or trivial. Thus the \hyperref[ni:chords]{chord argument} gives local quasiconvexity of $\widehat G$.

Replace $G$ at the centre by $P$, leaving the surface and edge groups unchanged. Normal forms embed $\widehat P$ in $\widehat G$ with $\widehat P\cap G=P$. Its rank is bounded by $r$ plus four times the length of the list. It contains a surface group, hence is non-elementary. It is freely indecomposable. Indeed in a free splitting each surface group fixes a vertex. The list forces $H$ to fix a vertex. Kurosh then forces $P$ to fix it, since a vertex stabilizer for the restricted action is a free factor of $P$. Each surface fixes the same vertex as $P$, since their intersection contains $h\ne1$. Thus the entire group fixes a vertex.

By Kapovich--Weidmann \cite[Corollary~1.5]{KW} only finitely many conjugacy classes of such $\widehat P$ occur. Fix a representative $Q$ of one class and an element $1\ne h\in H$. Only finitely many conjugates of $Q$ contain $h$. Indeed, if $g^{-1}hg\in Q$, all the points $h^ng$ belong to $gQ$. A fixed geodesic joining the limit points of $h$ therefore lies uniformly near $gQ$ by quasiconvexity. Thus each such coset meets a common finite ball. This leaves finitely many conjugates, and intersecting with $G$ recovers $P$.
\end{proof}

\begin{corollary}\label{model:chainscor}
In a group $G$ as in Proposition~\ref{model:finite}, ascending chains of bounded finite rank stabilize. The intersection of a descending chain of bounded finite rank is a free factor of all sufficiently late terms.
\end{corollary}
\begin{proof}
Let $L$ be the union or intersection, respectively. Assume $L\ne1$ and start with $1\ne h\in L$. In each sufficiently late term take a free factor of smallest rank containing $h$. The inclusion of $\langle h\rangle$ in this factor is algebraic by transitivity. Proposition~\ref{model:finite} gives a single factor $P$ occurring on a cofinal subsequence. In both cases $P\le L$.

If $P\ne L$, choose $x\in L-P$ and repeat along that subsequence with $\langle P,x\rangle$. By Kurosh, $P$ is a proper free factor of the new factor, since it was a free factor in every term of the subsequence. Ranks cannot increase indefinitely, so $L$ itself occurs as a free factor cofinally. For an ascending chain this forces equality. For a descending chain apply Kurosh once more to all terms after the first such occurrence.
\end{proof}

\section{Affine closure}\label{model:closure}

Let $J$ be finitely generated and locally indicable. Take $D=D_J$
in \eqref{nph:aug}. As in \sect{nph:towers} we write
$\Hm(H)=H_1(H;D)$ and $\beta(H)=\dim_D\Hm(H)$, even for
infinitely generated $H$. For a subgroup $H\le J$ put
\[
 W_H=\operatorname{span}_D\{\partial_J h:h\in H\},\qquad
 \overline H=\{g\in J:\partial_Jg\in W_H\},\qquad r(H)=\dim_D W_H .
\]
Thus $\overline H$ is the stabilizer of zero in $V_J/W_H$. We have
$W_{\overline H}=W_H$, so $H\mapsto\overline H$ is increasing
and idempotent. Call $H$ \emph{closed in $J$} if $\overline H=H$.
The closure is malnormal. Indeed $\overline H$ and
$g\overline Hg^{-1}$ stabilize $0$ and $g\cdot0$, and a nonidentity
element fixes a unique point. In particular the two stabilizers
intersect trivially if $g\notin\overline H$.

\begin{proposition}\label{model:closed}
For $1\ne H\le J$, the largest subgroup $B$ of $J$ containing $H$
and minimizing $\beta(B)$ is $\overline H$. More precisely,
\[
 \dim_D\im\big(\Hm(H)\to\Hm(J)\big)=r(H)-1
     =\beta(\overline H)=\min_{H\le B\le J}\beta(B).
\]
The closed subgroups are precisely the point stabilizers in the
affine actions of Theorem~\ref{nph:ordinary}. Every intersection
of closed subgroups is an intersection of at most $\dim_D V_J$
members of the family.
\end{proposition}
\begin{proof}
Multiplication on $W_H$ has rank one. Its kernel is the image
of $\Hm(H)$ by \eqref{nph:aug}. The same holds for $\overline H$,
which injects on homology by \hyperref[nph:ordinary]{(H)} of Theorem~\ref{nph:ordinary}.
Every $B$ under consideration has
$\beta(B)\ge r(B)-1\ge r(H)-1$. Equality forces $W_B=W_H$,
whence $B\le\overline H$.

A point stabilizer for the action defined by $d$ is the zero set
of the derivation $g\mapsto d(g)+(g-1)x$, where $x$ is the point.
This derivation factors through a left linear map on $V_J$, by
the universal property of the augmentation ideal. Hence its
zero set is closed. Conversely $V_J/W_H$ realizes $\overline H$
as a stabilizer. This includes $\overline1=1$, since
$\mu(\partial_Jg)=g-1$. Intersections of stabilizers are stabilizers
by taking products. Starting with $J$, intersect with another
member whenever this decreases the subgroup. Each proper inclusion
of closed subgroups gives a proper inclusion of their spans.
Since the derivatives of any generating set of $J$ span $V_J$,
the process stops after at most $\dim_D V_J$ strict steps.
\end{proof}

For $H,K\le J$ the derivation rule gives
$W_{\langle H,K\rangle}=W_H+W_K$ and $W_{H\cap K}\subseteq W_H\cap W_K$.
In particular
\[
              r(\langle H,K\rangle)+r(H\cap K)\le r(H)+r(K).
\]

\section{Passing to a finite cover}\label{model:hall}

Suppose now that $G$ satisfies the equivalent conditions of
Corollary~\ref{model:positive}. For $J\le G$, extending
coefficients from $D_J$ to $D_G$ preserves linear independence
and detects membership in the span of any set of derivatives.
Thus we may compute the closure in $J$ using $D_G$.

\begin{theorem}\label{model:vclosed}
Let a finitely generated $J\le G$ act affinely on a vector space
as in Theorem~\ref{nph:ordinary}. Every point stabilizer is
finitely generated. For every finitely generated $H\le G$ there
is a finite-index subgroup $J\le G$ containing $H$ in which
$H$ is closed. For this $J$ and every finitely generated $A\le J$,
\[
       \sum_{AgH\in A\backslash J/H}\beta(A\cap gHg^{-1})
                         \le\beta(A).
\]
\end{theorem}
\begin{proof}
For a nontrivial stabilizer $P$ choose $1\ne L\le P$ generated by
finitely many elements whose derivatives form a basis of $W_P$.
Then $\overline L=P$ in $J$ by Proposition~\ref{model:closed}.
Coherence gives \eqref{nph:F}, so by Corollary~\ref{nph:minimum}
any finite subset of $P$ lies in a finitely generated
$L\le B\le P$ with $\beta(B)$ minimal among finitely generated
overgroups of $L$ in $J$. Such $B$ is algebraic over $L$.
Indeed if $B=B_1*B_2$ with $L\le B_1$ and $B_2\ne1$, both
factors are infinite and
$\beta(B)=\beta(B_1)+\beta(B_2)+1>\beta(B_1)$.

Since $\beta(B)\le\beta(L)$, the ranks of these groups are bounded
by \eqref{model:rank}. Proposition~\ref{model:finite} leaves only
finitely many possibilities for $B$. One equals $P$, for otherwise
we could prescribe one element of $P\setminus B$ for each possibility.

For the second assertion suppose $H\ne1$, since $1$ is closed.
By Proposition~\ref{model:finite} and \eqref{model:rank}, there
are only finitely many proper algebraic overgroups $B$ of $H$ in
$G$ of finite rank with $\beta(B)\le\beta(H)$.
From each choose an element outside $H$. Quasiconvexity of $H$
and separability \cite[Theorem~1.3 and Lemma~7.5]{fillHW}
give a finite-index subgroup $J$ containing $H$ and omitting
all chosen elements. If the closure of $H$ in $J$ contained an
extra element, prescribe it in Corollary~\ref{nph:minimum}.
The resulting $B$ would be one of those overgroups and contained in $J$,
a contradiction. Finally restrict the action on $V_J/W_H$ to $A$
and apply \hyperref[nph:ordinary]{(H)} to the orbits in $J\cdot0=J/H$.
\end{proof}

In particular $H_1(H;D_G)\to H_1(J;D_G)$ is injective by \hyperref[nph:ordinary]{(H)}.
This is the $L^2$-Hall property of \sect{hn:hall}. The cover
constructed in \sect{hn:geometry} works over every field, as
we show in \hyperref[hn:allfields]{\S\ref*{hn:apps}}.

\chapter{Finite height, towers and quasiconvexity}\label{ch:height}
\begingroup
\def\trim{\operatorname{trim}}

\section{When is a given hierarchy quasiconvex?}\label{ht:criterion}

Theorem~\ref{nph:main} gives finitely generated edge groups.
Are they quasiconvex? In the natural splitting of a hyperbolic
group $G=F\rtimes\Z$ with $F$ free of finite positive rank, the
edge group $F$ is normal of infinite index, so it is not quasiconvex.
All its cosets have the same infinite stabilizer.

A subgroup $H\le G$ has \emph{height at most $h$} in $G$ if
\[
       \bigcap_{i=0}^{h} g_i H g_i^{-1}
       \quad\text{is finite whenever the cosets } g_i H
       \text{ are distinct.}
\]
Here we measure subgroup height. The directed height in
\sect{ni:awcuts} concerns iterates of a partial immersion.
Quasiconvex subgroups of hyperbolic groups have finite height
by Gitik--Mitra--Rips--Sageev \cite{htGMRS}. Bestvina records
Swarup's question about the converse for finitely presented
subgroups \cite[Question~1.8]{htBest}. Mitra
\cite[Theorem~4.6]{htMitra} treats a splitting with hyperbolic
vertex and edge groups and quasi-isometric edge inclusions.

\begin{theorem}\label{ht:main}
Let $G$ be a hyperbolic virtually free-by-cyclic group. A finitely
generated subgroup of $G$ is quasiconvex if and only if it has
finite height in $G$. The free kernel may have infinite rank.
\end{theorem}

In particular every finitely generated malnormal subgroup is
quasiconvex, the case singled out by Gitik \cite[Remark following
Question~1.8]{htBest}. For a subgroup projecting nontrivially
to $\Z$ we can test height inside the free kernel.

\begin{theorem}\label{ht:horizontal}
Let $G=F\rtimes\Z$ be hyperbolic, with $F$ free, and let
$H\le G$ be finitely generated with nonzero image in $\Z$. Then
\[
 H\text{ is quasiconvex in }G\quad\Longleftrightarrow\quad
 H\cap F\text{ has finite height in }F.
\]
\end{theorem}

The example $H=F$ above explains the hypothesis on the image
in $\Z$. There $F$ has height one in itself.

\begin{corollary}\label{ht:towers}
Let $X$ be a connected combinatorial $2$-complex satisfying
\eqref{nph:NT}, for instance one with nonpositive towers or
nonpositive immersions. Suppose $G=\pi_1X$ is hyperbolic and
virtually RFRS. A finitely generated subgroup of $G$ is quasiconvex
if and only if it has finite height in $G$.
\end{corollary}
\begin{proof}
We can suppose $G\ne1$. By \hyperref[nph:early]{\S\ref*{nph:towers}}, $X$ is aspherical
and $b_2(A)<b_1(A)$ over $\Q$ for every nontrivial finitely
generated $A\le G$. Thus $\operatorname{cd}_{\Q}G\le2$ and
Fisher--S\'anchez-Peralta \cite[Corollary~1.6, (4) $\Rightarrow$ (7)]{niFS}
give virtual free-by-cyclicity. Apply Theorem~\ref{ht:main}.
\end{proof}

\begin{corollary}\label{ht:hierarchy}
Let $G$ be as in Theorem~\ref{ht:main} or Corollary~\ref{ht:towers}.
A finite hierarchy of $G$ over finitely generated groups is
quasiconvex if and only if at every splitting each edge group has
finite height in the group being split.
\end{corollary}
\begin{proof}
At the first splitting the equivalence follows from
Theorem~\ref{ht:main}. To continue down the hierarchy we first
show that quasiconvexity of the edge groups gives quasiconvexity
of the vertex groups.

Use a tree of Cayley graphs over the Bass--Serre tree. Choose
finite generating sets for the vertex groups in the quotient.
Over each vertex take the corresponding Cayley graph, and over each
tree edge join corresponding points of the two incident edge cosets
by edges of length one, making the construction equivariantly.
This connected graph has a proper cocompact
action of the group being split, so it is hyperbolic and its edge
cosets are uniformly quasiconvex by the first step. A geodesic with
endpoints in one vertex space returns from each excursion across
the same tree edge by which it left. The endpoints of the excursion
therefore belong to a common edge coset. This proves quasiconvexity
of the vertex space and hence of the vertex group.

Fix a free-by-cyclic subgroup $G_0\le G$ of finite index.
For each vertex group $V$, the subgroup $V\cap G_0$ has finite
index in $V$. If $V\cap G_0$ projects nontrivially to $\Z$,
it is free-by-cyclic by Nielsen--Schreier.
Otherwise it is free, and the vertex group is virtually free,
where every finitely generated subgroup is quasiconvex.
The same alternatives hold for subgroups at each subsequent
step. Induction proves both directions.
\end{proof}

\step{The height hypothesis}
The mapping torus in the opening example has nonpositive towers. Indeed, it is aspherical,
and each nontrivial finitely generated subgroup $A$ has a finite
two-dimensional classifying space of Euler characteristic at most
zero by the presentation \eqref{hn:pres} of Feighn--Handel.
Thus $b_2(A)<b_1(A)$ and Theorem~\ref{towers:equiv} applies.
Split first over $F$ and then split the free vertex group using
a bouquet of circles. This is a finite hierarchy ending in trivial
groups, yet the first edge group has infinite height.

For negative immersions the \hyperref[ni:combination]{combination
argument} in \sect{ni:secgeom} gives quasiconvex edge groups,
hence finite height by \cite{htGMRS}.

\step{Proof of Theorems~\ref{ht:main} and~\ref{ht:horizontal}}\phantomsection\label{ht:strategy}
For a torsion-free group, height at most $h$ means that each
nonidentity element fixes at most $h$ points of $G/H$.
First let $G=F\rtimes\Z$ be hyperbolic with $F$ free of finite rank. We shall
need this bound only for nonidentity elements of $F$. We take
$h\ge1$. A finite tower carrying a loop in the $H$-cover will give
a filling as in \sect{fill:criterion}. By Lemma~\ref{ht:dup}, the height bound makes the
$(h+1)$-fold fibre product of each horizontal graph a forest
off the diagonals. If there are too many faces in the tower,
flaring produces arbitrarily long words with a uniformly
positive number of lifts per face (\sect{ht:freq}). The forest
then forces long powers of short words (Lemma~\ref{ht:period}),
contrary to hyperbolicity.

We pass to arbitrary rank and finite extensions in \sect{ht:rank}.
For injective endomorphisms we can transfer paths in only one
direction (\S\S\ref{ht:endo}--\ref{ht:length}).

\section{A tower for a loop}\label{ht:loops}

\step{The model} Take $G=F\rtimes_\phi\Z$ with $F$ of finite rank $d$. The case $F=1$ is immediate. In rank one the group contains $\Z^2$, contrary to hyperbolicity. Let $H\le G$ be finitely generated and suppose each $1\ne g\in F$ fixes at most $h$ points of $G/H$. Factor $\phi$ into signed permutations and elementary Nielsen moves. Use a cyclic list of $p\ge3$ rank-$d$ roses (insert identities if necessary), joining consecutive roses by mapping cylinders. Each transition $f_i$ has one vertical edge, and one polygon per generator $x$ with bottom $x$, two vertical sides and top $f_i(x)$. Indices are taken modulo $p$. In suitable orientations each Nielsen move is
\[
                         a\longmapsto ab,\qquad x\longmapsto x\quad(x\ne a).
\]
This defines $X$. The graphs at these levels and their lifts are called \emph{horizontal}. Height on $\pi_1X$ is the map to $\Z$ counting turns around the list with sign. The degree of a loop is its image under this map. The horizontal graphs are $\pi_1$-injective by normal form. Let $Y=H\backslash\widetilde X$. Fix a finite connected graph $P\subset Y^{(1)}$ carrying generators of $H$, and put $k=\rk\pi_1 P$.

\step{Construction}
By Feighn--Handel \cite[Theorem~1.1]{hnFH}, $H$ is finitely
presented. Given a closed edge path $c$ of length $n$ in $Y$,
take a finite connected graph $A\subset Y$ containing $P$ and
$c$. Apply Lemma~\ref{nph:kill} to a finite set of normal
generators of $\ker(\pi_1A\to H)$ as in \sect{fill:up}.
The resulting finite tower $Z\to Y$ contains $A$ and induces
an isomorphism $\pi_1 Z\cong H$. In particular $\chi(Z)=1-b_1(H)+b_2(Z)\ge1-k$.

\step{The filling to be estimated}
Mark the edges of $P$ and $c$. Collapse faces along unmarked free
edges until every unmarked edge used by a face has at least two
face occurrences. Retain the notation $Z$ for the resulting complex.
The inclusion of $P$ still surjects on fundamental groups and
$\pi_1Z\to\pi_1Y$ is still an isomorphism. Let $M$ be the number
of remaining faces. In the notation of \sect{fill:criterion} we have
\begin{equation}\label{ht:cost}
                            m_P(c)\le M .
\end{equation}
Indeed, join the basepoint of $P$ to the start of $c$ by a path
$v$ in $Z$. Choose a loop $w$ in $P$ representing $vcv^{-1}$
in $Z$. Map a disc for $vcv^{-1}w^{-1}$ to $Y$ through $Z$.
Lift the disc to $Y_c$ so that $c$ lifts to $\widehat c$. The
two copies of the stem cancel in the boundary chain and the lift
of $w$ lies in $P_c$. Only images of the $M$ faces can occur in
the projected support. Since $G$ is hyperbolic, the \hyperref[fill:single]{single-subgroup
version} of Lemma~\ref{fill:test} shows
that $M=O(n+1)$ will prove quasiconvexity of $H$.

\step{Horizontal circuits}
In a tower a specified incidence of a base face at a given lifted
edge occurs at most once. Follow the incidence through the tower.
A cover lifts it uniquely and a subcomplex can omit it. The same
applies to edge germs.

\begin{lemma}\label{ht:local}
In any connected tower $D\to X$, the kernel of the height homomorphism $\pi_1D\to\Z$ is locally free.
\end{lemma}
\begin{proof}
Pull back the infinite cyclic cover of $X$ which unfolds the list of roses. Each component realizes the kernel. Every finite strip of consecutive levels, with all polygons between them, has the homotopy type of a graph. Indeed each lowest bottom edge is used by just one face in that strip if used at all. Collapse all such faces along their bottoms. The remaining lowest edges and verticals just add a graph to the higher strip. Induct on the number of levels.

For finitely many based loops the ranks of the free subgroups they generate in successively larger strips are nonincreasing. Once these ranks stabilize, the surjections between them are isomorphisms by Hopficity of finitely generated free groups. The direct limit is therefore free. Every relation is seen in a finite strip.
\end{proof}

\begin{lemma}\label{ht:dup}
A nonempty reduced horizontal loop of $Y$ has at most one closed lift to $Z$.
\end{lemma}
\begin{proof}
Suppose two lifts start at different vertices. Join their starts by a path $v$ in $Z$ whose image is nullhomotopic in $Y$, using surjectivity on $\pi_1$. Since $\pi_1Z\to\pi_1Y$ is injective, $v$ conjugates the two loops in $Z$.

Follow the tower down to the first stage $D$ where the endpoints of $v$ agree. This identification occurs under a covering map. The two horizontal loops now coincide by uniqueness of path lifting over $Y$. In $\pi_1D$ the resulting loop $v$ commutes with this common loop $b$. Both have height zero. By Lemma~\ref{ht:local} they generate a cyclic group, and its map to $\pi_1Y$ is injective since $b$ has infinite-order image. Thus $v$ is trivial in $\pi_1D$. It must have lifted closed through that covering map, a contradiction.
\end{proof}

\step{The forest}\phantomsection\label{ht:forestconstruction} With $r=h+1$ take the $r$-fold fibre product of any horizontal level of $Z$ over its rose, keeping ordered tuples of distinct vertices. Unique lifting in both directions makes this a union of components. We claim it is a forest. Indeed a reduced circuit projects to a nontrivial
element of $F$, which has at most $h$ closed lifts in $Y$ since
the starts of such lifts correspond to fixed cosets. Thus two
coordinates would give distinct closed lifts in $Z$ of the same
loop in $Y$, contrary to Lemma~\ref{ht:dup}.

\section{Two counts at a Nielsen move}\label{ht:counts}

Let $K$ be the union of closed faces in $Z$. Assume $M>0$. Since $Z$ is connected, adding its remaining graph cannot increase Euler characteristic. Thus $\chi(K)\ge1-k$. Work only in $K$. At level $i$ write $R_i$ for the horizontal graph including all vertices at that level. Every vertex has a horizontal germ. Let $C_*$ bound the face perimeters, so we can take $C_*=5$ here. Let $V,E,T$ denote the total numbers of vertices, horizontal edges and vertical edges of $K$. We have
\[
                V\le C_* M,\qquad \chi(K)=V-T-(E-M).
\]
Horizontal valences are at most $2d$. There is at most one incoming and one outgoing vertical edge at each vertex. Each horizontal edge is used at most once as a bottom. Each specified occurrence in a top word can likewise be used at most once at a given lifted edge, by local injectivity. In particular every unmarked horizontal edge is used as a top at least once. Implicit constants may depend on the fixed model, $H$ and $P$. All estimates below count the marked edges and their endpoints as $O(n+1)$.

\step{Missing bottoms} There are $V-T$ vertices with no outgoing vertical edge and $E-M$ horizontal edges with no bottom face. We claim that all but $O(n+1)$ edges missing a bottom face end at a vertex of horizontal degree one, orienting these edges appropriately.

Consider a vertex missing its outgoing vertical edge and not incident to any mark. All its incident edges lack a bottom. To occur twice as a top, an edge must be a $b$ in an incoming Nielsen step $a\mapsto ab$, and must be used by both the $ab$ and the $b$ top. At the initial vertex of such a $b$ there is an incoming horizontal $a$. That $a$ has at most one top occurrence, hence has a bottom unless marked. So the vertex missing its outgoing vertical edge can only be the terminal vertex of $b$. It has just the one germ $b^{-1}$. For a signed permutation no such vertex occurs away from the marks. Thus at least $V-T-O(n+1)$ distinct missing bottoms are terminal leaf edges. The claim follows since $(E-M)-(V-T)=-\chi(K)\le k-1$.

\step{Missing tops} Designate one edge per top word, namely $a$ in $ab$ and the unique edge in every one-letter top. These $M$ edges are all distinct. An unmarked undesignated edge has label $b$ and occurs only as the second letter of $ab$, with no $b$-face from below.

At a vertex with no incoming vertical edge, away from marks, every incident germ comes from an internal position of a top word. The only possibility is the turn between $a$ and $b$. Thus the germs are exactly $a^{-1},b$, and the outgoing horizontal $b$ is undesignated. Different such vertices account for different edges. There are again $V-T$ missing vertices and $E-M$ undesignated edges. Hence only $O(n+1)$ undesignated edges remain after accounting for these turns.

\step{Exceptional edges} Mark also the exceptional edges in these two counts and their endpoints. Their number is $O(n+1)$. For each fixed word, only $O_w(n+1)$ lifts can meet this set or a fixed-radius neighbourhood of it, by bounded valence and uniqueness of path lifting in both directions.

Write $L_i(w)$ for the number of lifts of an oriented reduced word $w$ in $R_i$, counted by initial vertex. Write $[w]$ for free reduction and $\trim_b(w)$ for deletion of $b$ letters at each end of a reduced word. We apply this notation only when the result is nonempty.

\begin{lemma}\label{ht:move}
For any one step $f=f_i$ the following hold for sufficiently long $w$ in the appropriate basis.
\[
\begin{aligned}
 L_{i+1}(\trim_{10}([f(w)])) &\ge L_i(w)-O_w(n+1),\\
 L_i(\trim_{10}([f^{-1}(w)])) &\ge L_{i+1}(w)-O_w(n+1).
\end{aligned}
\]
\end{lemma}

\begin{proof}
Discard lifts meeting the exceptional set or its closed one-edge neighbourhood. This allows us to use auxiliary edges incident to the lift. For the first inequality remove the first and last letters of $w$, obtaining $w'$. Each remaining edge has a bottom face since a reduced path cannot have a leaf edge in its interior. The tops concatenate because consecutive faces use the same vertical edge at the common bottom vertex. Tightening gives a lift of $[f(w')]$. Distinct original starts give distinct starts after the first cut, and the vertical edges have distinct terminal vertices by local injectivity. Free reduction preserves endpoints. The required central subword occurs at a fixed position in $[f(w')]$ since restoring the two letters adds at most two letters on each side before reduction. Passing to the start of a fixed subword is injective by lifting its prefix backwards.

For the second inequality take $w$ in the target rose. A signed permutation is immediate. For $a\mapsto ab$, call a cut between letters split if it divides $ab$ or $b^{-1}a^{-1}$. No two consecutive cuts of a reduced word are split. Choose a nonsplit cut one or two letters in from each end, determined by $w$ alone. At each such cut there is an incoming vertical edge, since the two germs at a vertex without one would force a split cut. Read the intervening word $w'$ grouping $ab$ and $b^{-1}a^{-1}$ into blocks. These blocks do not overlap. Every cut between blocks, counting single letters as blocks, is nonsplit and so has an incoming vertical edge.

Each $ab$ lifts back to a bottom $a$. Indeed the top $a$ must come from that face, and the following $b$ agrees by uniqueness. Every single $b$ lifts back to a bottom $b$, since otherwise its initial vertex has no incoming vertical edge and lies at a split cut. For a single $a$, the top continues along an auxiliary $b$. Its initial vertex, at the end of $a$, has an incoming vertical edge, so this auxiliary $b$ is designated. Follow the bottom $a$ and then the bottom $b$ backwards. They meet by uniqueness of the incoming vertical edge at the end of the auxiliary $b$. This gives $ab^{-1}$. Reverse these rules for inverse letters. Other letters lift unchanged.

The paths concatenate by the same uniqueness at block boundaries. After tightening we have $[f^{-1}(w')]$, starting at the lower endpoint of the vertical edge at the first cut. These starts are distinct. Restoring the deleted ends adds words of length at most four at each end before reduction, so the same central subword argument finishes the proof.
\end{proof}

\section{Flaring from linear area}\label{ht:flaring}

Let $\alpha$ be an injective endomorphism of a finite-rank free
group $F$. Suppose its ascending HNN extension
\[
                \langle F,t\mid t^{-1}xt=\alpha(x),\ x\in F\rangle
\]
is hyperbolic. Use a basis of $F$ and ordinary reduced word length.

\begin{lemma}\label{ht:flare}
There is an $m\ge1$ so that for $\psi=\alpha^m$ and every reduced word $w$,
\[
      8|\psi(w)|\le\max\{|w|,|\psi^2(w)|\}+O_m(1).
\]
If $\alpha$ is an automorphism then, for all sufficiently long $w$,
\begin{equation}\label{ht:flareeq}
           \max\{|\psi(w)|,|\psi^{-1}(w)|\}\ \ge\ 4|w|.
\end{equation}
\end{lemma}
\begin{proof}
Use the ordinary one-rose mapping torus with one polygon per basis element. In its universal cover a finite mod-two $2$-chain is determined by its boundary. A nonzero chain has a lowest polygon and its bottom is used just once at that minimum height.

Write $l_j=|\alpha^j(w)|$. The usual stack of strips for $t^{-s}wt^s=\alpha^s(w)$ uses $\sum_{j=0}^{s-1}l_j$ distinct polygons upstairs. Indeed, tighten the top path of each row before using it as the next bottom. Each bottom is a reduced path in a free tree so uses distinct edges. Different rows have different heights. By uniqueness, any disc filling the boundary has at least this many faces. The linear Dehn inequality, with the last term added, now gives for some $C\ge1$
\[
                \sum_{j=a}^b l_j\le C(l_a+l_b+2(b-a))
\]
by starting with $\alpha^a(w)$. Put $S=\sum_{j=0}^{2m}l_j$. Choose $i<m<j$ with $l_i,l_j\le S/m$. Then
\[
 l_m\le C(2S/m+4m)\le(2C^2/m)(l_0+l_{2m}+4m)+4Cm.
\]
Take $m\ge32C^2$. This gives the first inequality. For an automorphism apply it to $\psi^{-1}(w)$, and absorb the additive constant for long words.
\end{proof}

We need \eqref{ht:flareeq} for based words, since the paths in
\sect{ht:freq} need not be cyclically reduced. For automorphisms
one can also use Brinkmann \cite[Theorem~1.2]{htBr}.

\section{Words of positive frequency}\label{ht:freq}

We now prove $M=O(n+1)$. Suppose instead there is a sequence of the towers of \sect{ht:loops} with $M/(n+1)\to\infty$. Pass to a diagonal subsequence so that for every level and every fixed reduced word we have a limit
\[
              \mu_i(w)=\lim L_i(w)/M\in[0,C_*].
\]
For fixed $w$ the additive errors in Lemma~\ref{ht:move} vanish after division by $M$. A fixed subword of $w$ has frequency at least $\mu_i(w)$ by unique backward path lifting.

\step{An initial word} At each level take the graph $S_i$ of bottom edges with the vertices having an outgoing vertical edge. Its total number of edges over all levels is $M$. The degree in $S_i$ at such a vertex equals the number of side occurrences of its outgoing vertical edge, by uniqueness of that edge. Hence this degree is at least two except at $O(n+1)$ vertices. For any fixed length $l$, all but $O_l(n+1)$ of the $2M$ directed bottom edges can be continued to a reduced path of length $l$ in these graphs. Indeed one can avoid starting near a vertex of degree less than two. Pigeonholing the finitely many words and levels gives a word of length $l$ of positive frequency.

\step{One return} Based at any level $i$, one full turn induces an automorphism $\alpha_i$ conjugate to $\phi$ by a change of marking. Apply Lemma~\ref{ht:flare} to $\alpha_i$ and take $m_i$ as in \eqref{ht:flareeq}.

For $\psi=\alpha_i^{\pm m_i}$ there is a constant $B$ so that for all sufficiently long $w$,
\begin{equation}\label{ht:transfer}
                      \mu_i(\trim_B([\psi(w)]))\ge\mu_i(w).
\end{equation}
Indeed compose Lemma~\ref{ht:move} through this fixed number of steps. Intermediate words remain long since a Nielsen move and its inverse are $2$-Lipschitz. After $j$ steps the word obtained has form $[u\,f_{(j)}(w)\,v]$, with $f_{(j)}$ the composite and $|u|,|v|\le B_j$ where $B_0=0$, $B_{j+1}=2B_j+10$. Its middle therefore contains the word in \eqref{ht:transfer} for $B$ sufficiently large. Use common thresholds for the finitely many levels and signs.

\step{Iteration} Choose the initial word $w_0$ sufficiently long and of positive frequency $\epsilon$ at level $i$. Write $\operatorname{Lip}(f)$ for the largest reduced length of an image of a basis letter. Choose the expanding sign in \eqref{ht:flareeq} and put $w_{j+1}=\trim_B([\psi(w_j)])$. Then
\begin{equation}\label{ht:grow}
                   |w_{j+1}|\ge3|w_j|,\qquad \mu_i(w_j)\ge\epsilon.
\end{equation}
Indeed $|\psi^{-1}(w_{j+1})|\le |w_j|+2B\operatorname{Lip}(\psi^{-1})$. Thus after the first expansion \eqref{ht:flareeq} keeps forcing expansion in the same direction. Take $|w_0|$ larger than all thresholds and $2B(1+\operatorname{Lip}(\psi^{-1}))$ for both choices of sign.

\section{What a forest permits}\label{ht:forest}

\begin{lemma}\label{ht:period}
Every sufficiently long word $w$ with $\mu_i(w)\ge\epsilon$ contains a subword $u^s$ of length at least $|w|/6$ with $1\le|u|\le D$, where $D$ depends only on $\epsilon$, $C_*$ and $r=h+1$.
\end{lemma}
\begin{proof}
Write $l=|w|$. For all sufficiently large members of the sequence there are at least $(\epsilon M/3)^r$ ordered tuples of distinct lifts. They are lifts of $w$ in the \hyperref[ht:forestconstruction]{fibre product forest} of \sect{ht:loops} restricted to $R_i\subset K$, with at most $(C_*M)^r$ vertices. Thus the number of paths is at least $\eta$ times the number of forest vertices, with $\eta=(\epsilon/(3C_*))^r$.

Root each component. On each of these simple paths, the distance to the root first decreases and then increases. Reversing all paths if necessary, at least half move toward the root for their first $\lfloor l/2\rfloor$ steps. Record positions $0$ through $\lfloor l/4\rfloor$ of these paths. Some vertex receives at least $\eta l/8$ records. Their positions are distinct since a specified position and vertex determine the entire lift. For $l$ large, two recorded positions differ by $1\le p\le\lceil 8/\eta\rceil$.

Starting at both positions, the next $\lfloor l/4\rfloor$ letters agree, since they follow the same route to the root. These overlapping subwords exhibit a periodic segment of period $p$. Keeping whole periods gives the assertion, also after undoing a reversal.
\end{proof}

\step{Contradiction} The argument here also applies in \sect{ht:forward}, where $\psi$ need only be injective. Take the group metric from the chosen basis and stable letter. There is a constant $\tau>0$ such that
\[
                 |u^s|_G\ge \tau s
            \qquad(1\le|u|_F\le D,\ s\ge1)
\]
since each of the finitely many nontrivial elements in question has positive stable length in a hyperbolic group.

Fix an integer $q>0$. By the construction in \eqref{ht:grow}, $w_j$ is the free reduction of $a\,\psi^q(w_{j-q})\,b$, for $j\ge q$, with $|a|,|b|=O_q(1)$. Every vertex on this reduced path in the free tree is within $O_q(1)$ of $a\psi^q(v)$ for a prefix $v$ of $w_{j-q}$. Indeed, the unreduced path contains the geodesic, and the image of a letter has bounded length for fixed $q$. Apply this to the two ends of $u^s$ in Lemma~\ref{ht:period}, obtaining prefixes $v,v'$. Since $\psi^q$ acts by conjugation by a fixed power of a stable letter,
\[
 \frac{\tau |w_j|}{6D}\le \tau s\le |u^s|_G
 \le |\psi^q(v^{-1}v')|_G+O_q(1)
 \le |w_{j-q}|+O_q(1)\le 3^{-q}|w_j|+O_q(1).
\]
Choose $q$ with $3^{-q}<\tau/(6D)$ and let $j\to\infty$. This proves $M=O(n+1)$. By \eqref{ht:cost} and the \hyperref[fill:single]{single-subgroup
version} of Lemma~\ref{fill:test}, $H$ is quasiconvex.
This proves the finite-rank case under the
\hyperref[ht:strategy]{fixed point bound} on $F$.

\section{The kernel and the passage to arbitrary rank}\label{ht:rank}

\step{The criterion inside the kernel}
Write $N$ for the kernel of the projection to $\Z$, so $N=F$
in the present case. If $H$ has image of index $a<\infty$ in $\Z$, then $N$ acts on $G/H$ with $a$ orbits. Their stabilizers are conjugates of $H\cap N$ by elements of $G$, acting by automorphisms of $N$. If $H\cap N$ has height at most $b$ in $N$, each $1\ne g\in N$ fixes at most $ab$ points in total. Thus the
fixed point bound just used follows from the condition on $H\cap N$
in Theorem~\ref{ht:horizontal}. Necessity follows from Gitik--Mitra--Rips--Sageev \cite{htGMRS} and the injection $N/(H\cap N)\hookrightarrow G/H$.

\step{Arbitrary rank} By Linton \cite[Theorem~1.2, \S4.4 and Corollary~1.4]{htLin}, $G=F\rtimes\Z$ embeds quasiconvexly in a hyperbolic $\widehat G=\widehat F\rtimes\Z$ with $\widehat F$ of finite rank, preserving the projection to $\Z$. Hence $G$ has finite height in $\widehat G$ and $F=G\cap\widehat F$ has finite height in $\widehat F$ by the injection
$\widehat F/F\hookrightarrow\widehat G/G$. Also
$H\cap\widehat F=H\cap F$. If $A\le B\le C$ and the two successive heights are at most
$p,q$, then $A$ has height at most $pq$ in $C$. Indeed cosets
of $A$ with a common infinite stabilizer lie in at most $q$
cosets of $B$, with at most $p$ of them in each. Apply this to $H\le G\le\widehat G$ for Theorem~\ref{ht:main} or to $H\cap F\le F\le\widehat F$ for Theorem~\ref{ht:horizontal}. In either case the finite-rank theorem applies in $\widehat G$,
and quasiconvexity restricts back to $G$.

\step{Finite index} Finally let $G$ be hyperbolic and virtually
free-by-cyclic. Choose a free-by-cyclic subgroup $G_0$ of finite
index. For $H\le G$, the subgroup $H_0=H\cap G_0$ has finite index in $H$ and height in $G_0$ at most that of $H$ in $G$, by $G_0/H_0\hookrightarrow G/H$. If $H$ is finitely generated and has finite height, then $H_0$
is quasiconvex in $G_0$ by the case just proved. Since $G_0$
is quasi-isometric to $G$ by inclusion and $H$ is a bounded
distance from $H_0$, this proves Theorem~\ref{ht:main}.

The argument for Corollary~\ref{ht:towers} uses virtual RFRS
only to obtain the virtual free-by-cyclic structure. Can one
omit virtual RFRS in that corollary?

\section{Injective endomorphisms}\label{ht:endo}

Lemma~\ref{ht:move} transfers paths in both directions. What
happens when the endomorphism has no inverse?

\begin{theorem}\label{ht:asc}
Let $G=\langle F,t\mid t^{-1}xt=\phi(x),\,x\in F\rangle$ be hyperbolic, where $F$ is free of finite rank and $\phi$ is injective. Put $N=\ker(G\to\Z)$ for the projection killing $F$ and taking $t$ to $1$. If $H\le G$ is finitely generated and there is $h\ge1$ such that each $1\ne g\in N$ fixes at most $h$ points of $G/H$, then $H$ is quasiconvex.
\end{theorem}

This includes all finitely generated $H$ of finite height. When $H$ projects nontrivially, the criterion of Theorem~\ref{ht:horizontal} holds with $N$ in place of $F$ by \sect{ht:rank}. The kernel $N$ is an increasing union of conjugates of $F$ and need only be locally free.

\step{Factoring the map} If $F=1$ then $G=\Z$. We may assume $\rk F=d\ge2$. In rank one the stable length of a generator would be multiplied by the absolute exponent under conjugation. That exponent would have to be one, giving a subgroup $\Z^2$. Start with a rose $B_0$ for $F$ and let $g:\Gamma\to B_0$ be the finite based Stallings graph of $\phi(F)$. Allow a stem to the basepoint. This is an immersion taking each edge to an edge. Root a spanning tree $T_0\subset\Gamma$ at the basepoint. Map a rose onto $\Gamma$ by sending each letter out along the tree, across the corresponding edge outside the tree, and back along the tree. Call this map $e$. The map $ge$ identifies the rose group with $\phi(F)$. Precompose by an automorphism to get precisely $\phi$, and factor that automorphism into Nielsen moves and signed permutations as before.

Thus one period is a succession of rose moves, then $e$, then $g$. Use at least three levels, adding identity moves if necessary. Write $B_i$ for the successive horizontal graphs and $f_i:B_i\to B_{i+1}$ for the successive maps, numbering cyclically with $g$ ending at level zero. Form the mapping cylinders with a vertical edge at every source vertex and one polygon per source edge. Each horizontal graph injects on $\pi_1$ by normal form. \sect{ht:loops} applies with the horizontal graphs in place of roses. In particular Feighn--Handel \cite[Theorem~1.1]{hnFH} applies, each bottom occurs at most once, and the strip proof of Lemma~\ref{ht:local} is unchanged. All horizontal loop classes have degree zero.

\step{The problem with going backwards} Two distinct edges in $\Gamma$ can have the same label in $B_0$. In particular a long path at the top might have several different predecessors. Lemma~\ref{ht:nomissing} lets us transfer almost every sufficiently long path forwards, up to bounded end errors. Expansion contradicts Lemma~\ref{ht:period} as before. To rule out contraction we count the total length of the images in two ways (\sect{ht:length}).

\section{Pruning the horizontal graphs}\label{ht:prune}

Suppose $M/(n+1)\to\infty$ in the construction of \sect{ht:loops}. Use $K$, the union of closed faces, as in \sect{ht:counts}. Each level has a horizontal graph $R_i$ over $B_i$ and a subgraph $S_i$ consisting of all bottoms and the initial vertices of the outgoing verticals. There are $M$ bottom edges in total. All local degrees and polygon perimeters are uniformly bounded. With $C_*$ a common perimeter bound there are at most $C_*M$ vertices. Write $O(n+1)$ for bounds whose constants may depend on the base model and $P$.

As in \sect{ht:freq}, each vertex in $S_i$ has degree at least two there, except for the initial vertices of marked verticals. Also every unmarked horizontal edge is used as a top. Prune $R_i$ to a graph $R_i^\circ$ containing $S_i$, removing only hanging trees of uniformly bounded depth. We require degree at least two in $R_i^\circ$ except at $O(n+1)$ vertices. Protect all vertices of $S_i$ and endpoints of marked edges.

\begin{enumerate}\setlength{\itemsep}{3pt}
\item After a signed permutation or Nielsen move use the missing-bottom argument of \sect{ht:counts}. An unprotected vertex can only be a terminal $b$-leaf. Its initial vertex lies on an $a$ with a bottom or a mark, hence is protected. Delete these leaves.
\item After $e$, each edge outside $T_0$ occurs at most once as a top, so it is a bottom or marked. Each component over $T_0$ embeds in that finite tree. It contains a protected vertex, since every unmarked nonbottom edge occurs on a top path to an edge outside $T_0$. Keep the minimal subtree spanning the protected vertices in each component. A bottom edge over $T_0$ survives since both endpoints are protected.
\item After $g$, no pruning is needed. At an unprotected vertex take an incident top occurrence. Its endpoint has an incoming vertical. That vertical is unmarked, so it has at least two side occurrences. The corresponding bottom germs are distinct, and remain distinct at the top because $g$ is an immersion.
\end{enumerate}

Let $E^\circ,V^\circ$ denote the total horizontal edge and vertex counts after pruning, and $T$ the original number of verticals. The verticals have distinct initial vertices, even though several may end at one vertex. Pruning preserves horizontal Euler characteristic. Put $R^\circ=\coprod_iR_i^\circ$, $S=\coprod_i S_i$. Let $Q$ and $U$ be the sets of edges and vertices of $R^\circ$ outside $S$. Then
\[
                 |Q|-|U|=(E^\circ-M)-(V^\circ-T)=-\chi(K)\le k-1 .
\]
Let $a$ count the ends of edges of $Q$ incident to $S$, with multiplicity.
Every germ at a vertex of $U$ belongs to $Q$. Thus
\[
 a+\sum_{v\in U}\big(\deg_{R^\circ}v-2\big)
           =2(|Q|-|U|)\le 2(k-1).
\]
Only $O(n+1)$ summands are negative, each at least $-2$.
Hence $a=O(n+1)$ and only $O(n+1)$ vertices of $U$ have degree
different from two.

\section{Horizontal lines in a limit}\label{ht:limit}

Use distance in the incidence graph of the cells of $K$. Record
labels, marks, oriented incidences with multiplicity, attaching maps
and membership in $S$ and $R^\circ$. We may root at a cell or at an
oriented edge. There are $O(M)$ possible roots and, for each fixed
radius, only finitely many types of rooted balls. Pass to a diagonal
subsequence on which the count for each type divided by $M$ converges.

\step{Finite neighbourhoods}\phantomsection\label{ht:localrule}
Call a pointed limit \emph{typical} if each ball about its root has
positive limiting frequency. Any assertion decided by a ball of
fixed radius and true at the root of every typical limit holds at
all but $o(M)$ roots. Indeed, otherwise some counterexample ball
has positive frequency. Among its finitely many extensions to the
next radius at least one has positive frequency. Iterating and
taking the union gives a typical limit with that counterexample.

Every rerooting of a typical limit at finite distance is typical.
For a new root at distance $s$, its radius-$r$ ball occurs inside
the old radius-$(r+s)$ ball. Each occurrence at the new root can
account for only boundedly many old roots, by bounded incidence.
In particular a set of $o(M)$ exceptional cells disappears throughout
every typical limit if membership is detected in a fixed ball.

\step{Horizontal trees}
In a typical limit all horizontal graphs are forests. Indeed for
each fixed length there are only finitely many reduced closed paths
in the base graphs of that length. Each nonempty one represents a
nonidentity element of $N$ after a choice of base path, since
$\pi_1B_i$ embeds in $G$. It has at most $h$ closed lifts to $Y$.
By Lemma~\ref{ht:dup} each has at most one closed lift to $Z$.
Thus the number of roots on such circuits is bounded independently of $M$.

All marks disappear since $n+1=o(M)$. Wherever present, $S_i$ has
minimum degree two. By the count in \sect{ht:prune}, no edge of
$R_i^\circ$ outside $S_i$ meets $S_i$, and every vertex of $R_i^\circ$ outside
$S_i$ has degree two in $R_i^\circ$. Hence each component of
$R_i^\circ$ is either a component of $S_i$ or a bi-infinite line
disjoint from $S_i$. Its component in $R_i$ is obtained by attaching
trees of uniformly bounded depth. A disjoint line could occur only
immediately after $g$. After a rose move all unprotected vertices
were pruned, and after $e$ such a line would immerse in the finite
tree $T_0$.

\step{Pulling back a line}\phantomsection\label{ht:predecessor} Suppose a component of $R_{i+1}^\circ$ is a line $L$, whether in $S_{i+1}$ or not. Every edge on $L$ has a top occurrence. Pick one. Its bottom lies in a component $D$ of $S_i$. Sending vertices along their outgoing verticals and bottom edges along the tops defines a graph map $D\to R_{i+1}$ into the component of $L$.

More generally, for any component $D$ of $S_i$ the map of tops
$D\to R_{i+1}$ is a uniform quasi-isometric embedding. Write $D'$
for the target component. The immersions $D\to B_i$ and
$D'\to B_{i+1}$ lift to isometric embeddings of trees in the
universal covers. Fix these embeddings. Choose a lift of $f_i$
taking one vertex of the embedded $D$ to its prescribed image
in the embedded $D'$. Uniqueness of path lifting gives agreement
on every edge of $D$, including the full top path before tightening.
The rose moves and $e$ are homotopy equivalences of finite
graphs, so their lifts are quasi-isometries. Each lift of $g$ is
an isometric embedding. The constants are uniform over the period.

In our case $D'$ has just the two ends of $L$. Rays in $D$ with
distinct ends have images with distinct ends, since the line they
form maps to a quasi-geodesic in a tree. A vertex of degree at
least three in $D$ would give three such ends, as $D$ has minimum
degree two. Thus $D$ is a line and its tightened image is $L$.
Since $D$ is itself a component of $R_i^\circ$, we may repeat
the argument.

\section{Excluding lines without bottoms}\label{ht:pullback}

Put $F_j=\phi^j(F)$. We use the following consequence of Mutanguha \cite[Proposition~5.5 and the definition after Lemma~5.1]{htMut}. There is a $k_0\ge1$ such that
\begin{equation}\label{ht:mut}
                   F_{k_0}\cap zF_{k_0}z^{-1}=1
                         \quad\text{for all } z\in F\setminus F_1.
\end{equation}
Indeed hyperbolicity precludes an iterate carrying a nontrivial element to a conjugate of a proper power of itself, by stable translation length. The new part of the iterated pullback consists of the components recording nontrivial intersections of the form in \eqref{ht:mut}. By the contrapositive of that proposition this part is empty for some $k_0$.

\begin{lemma}\label{ht:nomissing}
In every typical limit $R_i^\circ=S_i$ at every level.
\end{lemma}
\begin{proof}
Suppose a line $L$ disjoint from $S_0$ occurs just after $g$. Each edge on it has at least two top occurrences, since it is unmarked and has no bottom. Choose two over one oriented edge. They correspond to distinct oriented edges of $\Gamma$, since a specified occurrence of a given top can be used only once over a lifted edge. Orient the lower edges compatibly.

Lift $L$ to a line $\ell$ in the free tree of $B_0$. Each of the chosen occurrences gives a lift of $g$ from the universal tree of $\Gamma$, aligned over $\ell$ at the chosen edge. By the \hyperref[ht:predecessor]{line argument} in \sect{ht:limit} the two source lines map onto $\ell$. Relative to a fixed based lift of $g$, these two lifts differ from it by target translations $a,b\in F$, up to changing the source lifts. We have $aF_1\ne bF_1$. Otherwise an equivariant change by a source deck transformation would align the two isometric embeddings. The common oriented edge would then project to the same edge in $\Gamma$.

Pull both lines back through $k_0$ whole periods, counting the chosen
$g$ as the final step. In each history keep the embedding of the
target component already chosen and lift the preceding map as in
\sect{ht:limit}. This aligns the entire path of tops, including
excursions off the target line. At each step the two source ends
map onto the two target ends. Consequently each composite is a
lift of the representative of $\phi^{k_0}$ whose tightened image
of the initial line is $\ell$. Relative to the based composite the resulting translations $a',b'$ still lie respectively in $aF_1,bF_1$. Indeed, for based lifts $\widetilde g$ and $\widetilde r$ of the last map and of the preceding composite, respectively, a change by a deck transformation $\gamma$ before $g$ gives
\[
 a\widetilde g\,\gamma\widetilde r=a\,g_*(\gamma)\widetilde g\widetilde r,\qquad g_*(\gamma)\in F_1.
\]

Write $T_j$ for the minimal $F_j$-subtree of the free tree.
The based composite takes the orbit of a base vertex to an
$F_{k_0}$-orbit. Its whole image therefore lies in a bounded
neighbourhood of $T_{k_0}$, by cocompactness in the domain. Consequently
\[
                        \ell\ \subseteq\ a'T_{k_0}\cap b'T_{k_0}.
\]
Indeed both ends of $\ell$ belong to the boundary of each translated
tree, and the geodesic between them lies in the tree. Since $F_{k_0}$
is finitely generated, $T_{k_0}/F_{k_0}$ is finite. Two different
vertices of $\ell$ therefore project to the same pair of quotient
vertices. The elements carrying the first to the second in
$a'F_{k_0}(a')^{-1}$ and $b'F_{k_0}(b')^{-1}$ agree by freeness.
Conjugating this nonidentity element by $(a')^{-1}$ contradicts
\eqref{ht:mut}, since $(a')^{-1}b'\notin F_1$.
\end{proof}

\section{Forward transfer and contraction}\label{ht:forward}

For a fixed reduced path $w$ in $B_i$ let $\mu_i(w)$ be the limit
of its number of lifts to $S_i$ divided by $M$. This limit exists
by the choice of subsequence in \sect{ht:limit}. Fix $b$ greater
than the maximum pruning depth. In a typical limit the tops over a
lift of $w$ form a path. Its tightening is a lift of $[f_i(w)]$
since the target graph immerses in $B_{i+1}$. For $|w|$ sufficiently
large the tightened path has length greater than $2b$, by the uniform
quasi-isometric embeddings in \sect{ht:limit}. Its excursions outside
$R_{i+1}^\circ$ can only be initial and terminal segments of length
less than $b$. Thus after trimming it lies in $S_{i+1}$ by
Lemma~\ref{ht:nomissing}.

For fixed $w$ the \hyperref[ht:localrule]{finite neighbourhood argument}
applies at the initial vertex. All but $o(M)$ lifts give such a
trimmed path. Their starts remain distinct. Indeed the outgoing
verticals at the original starts have the same base label, even
at the step $g$, because $w$ has a specified initial vertex in
$B_i$. Two of them ending at one vertex would violate local
injectivity there. Tightening preserves endpoints, and after
trimming we can lift the deleted prefix backwards uniquely. Hence
\[
             \mu_{i+1}\big(\trim_b([f_i(w)])\big)\ \ge\ \mu_i(w).
\]
At least one level carries a positive limiting proportion of the
$M$ bottom edges. At that level the continuation argument of
\sect{ht:freq} gives arbitrarily long paths of positive frequency.
Transferring them through the finitely many steps to level zero
gives arbitrarily long such words there too. In particular
$D_0=2|E(S_0)|$ satisfies $\lim D_0/M>0$.

\step{Dichotomy} Write $\mu=\mu_0$. Take $\psi=\phi^m$ from Lemma~\ref{ht:flare}. Composing the transfer inequalities gives, for a fixed $B$ and all sufficiently long reduced words $w$,
\[
                \mu(\trim_B([\psi(w)]))\ge\mu(w).
\]
As in \sect{ht:freq}, end errors obey $B_{j+1}=C B_j+b$ where $C$ bounds the Lipschitz constants of the finitely many maps. All intermediate lengths tend to infinity with $|w|$ for this fixed number of steps.

Call $w$ frequent if $\mu(w)>0$. We claim that all sufficiently long frequent words satisfy
\begin{equation}\label{ht:contract}
                              |\psi(w)|\le |w|/4 .
\end{equation}
Otherwise choose an arbitrarily long frequent $w$ with $|\psi(w)|>|w|/4$. Lemma~\ref{ht:flare} gives $|\psi^2(w)|\ge 8|\psi(w)|-O(1)$, since $|w|<4|\psi(w)|$. Put $v=\trim_B([\psi(w)])$. It is frequent and $|\psi(v)|\ge8|v|-O(1)$, since only bounded end words were removed. Starting at $v$, iterate this argument. Each new word is at least three times as long and has frequency at least $\mu(w)$. Apply Lemma~\ref{ht:period} with the perimeter bound $C_*$ of this model. The stable length argument of \sect{ht:forest} contradicts this growth. This proves \eqref{ht:contract}.

\step{Few frequent words} Let $p(l)$ be the number of frequent words of length $l$. It is positive, since each subword of a frequent word is frequent. For each fixed $q$, successive applications of \eqref{ht:contract} with the bounded trims give
\[
             |\psi^q(w)|\le 4^{-q}l+O_q(1)
\]
for all sufficiently long frequent $w$ of length $l$. The intermediate trimmed words are still long for fixed $q$, since $\psi$ is a quasi-isometric embedding of the free group. As $\psi^q$ is injective, counting reduced words of length up to this bound gives
\[
                  \limsup_{l\to\infty}\frac{\log p(l)}{l}
                         \le 4^{-q}\log(2d-1).
\]
Letting $q$ grow gives zero.

\step{Branching creates many words} Suppose a positive proportion, at least $\delta>0$, of oriented edges of $S_0$ end at vertices of degree at least three along a subsequence. Start with a uniform oriented edge. Make $l-1$ further nonbacktracking steps, choosing uniformly and reversing only when forced by a leaf. The uniform distribution is stationary, since the transition matrix has column sums one. The expected number of branching choices is at least $\delta(l-1)$. Thus with probability at least $\delta/2$ there are at least $\delta(l-1)/2$ such choices.

Fix $l$ before letting $M$ grow. Stationarity bounds the probability
of a forced reversal by $O_l((n+1)/M)$. Each reduced word of length
$l$ with zero frequency has only $o(M)$ starts among the $D_0$
oriented edges, and there are only finitely many such words. Thus
for large $M$ some initial edge gives conditional probability at
least $\delta/3$ of a frequent word with no reversal and at least
$\delta(l-1)/2$ branching choices. From this edge the word determines
the whole path. Its conditional probability is at most
$2^{-\delta(l-1)/2}$ on this event. Consequently
\[
                   p(l)\ge (\delta/3)\,2^{\delta(l-1)/2}.
\]
This holds for every $l\ge2$, contradicting the subexponential
bound. Branching therefore occurs at only $o(M)$ oriented edges.
By rerooting, all components of $S_0$ in every typical limit
are lines.

\section{Counting the length twice}\label{ht:length}

We finish the proof of Theorem~\ref{ht:asc}. In a typical limit
each component of $S_0$ is a line by \sect{ht:forward}. Choose
a \hyperref[ht:predecessor]{predecessor line} at each step going back
through the $m$ periods defining $\psi$.

\step{A finite counting rule} For each oriented reduced path of length $l$ in $S_0$ of a finite complex, take the tops, tighten, and trim $b$ at each end. Repeat through the prescribed number of steps. Discard a path if any trimmed image is empty or fails to lie in the next $S_i$. Call the final path its output. For fixed $l$ this rule is local and deterministic. Every surviving output has length at most $|\psi(w)|+C_0$, where $w$ is the initial label and $C_0$ is independent of $l$. This follows from the end error estimate in \sect{ht:forward}.

\step{Lower bound} In a typical limit each oriented edge of $S_0$ is crossed in its orientation by outputs of at least $l-2C_1$ distinct initial paths, for a uniform $C_1$. To see this, take its history of lines and orient successively so the maps preserve the chosen forward ends. Between consecutive lines use the top map followed by projection of the bounded hanging trees onto their roots. These maps are uniform quasi-isometries of lines. Their finite composite is coarsely onto, so some source vertex maps within bounded distance of the chosen edge. Use coordinate zero there.

Let $s$ be the number of steps in the $m$ periods, $L$ a common
Lipschitz bound for the projected maps and $d_0$ the maximum pruning
depth. At each step the tightened path has the original image endpoints.
Projection moves these by at most $d_0$, and trimming changes
them by $b$ along that path. Thus the errors relative to the
successive projected images are bounded by
\[
                 E_0=0,\qquad E_{i+1}=LE_i+d_0+b .
\]
The uniform lower bounds for the quasi-isometries ensure that all
intermediate intervals survive for sufficiently large $l$, since
$s$ is fixed. Put $E=E_s$.

Give the target line coordinate zero at the initial vertex of the
chosen oriented edge. Write $u$ for the composite and take $R\ge1$
bounding its increments and $|u(0)|$. Suppose
$|u(j)-u(0)|\ge |j|/A-C$. For $j>A(C+2R+E+2)$ we have
$u(j)>E+1$. Indeed $|u(j)|>R+E+1$, and if $u(j)$ were negative,
a later value would lie within $R$ of zero since $u$ preserves
the forward end. This contradicts the same lower bound. Similarly
$u(-j)<-E-1$. Choose an integer $C_1$ above this threshold. For
$C_1\le j\le l-C_1$, the output from $[-j,l-j]$ therefore crosses
the chosen edge in its orientation. These initial intervals have
distinct starts on the source line.

\step{Contradiction}
Count pairs consisting of an initial path and an occurrence of an
oriented edge in its output. Fix $l$ sufficiently large that
\eqref{ht:contract} applies to frequent words of length $l$ and
$l-2C_1>l/4+C_0$. Let $T_l$ be the sum of the output lengths.

The lower bound at an output edge is decided in a ball of radius
depending only on $l$ and the model. Indeed each surviving letter
comes from a top occurrence over a preceding letter. Tracing back
$s$ times reaches an edge of the initial path at incidence distance
at most $2s$. We can list every length-$l$ path through these
edges and compute each output in a bounded ball, since each step
multiplies length by at most a fixed constant. Thus the
\hyperref[ht:localrule]{finite neighbourhood argument} gives
the lower bound at all but $o(M)$ oriented edges.

In the other direction, all but $o(M)$ initial oriented edges have
exactly one reduced continuation to length $l$, since their typical
limits are lines. Only $o(M)$ starts give a word of zero frequency.
The exceptional edges have boundedly many continuations of bounded
output length for this fixed $l$. Consequently
\[
       (D_0-o(M))(l-2C_1)\ \le\ T_l\
             \le\ D_0(l/4+C_0)+o(M).
\]
Divide by $D_0$ and let $M$ tend to infinity. Since $\lim D_0/M>0$,
this contradicts the choice of $l$. Thus $M=O(n+1)$.
By \eqref{ht:cost} and the \hyperref[fill:single]{criterion for one
subgroup} in \sect{fill:criterion}, $H$ is quasiconvex.\hfill$\square$

\needspace{15\baselineskip}
\section{Partial ascending HNN extensions}\label{ht:partcase}
For the splitting in \eqref{bridge:split} we can apply
Theorem~\ref{ht:asc} after enlarging the ambient group. We use
the resulting criterion in Corollary~\ref{geom:oneside}.

\begin{corollary}\label{ht:partial}
Let $G$ be a word-hyperbolic partial ascending HNN extension of a finite-rank free group, with the associated monomorphism defined on a free factor. Then every finitely generated subgroup of finite height is quasiconvex in $G$.
\end{corollary}
\begin{proof}
By Chong--Wise \cite[Theorem~1.1 and Corollary~5.13]{htCW}, embed $G$ in an ascending HNN extension of a finite-rank free group which is hyperbolic relative to $G$. The overgroup is hyperbolic since $G$ is hyperbolic, and $G$ is undistorted, hence quasiconvex there \cite[Corollary~2.41 and Lemma~5.4]{htOs}. Apply the height and restriction argument of \sect{ht:rank} with Theorem~\ref{ht:asc}.
\end{proof}

\step{Subgroups of mapping tori}
More generally, let $G$ be a hyperbolic subgroup of a mapping
torus of a free group monomorphism. Every finitely generated
subgroup of finite height in $G$ is quasiconvex. If $G$ is free
this is immediate. Otherwise by Linton \cite[Theorem~1.1]{niLT}, $G$ is locally relatively quasiconvex with respect to a finite collection of mapping tori of finite-rank free groups. These peripherals are undistorted in $G$ \cite[Lemma~5.4]{htOs}, hence hyperbolic. For a finitely generated $H$ of finite height the induced peripheral groups $H\cap gPg^{-1}$ are finitely generated by \cite[Theorem~9.1]{htHru} and \cite[Theorem~1.1]{htOs}, and have finite height in $gPg^{-1}$ by restriction. Theorem~\ref{ht:asc} makes them undistorted there. By Hruska \cite[Theorem~10.5]{htHru}, $H$ is undistorted in $G$, hence quasiconvex.

\endgroup

\chapter{Hanna Neumann inequalities}\label{ch:hn}

\section{Intersections and the join}\label{hn:start}

Finite height bounds the number of cosets whose stabilizers
have infinite common intersection. How large can the intersections
themselves be? Suppose two subgroups of a free group each have rank four.
Their intersection has rank at most ten. What if together they generate
a group of rank five? Then the rank is at most three, and three is possible.

Write $\beta(H)=b^{(2)}_1(H)$ for the first $L^2$-Betti number of $H$.
For a free group of finite rank this is the \emph{reduced rank},
$\max\{0,\rank H-1\}$. Given subgroups $A,B\le G$, put
$L_g=A\cap gBg^{-1}$. We take one $g$ in each double coset $AgB$.
A change of representative conjugates $L_g$ in $A$.

\begin{theorem}\label{hn:main}
Let $G$ be torsion-free, hyperbolic, locally quasiconvex and virtually
compact special. For finitely generated $A,B\le G$ we have
\begin{equation}\label{hn:product}
 \sum_{AgB\in A\backslash G/B}\beta(L_g)\ \le\ \beta(A)\beta(B).
\end{equation}
\end{theorem}

The coefficient one in \eqref{hn:product} is sharp. Take $A=B=G$
free of rank two. There is just one double coset and both sides
equal one. For free groups \eqref{hn:product} is the strengthened
Hanna Neumann inequality, proposed by W.~D.~Neumann
\cite[Question~2.2]{hnWalter} and proved independently by Friedman
and Mineyev \cite{hnFr,hnMineyev}.
If $G=\pi_1X$ and $X$ has negative immersions, the hypotheses
follow from Theorem~\ref{ni:main} and local indicability
(\sect{ni:secNI}). Corollary~\ref{model:positive} gives a
group-theoretic criterion.
For surface groups see
Antol\'in--Jaikin-Zapirain \cite{hnAJ}. For limit groups and a class of
graphs of free groups with cyclic edge groups see Fisher--Morales
\cite{hnFM}.

The \emph{join} of $A$ and $B$ is $\langle A,B\rangle$. In the next theorem we count double cosets in the join. The \hyperref[hn:outside]{second example} in \sect{hn:join} shows why the ambient group matters.

\begin{theorem}\label{hn:sharp}
Under the hypotheses of Theorem~\ref{hn:main}, suppose further that
$G=\langle A,B\rangle$ and $A\cap B\ne1$. Put $a=\beta(A)$, $b=\beta(B)$
and $d=\beta(G)$. If the sum is positive, then
\begin{equation}\label{hn:cap}
 \sum_{AgB\in A\backslash G/B}\beta(L_g)
 \ \le\ \max\{xy:1\le x\le a,\ 1\le y\le b,\ x+y=a+b-d+1\},
\end{equation}
where $x,y$ are integers. In particular, equality in
\eqref{hn:product} with $ab>0$ forces $d=1$.
\end{theorem}

In the opening example take the join as ambient group. If the
intersection has rank at least two then $a=b=3$ and $d=4$, so
$x+y=3$. Thus the reduced rank is at most $1\cdot 2=2$. We
\hyperref[hn:sharpness]{attain this bound} in \sect{hn:join}.

In a regular cover of a rose we intersect one subgraph with all
translates of another. Lemma~\ref{hn:translate} bounds the sum of
the dimensions of the cycle spaces. We give two proofs of the lemma
in \sect{hn:count}, by maximum excess and by
\hyperref[hn:rows]{generic rows}. Quotienting by one line at a time
gives the join bound in \sect{hn:join}.

For general $G$ we need one finite cover in which the homology of
each intersection survives (\sect{hn:hall} and \sect{hn:geometry}).
Using this same cover, \sect{hn:marks} gives a second proof of both
theorems by matching pairs of marks as in Dicks's proof for
\hyperref[bridge:free]{free groups}. It counts each coordinate separately and
can \hyperref[hn:square]{improve} \eqref{hn:gain} by using the span
of the intersection images \eqref{hn:spanbound}.

\section{Two graphs in one cover}\label{hn:graphs}

For free groups it suffices to consider finite rank. Indeed the
generators of $A,B$ use only finitely many basis letters, and the
free factor on these letters is malnormal. Thus every $g$ with
$L_g\ne1$ already belongs to this free factor.

Let $X$ be a rose with fundamental group $G$ free of finite rank.
Represent $A$ and $B$ by their finite based core graphs $Y_0,Z_0$
over $X$. Pair missing directions of each label to complete each
graph to a finite cover. Take a connected finite regular cover
$X_N\to X$ dominating both completions, where $N\triangleleft G$.
Write $Q=G/N$ and use a bar to denote the image in $Q$.
Let $Y,Z$ be the components over $Y_0,Z_0$ through a common lift
of the basepoint. Their degrees are respectively
$u=|\bar A|$ and $v=|\bar B|$, by path lifting.

\step{Count twice} Given $(y,z)\in Y\times_X Z$, there is a unique
$\gamma\in Q$ with $y=\gamma z$. Thus
\[
 \coprod_{\gamma\in Q} Y\cap\gamma Z
       \ \cong\ Y\times_X Z\ \longrightarrow\ Y_0\times_X Z_0
\]
is a cover of degree $uv$. Write $\bar r$ for reduced rank, added over
the components of a graph. Then
\begin{equation}\label{hn:graphsformula}
 \sum_{\gamma\in Q}\bar r(Y\cap\gamma Z)
       =uv\sum_{AgB\in A\backslash G/B}\beta(L_g).
\end{equation}
Indeed reduced rank multiplies by the covering degree, also for trees
and circles. The components of the fibre product of the full subgroup covers
correspond to the double cosets, with groups conjugate to $L_g$.
Passing to the cores loses no cyclically reduced circuits. Nor can two
components of the core product be joined by an extra reduced path,
since its projections would be reduced paths between core vertices.

\step{Which cycles?} With ordinary rational coefficients a circle
would count once. We want it to count zero. Recall from
\sect{nph:towers} that for a locally indicable group $G$ (each nontrivial finitely generated subgroup maps onto $\Z$) we take
$D=D_G$ to be the division closure of $\Q G$ in the affiliated operators.
For $H\le G$, let $D_H$ be the division subring generated by $\Q H$.
Use $D_H$ as a right $H$-module by multiplication and take dimensions
on the left. Thus $\dim_{D_H} H_1(H;D_H)=\beta(H)$
for $H$ finitely generated. Extending scalars to $D$ preserves this
dimension.

Put $\Delta=D_N$ and use the coefficient system on $X_N$ coming
from $N$, restricted to each subgraph. Its first homology on a
connected subgraph has dimension the reduced rank. Indeed for a
nontrivial loop $h$ the element $h-1$ is invertible, so $H_0$ vanishes
and we use Euler characteristic.

Let $U,V$ be the cycle spaces of $Y,Z$ inside $H_1(X_N;\Delta)$.
Their $\Delta$-dimensions are $u\beta(A)$ and $v\beta(B)$. A graph
has no two-boundaries, so intersecting the cycle spaces amounts to
intersecting supports. With the action on coefficients in \sect{hn:count},
\[
 H_1(Y\cap\gamma Z;\Delta)=U\cap\gamma V.
\]
Thus it remains to bound the sum of the dimensions of these intersections.

\section{Counting translates}\label{hn:count}

Let $G$ now be a finitely generated locally indicable group.
Keep the notation $D,D_H$ for its division rings.
Let $N\triangleleft G$ have finite index $n$. Set $Q=G/N$ and $\Delta=D_N$. We have
\[
 D=\bigoplus_{\gamma\in Q}\Delta g_\gamma
\]
where $g_\gamma$ is any lift of $\gamma$. Indeed the sum is direct by coset independence and is a ring by normality. Right multiplication by a nonzero element is injective, hence onto by finite left dimension. This proves equality. In particular $[D_P:\Delta]=[P:N]$ for $N\le P\le G$.

\noindent Given $\gamma\in Q$ and a $\Delta$-subspace $V$ of a left $D$-space, put $\gamma V=g_\gamma V$. This is well defined since $N$ acts by $\Delta$-scalars. Each lift acts semilinearly since $g(\lambda w)=(g\lambda g^{-1})gw$ and $g\Delta g^{-1}=\Delta$.

\begin{lemma}[Counting translates]\label{hn:translate}
For $\Delta$-subspaces $U,V$ of a finite-dimensional $D$-space $W$, with dimensions taken over $\Delta$,
\begin{equation}\label{hn:basic}
\boxed{\displaystyle\sum_{\gamma\in Q}\dim(U\cap\gamma V)\le\dim U\dim V.}
\end{equation}
\end{lemma}

\begin{proof}
Fix $V$. Among the $\Delta$-subspaces $X$ of $W$ maximize $f(X)=\sum_\gamma\dim(X\cap\gamma V)-\dim X\dim V$. The intersection formula for dimension gives
\[
                  f(X)+f(Y)\le f(X+Y)+f(X\cap Y),
\]
since $(X\cap Z)+(Y\cap Z)\subseteq (X+Y)\cap Z$. Hence sums of maximizers are maximizers. The possible values of $f$ form a finite set of integers. A maximizer of greatest dimension therefore contains all maximizers. Translation permutes the summands and preserves dimension, so this largest maximizer is invariant. Being closed under $\Delta$ and all lifts, it is a $D$-space. If nonzero it has dimension at least $n$ over $\Delta$, so $f(X)$ is at most $n\dim V-n\dim V=0$. Finally $f(0)=0$.
\end{proof}

This is the maximum excess argument of Friedman \cite{hnFr} applied to
subspaces. To use it for graphs, identify
$H_1(X_N;\Delta)$ with $H_1(X;D)$ by the chain isomorphism
\[
 \Delta\otimes_{\Q N} C_*(\widetilde X;\Q)
       \ \longrightarrow\ D\otimes_{\Q G} C_*(\widetilde X;\Q).
\]
Indeed multiplication identifies $\Delta\otimes_{\Q N}\Q G$ with $D$.
Left multiplication by $g$ on the right corresponds on the left to
$w\otimes c\mapsto gwg^{-1}\otimes gc$. This is precisely the deck
translation with the induced change of coefficients.
Now \eqref{hn:graphsformula} and Lemma~\ref{hn:translate} give
\eqref{hn:product} for free groups on division by $uv$.

\step{One line at a time} We can improve \eqref{hn:basic} by measuring how much dimension is lost under extension of scalars.
Suppose $A,B\le G$ and $U,V$ are stable under $A,B$, respectively. Use bars for
images in $Q$ and put $u=|\bar A|$, $v=|\bar B|$. Then $U$ is a space
over $D_{AN}$ and $V$ over $D_{BN}$. For this calculation put
\[
 a=\dim_{D_{AN}}U,\quad b=\dim_{D_{BN}}V,\quad e=\dim_D(DU+DV).
\]
Write $\alpha=a-\dim_D DU$ and $\eta=b-\dim_D DV$. Both are
nonnegative since a basis over the smaller ring spans over the larger one.
We claim
\begin{equation}\label{hn:line}
\frac{1}{uv}\sum_{\gamma\in Q}\dim_\Delta(U\cap\gamma V)
                   \le a+b-e+\alpha\eta.
\end{equation}

We induct on $e$. If all intersections vanish there is nothing to prove
since $e\le a+b$. Otherwise choose $0\ne w\in U\cap gV$ and take the
line $L=Dw$. Put
\[
 s=\dim_{D_{AN}}(U\cap L),\qquad t=\dim_{D_{BN}}(V\cap L).
\]
Both numbers are positive, since $w\in U$ and $g^{-1}w\in V$ lie on $L$.

Each translate preserves $L$. The part of $U\cap\gamma V$ on the line
is $(U\cap L)\cap\gamma(V\cap L)$. Summed over $\gamma$ and divided
by $uv$, this contributes at most $st$ by \eqref{hn:basic}. The image in $W/L$ lies
in the intersection of the images, so induction applies there.

In the quotient $a,b,e$ become $a-s,b-t,e-1$. Both $DU$ and $DV$
lose exactly one dimension over $D$. Thus the new differences are
$\alpha'=\alpha-(s-1)$ and $\eta'=\eta-(t-1)$. Adding the two bounds gives
\[
 \begin{aligned}
 st+(a-s)+(b-t)-(e-1)+\alpha'\eta'
    &=a+b-e+(s-1)(t-1)+\alpha'\eta'\\
    &\le a+b-e+\alpha\eta .
 \end{aligned}
\]
Indeed $\alpha\eta=(\alpha'+s-1)(\eta'+t-1)$ and both cross terms
are nonnegative. This proves \eqref{hn:line}.

\step{Back to graphs} In \sect{hn:graphs} the lifts of loops in $Y_0$
show that $\bar A$ preserves $Y$. Thus $A$ preserves $U$, and
similarly $B$ preserves $V$. The same chain isomorphism as above,
applied to $Y\to Y_0$, identifies $U$ with $H_1(A;D_{AN})$. Indeed
multiplication identifies $\Delta\otimes_{\Q(A\cap N)}\Q A$ with
$D_{AN}$, using one lift in $A$ of each element of $\bar A$.
Consequently $DU$ is the image of $H_1(A;D)$ in $H_1(G;D)$, and
likewise for $B$. Now \eqref{hn:graphsformula} and \eqref{hn:line}
give \eqref{hn:gain} directly. For free groups continue with \hyperref[hn:spanproof]{the spanning argument}
in \sect{hn:join}.

\step{A second proof of Lemma~\ref{hn:translate}}\phantomsection\label{hn:rows}
We can also separate the summands by generic rows, as in Friedman
\cite[\S2.7]{hnFr}. The idea of permuting the variables along with
the coordinates occurs in Dicks \cite[Appendix, proof of Theorem~1.12]{hnFr}
and in Jaikin-Zapirain \cite[\S6 and proof of Theorem~7.2]{hnProjection}.

Let $m=\dim_\Delta V>0$. Take the free abelian group $Z$ on
$z_{j,\gamma}$ for $1\le j\le m$, $\gamma\in Q$, with $G$ acting
by $gz_{j,\gamma}g^{-1}=z_{j,\bar g\gamma}$. The group $Z\rtimes G$
is locally indicable, by projecting to $G$ or working in $Z$.
Put $\mathcal D=D_{Z\rtimes G}$ and $E=D_{Z\times N}$.
The variables are central in $E$. Using the coset decompositions
of $\mathcal D$ over $E$ and $D$ over $\Delta$, identify
\[
 T=\mathcal D\otimes_\Delta V
   =\bigoplus_{\gamma\in Q} E\otimes_\Delta(\gamma V),
 \qquad
 \mathcal D\otimes_D W=E\otimes_\Delta W .
\]
In the first identification $e g_\gamma\otimes v$ goes to
$e\otimes g_\gamma v$ in position $\gamma$. Thus the rows
\[
 T\longrightarrow E\otimes_\Delta W,\qquad
 (x_\gamma)_\gamma\longmapsto \sum_\gamma z_{j,\gamma}x_\gamma
\]
are $\mathcal D$-linear. Indeed they are $E$-linear and $g$ carries
$e\otimes w$ in position $\gamma$ to $geg^{-1}\otimes gw$ in
position $\bar g\gamma$, permuting the variables in the same way.

Each row decreases the $\mathcal D$-dimension of the remaining
kernel if it is positive. To see this, let $Z_{<j}$ be generated by
the variables in the earlier rows. In $\Delta$-bases of $\gamma V$
and $W$ the earlier equations are defined over $D_{Z_{<j}\times N}$.
Scalar extension is exact, so a nonzero kernel has a nonzero vector
defined over this smaller ring. In some coordinate the next row
on this vector is $\sum_\gamma c_\gamma z_{j,\gamma}$ with
$c_\gamma$ in the smaller ring, not all zero. This is nonzero by
coset independence (\sect{nph:towers}), since the new variables
represent distinct right cosets of $Z_{<j}\times N$.

Since $\dim_{\mathcal D}T=m$, the $m$ rows together are injective.
Restricting gives an $E$-linear injection
\[
 \bigoplus_{\gamma\in Q}E\otimes_\Delta(U\cap\gamma V)
          \ \longrightarrow\ (E\otimes_\Delta U)^m .
\]
Comparing dimensions over $E$ proves \eqref{hn:basic}.

\section{What survives in a finite cover}\label{hn:hall}

In a $2$-complex homologous cycles can have different supports.
We need a single finite cover in which each of a prescribed finite
list of intersections contributes its full homology dimension.

Say that $G$ has the \emph{$L^2$-Hall property} if each finitely generated
$H\le G$ is contained in a subgroup $P$ of finite index in $G$ such that
\[
                        H_1(H;D)\longrightarrow H_1(P;D)
\]
is injective. Such a $P$ is called a \emph{witness} for $H$. Every intermediate subgroup of
finite index in $G$ is again a witness, by factoring this map.
For this use of the Hall property see \cite{hnAJ,hnFM}.

In this section and \sect{hn:join} suppose $G$ is finitely generated,
locally indicable and has the $L^2$-Hall property. Suppose also that
intersections of finitely generated subgroups are finitely generated,
and that their products are separable. This means that
an element outside a product can be separated from it in a finite quotient.
We verify all these assumptions in \sect{hn:geometry}.

Compute with a fixed free resolution of $\Q$ over $\Q G$, restricted to the subgroups. Write $W=H_1(G;D)$, finite dimensional since $G$ is finitely generated. For $H\le G$ let $I(H)$ be the image of $H_1(H;D_H)$ in $W$ by inclusion of groups and coefficients. It is a $D_H$-space. Then
\[
       I(H)\subseteq I(K)\quad(H\le K),\qquad I(gHg^{-1})=gI(H).
\]
Indeed on chains the conjugation map is $x\otimes c\mapsto gxg^{-1}\otimes gc$, which becomes $gx\otimes c$ in the ambient complex. If $H\le K$ and $[K:H]$ is finite the natural map is an isomorphism
\begin{equation}\label{hn:shap}
H_1(H;D_H)\ \xrightarrow{\ \simeq\ }\ H_1(K;D_K)
\end{equation}
over $D_H$. Indeed, group the coset summands for the normal core
of $H$ in $K$ to obtain
\[
                     D_K=\bigoplus_{Hr\in H\backslash K}D_H r.
\]
Thus multiplication gives an isomorphism
$D_H\otimes_{\Q H}\Q K\to D_K$ of $(D_H,\Q K)$-bimodules.
Tensoring with the restricted resolution gives the inclusion map
on chains and proves \eqref{hn:shap} in every degree. In particular
$I(H)=I(K)$ and restriction of scalars from $D_K$ to $D_H$
multiplies dimensions by $[K:H]$.

\step{Hall witnesses} For $H$ finitely generated and $H\le P\le G$ with $[G:P]$ finite, consider
\[
 D_P\otimes_{D_H}H_1(H;D_H)\longrightarrow H_1(P;D_P)
 \xrightarrow{\ \simeq\ } W .
\]
The second arrow is \eqref{hn:shap}. The source of the first is $H_1(H;D_P)$ of dimension $\beta(H)$ over $D_P$. The first arrow is injective exactly when it is so after extending scalars to $D$. The composite has image $D_P I(H)$, giving the equivalent test
\begin{equation}\label{hn:halltest}
\dim_{D_P} D_P I(H)=\beta(H).
\end{equation}
In \eqref{hn:shap} the coefficients change from $D_H$ to $D_K$.
The Hall injection uses $D$ on both sides. For each finitely
generated $H$ choose a witness $P_H$.

\step{One regular cover} Fix finitely generated $A,B\le G$. Take finitely many distinct double cosets $AgB$. We choose $N\triangleleft G$ of finite index with $N\le P_A\cap P_B$ so that the double cosets remain distinct in $Q=G/N$ and, for each listed representative $g$,
\begin{equation}\label{hn:separate}
R_g=AN\cap gBNg^{-1}\le P_{L_g}.
\end{equation}
Start with $N$ normal of
finite index inside all the specified witnesses. Fix a listed $g$
and put $C=gBg^{-1}$ and $H=A\cap P_{L_g}$. Then $H$ has finite
index in $A$ and contains $A\cap C$. For each of the finitely many
cosets $a_0H\ne H$ in $A$ we have $1\notin a_0HC$. Both $H$ and $C$
are finitely generated. By product separability we may shrink $N$
so that it misses all these sets. If $z\in A\cap CN$ lies in $a_0H$,
write $z=nc$ with $n\in N$, $c\in C$. Then $n=zc^{-1}\in a_0HC$,
so $a_0H=H$. Hence
\[
              AN\cap CN=(A\cap CN)N\le HN\le P_{L_g}.
\]
For distinct listed cosets $Ag_iB,Ag_jB$ also separate
$g_i g_j^{-1}$ from $A(g_jBg_j^{-1})$. All these requirements
persist on passing to a smaller normal subgroup of finite index.

As before, $a=\beta(A)$ and $b=\beta(B)$. Put $U=D_{AN}I(A)$, $V=D_{BN}I(B)$, $u=|\bar A|$, $v=|\bar B|$, using bars for images in $Q$. By \eqref{hn:halltest},
\[
                      \dim_\Delta U=ua,\qquad\dim_\Delta V=vb.
\]
For each listed $g$, the space $U\cap gV$ contains $I(L_g)$ by
inclusion and conjugation. It is a $D_{R_g}$-space since $gV$
is a space over $gD_{BN}g^{-1}=D_{gBNg^{-1}}$. By \eqref{hn:separate}, $R_g$ is itself a witness for $L_g$.
Thus $\dim_{D_{R_g}}D_{R_g}I(L_g)=\beta(L_g)$ by \eqref{hn:halltest}. With $c_g=|R_g/N|$, restriction of scalars gives
\[
          \dim_\Delta(U\cap gV)\ \ge\ \dim_\Delta D_{R_g}I(L_g)=c_g\beta(L_g).
\]

\step{The cancellation}
The stabilizer of $\bar g$ for the action $(p,q)\cdot z=pzq^{-1}$
of $\bar A\times\bar B$ projects bijectively onto
$\bar A\cap\bar g\bar B\bar g^{-1}=R_g/N$. Thus there are $uv/c_g$
elements of $\bar A\bar g\bar B$, and each gives the same dimension
of $U\cap\gamma V$, by $A$- and $B$-invariance. The contribution of
this double coset is at least
\[
               \frac{uv}{c_g}\,c_g\beta(L_g)=uv\beta(L_g).
\]
Summing over the chosen list of distinct double cosets gives
\begin{equation}\label{hn:sum}
\sum_{\rm list}\beta(L_g)
 \le\frac1{uv}\sum_{\gamma\in Q}\dim_\Delta(U\cap\gamma V)
 \le ab .
\end{equation}
The last step uses \eqref{hn:basic} with $\dim_\Delta U=ua$ and $\dim_\Delta V=vb$. Taking the supremum over finite lists proves
the product bound. In particular there are only finitely many positive
terms since they are integers. Cyclic intersections contribute zero.

The factor $c_g$ can exceed $|\overline{L_g}|$. For instance take the free group $G=F(p,q,c,d)$, $A=\langle p,q,c\rangle$, $B=\langle p,q,d\rangle$. Map $p,q$ to zero and $c,d$ to the generator of $\Z/m\Z$, $m>1$. For the identity coset all three groups $A,B,L_1$ are free factors with witness $G$ by inclusion of rose chains. Here $c_1=m$ while $|\overline{L_1}|=1$.

\section{The rank of the join}\label{hn:join}

For general $G$ as in \sect{hn:hall}, apply \eqref{hn:line} to the middle expression of \eqref{hn:sum}. As $D$-spaces, $DU$ and
$DV$ are just the images of $H_1(A;D)$ and $H_1(B;D)$ in $W$.
In particular neither space depends on the finite cover. Thus
$e=\dim_D(DU+DV)$ is fixed, and $\alpha,\eta$ are the kernel dimensions
of the maps from $H_1(A;D)$ and $H_1(B;D)$ to $W$, respectively. Taking the supremum over finite lists gives
\begin{equation}\label{hn:gain}
\sum_{AgB\in A\backslash G/B}\beta(L_g)+e
             \le a+b+\alpha\eta .
\end{equation}

\step{Why the images span}\phantomsection\label{hn:spanproof}
Suppose $1\ne h\in A\cap B$. In the bar resolution write $[g]$ for
the generator with boundary $g-1$. Modulo two-boundaries put
\[
                   z(g)=[g]-(g-1)(h-1)^{-1}[h].
\]
These are cycles. They span $W$, since the correction terms cancel
in any cycle. The relation $[xy]=[x]+x[y]$ gives
$z(xy)=z(x)+xz(y)$. For $g\in A$ or $B$ we have $z(g)\in DU$ or
$DV$ respectively. Thus $e=\beta(G)$ when $G=\langle A,B\rangle$.

We may even adjoin generators $g$ with $L_g\ne1$. Indeed if
$1\ne x=gyg^{-1}$ with $x\in A$ and $y\in B$, apply the identity to
$xg=gy$ to obtain $(1-x)z(g)=z(x)-gz(y)$. Now $1-x$ is invertible.
We still require the initial common element $h$.

\step{A numerical bound}
Suppose the intersection sum is positive. By \eqref{hn:graphsformula} for graphs, or \eqref{hn:sum} for a list containing a positive term, some $U\cap gV$
is nonzero. Hence $DU$ and $DV$ have a common line, so
\[
 \alpha\le a-1,\qquad\eta\le b-1,\qquad \alpha+\eta\le a+b-e-1 .
\]
We may increase the two integers within these bounds until the last
inequality is an equality, since $e\ge1$. Adding one to the resulting
integers gives $x,y$. Then $a+b-e=x+y-1$ and $\alpha\eta\le(x-1)(y-1)$. Thus \eqref{hn:gain} gives
\[
 \sum_{AgB\in A\backslash G/B}\beta(L_g)
 \le\max\{xy:1\le x\le a,\ 1\le y\le b,\ x+y=a+b-e+1\}.
\]
Equality in \eqref{hn:product} with $ab>0$ requires $x=a$ and $y=b$, so $e=1$.

\step{Which group do we count in?} For $G$ as in Theorem~\ref{hn:main} take a set $T$ of representatives of the double cosets with $L_g\ne1$, including cyclic intersections. This is finite by \sect{hn:geometry}. If $T=\varnothing$, the sum is zero. Otherwise choose $t\in T$ and set
\[
 B'=tBt^{-1},\qquad J=\langle A,B',Tt^{-1}\rangle .
\]
Now $A\cap B'=L_t\ne1$. The bijection $AgB\mapsto Agt^{-1}B'$ preserves each intersection. All relevant new cosets have representatives in $J$ and their equivalence uses only $A,B'\le J$. Thus the sum for $A,B'$ in $J$ equals the sum for $A,B$ in $G$. Apply \eqref{hn:gain} in $J$, computing both kernel dimensions there. Indeed $J$ inherits local indicability, the intersection and separation assumptions, and Hall by intersecting a witness with $J$, factoring the map and using faithful scalar extension from $D_J$ to $D$.

In particular, suppose $G$ is free and the sum attains $ab>0$.
In $J$ the extra generators in $Tt^{-1}$ each have nontrivial
intersection for the new pair. The spanning argument therefore gives
$e=\beta(J)$, and equality forces $\beta(J)=1$. Thus $J$ has
rank two. Before conjugating $B$ we obtain the sharp bound
\[
          \rank\langle A,B,T\rangle=\rank\langle J,t\rangle\le3 .
\]

\step{Two examples} In $G=A*\langle t\rangle$ with $A$ free of rank two and $B=t^{-1}At$, malnormality leaves only the coset of $t$. Thus the sum in $G$ equals $ab=1$ and both kernels vanish by free-factor inclusion. Yet $\beta(G)=2$ while $J=A$. Here $\langle A,B,T\rangle=G$
has rank three.

\phantomsection\label{hn:outside}Even if $A\cap B\ne1$, replacing the ambient group by the join can change the sum. In the free group $G=F(p,q,t)$ take $A=\langle p,q\rangle$ and $B=\langle p,t^{-1}pt,t^{-1}qt\rangle$. The ordinary join $J_0=A*t^{-1}At$ has rank four. In the core product with the $A$-rose the connecting $t^{-1}$-edge disappears, leaving a based $p$-circle and a two-petal rose represented by $t\notin J_0$. The sum is zero in $J_0$ and one in $G$. Here $a+b=3=\beta(J_0)$ and $A$ is a free factor of $J_0$, so counting in $G$ instead of $J_0$ in the join bound would fail.

\step{Sharpness in free groups}\phantomsection\label{hn:sharpness} Write $F_j$ for the free group of rank $j$. Fix positive integers $a,b,d$ for which the set in \eqref{hn:cap} is nonempty. For a pair $x,y$ attaining its maximum, take in $F=F(p,q)$ the kernels $A_0,B_0$ of the $p$- and $q$-exponent maps modulo $x,y$ respectively. Using separate free factors, possibly trivial, put
\[
 G=F*F_{a-x}*F_{b-y},\qquad A=A_0*F_{a-x},\quad B=B_0*F_{b-y}.
\]
The join contains $p,q$ and both new factors. Hence it is $G$, and $\beta(G)=1+a-x+b-y=d$. The indices give $\beta(A)=a,\beta(B)=b$. By normal forms the intersection is $A_0\cap B_0$, of index $xy$ in $F$ by the product map. Thus the single identity term attains the maximum. In the opening example take $x=1$ and $y=2$. Adjoin two new letters to $A_0$ and one to $B_0$. They generate a group of rank five and intersect in an index-two subgroup of the original rank-two group.

More generally suppose the ranks of the two subgroups are $h,k$ with
$2\le h\le k$ and their join has rank $v$. Write $i=h+k-v$. If $i=0$,
the epimorphism $A*B\to\langle A,B\rangle$ is an isomorphism by Hopficity.
For $i>0$ the rank of the intersection is at most
\[
 1+\begin{cases}
      \lfloor i^2/4\rfloor & i\le 2(h-1),\\
      (h-1)(i-h+1) & i\ge 2(h-1).
    \end{cases}
\]
Trivial and cyclic intersections satisfy the bound. Otherwise
the identity double coset contributes positively, so \eqref{hn:cap}
gives positive integers $x,y$ with $x+y=i$. In particular $i\ge2$.
Maximize $x(i-x)$ subject to $1\le x\le h-1$ and $1\le i-x\le k-1$.
Take $x=\min\{\lfloor i/2\rfloor,h-1\}$. This is the upper boundary
proposed by Soroko \cite[Conjecture~1.3]{hnSor}. The examples above
attain it for $i\ge2$. For $i=0,1$ take two basis subsets sharing $i$
letters. For the intermediate ranks see \cite[Theorem~1.1]{hnSor}.

\section{The Hall property}\label{hn:geometry}

Theorems~\ref{hn:main} and~\ref{hn:sharp} are immediate for $G=1$.
Let $G\ne1$ satisfy the hypotheses of Theorem~\ref{hn:main}.
Theorem~\ref{model:vclosed} gives the $L^2$-Hall property by the
argument at the end of \sect{model:hall}. The following direct
construction gives a single cover that works over every field
(\hyperref[hn:allfields]{\S\ref*{hn:apps}}).
Which cells of the subgroup cover must we retain to keep a cycle
from becoming a boundary in the finite cover?

\step{Intersections}\phantomsection\label{hn:intersections} Finitely generated subgroups $U,V$ of $G$ are quasiconvex. A geodesic between points of $U\cap V$ stays close to both subgroups. For $u\in U,v\in V$ close to the same point of the geodesic, there are only finitely many possibilities for $u^{-1}v$. Fix one pair $u_0,v_0$ per value. Then $uu_0^{-1}=vv_0^{-1}\in U\cap V$ is uniformly close to that point. Thus the intersection is quasiconvex and finitely generated. Quasiconvex subgroups are separable by Haglund--Wise \cite[Theorem~1.3 and Lemma~7.5]{fillHW}, and their products by Minasyan \cite[Theorem~1.1]{hnMin}.

Only finitely many $UgV$ have $U\cap gVg^{-1}\ne1$. Indeed, take $1\ne h$ in this intersection. In a Cayley graph with $\delta$-thin triangles, consider the quadrilateral $1,g,h^ng,h^n$. Since $h$ has infinite order, the midpoint of $[1,h^n]$ eventually lies farther than $2\delta$ from the sides of length $|g|$, hence within $2\delta$ of $[g,h^ng]$. Quasiconvexity of $U$ and $gV$ gives a representative $u^{-1}gv$ of uniformly bounded length.

\step{Local indicability} The proof of Corollary~\ref{model:positive}
gives local indicability directly from the geometric hypotheses.
We use the finite-index free-by-$\Z$ subgroup $G_0$ and the
presentations \eqref{hn:pres} from that proof.

\step{What to keep} Let $Z$ be the complex of \eqref{hn:pres} for $G_0$ and let $Z_K$ denote its based cover for $K\le G_0$. Call the rose edges horizontal and the $t$-edges vertical. Each $X$-edge is the bottom of one rectangle. Each vertex has one outgoing vertical edge.

Fix a finitely generated $H\le G_0$. Start in $Z_H$ with a finite connected graph $\Gamma$ carrying based generating loops. The $X$-rose is $\pi_1$-injective by the HNN normal form.
Thus the components $E$ of the full $X$-subgraph correspond to
$HgF(X)$ in $G_0$ and have fundamental groups conjugate to
$H\cap gF(X)g^{-1}$. By the \hyperref[hn:intersections]{intersection
argument} only finitely many $E$ contain circuits, and each has
finitely generated fundamental group.

Enlarge $\Gamma$ by paths to meet every $E$ containing a circuit. For each $E$ meeting the enlarged graph, choose a finite connected subgraph $C_E$ carrying $\pi_1 E$ and containing $\Gamma\cap E$. Adjoin to $\Gamma$ the cylinders on the $C_E$, including their top images. Call the resulting finite connected subcomplex $C$. The tops add only horizontal paths, even if they fold. Thus every vertical edge of $C$ starts on some $C_E$.

By separability, $C$ embeds in a finite cover $Z_P$ with $H\le P\le G_0$. Indeed, for each pair of distinct vertices $Hg_i,Hg_j$ of $C$, exclude $g_i g_j^{-1}$ from $P$. An oriented edge is determined by its initial vertex and label, and each rectangle by its bottom.

\step{The forest} Delete the open edges of the bottom graphs $C_E$ from the $X$-subgraph of $C$. What remains is a forest, each component meeting the bottom graphs in at most one vertex. Indeed, extend a spanning tree of $C_E$ to one of $E$. Every edge outside $C_E$ must be in this tree, since an omitted edge would give an additional free generator. Nor can the outside edges reconnect vertices already joined inside $C_E$. The unselected $E$ are trees.

\step{Reading the constant term}\phantomsection\label{hn:constant} We claim that
\[
                    H_2(Z_P,C;D_{G_0})=0 .
\]
Let $\widetilde C$ be the full inverse image of $C$ in the universal
cover $\widetilde Z$. We use the left $D_{G_0}$-spaces
\[
       D_{G_0}\otimes_{\Q P} C_*(\widetilde Z,\widetilde C;\Q).
\]
Start each rectangle at the initial vertex of its bottom. For a lift
$\tilde e$ of an oriented cell starting at $g\in G_0$ use the basis
vector $g^{-1}\otimes\tilde e$. It is independent of the lift since
$(pg)^{-1}\otimes p\tilde e=g^{-1}\otimes\tilde e$ for $p\in P$.
Thus a boundary occurrence of an edge $a$ after a prefix $u$
contributes $wu$ for a cell coefficient $w$. An occurrence of
$a^{-1}$ contributes $-wua^{-1}$ on the positively oriented edge.

Let $M$ be the kernel of the height map $G_0\to\Z$ sending $t$ to one and horizontal letters to zero. As in \sect{nph:coeff}, finite sums $\sum_j d_jt^j$, $d_j\in D_M$, have unique coefficients in $D_{G_0}$. They form a ring since $t$ normalizes $D_M$.

This skew Laurent ring has Ore division ring of fractions $D_{G_0}$.
Multiply a nonzero relative two-cycle on the left by a common left
denominator. If $m$ is the least exponent occurring in the resulting
coefficients, multiply on the left by $t^{-m}$. This shifts all
exponents by $-m$ and conjugates each $d_j$ by $t^{-m}$. We still
have a cycle, now with polynomial coefficients, at least one with
nonzero constant term.

For a rectangle with bottom $x\in X$ read $xt\phi(x)^{-1}t^{-1}$. A coefficient $w$ contributes
\[
 \underbrace{w}_{\text{bottom}},\qquad
 \underbrace{-w,\ wx}_{\text{vertical sides}},\qquad
 \underbrace{\pm wtv}_{\text{top occurrences}},
\]
where $v$ is a word in horizontal letters. Indeed $xt=t\phi(x)$, so each top edge starts at a vertex labelled by $t$ times a horizontal word relative to the initial vertex. Right multiplication by $tv$ raises every exponent by one. Thus
if $w_0$ is the constant term of $w$, the bottom contributes $w_0$,
the sides contribute $-w_0,w_0x$ and the top contributes zero
in degree zero.

\step{A leaf} Keep the rectangles with nonzero constant term. Each retained bottom belongs to $C$, since it occurs as a bottom of
just one rectangle in $Z_P$ and no top contributes in degree zero. None lies in a bottom graph $C_E$, since then its rectangle would belong to $C$. Thus the kept bottoms form a nonempty subforest. A component with an edge has at least two leaves, at most one on the bottom graphs. Choose a leaf off these graphs. There the outgoing vertical edge survives modulo $C$. Its constant terms come from ends of kept bottoms at this vertex, so there is just one. It is nonzero since $x$ is a unit of $D_M$. This contradiction proves the claim.

Pull back the same coefficient system from $Z_P$ to $Z_H$ and $C$.
The exact sequence of the pair gives injectivity of the composite
\[
 H_1(C;D_{G_0})\longrightarrow H_1(Z_H;D_{G_0})\longrightarrow H_1(Z_P;D_{G_0}).
\]
The first arrow is onto. Indeed the generating loops in $\Gamma$ give a bouquet mapping through $C$. Attach cells of dimensions at least two to this bouquet to obtain a classifying space for $H$. The map to $Z_H$, itself a $K(H,1)$, extends to a homotopy equivalence, and the attachments add no relative one-chains. Thus the second arrow is injective. Extension of scalars to $D_G$ gives the Hall injection for $H\le P$.

\step{Passing up}\phantomsection\label{hn:passup} For finitely generated $A\le G$ put $H=A\cap G_0$. Choose $P$ as above and $N\triangleleft G$ of finite index inside $P$. Then $HN\le P$ witnesses Hall for $H$. By \eqref{hn:shap}, $I(H)=I(A)$. Since $D_{AN}=\sum_{a\in A}D_Na$, and similarly for $HN$,
the $A$-invariance of $I(A)$ gives
\[
                 D_{HN} I(H)=D_N I(A)=D_{AN} I(A).
\]
This space has dimension $\beta(H)$ over $D_{HN}$ by \eqref{hn:halltest}. As $HN\le G_0$ we have $A\cap HN=H$, so
$[AN:HN]=[A:H]$. Thus its dimension over $D_{AN}$ is $\beta(H)/[A:H]=\beta(A)$ by \eqref{hn:shap}. By \eqref{hn:halltest}, $AN$ witnesses Hall for $A$.

This verifies the hypotheses of \sect{hn:hall}. Now \eqref{hn:sum} proves Theorem~\ref{hn:main}, and the argument in
\sect{hn:join} with $e=\beta(G)$ proves Theorem~\ref{hn:sharp}.

\section{Consequences}\label{hn:apps}

\step{Which intersections contribute?} For $G$ as in
Theorem~\ref{hn:main} and $1\ne J\le G$ finitely generated, we have
\[
                   \beta(J)=-\chi(J).
\]
Indeed put $K=J\cap G_0$, with $G_0$ as in \sect{hn:geometry}.
Since $K$ has finite index in the infinite group $J$, it is
nontrivial. Use \eqref{hn:pres} for $K$ with its own height map,
since the height on $G_0$ might vanish on $K$. In the
\hyperref[hn:constant]{constant term argument} for absolute chains
each bottom survives, so $H_2(K;D_K)=0$. Also $H_0(K;D_K)=0$.
Apply the Euler formula and scale by the index using
\eqref{hn:shap} and $\chi(K)=[J:K]\chi(J)$.

By Corollary~\ref{model:positive} we have $\beta(J)=0$ precisely
when $J$ is cyclic. In particular there are at most
$\beta(A)\beta(B)$ double cosets with noncyclic intersection.
The finiteness of the double cosets with nontrivial cyclic intersection
follows separately from the \hyperref[hn:intersections]{short
representative argument} in \sect{hn:geometry}.

\step{The same cover in every characteristic}\phantomsection\label{hn:allfields}
Suppose $G\ne1$ is as in Theorem~\ref{hn:main}. The complex of
\eqref{hn:pres} for $G_0$ gives a free resolution of length two over
$\Q G_0$. Inducing to $G$ resolves $\Q[G/G_0]$, which contains $\Q$
as a direct summand by averaging. Thus $G$ has rational cohomological
dimension at most two. The \hyperref[hn:constant]{constant term argument} gives
$b_2^{(2)}(G_0)=0$, hence $b_2^{(2)}(G)=0$ by the degree-two version
of \eqref{hn:shap}. Theorem~\ref{nph:algebra} now gives a finite
hierarchy for $G$. By Theorem~\ref{rings:thm}, for every field $k$
there is a Linnell embedding $kG\hookrightarrow D_{G,k}$.

For each finitely generated $A\le G$, the \hyperref[hn:passup]{same subgroup $AN$}
of \sect{hn:geometry} gives injections
\[
             H_1(A;D_{G,k})\longrightarrow H_1(AN;D_{G,k})
             \qquad\text{for every field }k .
\]
Indeed take $D_{J,k}$ to be the division subring generated by $kJ$.
Coset independence gives the skew Laurent description of
\sect{nph:coeff} and the coefficient change \eqref{hn:shap} over $k$.
For $1\ne J\le G$ finitely generated, put $K=J\cap G_0$. By
\eqref{hn:shap} over $k$ and the absolute calculation for $K$,
\[
 [J:K]\dim_{D_{J,k}}H_1(J;D_{J,k})
 =\dim_{D_{K,k}}H_1(K;D_{K,k})=-\chi(K).
\]
Thus extension to $D_{G,k}$ gives dimension $-\chi(J)=\beta(J)$.
For $J=1$ the dimension is zero. The index here multiplies integer
dimensions, so the calculation also holds when the characteristic
divides the index. The averaging above was only over $\Q$.

The construction of $C,P,N$ uses only the covering spaces. At a leaf of the forest the
surviving coefficient is a single nonzero term in every characteristic.
Thus the relative argument, the dimension test \eqref{hn:halltest}
and the passage from $HN$ to $AN$ all apply over $k$.

\step{The minimum in the join} The correction term in \eqref{hn:gain}
measures how far each subgroup is from
minimizing its first $L^2$-Betti number among its overgroups.
For the minimum-rank formula in the free case see Jaikin-Zapirain
\cite[Theorem~3.12]{hnJZ}.

\begin{corollary}\label{hn:minimum}
Let $G,A,B$ be as in Theorem~\ref{hn:sharp}. For $H=A,B$ put
\[
 m_G(H)=\min\{\beta(C):H\le C\le G,\ C\text{ finitely generated}\}.
\]
Then
\[
 \sum_{AgB\in A\backslash G/B}\beta(L_g)+\beta(G)
 \le \beta(A)+\beta(B)+
       \big(\beta(A)-m_G(A)\big)\big(\beta(B)-m_G(B)\big).
\]
\end{corollary}
\begin{proof}
Local indicability was proved in \sect{model:torsion}. Each finitely
generated subgroup of $G$ is quasiconvex, hence hyperbolic and finitely
presented, which gives \eqref{nph:F}. Thus by Corollary~\ref{nph:minimum}
the image of $H_1(H;D)$ in $H_1(G;D)$ has dimension $m_G(H)$ for each
nontrivial finitely generated $H\le G$. Taking $H=A,B$ identifies the
two kernel dimensions in \eqref{hn:gain} as $\beta(A)-m_G(A)$ and
$\beta(B)-m_G(B)$. Finally $e=\beta(G)$ by the spanning argument
in \sect{hn:join}.
\end{proof}

The same calculation works when the join $J=\langle A,B\rangle$ is
proper in $G$, provided $A\cap B\ne1$. We continue to sum over
$A\backslash G/B$ and replace $\beta(G)$ on the left by $m_G(J)$.
Indeed, the cycles $z(g)$ for $g\in J$ in \sect{hn:join} span the
image of $H_1(J;D)$ in $H_1(G;D)$. This image is $DU+DV$, so
Corollary~\ref{nph:minimum} applied to $H=J$ gives $e=m_G(J)$.
In the \hyperref[hn:outside]{second example} of \sect{hn:join} we obtain $m_G(J_0)=2$,
although $\beta(J_0)=3$. The distinction persists for virtually
free groups.

\step{Sharpness with the two minima prescribed}
In Corollary~\ref{hn:minimum} we can attain equality even after
prescribing both minima and both differences from the minima.
Fix integers $r,s\ge c\ge1$ and $\alpha,\eta\ge0$. In $F=F(p,q)$
take the kernels $A_0,B_0$ of the $p$- and $q$-exponent maps
modulo $\alpha+1$ and $\eta+1$, respectively. Adjoin $c-1$ common
new basis letters to both, and another $r-c$ to $A_0$ and $s-c$ to
$B_0$, all distinct. Call the resulting subgroups $A,B$ and let
$G$ be the free group on $p,q$ and all the new letters.

Since $q\in A_0$ and $p\in B_0$, the join is $G$. We have
$m_G(A)=r$ and $m_G(B)=s$. Indeed, the free factors on the
corresponding letters together with $p,q$ give the upper bounds.
The images of $A,B$ in $H_1(G;\Q)$ have dimensions $r+1,s+1$,
giving the lower bounds. By Schreier's formula $\beta(A)=r+\alpha$
and $\beta(B)=s+\eta$. The two kernels intersect in index
$(\alpha+1)(\eta+1)$ in $F$. By normal forms only the common
letters are added to this intersection. Consequently
\[
 \beta(A\cap B)=(\alpha+1)(\eta+1)+c-1
               =\beta(A)+\beta(B)-\beta(G)+\alpha\eta .
\]
Already the identity double coset attains the entire bound.

\step{The number of generators} Write $d(H)$ for the least number
of generators of $H$ and $\bar d(H)=\max\{0,d(H)-1\}$.

\begin{corollary}\label{hn:gens}
Let $X$ have negative immersions with constant $\kappa$ as in
Theorem~\ref{ni:main}. For $G=\pi_1 X$ and finitely generated $A,B\le G$,
\[
 \sum_{AgB\in A\backslash G/B}\bar d(A\cap gBg^{-1})
 \ \le\ (1+\kappa^{-1})\,\beta(A)\beta(B).
\]
\end{corollary}
\begin{proof}
By Theorem~\ref{ni:main} and local indicability, $G$ satisfies the
hypotheses of Theorem~\ref{hn:main}. Each intersection is finitely
generated. Apply $\bar d(L_g)\le(1+\kappa^{-1})\beta(L_g)$ from
the \hyperref[ni:estimates]{generator estimate} in \sect{ni:secNI} to each summand and use \eqref{hn:product}.
Only the intersections incur the factor $1+\kappa^{-1}$.
By \sect{ni:secaction}
one can replace $\beta(A)\beta(B)$ on the right by
$\bar d(A)\bar d(B)$. For a bound on the ordinary
second Betti numbers under the point convention, see \eqref{blob:pullback}.
\end{proof}

For a nontrivial $G$ as in Theorem~\ref{hn:main}, take $n,\kappa$
as in \eqref{model:rank}. Since each noncyclic $L_g$ contributes
at least one, the same proof gives a bound with constant
$n(1+\kappa^{-1})+n-1$ in place of $1+\kappa^{-1}$.

\section{Intersections in virtually free groups}\label{vfhn:section}

What changes if the ambient group is only virtually free? In $C_2*C_3$
the kernel of the map to $C_2\times C_3$ is free of rank two. Indeed its
quotient of the Bass--Serre tree has six edges and five vertices. Take
both subgroups equal to this kernel. Each of six double cosets contributes
one, though the product of the reduced ranks is one.

Let $G$ be finitely generated and let $F\le G$ be free of finite index $n$.
For each finitely generated $H\le G$ use the definition of $m_G(H)$
in Corollary~\ref{hn:minimum}. This minimum exists since $n\beta(K)$
is an integer for every finitely generated $K\le G$, as we shall see.
Let $A,B\le G$ be finitely generated, put $a=\beta(A)$, $b=\beta(B)$,
and let $J=\langle A,B\rangle$.

\begin{theorem}\label{vfhn:main}
We have the inequality of Klyachko and Zakharov \cite{hnKZ}
\begin{equation}\label{vfhn:product}
 \sum_{AgB\in A\backslash G/B}\beta(A\cap gBg^{-1})\le n ab.
\end{equation}
If $A$ and $B$ are infinite, then
\begin{equation}\label{vfhn:join}
\begin{aligned}
 \sum_{AgB\in A\backslash G/B}\beta(A\cap gBg^{-1})+m_G(J)
 &\le a+b+b^{(2)}_0(A\cap B)\\
 &\quad +n\big(a-m_G(A)\big)\big(b-m_G(B)\big).
\end{aligned}
\end{equation}
Here $b^{(2)}_0(C)$ is zero for infinite $C$ and $1/|C|$ otherwise.
\end{theorem}

If $J=G$ and $A\cap B$ is infinite, the join contributes $\beta(G)$,
and the index occurs only in the product of the two differences. If $J<G$,
the sum still runs over the whole of $G$. The minimum $m_G(J)$ allows
for the possibility that some contributing double cosets miss $J$.

We work in the free subgroup $F$ throughout. A single $G$-orbit
may break up into several $F$-orbits. Theorem~\ref{nph:ordinary}
will let us minimize for all of them at once.

\step{Restriction}\phantomsection\label{vfhn:restriction}
For a group $K$ acting on a set $X$ write $K_x$ for a point stabilizer and put
\[
 b_K(X)=\sum_{Kx\in K\backslash X}\beta(K_x).
\]
For every $G$-set $X$ we have $b_F(X)=n b_G(X)$. Indeed by
finite-index scaling of $L^2$-Betti numbers \cite[Theorem~6.1(iii)]{niLu},
on $G/H$ the
summand at $FgH$ is
\[
 \beta(F\cap gHg^{-1})=[H:H\cap g^{-1}Fg]\,\beta(H).
\]
The index counts the cosets $Fgh$ in $FgH$. Thus the indices sum to $n$.
This proves the integrality assertion since subgroups of $F$ are free.

Take $X=G/A$ and $Y=G/B$. The orbits on $X\times Y$ are represented
by $(A,gB)$ with stabilizer $A\cap gBg^{-1}$. Apply the free-group
inequality to each pair of $F$-orbits and add to obtain
\[
 n\,b_G(X\times Y)=b_F(X\times Y)
 \le b_F(X)b_F(Y)=n^2ab.
\]
This proves \eqref{vfhn:product}. To keep track of the join we must count
all the orbits in the same homology group.

\step{A minimum for several orbits}
Let $X$ now be any $F$-set with finitely many orbits and nontrivial
finitely generated stabilizers. Write $D$ for the division closure of
$\mathbb Q F$ in the affiliated operators. Use right group coefficients
and left dimensions. In $W=H_1(F;D)$ let $P_X$ be the sum of the images
of $H_1(F_x;D)$ for $x\in X$. Use the same definition on quotients,
where stabilizers may have infinite rank.

\begin{lemma}\label{vfhn:orbits}
Among all $F$-equivariant quotients $X\twoheadrightarrow Z$ the minimum
of $b_F(Z)$ is $\dim_D P_X$. There is a minimizing quotient $X\to Z_*$
such that for every minimizing quotient $X\to Z$ there is a factorization
$X\to Z\to Z_*$.
\end{lemma}

\begin{proof}
Let $I_F$ be the augmentation ideal of $\mathbb Q F$. In
$E=D\otimes_{\mathbb Q F}I_F$ put $\partial f=1\otimes(f-1)$. Multiplication
$E\to D$ has kernel $W$. For $1\ne h\in F$ put
\[
 p_h=(1-h)^{-1}\partial h.
\]
Each $p_h$ maps to $-1$. For $1\ne K\le F$ the image of $H_1(K;D)$ in $W$
is spanned by the differences $p_h-p_k$ for $h,k\in K-\{1\}$.
Indeed by the augmentation sequence it is the kernel of multiplication
on the span of $\partial K$, which is also the span of these $p_h$.

The rule $f\cdot z=fz+\partial f$ defines an affine action on $E$,
since $\partial(fg)=\partial f+f\partial g$. The unique fixed point of
$h\ne1$ is $p_h$, so $p_{fhf^{-1}}=f\cdot p_h$. Thus conjugate subgroups
give the same image in $W$, as the differences are multiplied by $f$.
Every quotient $X\twoheadrightarrow Z$ therefore satisfies
\[
 P_X\subseteq P_Z,\qquad \dim_D P_Z\le b_F(Z).
\]
Here $\dim_D H_1(K;D)$ is the reduced rank of $K$, also for infinite
rank, by the free resolution coming from a basis.

To construct the coarsest minimizing quotient, descend the action to $E/P_X$. Send $x$ to the class of $p_h$ for any
$1\ne h\in F_x$. This is well defined by the description using differences,
and equivariant by the conjugation formula. Denote the image by $Z_*$.
Every nonidentity element of the stabilizer of a point of $Z_*$ has that
point as its unique fixed point in $E/P_X$. Thus all the corresponding
differences lie in $P_X$, giving $P_{Z_*}=P_X$.

Apply Theorem~\ref{nph:ordinary}(H) to $F$ acting on $E/P_X$.
The group $F$ is locally indicable and satisfies \eqref{nph:F}, since
its finitely generated subgroups are free of finite rank.
Thus the homologies of the stabilizers
of representatives of the orbits in $Z_*$ inject as a direct sum into
$W$. Consequently $b_F(Z_*)=\dim_D P_X$. In particular these stabilizers
have finite rank. For any minimizing quotient $Z$ we have $P_Z=P_X$,
so the same fixed-point map on $Z$ gives a factorization
$X\twoheadrightarrow Z\twoheadrightarrow Z_*$. This proves the lemma.
\end{proof}

\step{Returning to the ambient group}
For $X=G/H$ with $H$ infinite and finitely generated, we obtain
\begin{equation}\label{vfhn:min}
 \dim_D P_{G/H}=n\,m_G(H).
\end{equation}
First take a finite-index normal subgroup $N$ of $G$ contained in $F$.
Apply Lemma~\ref{vfhn:orbits} to $N$ acting on $X$. Conjugation by $G$ permutes the
$N$-invariant equivalence relations and preserves the sums for their quotients.
The coarsest minimizing relation is therefore $G$-invariant. Its quotient
is $G/K$ for some $K\ge H$, finitely generated since $N\cap K$ has finite
rank. Conversely every $G/K$ with $H\le K\le G$ is an $N$-quotient.
Thus the minimum for $N$ is $[G:N]m_G(H)$. Every $F$-quotient is
an $N$-quotient, and restriction multiplies its sum by $[F:N]$. A
minimizing $G$-quotient attains the resulting lower bound for $F$.

\needspace{11\baselineskip}
\step{Counting two families}
We extend Lemma~\ref{hn:translate} to several orbits. Let $U_i,V_j$ be
two finite indexed families of subspaces of a finite-dimensional
$\Delta$-space, where $\Delta$ is a division ring. Suppose a group acts
semilinearly, permuting the first family with multiplicities, and each
nonzero invariant subspace has dimension at least $q>0$. Take dimensions
over $\Delta$ and put
\[
 P=\sum_i U_i,\quad R=\sum_j V_j,\quad
 d=\sum_i\dim U_i-\dim P,\quad e=\sum_j\dim V_j-\dim R.
\]
We claim
\begin{equation}\label{vfhn:count}
 \sum_{i,j}\dim(U_i\cap V_j)+\dim(P+R)
 \le \sum_i\dim U_i+\sum_j\dim V_j+\frac{de}{q}.
\end{equation}

For a subspace $T$ put $f(T)=\sum_i\dim(U_i\cap T)-\dim T$.
The kernel of the summation map on $\bigoplus_i(U_i\cap T)$ has
dimension at most $d$, since it lies in the kernel for the full family.
Its image lies in $P\cap T$. Thus
\[
 f(T)\le d+\dim(P\cap T)-\dim T\le d.
\]
We also have $f(T)\le(d/q)\dim T$. Indeed maximize $f(T)-(d/q)\dim T$.
The dimension formula gives
\[
 f(S)+f(T)\le f(S+T)+f(S\cap T),
\]
and the same holds after subtracting a multiple of dimension. Thus sums
of maximizers are maximizers. The range is finite, so a maximizer of greatest dimension contains
every other maximizer. As the group permutes the maximizers, this one
is invariant. If nonzero it has dimension at least $q$, so the
maximum is at most $d-(d/q)q=0$. At zero the value is zero.

Set $R_0=0$ and $R_j=V_1+\cdots+V_j$. Apply the last displayed inequality
to $R_{j-1},V_j$ and add. The intermediate terms cancel, leaving
\[
\begin{aligned}
 \sum_j f(V_j)
 &\le f(R)+\sum_j f(R_{j-1}\cap V_j)\\
 &\le d+\dim(P\cap R)-\dim R
       +\frac{d}{q}\sum_j\dim(R_{j-1}\cap V_j).
\end{aligned}
\]
The last sum is $e$ by the dimension formula. This proves \eqref{vfhn:count}.

\step{One cover for all orbits}
Return to $X=G/A$, $Y=G/B$ with $A,B$ infinite. Represent one stabilizer
from each $F$-orbit on $X$ or $Y$ by a finite based core graph over a
rose with fundamental group $F$. Complete each graph to a finite cover
by pairing missing directions. Let $N\triangleleft F$ have finite index
$q$ and give a regular cover dominating all these completions. Write
$\Delta$ for the division closure of $\mathbb Q N$ in $D$.

Pull back each core over the rose to this regular cover. Every component
embeds in the regular cover, since the pullback of the corresponding
completion is a disjoint union of copies of the regular cover. Keep all
components, even if their images coincide. Let $U_i$ and $V_j$ be their
respective cycle spaces in $H_1(N;\Delta)$.

Cycle spaces intersect by support. For each pair of cores the disjoint
union of the intersections of their lifted components is the pullback of
the core fibre product. The total degree over each component downstairs is
$q$. Consequently, using the reduced rank calculation for graphs,
\[
\begin{gathered}
 \sum_i\dim_\Delta U_i=q b_F(X),\qquad
 \sum_j\dim_\Delta V_j=q b_F(Y),\\
 \sum_{i,j}\dim_\Delta(U_i\cap V_j)=q b_F(X\times Y).
\end{gathered}
\]
As in \sect{hn:count}, $D=\bigoplus_{gN\in F/N}\Delta g$
and Shapiro identifies $H_1(N;\Delta)$ with $W$ over $\Delta$. For $g\in F$ the action
$d'\otimes c\mapsto gd'g^{-1}\otimes gc$ on chains becomes
left multiplication by $g$. Thus invariant $\Delta$-subspaces are
$D$-spaces and have dimension over $\Delta$ divisible by $q$.

The two spans are $P_X$ and $P_Y$. Indeed $F$ acts transitively
on the components over each core. For a core representing $H\le F$, put $K=N\cap H$. The based
component gives the image of $H_1(K;\Delta)$ in $W$. In the notation
of \sect{hn:hall}, with ambient group $F$, this is $\Delta I(K)$
by scalar extension from $D_K$. Its translates span $D I(K)$ by
the coset decomposition. Since $[H:K]<\infty$, \eqref{hn:shap}
gives $I(K)=I(H)$. Thus the span is the image of $H_1(H;D)$ in $W$.
By \eqref{vfhn:min} we have $d=qn(a-m_G(A))$ and $e=qn(b-m_G(B))$. Dividing \eqref{vfhn:count} by $q$ gives
\begin{equation}\label{vfhn:span}
 b_F(X\times Y)+\dim_D(P_X+P_Y)
 \le na+nb+n^2\big(a-m_G(A)\big)\big(b-m_G(B)\big).
\end{equation}

\step{What it costs to join two orbits}
Use the fixed-point map $p$ from the proof of
Lemma~\ref{vfhn:orbits} on $X$ and $Y$, now with values in $E/(P_X+P_Y)$. For each $g\in G$ consider
\[
 p(gA)-p(gB).
\]
These differences belong to $W/(P_X+P_Y)$ since both terms map to $-1$.
If $A\cap B$ is infinite, $F\cap g(A\cap B)g^{-1}$ contains a nonidentity
element fixing both points, so every difference is zero. Otherwise the
pairs $(gA,gB)$ form $n/|A\cap B|$ orbits under $F$, since
$A\cap B$ acts freely on $F\backslash G$ by torsion-freeness of $F$.
Translating by $f\in F$
multiplies the difference by $f$, so their span has dimension at most
$n/|A\cap B|$.

Factor out this $D$-span. The affine $F$-action descends. The resulting map identifies $gA$ and $gB$ for every
$g$. Hence it factors through $G/J$, since these identifications generate
exactly the relations obtained by right multiplication by $A$ and $B$.
Each stabilizer $F_{gJ}$ fixes the image of $gJ$. For $h,k\in
F_{gJ}-\{1\}$ the points $p_h,p_k$ therefore have the same image.
Their differences span the image of the homology of $F_{gJ}$, so $P_{G/J}$
maps to zero. By \eqref{vfhn:min},
\[
 n\,m_G(J)=\dim_D P_{G/J}
 \le\dim_D(P_X+P_Y)+n b^{(2)}_0(A\cap B).
\]
Substitute in \eqref{vfhn:span} and divide by $n$. This proves
\eqref{vfhn:join}.

\step{Changing the conjugate}
Suppose $A\cap gBg^{-1}$ is infinite and put $J_g=\langle A,gBg^{-1}\rangle$.
Then
\[
 m_G(J_g)=\frac{1}{n}\dim_D(P_X+P_Y).
\]
Indeed replace $B$ by $gBg^{-1}$. The $G$-set $Y$ is unchanged up to
isomorphism, and all the differences in the proof vanish. Conversely
the maps $xA\mapsto xJ_g$ and $xB\mapsto xg^{-1}J_g$ give
$P_X+P_Y\subseteq P_{G/J_g}$. Thus \emph{every conjugate giving an
infinite intersection gives the same minimum}.

Suppose also that $A\cap B$ is infinite. We may enlarge $J$ by adjoining
finitely many elements $s$ with $A\cap sBs^{-1}$ infinite, without
changing the minimum. Indeed $p(gA)=p(gsB)=p(gsA)$ for all $g$,
so the same map factors through the cosets of the enlarged subgroup.
In particular, if these elements together with $A,B$ generate $G$,
then $m_G(J)=\beta(G)$.

\step{Sharpness}
Take $G=F_2\times C_n$, $A=F_2\times\{1\}$ and $B$ the graph of an
epimorphism $F_2\to C_n$. Then $G=AB$ and $[A:A\cap B]=n$. The
single term is $n$. Here $a=b=1$ and $m_G(A)=m_G(B)=\beta(G)=1/n$,
since no overgroup of either subgroup is virtually cyclic and
$n\beta(K)$ is integral for each finitely generated overgroup $K$. Both
inequalities are equalities. For the
finite-intersection term take $G=(F_2*F_2)\times C_n$ and $A,B$ the
respective free factors times $C_n$. All conjugate intersections are
finite. Here $a=b=m_G(A)=m_G(B)=1/n$, whereas $\beta(G)=3/n$.
Indeed every overgroup of either subgroup has positive Betti number
in $\tfrac1n\mathbb Z$. The missing $1/n$ is exactly $1/|A\cap B|$.

Finally, if $ab>0$ and $A\cap B$ is infinite then $m_G(A),m_G(B)\ge1/n$.
Thus the right side of \eqref{vfhn:join} is at most
$a+b+n(a-1/n)(b-1/n)=nab+1/n$.
Equality in \eqref{vfhn:product} therefore forces $m_G(J)=1/n$.
When $J=G$ this says that $F$ has rank two.

\section{A second proof by marking coordinates}\label{hn:marks}

Return to Theorem~\ref{hn:main}. Two lifts of the same oriented edge
to a connected regular cover determine the deck transformation
taking one to the other. We give homology classes marks with the
same property. This replaces both Lemma~\ref{hn:translate} and the
cancellation in \sect{hn:hall}.

Take one representative $g$ for each $AgB$ with $L_g\ne1$.
The list is finite by the \hyperref[hn:intersections]{short
representative argument} in \sect{hn:geometry}. Choose $N$ as in
\eqref{hn:separate}, keeping the listed double cosets distinct.
With $P=AN$, $R=BN$ and $R_g=P\cap gRg^{-1}$ put
\[
 U=D_P I(A),\qquad V=D_R I(B),\qquad E_g=D_{R_g}I(L_g)\subseteq U\cap gV.
\]
By the Hall test \eqref{hn:halltest} the dimensions over the respective
rings are $a=\beta(A)$, $b=\beta(B)$ and $\beta(L_g)$.

Choose an ordered $D$-basis of $W=H_1(G;D)$ and let $W_i$ be the span
of the first $i$ vectors, $0\le i\le d=\beta(G)$. For a $D_H$-subspace
$E$ of $W$, with $H$ of finite index in $G$, put
\[
  c_i(E,H)=\dim_{D_H}\frac{E\cap W_i}{E\cap W_{i-1}}\qquad(1\le i\le d).
\]

\begin{proposition}\label{hn:colour}
For every such basis, put $s_i=c_i(U,P)$ and $t_i=c_i(V,R)$. Then
\[
             \sum_g c_i(E_g,R_g)\le s_i t_i\qquad(1\le i\le d).
\]
In particular
\begin{equation}\label{hn:matched}
 \sum_{AgB}\beta(L_g)\le\sum_i s_i t_i
             \le\Big(\sum_i s_i\Big)\Big(\sum_i t_i\Big)=ab .
\end{equation}
\end{proposition}

\begin{proof}
By local indicability, $G$ admits a Conradian left order, i.e.\ a
left order in which for $f,g>1$ some $n>0$ satisfies $fg^n>g$.
For the Hughes-free ring $D$ of \sect{nph:towers} we use Gr\"ater
\cite[Theorem~2.13, Definitions~7.1--7.2, Theorem~8.1, Corollary~8.3
and Lemma~8.6(5)]{Graeter}. The ring acts on formal $\Q$-series on $G$
with well-ordered support, extending left translation. Each nonzero
operator preserves strict comparisons of the least elements of
supports. For $x\in D^\times$ let $\nu(x)$ be the least element of
the support of $x(1)$, where $1$ denotes the monomial at the identity.
In particular $\nu(gx)=g\nu(x)$.

\step{Marks} If $w_i$ is the last nonzero coordinate of $w$, mark
$w$ by $(\nu(w_i),i)$. Call $i$ the colour. Write $M(E)$ for the
set of marks of nonzero vectors in $E$. Clearly
\[
 E\subseteq F\ \Longrightarrow\ M(E)\subseteq M(F),\qquad
 M(gE)=gM(E),
\]
where $G$ acts freely by left translation on the first coordinate.
We claim that
\begin{equation}\label{hn:orbitmarks}
                 |H\backslash M(E)|=\dim_{D_H}E .
\end{equation}

Indeed write $x=\sum_{Hr} \delta_r r$ with $\delta_r\in D_H$ by the
coset decomposition in the proof of \eqref{hn:shap}. Restriction of
a series to $Hr$ commutes with each $H$-translation, hence with $D_H$
by sums, products and inverses. Thus the part of $x(1)$ on $Hr$ is
$\delta_r(r)$, which is nonzero precisely when $\delta_r\ne0$.
For $\delta\in D_H^\times$ these finitely many nonzero parts stay in
their respective cosets and the one with least term stays first. Hence
\[
                         H\nu(\delta x)=H\nu(x).
\]

Choose a vector for each $H$-orbit of marks. In any nontrivial
$D_H$-linear combination look at the last coordinate used by a
summand with nonzero coefficient. There the nonzero summands have
least terms in distinct cosets, so the least of them survives.
This gives independence. Conversely projection onto the slots
$(Hr,i)$ occurring as orbits of marks is $D_H$-linear and injective
on $E$, since each nonzero vector has a nonzero entry at its own
slot. This proves \eqref{hn:orbitmarks}. Applying it to $E\cap W_i$
and $E\cap W_{i-1}$ shows that $c_i(E,H)$ counts the orbits of
colour $i$.

\step{Matching marks}\phantomsection\label{hn:matching}
We use the last step of Dicks's proof \cite[p.~2]{bridgeD}.
There is an injection
\[
 \coprod_g R_g\backslash M(E_g)
 \longrightarrow (P\backslash M(U))\times(R\backslash M(V)),
 \qquad [m]\longmapsto([m],[g^{-1}m]).
\]
Indeed $E_g\subseteq U\cap gV$ and $R_g=P\cap gRg^{-1}$ give
well-definedness. If $m'=pm$ and $g'^{-1}m'=rg^{-1}m$ for $p\in P$
and $r\in R$, freeness gives $g'=pgr^{-1}$. The listed $PgR$ are
distinct, so $g'=g$ and $p\in R_g$. Both entries have the colour
of $m$. Counting each colour gives the first inequality, and
summing gives \eqref{hn:matched}.
\end{proof}

We can also recover Proposition~\ref{hn:colour} from
Lemma~\ref{hn:translate}. In $W_i/W_{i-1}$ let $U_i,V_i$ be the
images of $U\cap W_i,V\cap W_i$. The image of $E_g\cap W_i$
lies in $U_i\cap gV_i$ and has $\Delta$-dimension
$[R_g:N]\,c_i(E_g,R_g)$. Thus the cancellation in \sect{hn:hall}
applied to $U_i,V_i$ gives the inequality for colour $i$.

\step{The span of the intersections}\phantomsection\label{hn:markjoin}
Which colours can occur in the source? Put
\[
 C=\sum_g D I(L_g)\subseteq DU\cap DV,\qquad r=\dim_D C.
\]
Choose the first $r$ basis vectors from the union of the $I(L_g)$
so that $W_r=C$. Every $E_g$ lies in $C$, so all source colours are at most $r$.
For $i\le r$ the $i$th basis vector lies in some $I(L_g)$, hence
in $U$, and its $g^{-1}$-multiple lies in $V$. Thus $s_i,t_i\ge1$.

Use $\alpha=a-\dim_D DU$, $\eta=b-\dim_D DV$ and
$e=\dim_D(DU+DV)$ as in \sect{hn:count}. The image of $U$ modulo
$C$ spans $DU/C$ over $D$, so
\[
 a-\sum_{i\le r}s_i\ge\dim_D DU-r,\qquad
 \sum_{i\le r}(s_i-1)\le\alpha .
\]
Likewise $\sum_{i\le r}(t_i-1)\le\eta$. Expanding each product gives
\begin{equation}\label{hn:spanbound}
 \sum_{AgB}\beta(L_g)\le\sum_{i\le r}s_it_i
       \le r+\alpha+\eta+\alpha\eta
       \le a+b-e+\alpha\eta ,
\end{equation}
since $r\le\dim_D(DU\cap DV)=a+b-e-\alpha-\eta$.
This proves \eqref{hn:gain} and improves it whenever $C$ is a proper
subspace of $DU\cap DV$. For a positive sum we have $r\ge1$.
The \hyperref[hn:spanproof]{spanning argument} and the numerical
bound in \sect{hn:join} now give Theorem~\ref{hn:sharp}.

\step{A strict improvement}\phantomsection\label{hn:square}
In $G=F(p,q,s)$ take
\[
        A=\langle p,qpq^{-1},s\rangle,\qquad
        B=\langle q,pqp^{-1},s\rangle .
\]
Here are the two core graphs and their fibre product over the rose.
The large dots are the basepoints.
\begin{center}
\begin{tikzpicture}[x=1.12cm,y=1.12cm,thick,draw=crossref,>=stealth,
                    directed/.style={postaction={decorate},
                      decoration={markings,mark=at position .56 with {\arrow{>}}}},
                    every node/.style={font=\small,inner sep=2pt}]
\coordinate (a) at (0,0);
\coordinate (a') at (0,1.36);
\coordinate (b) at (3,0.68);
\coordinate (b') at (4.55,0.68);
\coordinate (c) at (7.42,0);
\coordinate (d) at (8.97,0);
\coordinate (e) at (7.42,1.36);
\coordinate (f) at (8.97,1.36);
\foreach \i in {a,a'}{
  \draw[directed] (\i) .. controls +(1.08,.83) and +(1.08,-.83) .. (\i);
  \node[right] at ([xshift=9mm]\i) {$p$};}
\foreach \i in {b,b'}{
  \draw[directed] (\i) .. controls +(-.83,1.08) and +(.83,1.08) .. (\i);
  \node[above] at ([yshift=9mm]\i) {$q$};}
\foreach \i in {a,b,c}{
  \draw[directed,paperref] (\i) .. controls +(-1.08,.83) and +(-1.08,-.83) .. (\i);
  \node[left] at ([xshift=-9mm]\i) {$s$};}
\foreach \i/\j in {b/b',c/d,e/f}{
  \draw[directed] (\i) --node[above]{$p$} (\j);}
\foreach \i/\j in {a/a',c/e,d/f}{
  \draw[directed] (\i) --node[left]{$q$} (\j);}
\foreach \i in {a,b,c}{\fill[paperref] (\i) circle (2.45pt);}
\foreach \i in {a',b',d,e,f}{\fill[crossref] (\i) circle (1.35pt);}
\node at (0,-.77) {$Y_0$};
\node at (3.77,-.77) {$Z_0$};
\node at (8.18,-.77) {$Y_0\times_X Z_0$};
\end{tikzpicture}
\end{center}
\noindent Only the identity double coset contributes.
Its group is $\langle pqp^{-1}q^{-1},s\rangle$ of rank two,
so the sum is one. With $h=p$ in the
\hyperref[hn:spanproof]{spanning argument}, $z(p)=0$ and
\[
                 z(qpq^{-1})=(1-qpq^{-1})z(q).
\]
Thus $DI(A)$ contains $z(q),z(s)$ and equals $W$.
By symmetry $DI(B)=W$, so $\alpha=\eta=0$ and \eqref{hn:gain}
gives two. But $r=1$ by Corollary~\ref{nph:minimum}, since $L_1$
has rank two and every overgroup is noncyclic. Thus \eqref{hn:spanbound} gives one.

\chapter{Intersections in covers and trees}\label{ch:geometry}

In \sect{hn:graphs} we counted cycles in a fibre product of graphs.
For covers of a complex with negative immersions we count faces.
The face count in \eqref{blob:pullback} bounds the sum of the ordinary
second Betti numbers of the intersections. The \hyperref[blob:circle]{surface example} in
\sect{blob:intersections} shows that the two cores can miss an
infinite cyclic intersection even when both subgroups are freely
indecomposable.

For the first $L^2$-Betti number we consider an HNN extension
with a free factor at one end, as in \eqref{bridge:split}.
In place of the marks in \sect{hn:marks}, Theorem~\ref{bridge:main}
uses edges in ordered trees, one height at a time. The edge labels
give the refinement
\eqref{bridge:colour} of the product bound for quasiconvex subgroups.

\section{The union of blobs in a cover}\label{blob:cover}

Let $X$ be a finite connected combinatorial $2$-complex
with negative immersions in the \emph{point convention} of
\sect{ni:statement}, with constant $\kappa>0$. We take the attaching
paths of faces to be nonempty. Write $G=\pi_1X$ and let $X_A$ be
the connected cover for $A\le G$. For any cover $Z$ write
$\mathcal P(Z)$ for the union of its blob subcomplexes
(\sect{ni:secNI}). Put $\bar b(A)=\max\{0,b_1(A;\Q)-1\}$.

\begin{proposition}\label{blob:union}
If $A$ is finitely generated, then $\mathcal P(X_A)$ is finite and
\[
                  \kappa\,\area(\mathcal P(X_A))\le\bar b(A).
\]
Its components $P_i$ give simultaneous free factors with free
complement. That is, for suitable base paths,
$A=(*_i\pi_1P_i)*F$ with $F$ free.
\end{proposition}

\begin{proof}
Choose a finite connected subcomplex of $X_A$ containing any prescribed
finite family of blobs and carrying generators of $A$. By the proof of
Theorem~\ref{ni:main} in \sect{ni:secNI}, $A$ is finitely presented. Apply
Lemma~\ref{nph:kill} as in \sect{fill:up} to obtain a finite connected
tower $W\to X_A$ containing this subcomplex and inducing an
isomorphism on fundamental groups.

Collapse free faces and spurs in $W$. The chosen blobs survive, since
each of their edges already has at least two incident sides. If there
is a chosen blob, the remaining complex $W_0$ is a collapsed immersion
in $X$ with faces. Thus
\[
       \kappa\,\area(W_0)\le -\chi(W_0)
          =b_1(A;\Q)-1-b_2(W_0;\Q)\le\bar b(A).
\]
Any finite set of faces of $\mathcal P(X_A)$ is covered by such
a family. This proves the bound and finiteness, since each blob
is the union of its closed faces.

Repeat the construction with all of $\mathcal P(X_A)$ included.
The components $C$ of the union of closed faces of $W_0$ give
simultaneous free factors of $A$ with free complement, since the
remaining cells form a graph between them. Each $C$ maps into some
$P_i$, as an immersion preserves distinct incident sides. Each $P_i$
is itself a blob and lies in a component $C$ mapping onto it.
The immersion $C\to P_i$ has the inclusion as a section, so $C=P_i$
by uniqueness of path lifts starting in the section. Any additional
component would have nonzero rational first homology by strict
negativity. Its image would lie in the image of a different summand,
contrary to injectivity of $H_1(W_0;\Q)\to H_1(X_A;\Q)$.
\end{proof}

\section{Second homology in the pullback}\label{blob:intersections}

Let $A,B\le G$ be finitely generated and put $Y=X_A\times_X X_B$.
For each face $f$ of $X$ let $n_A(f)$ count its lifts in
$\mathcal P(X_A)$, and similarly for $B$. As in \sect{hn:start},
write $L_g=A\cap gBg^{-1}$. In ordinary rational homology we have
\begin{equation}\label{blob:pullback}
 \sum_{AgB\in A\backslash G/B} b_2(L_g;\Q)
 \ \le\ \area(\mathcal P(Y))
 \ \le\ \sum_f n_A(f)n_B(f)
 \ \le\ \frac{\bar b(A)\bar b(B)}{\kappa^2}.
\end{equation}

Indeed Proposition~\ref{blob:union} for $A=1$ excludes blobs in
$\widetilde X$, so the contraction in Lemma~\ref{fill:dim} leaves
$\widetilde X$ unchanged. Thus $X$ is aspherical. The components of
$Y$ are classifying spaces for the $L_g$, one per double coset.
Each finite cellular $2$-cycle is supported on blobs, since an edge
with just one side in its support would have nonzero boundary
coefficient. This gives the first inequality. Every blob in $Y$
projects to blobs in both covers. A face of $Y$ is determined by
the pair of its projections, giving the second inequality. For the
last, bound the sum of products by the product of the sums and
apply Proposition~\ref{blob:union}.

If the face perimeters are at most $p$, the sum of the generator
ranks of the noncyclic freely indecomposable Grushko factors of
all the $L_g$ is at most $(p/2)\area(\mathcal P(Y))$. Indeed the
$L_g$ are finitely generated by Theorem~\ref{ni:main} and the
\hyperref[hn:intersections]{intersection argument} in \sect{hn:geometry}. Apply Proposition~\ref{blob:union} in each
component and use additivity of generator rank under free products.
Each edge of the blob union accounts for at least two sides.

\step{A circle missed by both cores}\phantomsection\label{blob:circle}
Let $S_1,S_2$ be closed orientable surfaces of genus two. In each
choose a separating circle $c_i$ cutting $S_i$ into two once-punctured
tori. Attach the ends of an annulus homeomorphically to $c_1,c_2$,
and triangulate compatibly to obtain $X$. With basepoints joined
across the annulus, normal forms give
\[
       G=A*_C B,\qquad A=\pi_1S_1,\quad B=\pi_1S_2,\quad
       A\cap B=C\cong\Z .
\]

To check negative immersions, take the union of the closed faces
in a finite connected collapsed immersion. Away from the gluing
circles its vertex links are circles. Over a gluing circle the link
embeds in a theta graph, with one path for each incident piece.
Having neither leaves nor isolated vertices, it consists of at least
two whole paths between the poles. Thus the preimages of the gluing
circles in the face union are circles. Separating the sheets along
them gives finite covers of the five pieces, since each link path
gives a half-disc neighbourhood.

Let $d$ be the total degree over the four punctured tori and $a$
the degree over the annulus. Each end of an annular sheet meets a
torus sheet, as only one path of the theta graph belongs to the
annulus. Counting boundary degrees gives $2a\le d$. Gluing along
circles gives Euler characteristic $-d$. If $M$ is the largest
number of faces of a piece, the area is at most $M(d+a)\le 3Md/2$.
When there are faces the remaining graph cannot increase Euler
characteristic. A collapsed connected graph other than a point
has a circuit. This proves the point convention with $\kappa=2/(3M)$.

In $X_A$ the distinguished surface vertex carries a copy of $S_1$.
Every other vertex stabilizer for $A$ in the Bass--Serre tree is
contained in a cyclic edge stabilizer, since it fixes the path to
the distinguished vertex. No blob can contain a punctured-torus
sheet there. Its nonabelian fundamental group would inject into
that stabilizer by the covering map and the surface splitting.
Nor can a blob use an annular sheet, which requires torus sheets
at both ends. Hence $\mathcal P(X_A)=S_1$ and similarly
$\mathcal P(X_B)=S_2$. These two blob cores have empty fibre product
over $X$, although the based component of the pullback of the
covers has infinite cyclic fundamental group.

\section{Counting bridges by height}\label{bridge:trees}

In the \hyperref[hn:constant]{constant term argument} of
\sect{hn:geometry} each rectangle had its own bottom edge.
We use the same free factor to count intersections in trees.

Consider the HNN extension
\begin{equation}\label{bridge:split}
 G=\langle V,t\mid t^{-1}ht=\phi(h),\ h\in H\rangle,\qquad
 V=H*F(Y),
\end{equation}
where $V$ is free of finite rank and $\phi:H\hookrightarrow V$ is
an injection. In Theorem~\ref{model:virtual}(iv) both associated
subgroups were free factors. Here we require this only of $H$.
Assume that $G$ is hyperbolic and $V$ is quasiconvex in $G$.

As in \sect{hn:start} write $\beta(A)=b^{(2)}_1(A)$ and
$L_g=A\cap gBg^{-1}$. Take one $g$ per double coset $AgB$ in $G$.
Let $G$ act on $G\times Y$ by left multiplication on the first
coordinate. Call $y$ the \emph{colour} of $(g,y)$.

\begin{theorem}\label{bridge:main}
To each quasiconvex subgroup $A\le G$ we can assign an $A$-invariant
set $\mathcal B(A)\subseteq G\times Y$ such that
\[
 |A\backslash\mathcal B(A)|=\beta(A),\quad
 \mathcal B(gAg^{-1})=g\mathcal B(A),\quad
 A\le B\ \Longrightarrow\ \mathcal B(A)\subseteq\mathcal B(B).
\]
If $b_y(A)$ counts the $A$-orbits of colour $y$, then for quasiconvex
$A,B\le G$ we have
\begin{equation}\label{bridge:colour}
 \sum_{AgB}\beta(L_g)
 \le \sum_{y\in Y} b_y(A)b_y(B)
 \le \beta(A)\beta(B).
\end{equation}
\end{theorem}

In a tree with a total order on its edges, a \emph{bridge} is the
greatest edge on some bi-infinite reduced path. Dicks
\cite[p.~2]{bridgeD} counted bridges in his simplification of
Mineyev's proof \cite{hnMineyev} for free groups. The edges of our
Bass--Serre tree can have nontrivial stabilizers. We replace it by
a family of trees with trivial edge stabilizers and count bridges
at each height.

\step{The construction} Let $q:G\to\Z$ send $t$ to one and $V$ to zero. Give the
vertex $gV$ of the Bass--Serre tree $T$ height $q(g)$. Orient $gH$ from $gV$ to
$gtV$. Fix $k\in\Z$. For a component $C$ of the full subforest on heights $\ge k$,
call its vertices of height $k$ the \emph{bottom} and the components at heights
$\ge k+1$ its \emph{children}.

Collapse the children to points. At a bottom vertex $gV$ the outgoing edges are
indexed by $gvH$ for $v\in V$. Replace this star by the Bass--Serre tree of
$V=H*F(Y)$ with one vertex group $H$ and one loop with trivial group for each $y\in
Y$. Its vertices $gvH$ correspond to the outgoing edges. Identify each with the
child reached by that edge. The edges are
\[
               (gv,y)\colon\quad gvH\longrightarrow gvyH,\qquad y\in Y.
\]
Distinct upward edges at $gV$ lead to distinct children, since $T$ has no circuits.
The result $S_C$ is a tree with one vertex per child. Indeed, we have replaced each
bottom vertex by a tree and contracted the attaching edges. Different stars can
meet the same child, but every labelled edge survives. If $Y$ is empty then $S_C$
is a point.
\begin{center}
\begin{minipage}{\linewidth}\centering
\begin{tikzpicture}[x=.94cm,y=.86cm,thick,draw=crossref,every node/.style={font=\small}]
\foreach \x/\name in {0/1,1.55/2,3.1/3,4.65/4}{
\draw[crossref] (\x,1.15) -- (2.32,0);
\fill[paperref] (\x,1.15) circle (2.8pt) node[above=3pt] {$D_{\name}$};
}
\fill[crossref] (2.32,0) circle (2.8pt) node[below=2pt] {$gV$};
\draw[->,paperref,very thick] (5.4,.6)--(6.9,.6);
\draw[crossref] (7.75,.55)-- (9.5,.55)--(11.35,1.25);
\draw[crossref] (9.5,.55)--(11.35,-.25);
\foreach \x/\y/\name/\pos in {7.75/.55/1/above,9.5/.55/2/above,11.35/1.25/3/right,11.35/-.25/4/right}{
\fill[paperref] (\x,\y) circle (2.8pt) node[\pos=3pt] {$D_{\name}$};}
\node[below=2pt,paperref] at (8.6,.55) {$(gv,y)$};
\end{tikzpicture}\par\smallskip

{\small A finite part of one star. The $D_i$ denote children on both sides.}
\end{minipage}
\end{center}
\noindent Each $(g,y)$ occurs once, at the height of $gV$. Translation by $a\in G$
carries $S_C$ to $S_{aC}$ and $(g,y)$ to $(ag,y)$. Thus $G$ acts freely on the
disjoint union of the edge sets of the $S_C$.

To count bridge orbits in the presence of vertex stabilizers
we adapt the argument of Dicks \cite[p.~2]{bridgeD} and
Antol\'in--Martino--Schwabrow \cite[Theorem~3.8]{bridgeAMS}.

\begin{lemma}\label{bridge:count}
Let a torsion-free group $P$ act without inversions on a tree with trivial edge
stabilizers and an invariant total order on edges. Let $s$ be the rank of the free
group obtained by killing the vertex stabilizers, and let $d_+$ count the vertex
orbits with nontrivial stabilizer. Suppose both numbers are finite. The number of
bridge orbits in the minimal subtree is
\[
                        s+d_+-1+\mathbf{1}_{P=1},
\]
with zero bridges by convention for an elliptic action.
\end{lemma}

\begin{proof}
If $P$ fixes a vertex, then $s=0$ and $d_+$ is one or zero according as $P\ne1$ or
$P=1$. Otherwise $P$ contains a translation, since each nonidentity elliptic has a
unique fixed vertex and elliptics with disjoint fixed sets have hyperbolic product.
Thus there is a minimal subtree $M$, the union of the axes of translations. Every
nontrivial vertex stabilizer fixes a unique vertex and that vertex belongs to $M$,
by nearest-point projection.

By Bass--Serre theory, $P$ is generated by suitable representatives of these
stabilizers and $s$ free letters. Hence $P\backslash M$ is finite. Indeed, join a
base vertex in $M$ to the indicated fixed vertices and to its translates by the
free letters. The translates of these paths form a connected invariant subtree. For
an element of a vertex stabilizer, the path to its fixed vertex and the translate
of this path join the base vertex to its image.

Cut $M$ at all open bridges. Call the remaining components islands. For each island
$I$ its stabilizer $P_I$ is nontrivial. Otherwise $I$ and the oriented edges
leaving it inject into their respective finite orbit sets. There must be an edge
leaving $I$ since $P\ne1$. Choose the least edge leaving $I$ and a line on which it
is greatest. After crossing that edge, the ray entering $I$ could leave only by a
smaller edge. Thus $I$ contains a ray, contrary to its finiteness.

If $P_I$ has no hyperbolic element it fixes a vertex in $I$, by the same fixed
point argument and projection to $I$. Otherwise it has an axis in $I$. Two distinct
axes cannot share a ray, since the commutator of the translations would fix a tail,
hence be trivial. Commuting translations have the same axis.

On each axis choose the end towards which the greatest edges of consecutive
translated periods decrease. This is possible by order invariance. Any ray to that
end along the axis has a greatest edge. With two distinct axes the line joining
these chosen ends would have a greatest edge in $I$, which is impossible.
Conjugation by $P_I$ permutes its axes, so $P_I$ preserves a single axis. It acts
faithfully on it by freeness on edges. Torsion-freeness rules out reflections.
Hence it is infinite cyclic.

The quotient $P_I\backslash I$ embeds in $P\backslash M$, since translates of an
island are equal or disjoint. By Bass--Serre theory it is either a tree with one
nontrivial vertex group, or a graph of rank one with trivial vertex groups. In
either case the edge count equals the vertex count minus the number of nontrivial
vertex groups. Sum over island orbits. Every vertex stabilizer preserves its
island, so the nonbridge edges number $|V(P\backslash M)|-d_+$ downstairs.
Subtracting from $|E(P\backslash M)|$ gives $s+d_+-1$.
\end{proof}

\step{The free group case}\phantomsection\label{bridge:free}
Here is the entire deduction of the strengthened Hanna Neumann
inequality from Lemma~\ref{bridge:count}. In the Cayley tree of a
free group $F$ order edges first by basis label, then by a left
order on their initial vertices, orienting by the basis.
For $1\ne P\le F$ write $T_P$ for its minimal subtree and take
$T_1$ empty. For finitely generated $A,B\le F$ take one $g$ per
double coset. Since $T_{L_g}\subseteq T_A\cap gT_B$ by inclusion
of axes, there is a map
\[
 \coprod_{AgB}L_g\backslash E(T_{L_g})
 \longrightarrow (A\backslash E(T_A))\times(B\backslash E(T_B)),
 \qquad [e]\longmapsto([e],[g^{-1}e]).
\]
If $e'=ae$ and $g'^{-1}e'=bg^{-1}e$ for $a\in A$, $b\in B$,
freeness on edges gives $g'=agb^{-1}$. Hence $g'=g$ and $a\in L_g$,
proving injectivity. The target is finite since the two quotient
graphs are finite cores. Thus each nontrivial $L_g$ has finite
core and is finitely generated.

A line witnessing a bridge still witnesses it in any larger subtree.
Restrict the injection to bridges. As all vertex stabilizers are
trivial, the lemma counts exactly $\max\{0,\rank P-1\}$ bridge
orbits for each of these subgroups $P$. Thus we obtain
\eqref{hn:product}, even with the product restricted to pairs of
bridge orbits of the same label. This is the
\hyperref[hn:matching]{matching argument} of \sect{hn:marks}
with actual edges. For the trees $S_C$ we must also count the
vertex orbits with nontrivial stabilizer.

\Needspace{7\baselineskip}
\section{Cancellation between consecutive heights}\label{bridge:heights}

\step{Ordering the edges} Order $G\times Y$ first by the colour $y$ in a fixed
order on $Y$, then by a left order on $G$. To see that $G$ admits such an order,
observe that $\ker q$ is locally free. Its graph of groups is a line. On a finite
interval build downwards, attaching each new group along one of its free factors.
Every nontrivial finitely generated subgroup of $G$ therefore maps onto $\Z$,
either by height or by freeness. In particular $G$ is torsion-free.

Given finitely many nonidentity elements, replace some by their inverses so that no
nonempty product is trivial. Indeed, map their group onto $\Z$, make each nonzero
image positive, and repeat on the shorter list in the kernel. Compactness of the
space of sign choices gives simultaneous choices for all nonidentity elements.
Exactly one of $g,g^{-1}$ is chosen for each $g\ne1$. If $g,h$ are chosen then
$gh\ne1$ and $(gh)^{-1}$ cannot be chosen. Thus the chosen elements form a positive
cone.

\step{Marking bridges} Fix a quasiconvex $A\le G$. For a subtree, vertex or edge
$D$ of $T$, let $A_D$ be its stabilizer in $A$. For each level $k$ and component
$C$ as in \sect{bridge:trees}, let $P=A_C$ act on $S_C$. Mark the bridges in the
minimal $P$-subtree, marking none if $P$ fixes a vertex. Let $\mathcal B(A)$ be the
union of the marked edges over all levels and components. We have
\[
 A\le B\ \Longrightarrow\ \mathcal B(A)\subseteq\mathcal B(B),\qquad
 \mathcal B(gAg^{-1})=g\mathcal B(A).
\]
Indeed, every axis for a subgroup is also an axis for the larger group. Thus the
minimal subtree for the subgroup, when it has an axis, lies in the larger minimal
subtree. The line witnessing a bridge survives. Left translation respects the order
and carries the construction at height $k$ to that at height $k+q(g)$.

Write $b_C$ for the number of $P$-orbits of marks in $S_C$. By
Lemma~\ref{bridge:count}, once we check finiteness of $s,d_+$ for this action,
\[
                 b_C=s+d_+-1+\mathbf{1}_{P=1}.
\]
Each child $D$ has a unique parent $C$, so $A_D\le P$. Thus $d_+$ counts the
$P$-orbits of children $D$ with $A_D\ne1$.

\step{A finite computation} Choose a nonempty $A$-invariant subtree $R\subseteq T$
with finite quotient containing every vertex with nontrivial $A$-stabilizer.
Indeed, $A,V$ are quasiconvex, as is the free factor $H$ of $V$. Hence the vertex
and edge stabilizers in $A$ are finitely generated. Only finitely many vertex
orbits have nontrivial stabilizer, by the \hyperref[hn:intersections]{short
representative argument} in \sect{hn:geometry} applied to $A$ and $V$.
That argument uses only hyperbolicity, torsion-freeness and
quasiconvexity of these two subgroups. Take the $A$-translates of a base vertex and of
paths from it to its generator translates and to representatives of the indicated
vertex orbits.

Every $C$ with $A_C\ne1$ meets $R$. Otherwise $A_C$ fixes the endpoint in $C$ of
the unique shortest segment to $R$, placing that vertex in $R$. This also applies
to children.

If $C$ misses $R$, then $P=1$ and $b_C=0$. Otherwise collapse each nonempty $D\cap
R$ in $C\cap R$ to a vertex. The quotient by $P$ is a finite connected graph of
groups with bottom vertices $v$, child vertices $D$ and outgoing edges $e$. An
$A$-translation between two bottom vertices or two outgoing edges there preserves
$C$, since it preserves their height. Thus there are finitely many such orbits
under $P$. Every child in this quotient is incident to an edge unless the graph is
a point. In particular $d_+$ is finite.

\step{The free quotient} To compute $s$, kill all child stabilizers in this
presentation of $P$. At $v$ the outgoing edge groups form, up to individual
conjugacy, a family of simultaneous free factors of $A_v$. This is the Kurosh
subgroup theorem applied to $A_v$ inside the conjugate of $H*F(Y)$. We take one
edge for each $A_v$-orbit of outgoing edges in $C\cap R$ at $v$. All nontrivial
outgoing groups occur, since both endpoints of such an edge lie in the subtree $R$.
Thus the residual vertex rank is $\rank A_v-\sum_{e\in E_v}\rank A_e$, where $E_v$
denotes these edge representatives. The stable letters are then free.

On $S_C$ killing the child stabilizers kills all vertex groups. The same quotient
of $P$ is obtained using $C\cap R$, since every child missing $R$ has trivial
stabilizer. In the finite graph of groups obtained from $C\cap R$ we have the
remaining bottom groups and one free letter per edge outside a spanning tree. Write
$d$ for the number of child orbits meeting $R$ and $\#v,\#e$ for the numbers of
bottom vertices and outgoing edges in this graph. Thus
\[
       s=\#e-\#v-d+1+\sum_v \rank A_v-\sum_e\rank A_e .
\]
Substituting in Lemma~\ref{bridge:count} gives
\begin{equation}\label{bridge:cancel}
 b_C=\sum_v(\rank A_v-1)-\sum_e(\rank A_e-1)
             +\mathbf{1}_{A_C=1}-\sum_D\mathbf{1}_{A_D=1}.
\end{equation}
The three sums are over bottom vertices, outgoing edges and children in that
quotient, respectively. Trivial groups have rank zero. The last sum equals $d-d_+$.

\step{Why cancellation is finite} If $A\cap\ker q=1$, all $A_C$ are trivial since
stabilizing a component preserves its minimum height. No edge is marked, and $A$ is
cyclic or trivial. Thus the count is $\max\{0,-\chi(A)\}$ in this case. Otherwise
fix $1\ne a\in A\cap\ker q$. Take representatives $r_i$ of the finitely many vertex
orbits of $R$ under $A$. Put $m=\max_i d_T(r_i,ar_i)$. If $r=b r_i\in C\cap R$ has
height at least $k+m$, the path from $r$ to $bab^{-1}r$ stays at height at least
$k$. Thus $bab^{-1}\in A_C$. So a component meeting $R$ with trivial stabilizer is
determined up to translation by a vertex orbit and a height difference in $[0,m)$.
There are finitely many such orbits, none if $m=0$. The vertex and edge sums have
finite support separately since $A\backslash R$ is finite.

\step{Summing over components} Sum \eqref{bridge:cancel} over representatives $C$
of the $A$-orbits of components meeting $R$. Every such component occurs exactly
once as a child, up to the parent stabilizer. The last two terms cancel, and the
$b_C$ count precisely the $A$-orbits of marked edges. Every vertex and every
oriented upward edge of $R$ is counted exactly once modulo $A$. We obtain
\[
 |A\backslash\mathcal B(A)|=\sum_{[C]} b_C
     =\sum_{v\in A\backslash R}(\rank A_v-1)
         -\sum_{e\in A\backslash R}(\rank A_e-1)
     =-\chi(A)
\]
for $A\cap\ker q\ne1$. The Euler formula is that of the finite graph of finite-rank
free groups. The trivial group has no marks. Thus the count gives
$\max\{0,-\chi(A)\}$ in every case.

\section{The intersection bound by colour}\label{bridge:intersections}

\step{A rotation argument}
To identify the count with $\beta(A)$, it remains to prove
$\beta(A)=-\chi(A)$ when $A\ne1$. We use height on $\ell^2$-chains.
Compare the \hyperref[hn:constant]{constant term argument}
in \sect{hn:geometry}.

Realize $A\backslash R$ as a finite aspherical graph of spaces with roses for the
vertex and edge groups. At each vertex the Kurosh decomposition in
\sect{bridge:heights} gives a basis containing bases of the outgoing edge groups
after individual conjugations. Choose the base paths to realize these conjugations.
Attach the bottoms of the cylinders by inclusion of the corresponding disjoint sets
of petals. Thus every rectangle has its own bottom edge.

Give each lifted rectangle the height of its bottom vertex in $R$. Project the
$\ell^2$ two-boundary onto the bottom edges, identifying them equivariantly with
their rectangles, with incidence $+1$. This gives $1+T_1$ where every term of $T_1$
raises height by one. For $|z|=1$ let $U_z$ multiply the basis vector at height $j$
by $z^j$. Then
\[
     U_zT_1U_z^{-1}=zT_1,\qquad U_za=z^{q(a)}aU_z\quad(a\in A).
\]
In particular the conjugate by $U_z$ of an $A$-equivariant operator is still
$A$-equivariant. Conjugating the kernel projection for $1+T_1$ by $U_z$ gives that
for $1+zT_1$ without changing its diagonal entries. Thus their von Neumann
dimensions agree. For $N$ distinct values of $z$ these kernels are eigenspaces for
distinct eigenvalues $-z^{-1}$. Addition from their external direct sum is
equivariant and injective. By polar decomposition,
\[
 N\dim_A\ker(1+T_1)\le \#\{\text{rectangle orbits}\}.
\]
As $N$ is arbitrary, $\ker(1+T_1)=0$ by faithfulness. Hence $b_2^{(2)}(A)=0$. Since
$A$ is infinite the $L^2$ Euler formula gives the desired equality.

\step{Dicks's last step} We apply the \hyperref[bridge:free]{free group
argument} to the disjoint union of the edge sets of the $S_C$.
For quasiconvex $A,B\le G$ put $L_g=A\cap gBg^{-1}$.
The \hyperref[hn:intersections]{intersection argument}
of \sect{hn:geometry} gives quasiconvexity of $L_g$. With one representative per double coset there is
an injection
\[
 \coprod_{AgB} L_g\backslash\mathcal B(L_g)
  \longrightarrow
    (A\backslash\mathcal B(A))\times(B\backslash\mathcal B(B)),\qquad
 [e]\longmapsto ([e],[g^{-1}e]).
\]
It is well defined by monotonicity and equivariance. If $e'=ae$ and $g'^{-1}e'=bg^{-1}e$, freeness on edges gives
$g'=agb^{-1}$. Thus the representatives agree and $a\in L_g$.
Both images have the colour of $e$, so
\[
             \sum_{AgB} b_y(L_g)\le b_y(A)b_y(B).
\]
Sum over $y\in Y$ to obtain \eqref{bridge:colour}, since
$\sum_y b_y(A)=\beta(A)$. This proves Theorem~\ref{bridge:main}.

\step{Where quasiconvexity enters}
The count uses finite generation of $A$ and its vertex and edge
stabilizers, and finiteness of the vertex orbits with nontrivial
stabilizer. Quasiconvexity gives these properties also for $B$
and each $L_g$.

\step{Finite index}
Suppose now that $U\triangleleft G$ has index $n$ and admits the
splitting \eqref{bridge:split} with the hypotheses of
Theorem~\ref{bridge:main}. Put $A_0=A\cap U$ and $B_0=B\cap U$.
Suppose $A_0$ and $B_0$ are quasiconvex in $U$.

Take $X=G/A$ and $Z=G/B$. The \hyperref[vfhn:restriction]{restriction calculation} in
\sect{vfhn:section} gives $b_U(W)=n b_G(W)$ for any $G$-set $W$.
The point stabilizers in $U$ on $X$ and $Z$ are conjugates
of $A_0$ and $B_0$ by elements of $G$. All are quasiconvex in $U$,
since conjugation by an element of $G$ induces an automorphism of $U$.
Apply \eqref{bridge:colour} to each pair of $U$-orbits and add to get
\[
 n\sum_{AgB}\beta(L_g)=b_U(X\times Z)
 \le b_U(X)b_U(Z)=n^2\beta(A)\beta(B).
\]
This gives a factor of $n$. For torsion-free hyperbolic,
locally quasiconvex, virtually compact special $G$,
Theorem~\ref{hn:main} gives constant one for all finitely generated
$A,B\le G$.

\needspace{32\baselineskip}
\section{The obstruction for a given splitting}\label{geom:obstruction}
In Theorem~\ref{model:virtual} we passed to finite index to
obtain a splitting. Suppose instead that we are given a splitting
as in \eqref{bridge:split}. We orient its edges with the free
factor at the bottom. When can we apply Theorem~\ref{bridge:main}
to all finitely generated subgroups?

By Corollary~\ref{ht:partial}, we can replace quasiconvexity of
$V$ in condition~(1) below by finite height of $V$ in $G$.

\begin{corollary}\label{geom:oneside}
Let $G$ be an HNN extension of a finite-rank free group $V$ with
one associated subgroup a free factor of $V$. The following are
equivalent.
\begin{enumerate}
\item $G$ is hyperbolic and $V$ is quasiconvex in $G$.
\item The splitting is acylindrical.
\item There is a bound on the lengths of directed segments with
nontrivial stabilizer.
\item $G$ has a model with negative immersions.
\item $G$ contains no ascending HNN extension of a nontrivial
finite-rank free group by an injective endomorphism.
\end{enumerate}
In this case $G$ is locally quasiconvex and virtually compact special.
For finitely generated $A,B\le G$, each $A\cap gBg^{-1}$ is finitely
generated, and only finitely many $AgB$ give nontrivial intersections.
\end{corollary}
\begin{proof}
A finite-order element fixes a vertex and so is trivial.
Assume (1). If $h\ne1$ fixes the vertices $g_iV$ of a segment,
then the coset $g_iV$ contains $h^ng_i$ for every $n\in\Z$. A
geodesic between the limit points of $h$ stays uniformly close to
each of these cosets by quasiconvexity. A ball of fixed radius about
one point on the geodesic meets them all. Its cardinality bounds
the number of vertices. This proves (2), which implies (3).

Orient the splitting with the free factor at the bottom.
Under (3), \sect{fill:realize} realizes this splitting by a partial
immersion of finite directed height. Its mapping torus has negative
immersions by Lemma~\ref{fill:bni}, proving (4). Under (4),
Theorem~\ref{ni:main} gives
hyperbolicity, local quasiconvexity and virtual compact specialness.
In particular $V$ is quasiconvex. The intersection assertions follow from the
\hyperref[hn:intersections]{quasiconvex subgroup argument}
of \sect{hn:geometry}.

Moreover (4) implies (5) by Corollary~\ref{ni:eulerobs}.
Indeed the mapping torus of a graph map realizing the injective
endomorphism is a finite classifying space of Euler characteristic
zero, by its tree of contractible spaces. The group is noncyclic
since its height kernel contains the nontrivial base.

It remains to prove (5) implies (3). We adapt the \hyperref[fill:blocks]{repeated-block argument}
of Lemma~\ref{fill:section}, using only one free-factor end.
The stabilizer of a directed segment is a free factor of its initial
vertex group. Induct from the far end. At the second vertex intersect
the stabilizer of the remaining segment with the incoming edge group.
By Kurosh this is a free factor of that edge group. Transport it to
the initial vertex and use transitivity of free factors. For each
fixed length there are only finitely many orbits of directed segments
with nontrivial stabilizer, by the same finite core product argument
as in Lemma~\ref{fill:section}. At the last vertex of a prefix
we need only finite generation of its stabilizer.

Suppose (3) fails. Choose $r$ maximal such that there are arbitrarily
long directed segments on which every positive-length subsegment
has stabilizer of rank at least $r$. Then $1\le r\le\rank V$.
For some $k$, every length-$k$ block in such a segment contains
a positive-length subsegment of stabilizer rank exactly $r$.
Otherwise the defining property holds for $r+1$.

Take more disjoint length-$k$ blocks than there are relevant orbits
of lengths $1,\ldots,k$. Two of the chosen subsegments are translates
$I$ and $gI$ in that order. Write $P=\Stab(I)$. The stabilizer of
their span is a free factor of $P$ by the common initial vertex and
Kurosh. It has rank at least $r=\rank P$, so it equals $P$. Thus
$P\le gPg^{-1}$. Since $g$ has positive height, $\langle P,g\rangle$
is the ascending HNN extension defined by $p\mapsto g^{-1}pg$.
Indeed a normal form $g^i p g^{-j}$ with $i,j\ge0$ can be trivial
only if $i=j$ by height and then $p=1$. This contradicts (5).
\end{proof}

If both ends are free factors, the same argument at the terminal
vertex gives $P=gPg^{-1}$. In this case one can replace (5) by
the exclusion of $F_r\rtimes\Z$ for $1\le r<\infty$, as in
Theorem~\ref{model:virtual}.

Here is a direct route from (2) to local quasiconvexity.
Both associated subgroups are finitely generated, hence quasiconvex
in $V$. Apply \hyperref[ni:combination]{combination} as in \sect{ni:secgeom} to obtain (1).
Proposition~\ref{ni:awedge} applied to the realization of
\sect{fill:realize} gives finite generation of $A\cap gVg^{-1}$
for each finitely generated $A$ and each $g\in G$.
The \hyperref[ni:chords]{chord argument} of \sect{ni:secgeom} now applies.
Thus the bridge count in Theorem~\ref{bridge:main} works for every pair
of finitely generated subgroups in this case.


\begin{thebibliography}{99}
\setlength{\baselineskip}{11.3pt}
\setlength{\itemsep}{.65pt plus .4pt minus .4pt}
\setlength{\parskip}{0pt}

\bibitem{niAW}
B.~Abdenbi and D.~T.~Wise, \emph{Negative immersions and finite height mappings},
\href{https://doi.org/10.1007/s11856-026-2902-y}{Israel J. Math. \textbf{275} (2026), 889--910}.
Numbering from \arxivref{2309.15961v2}.

\bibitem{fillAg}
I.~Agol, \emph{Criteria for virtual fibering}, \arxivref{0707.4522}.

\bibitem{hnAJ}
Y.~Antol\'in and A.~Jaikin-Zapirain,
\emph{The Hanna Neumann conjecture for surface groups},
Compos. Math. \textbf{158} (2022), 1850--1877.

\bibitem{bridgeAMS}
Y.~Antol\'in, A.~Martino and I.~Schwabrow,
\href{https://doi.org/10.4310/MRL.2014.v21.n4.a2}{\emph{Kurosh rank of intersections of subgroups of free products of right-orderable groups}},
Math. Res. Lett. \textbf{21} (2014), no.~4, 649--661.

\bibitem{AFW}
M.~Aschenbrenner, S.~Friedl and H.~Wilton, \emph{3-Manifold Groups}, EMS Ser. Lect. Math., 2015.

\bibitem{AL}
G. Avramidi and W. L\"uck, \emph{$L^2$-Betti numbers in prime characteristic and a conjecture of Wise}, \href{https://arxiv.org/abs/2602.04655v2}{arXiv:2602.04655v2} (2026).

\bibitem{BIKM}
L.~Bartholdi, V.~Ionin, A.~Kuzminskiy, and R.~Mikhailov,
\emph{On the Whitehead asphericity conjecture},
\href{https://arxiv.org/abs/2612.22493v1}{arXiv:2612.22493v1}, 2026.

\bibitem{niB}
E.~Bering IV, J.~Heikamp, J.~Kohav, N.~Lazarovich and Z.~Munro,
\emph{Ascending chains in 3-manifold and relatively hyperbolic groups},
\arxivref{2603.27447}.

\bibitem{htBest}
M.~Bestvina (collector),
\href{https://www2.math.utah.edu/~bestvina/eprints/questions.pdf}
{\emph{Questions in geometric group theory}}, revision of 22 August 2000.

\bibitem{niBF}
M.~Bestvina and M.~Feighn, \emph{A combination theorem for negatively
curved groups}, J. Differential Geom. \textbf{35} (1992), 85--101.
See also the \href{https://doi.org/10.4310/jdg/1214458531}{addendum and correction}, Theorem~1.2.

\bibitem{BS}
R.~Bieri and R.~Strebel, \href{https://doi.org/10.5169/seals-40766}{\emph{Almost finitely presented soluble groups}}, Comment. Math. Helv. \textbf{53} (1978), 258--278.

\bibitem{fillBow}
B.~H.~Bowditch, \emph{A short proof that a subquadratic isoperimetric inequality implies a linear one},
Michigan Math. J. \textbf{42} (1995), 103--107.

\bibitem{BH}
M.~R. Bridson and A. Haefliger,
\emph{Metric spaces of non-positive curvature},
Grundlehren der mathematischen Wissenschaften \textbf{319},
Springer-Verlag, Berlin, 1999.

\bibitem{htBr}
P.~Brinkmann, \emph{Hyperbolic automorphisms of free groups},
\arxivref{math/9906008}.

\bibitem{Brodskii}
S.~D. Brodski\u{\i},
\emph{Equations over groups, and groups with one defining relation},
Sibirsk. Mat. Zh. \textbf{25} (1984), no.~2, 84--103 (Russian).

\bibitem{CWT}
M. Chemtov and D.\,T. Wise, \emph{Nonpositive towers in Bing's neighborhood}, Proc. Amer. Math. Soc. Ser. B \textbf{13} (2026), 1--8. Numbering from \href{https://arxiv.org/abs/2210.01395v2}{arXiv:2210.01395v2}.

\bibitem{CWN}
M.~Chemtov and D.~T.~Wise, \emph{Nonpositive near-immersions and quotients}, manuscript, May 2026.

\bibitem{htCW}
H.~K.~Chong and D.~T.~Wise,
\emph{Embedding partial HNN extensions in ascending HNN extensions},
\arxivref{2408.00453}.

\bibitem{CohnFree}
P.~M. Cohn, \emph{On the free product of associative rings},
Math. Z. \textbf{71} (1959), 380--398.

\bibitem{Cohn}
P.~M. Cohn, \emph{Free ideal rings and localization in general rings},
New Mathematical Monographs \textbf{3}, Cambridge University Press,
Cambridge, 2006.

\bibitem{CT}
J. M. Corson and B. Trace,
\emph{Diagrammatically reducible complexes and Haken manifolds},
J. Austral. Math. Soc. Ser. A \textbf{69} (2000), 116--126.

\bibitem{Dicks}
W. Dicks, \emph{The HNN construction for rings},
J. Algebra \textbf{81} (1983), no.~2, 434--487.

\bibitem{bridgeD}
W.~Dicks, \href{https://mat.uab.cat/~dicks/SimplifiedMineyev.pdf}{\emph{Simplified Mineyev}},
5 June 2012 revision of the note of 17 May 2011.

\bibitem{DHS}
W. Dicks, D. Herbera and J. S\'anchez,
\emph{On a theorem of Ian Hughes about division rings of fractions},
Comm. Algebra \textbf{32} (2004), no.~3, 1127--1149.
\doiref{10.1081/AGB-120027970}.

\bibitem{DFJ}
N.~M.~Dunfield, S.~Friedl and N.~Jackson, \href{https://arxiv.org/abs/1108.3045}{\emph{Twisted Alexander polynomials of hyperbolic knots}}, Exp. Math. \textbf{21} (2012), 329--352.

\bibitem{fillDru}
C.~Dru\c{t}u, \emph{C\^ones asymptotiques et invariants de quasi-isom\'etrie pour les espaces m\'etriques hyperboliques},
Ann. Inst. Fourier (Grenoble) \textbf{51} (2001), 81--97.

\bibitem{nphDun}
M.~J. Dunwoody,
\href{https://doi.org/10.1112/plms/s3-38.2.193}{\emph{Accessibility and groups
of cohomological dimension one}},
Proc. London Math. Soc. (3) \textbf{38} (1979), 193--215.

\bibitem{Edmonds}
J.~Edmonds, \emph{Edge-disjoint branchings}, Combinatorial Algorithms (1973), 91--96.

\bibitem{hnFH}
M.~Feighn and M.~Handel, \href{https://arxiv.org/abs/math/9905209}{\emph{Mapping tori of free group automorphisms are coherent}}.

\bibitem{hnFM}
S.~P.~Fisher and I.~Morales,
\emph{The Hanna Neumann conjecture for graphs of free groups with cyclic edge groups},
Compos. Math. \textbf{161} (2025), 1576--1614, \arxivref{2311.12910}.

\bibitem{FisherS}
S.~P. Fisher, \href{https://sampfisher.github.io/PDFs/phd.pdf}{\emph{$L^2$-Betti numbers and kernels of maps to $\mathbb Z$}},
DPhil thesis, University of Oxford, 2025, Appendix~B.3.

\bibitem{FGS}
S.~P. Fisher, G. Gardam and P. S\'anchez-Peralta,
\emph{Stable finiteness and combination theorems for Hughes-free embeddings},
preprint, 25 November 2026. \arxivref{2611.34571}.

\bibitem{FS}
S.~P. Fisher and P. S\'anchez-Peralta,
\emph{Division rings for group algebras of virtually compact special
groups and $3$-manifold groups},
J. Comb. Algebra \textbf{10} (2026), no.~1/2, 153--193.
\doiref{10.4171/JCA/89}.

\bibitem{niFS}
S.~P.~Fisher and P.~S\'anchez-Peralta, \emph{Coherent RFRS groups},
\arxivref{2603.16763}. Appendix A by M.~Linton.

\bibitem{FisherW}
W. Fisher, \emph{Contractible complexes and non-positive immersions}, Ann. Math. Qu\'e. \textbf{49} (2025), 367--373.

\bibitem{FF}
B.~Freedman and M.~H.~Freedman, \href{https://doi.org/10.1016/S0040-9383(97)00007-4}{\emph{Kneser--Haken finiteness for bounded 3-manifolds, locally free groups, and cyclic covers}}, Topology \textbf{37} (1998), 133--147.

\bibitem{fillFV}
S.~Friedl and S.~Vidussi, \emph{Twisted Alexander polynomials detect fibered 3-manifolds},
Ann. of Math. (2) \textbf{173} (2011), 1587--1643.

\bibitem{hnFr}
J.~Friedman, \emph{Sheaves on graphs, their homological invariants, and a proof of the Hanna Neumann conjecture},
Mem. Amer. Math. Soc. \textbf{233} (2014), no.~1100, with an \href{https://mat.uab.cat/~dicks/SimplifiedFriedman.pdf}{appendix by W.~Dicks}.

\bibitem{htGMRS}
R.~Gitik, M.~Mitra, E.~Rips and M.~Sageev,
\emph{Widths of subgroups}, Trans. Amer. Math. Soc.
\textbf{350} (1998), no.~1, 321--329. \doiref{10.1090/S0002-9947-98-01792-9}.

\bibitem{Graeter}
J. Gr\"ater, \emph{Free division rings of fractions of crossed products
of groups with Conradian left-orders},
Forum Math. \textbf{32} (2020), no.~3, 739--772. Numbering from \arxivref{1910.07021}.

\bibitem{fillGM}
D.~Groves and J.~F.~Manning, \emph{Dehn filling in relatively hyperbolic groups},
\arxivref{math/0601311}.

\bibitem{fillHW}
F.~Haglund and D.~T.~Wise, \emph{Special cube complexes},
Geom. Funct. Anal. \textbf{17} (2008), 1551--1620.

\bibitem{HR1}
J.~Harlander and S.~Rosebrock, \href{https://doi.org/10.1016/j.topol.2023.108650}{\emph{The local structure of injective LOT-complexes}}, Topology Appl. \textbf{338} (2023), 108650.

\bibitem{HR2}
J.~Harlander and S.~Rosebrock, \href{https://arxiv.org/abs/2301.05877}{\emph{Relative non-positive immersion}}, arXiv:2301.05877.

\bibitem{HR3}
J.~Harlander and S.~Rosebrock, \href{https://doi.org/10.4153/S0008439526102069}{\emph{Local indicability in the presence of diagrammatic reducibility}}, Canad. Math. Bull. (2026).

\bibitem{Hatcher}
A. Hatcher, \emph{Algebraic topology}, Cambridge University Press, 2002.

\bibitem{Hig}
G. Higman, \emph{Units in group rings}, DPhil thesis,
University of Oxford, 1940.

\bibitem{HowPairs}
J.~Howie, \href{https://doi.org/10.1515/crll.1981.324.165}{\emph{On pairs of $2$-complexes and systems of equations over groups}},
J. Reine Angew. Math. \textbf{324} (1981), 165--174.

\bibitem{HowBrodskii}
J. Howie, \emph{A short proof of a theorem of Brodski\u{\i}},
Publ. Mat. \textbf{44} (2000), no.~2, 641--647.

\bibitem{HowLOT}
J.~Howie, \href{https://doi.org/10.1090/S0002-9947-1985-0779064-8}{\emph{On the asphericity of ribbon disc complements}},
Trans. Amer. Math. Soc. \textbf{289} (1985), 281--302.

\bibitem{HowRibbon}
J.~Howie,
\href{https://msp.org/gtm/1998/01/gtm-1998-01-012p.pdf}{\emph{Minimal Seifert manifolds for higher ribbon knots}},
The Epstein Birthday Schrift, Geom. Topol. Monogr. \textbf{1}
(1998), 261--293.

\bibitem{HuR}
G.~Huck and S.~Rosebrock, \href{https://doi.org/10.1017/S0013091599000474}{\emph{Aspherical labelled oriented trees and knots}}, Proc. Edinb. Math. Soc. \textbf{44} (2001), 285--294.

\bibitem{htHru}
G.~C.~Hruska, \href{https://doi.org/10.2140/agt.2010.10.1807}{\emph{Relative hyperbolicity and relative
quasiconvexity for countable groups}}, Algebr. Geom. Topol. \textbf{10} (2010), 1807--1856.
Numbering from \arxivref{0801.4596v3}.

\bibitem{Hughes}
I. Hughes, \emph{Division rings of fractions for group rings},
Comm. Pure Appl. Math. \textbf{23} (1970), 181--188.

\bibitem{hnProjection}
A.~Jaikin-Zapirain,
\href{https://matematicas.uam.es/~andrei.jaikin/preprints/hannaneumann.pdf}{\emph{Approximation by subgroups of finite index and the Hanna Neumann conjecture}},
Duke Math. J. \textbf{166} (2017), 1955--1987.

\bibitem{JZ}
A. Jaikin-Zapirain, \emph{The universality of Hughes-free division rings},
Selecta Math. (N.S.) \textbf{27} (2021), no.~4, Paper No.~74, 33~pp.
\doiref{10.1007/s00029-021-00691-w}.

\bibitem{hnJZ}
A.~Jaikin-Zapirain, \emph{Free groups are $L^2$-subgroup rigid},
\arxivref{2403.09515}.

\bibitem{JZL}
A.~Jaikin-Zapirain and M.~Linton,
\href{https://doi.org/10.4007/annals.2025.201.3.4}{\emph{On the coherence
of one-relator groups and their group algebras}},
Ann. of Math. (2) \textbf{201} (2025), no.~3, 909--959. We use the numbering of \arxivref{2303.05976}.

\bibitem{JZLA}
A. Jaikin-Zapirain and D. L\'opez-\'Alvarez,
\emph{The strong Atiyah and L\"uck approximation conjectures for
one-relator groups}, Math. Ann. \textbf{376} (2020), nos.~3--4, 1741--1793. We use the numbering of \arxivref{1810.12135}.

\bibitem{Kap}
I. Kaplansky, \href{https://www.nationalacademies.org/read/20747/chapter/2}{\emph{Problems in the theory of rings}},
in \emph{Report of a Conference on Linear Algebras} (Shelter Island, 1956),
National Academy of Sciences--National Research Council,
Washington, DC, 1957, pp.~1--3.

\bibitem{niKap}
I.~Kapovich, \href{https://doi.org/10.1142/S0218196701000553}{\emph{The combination theorem and quasiconvexity}},
Internat. J. Algebra Comput. \textbf{11} (2001), 185--216.

\bibitem{KW}
I.~Kapovich and R.~Weidmann,
\href{https://doi.org/10.1142/S0218196704001682}{\emph{Freely indecomposable groups acting on hyperbolic spaces}},
Internat. J. Algebra Comput. \textbf{14} (2004), 115--171.
Numbering from \arxivref{math/0203015}.

\bibitem{hnKZ}
A.~A.~Klyachko and A.~O.~Zakharov,
\emph{An analogue of the strengthened Hanna Neumann conjecture for virtually
free groups and virtually free products}, Michigan Math. J. \textbf{74} (2024),
347--356, \arxivref{2106.05821}.

\bibitem{KMfree}
I.~Kapovich and A.~Myasnikov, \emph{Stallings foldings and subgroups of free groups},
J. Algebra \textbf{248} (2002), 608--668.

\bibitem{Krogdahl}
S.~Krogdahl, \href{https://doi.org/10.1016/0012-365X(77)90118-2}{\emph{The dependence graph for bases in matroids}}, Discrete Math. \textbf{19} (1977), 47--59.

\bibitem{Lewin}
J. Lewin, \emph{Fields of fractions for group algebras of free groups},
Trans. Amer. Math. Soc. \textbf{192} (1974), 339--346.
\doiref{10.1090/S0002-9947-1974-0338055-4}.

\bibitem{LL}
J. Lewin and T. Lewin, \emph{An embedding of the group algebra of a
torsion-free one-relator group in a field},
J. Algebra \textbf{52} (1978), no.~1, 39--74.

\bibitem{Linnell}
P.~A. Linnell, \emph{Division rings and group von Neumann algebras},
Forum Math. \textbf{5} (1993), no.~6, 561--576.

\bibitem{LinnellLoc}
P.~A.~Linnell, \emph{Noncommutative localization in group rings},
\arxivref{math/0311071}.

\bibitem{Linton}
M.~Linton,
\href{https://doi.org/10.1215/00127094-2024-0040}{\emph{One-relator hierarchies}},
Duke Math. J. \textbf{174} (2025), 747--802.
We use the numbering of \arxivref{2202.11324}, \href{https://arxiv.org/abs/2202.11324v3}{v3 (27 June 2024)}.

\bibitem{niLT}
M.~Linton, \emph{The geometry of subgroups of mapping tori of free groups},
\arxivref{2510.03145}.

\bibitem{htLin}
M.~Linton, \emph{Embedding finitely generated free-by-cyclic groups
in \{finitely generated free\}-by-cyclic groups},
Int. Math. Res. Not. IMRN (2026), no.~4, rnag020.
\doiref{10.1093/imrn/rnag020}. \arxivref{2510.10178}.

\bibitem{Lopez}
D. L\'opez-\'Alvarez,
\href{https://www.icmat.es/Thesis/2021/Tesis_Diego_Lopez_Alvarez.pdf}{\emph{Sylvester rank functions, epic division rings and the strong
Atiyah conjecture for locally indicable groups}},
PhD thesis, Universidad Aut\'onoma de Madrid, 2021.

\bibitem{LW}
L.~Louder and H.~Wilton,
\href{https://doi.org/10.4310/MRL.2020.v27.n5.a9}{\emph{One-relator groups with torsion are coherent}},
Math. Res. Lett. \textbf{27} (2020), 1499--1511.

\bibitem{LWUniform}
L.~Louder and H.~Wilton,
\href{https://doi.org/10.1007/s00222-024-01246-4}{\emph{Uniform negative immersions and the coherence of one-relator groups}},
Invent. Math. \textbf{236} (2024), 673--712.

\bibitem{Lovasz}
L.~Lov\'asz, \emph{On two minimax theorems in graph theory}, J. Combin. Theory Ser. B \textbf{21} (1976), 93--103.

\bibitem{Luck}
W. L\"uck, \emph{$L^2$-Invariants: Theory and Applications to
Geometry and $K$-Theory}, Springer, 2002.

\bibitem{niLu}
W.~L\"uck, \emph{$L^2$-invariants from the algebraic point of view},
\arxivref{math/0310489}.

\bibitem{Malcolmson}
P. Malcolmson, \emph{Determining homomorphisms to skew fields},
J. Algebra \textbf{64} (1980), no.~2, 399--413.

\bibitem{MD}
N. Mghirbi and S. Douglas, \emph{Kaplansky's conjectures fail for
torsion-free hyperbolic groups in positive characteristic},
preprint, 3 November 2026. \arxivref{2611.04599}.

\bibitem{niMW}
J.~Meanwell and D.~T.~Wise, \emph{Compact cores and the Takahasi property
for 2-complexes with negative immersions}, manuscript dated March 2, 2026.

\bibitem{MVW}
A.~Miasnikov, E.~Ventura and P.~Weil, \emph{Algebraic extensions in free groups},
\arxivref{math/0610880}.

\bibitem{hnMS}
D.~Meintrup and T.~Schick, \emph{A model for the universal space for proper actions of a hyperbolic group}, \arxivref{math/0209163}.

\bibitem{hnMin}
A.~Minasyan, \emph{Separable subsets of GFERF negatively curved groups}, \arxivref{math/0502101}.

\bibitem{niMin}
A.~Minasyan, \emph{Virtual retraction properties in groups},
\arxivref{1810.02654}.

\bibitem{hnMineyev}
I.~Mineyev, \emph{Submultiplicativity and the Hanna Neumann conjecture},
Ann. of Math. (2) \textbf{175} (2012), 393--414.

\bibitem{htMitra}
M.~Mitra, \emph{Height in splittings of hyperbolic groups},
Proc. Indian Acad. Sci. Math. Sci. \textbf{114} (2004), no.~1, 39--54.
\arxivref{math/0403125}.

\bibitem{htMut}
J.~P.~Mutanguha, \emph{The dynamics and geometry of free group
endomorphisms}, \arxivref{2005.11896}.

\bibitem{hnHanna}
H.~Neumann, \emph{On the intersection of finitely generated free groups},
Publ. Math. Debrecen \textbf{4} (1956), 186--189. Addendum,
\textbf{5} (1957), 128.

\bibitem{hnWalter}
W.~D.~Neumann, \href{https://www.math.columbia.edu/department/neumann/preprints/genHannahNeumann.pdf}{\emph{On intersections of finitely generated subgroups of free groups}},
in \emph{Groups---Canberra 1989}, Lecture Notes in Math. \textbf{1456},
Springer, 1990, 161--170.

\bibitem{OAI}
OpenAI, \href{https://github.com/openai/math/tree/main/preprints/A-Torsion-Free-Group-Algebra-with-Zero-Divisors-September-23-2026}{\emph{A torsion-free group algebra with zero divisors}},
preprint dated 23 September 2026.
\href{https://github.com/openai/math/blob/main/README.md}{OpenAI Math repository}
and \href{https://github.com/openai/math/blob/main/lean/docs/196.md}{Lean formalization}.

\bibitem{NS}
OpenAI,
\href{https://github.com/openai/math/tree/main/preprints/Nonsingular-systems-of-equations-over-arbitrary-groups-October-5-2026}{\emph{Nonsingular systems of equations over arbitrary groups}},
OpenAI Math Release, preprint, 5 October 2026.

\bibitem{niV}
OpenAI, \href{https://github.com/openai/math/blob/fd4aeeb2ee4fc729c18d98444fed42fd0529eeeb/preprints/Virtual-compact-specialness-of-hyperbolic-one-relator-groups-September-25-2026/paper.pdf}{\emph{Virtual compact specialness of hyperbolic one-relator groups}},
manuscript dated September 25, 2026.

\bibitem{htOs}
D.~V.~Osin, \emph{Relatively hyperbolic groups: Intrinsic geometry,
algebraic properties, and algorithmic problems}, \arxivref{math/0404040}.

\bibitem{niPT}
J.~Peterson and A.~Thom, \emph{Group cocycles and the ring of affiliated operators},
\arxivref{0708.4327}.

\bibitem{SP}
P. S\'anchez-Peralta,
\emph{Universal localizations, Atiyah conjectures and graphs of groups},
Geom. Funct. Anal. \textbf{35} (2025), 842--876.
\doiref{10.1007/s00039-025-00710-4}.

\bibitem{Serre}
J.-P. Serre, \emph{Trees}, translated from the French by J. Stillwell,
Springer-Verlag, Berlin--New York, 1980.

\bibitem{Silver}
D.~S. Silver,
\href{https://doi.org/10.1017/S0305004100071449}{\emph{On the existence of minimal Seifert manifolds}},
Math. Proc. Cambridge Philos. Soc. \textbf{114} (1993), 103--109.

\bibitem{hnSor}
I.~Soroko, \emph{Realizable ranks of joins and intersections of subgroups in free groups},
\arxivref{1901.04463v3}.

\bibitem{niSW}
G.~A.~Swarup, \emph{Delzant's variation on Scott complexity}, \arxivref{math/0401308}.

\bibitem{Takahasi}
M.~Takahasi, \emph{Note on chain conditions in free groups},
Osaka Math. J. \textbf{3} (1951), 221--225.

\bibitem{Wh41}
J.~H.~C.~Whitehead, \href{https://doi.org/10.2307/1968907}{\emph{On adding relations to homotopy groups}},
Ann. of Math. (2) \textbf{42} (1941), 409--428.

\bibitem{Wise03}
D.~T.~Wise, \href{https://doi.org/10.1090/S1079-6762-03-00105-7}{\emph{Nonpositive immersions, sectional curvature, and subgroup properties}},
Electron. Res. Announc. Amer. Math. Soc. \textbf{9} (2003), 1--9.

\bibitem{Wise04}
D.~T.~Wise, \href{https://doi.org/10.1007/s00039-004-0463-x}{\emph{Sectional curvature, compact cores, and local quasiconvexity}},
Geom. Funct. Anal. \textbf{14} (2004), 433--468.

\bibitem{WP}
D.~T.~Wise, \emph{Positive one-relator groups are coherent}, manuscript, September 12, 2003.

\bibitem{Invitation}
D.~T. Wise,
\href{https://doi.org/10.2307/j.ctvthhdvv.16}{\emph{An invitation to coherent groups}},
in \emph{What's Next? The Mathematical Legacy of William P. Thurston},
Ann. of Math. Stud. \textbf{205}, Princeton Univ. Press, 2020, 326--414.

\bibitem{Wise}
D.~T. Wise,
\href{https://doi.org/10.1017/S1474748020000237}{\emph{Coherence, local indicability and nonpositive immersions}},
J. Inst. Math. Jussieu \textbf{21} (2022), 659--674.

\bibitem{niWise}
D.~T.~Wise, \emph{The structure of groups with a quasiconvex hierarchy},
Ann. of Math. Stud. \textbf{209}, Princeton Univ. Press, 2021.
For the formulation used here see E.~Einstein, \arxivref{1903.12284},
Definition~1.1 and Theorem~1.2.

\bibitem{Xie}
X. Xie, \emph{Quasi-isometric rigidity of Fuchsian buildings},
Topology \textbf{45} (2006), 101--169.

\bibitem{Yajima}
T.~Yajima, \href{https://doi.org/10.18910/10894}{\emph{On a characterization of knot groups of some spheres in $R^4$}},
Osaka J. Math. \textbf{6} (1969), 435--446.

\end{thebibliography}
\end{document}